\pdfoutput=1
\documentclass[11pt]{amsart}

\usepackage[margin=1.05in]{geometry}
\usepackage[T1]{fontenc}
\usepackage{lmodern}
\usepackage{microtype}
\usepackage{amsmath,amssymb,amsthm,mathtools}
\usepackage{enumitem}
\usepackage{booktabs,array}
\usepackage{placeins}
\usepackage{xcolor}
\usepackage{tikz}
\usepackage{pgfplots}
\pgfplotsset{compat=1.16}
\usetikzlibrary{arrows.meta,positioning}
\PassOptionsToPackage{obeyspaces}{url}
\usepackage{xurl}
\usepackage[colorlinks=true,linkcolor=blue!45!black,citecolor=blue!45!black,urlcolor=blue!45!black]{hyperref}
\usepackage{bookmark}
\usepackage[capitalise,noabbrev]{cleveref}
\hypersetup{pdftitle={An asymptotic formula for subset sums avoiding a prescribed value, with an extremal theorem on finite abelian groups},pdfauthor={Zhong Zhuang, Shisheng Li, Haijiao Cai, Xicheng Yang}}

\numberwithin{equation}{section}
\allowdisplaybreaks[2]

\newtheorem{theorem}{Theorem}[section]
\newtheorem{lemma}[theorem]{Lemma}
\newtheorem{proposition}[theorem]{Proposition}
\newtheorem{corollary}[theorem]{Corollary}
\theoremstyle{definition}
\newtheorem{definition}[theorem]{Definition}
\theoremstyle{remark}
\newtheorem{remark}[theorem]{Remark}

\newcommand{\N}{\mathbb{N}}
\newcommand{\Z}{\mathbb{Z}}

\newcommand{\R}{\mathbb{R}}

\newcommand{\ind}{\mathbf{1}}

\DeclareMathOperator{\Leb}{Leb}
\DeclareMathOperator{\Stab}{Stab}

\DeclareMathOperator{\lcm}{lcm}

\DeclareUrlCommand\leanurl{\urlstyle{tt}}
\newcommand{\leancommit}{\texttt{5b5bfaf57d3d5776b5a2466ebcf630b7050a56e2}}
\newcommand{\lean}[1]{\ifmmode\text{\texttt{\detokenize{#1}}}\else\leanurl{#1}\fi}

\title[Subset sums avoiding a prescribed value]{An asymptotic formula for subset sums\\ avoiding a prescribed value, with an extremal\\ theorem on finite abelian groups}

\author{Zhong Zhuang \and Shisheng Li \and Haijiao Cai \and Xicheng Yang}

\date{17 December 2026}


\begin{document}

\begin{abstract}
For real $c>0$ and a positive integer $n$, let $F_c(n)$ be the largest size of a set $A \subseteq \{1,\dots,\lfloor cn\rfloor\}$ no subset of which sums to $n$. Answering a question of Erd\H{o}s and Graham (Erd\H{o}s Problem \#361), we prove that $F_c(n) = n\Gamma_n(c) + o(n)$, where for $0<c<1$ the coefficient $\Gamma_n(c)$ is given explicitly in terms of $c$, the least positive integer not dividing $n$ and the least prime not dividing $n$, while $\Gamma_n(c) = c-1/2$ for $c \ge 1$. We also show that $F_c(n) \ge n\Gamma_n(c) - 2$ for all $c$ and $n$. For fixed $c$ the coefficient $\Gamma_n(c)$ is periodic in $n$ with an explicit minimal period, giving the limiting distribution of $F_c(n)/n$. A single round of the arithmetic removal lemma, applied to boundedly many equations, reduces the upper bound to an extremal problem for admissible families, that is, closed additive monoids in $[0,\infty)\times G$ avoiding a point $(1,\nu)$. We solve this problem exactly for every finite abelian group $G$ and every cutoff $0<d\le1/2$: the extremal value, a supremum over admissible families, equals the largest of the values given by three explicit constructions. The proof tracks a monoid together with its safe points, those whose reflection about the target lies outside the monoid, and inducts on $|G|$ along kernels of prime order. Kneser's theorem in cylinder quotients and a window inequality for the one-dimensional problem supply the basic estimates, and finite checks in exact rational arithmetic settle finitely many explicit comparisons. The main theorem, its corollaries and the extremal theorem for finite abelian groups have been formally verified in Lean~4, following the structure of the proof given here and using only Lean's standard axioms.

\end{abstract}

\maketitle

\section{Introduction}\label{sec:intro}

\subsection{The problem and background}\label{sec:intro-bg}

For finite $A \subseteq \N$ let $\Sigma(A)$ be the set of subset sums of $A$, including the empty sum $0$. For real $c > 0$ and integers $n\ge1$ let
\[
  F_c(n) = \max\bigl\{ |A| : A \subseteq \{1, \dots, \lfloor cn \rfloor\},\ n \notin \Sigma(A) \bigr\}.
\]
Erd\H{o}s and Graham~\cite{EG80} asked for the size of $F_c(n)$ and its irregularity in $n$ (Problem~\#361 in~\cite{EP361}). They used a fixed integer $k$ and the strict cutoff $x<n/k$~\cite[p.~59]{EG80}; for $c=1/k$ the candidate sets $\{1,\dots,\lceil n/k\rceil-1\}$ and $\{1,\dots,\lfloor n/k\rfloor\}$ differ by at most one element, so the two maxima differ by at most $1$ and have the same leading term.

For $c \ge 1$, $F_c(n) = \lfloor cn \rfloor - \lceil n/2 \rceil$ (see e.g.~\cite{Basile,PM1,Mat26}); the proof is short: $n\notin A$ and $A$ meets each of the $\lfloor (n-1)/2 \rfloor$ pairs $\{y, n-y\} \subseteq [1,n-1]$ at most once, forcing $1+\lfloor (n-1)/2\rfloor=\lceil n/2 \rceil$ omissions, while $[\lceil n/2 \rceil, \lfloor cn \rfloor] \setminus \{n\}$ is admissible, as any two distinct elements of it sum to more than $n$.

For $0 < c < 1$ the problem is arithmetic, as $c = 1/2$ shows: the even integers up to $n/2$ give density $1/4$ for odd $n$, while for even $n$ the multiples of $3$ (if $3 \nmid n$) or the integers in $(n/3, n/2)$ (if $6 \mid n$) give $1/6$, and Alon~\cite[Corollary~2.6]{Alon87} proved $F_{1/2}(n) = n/6 + o(n)$ for all even $n$ (take $m=n/2$ in his bound $(1/3+o(1))m$ for $A\subseteq[1,m]$, $2m\notin\Sigma(A)$). Beyer de Ryke~\cite{Basile} and Principia Math~\cite{PM1} independently proved that $F_c(n)/n$ diverges for every $0 < c < 1$. Matijasevick~\cite{Mat26} (November 2026) reproved this, determined $\limsup F_c(n)/n$, and found the leading term whenever $2^{g(n)-2}\min(c,1-c) \le 1$, $g(n)$ being the least positive integer not dividing $n$. The inverse zero-sum theorem of~\cite{PM2} (August 2026) gives it when $6 \nmid n$, covered by~\cite{Mat26} as then $g(n)\in\{2,3\}$. So the leading term was unknown when $6\mid n$ and the criterion of~\cite{Mat26} fails, except for $c=1/2$; Beyer de Ryke~\cite{Basile} raised the case $c = 3/4$, $6 \mid n$, $5 \nmid n$, where~\cite{Mat26} gave $5/16$ if $4 \nmid n$; $4 \mid n$ remained open.

\paragraph{Concurrent work.} While this paper was being completed, three manuscripts on Problem~\#361 were posted independently, in December 2026; none of them has been refereed, and we do not assess their proofs. The manuscript of ChanTinPing~\cite{Chan26} determines $\liminf_nF_c(n)/n$ for every $c>0$, stating that this answers the liminf part of Problem~9.3 of~\cite{Mat26}; its value is $(c-1/2)_++S(d)$ with $d=\min(c,1-c)$ for $0<c<1$ (and $c-1/2$ for $c\ge1$), its twelve pieces on $[1/4,1/2]$ are the six rows of \cref{tab:S-intervals}, each split at its corner, and its convergence along sequences on which $n$ eventually becomes divisible by each fixed positive integer is \cref{cor:period}\,(ii) below (the liminf itself follows from \cref{thm:main} and \cref{cor:period}\,(i)); it leaves the set of all limit points open. Henriksson~\cite{Hen26}, in a manuscript describing itself as computer-assisted, expresses the leading term as a supremum of periodic functions defined by interval families in residue classes, gives an exact finite recurrence for $F_c(n)$, and shows that to any fixed accuracy $F_c(n)/n$ depends for large $n$ only on $\gcd(n,Q)$ for some modulus $Q$; by \cref{thm:main} this leading term is $\Gamma_n(c)+o(1)$, and by \cref{cor:period}\,(i) one can take $Q=L(S(d))$ for every accuracy: by \eqref{eq:period-equiv}, $M_n(d)$ is the least $t\ge S(d)$ with $L(t)\mid n$, and as each $L(t)$ divides $L(S(d))$, this depends only on $\gcd(n,L(S(d)))$. The project of Davis~\cite{Dav26} states exact formulas for $F_{1/k}(n)$, $k\ge2$ an integer, for all sufficiently large $n$ (with no explicit threshold), under both the strict and the inclusive cutoff; for $k=2$ and the inclusive cutoff this includes \eqref{eq:half-even} for all sufficiently large even $n$ (\cref{sec:questions}). It also states a negative answer to Problem~9.1 of~\cite{Mat26}, for $c$ slightly above $1/3$ and $g(n)=4$, which agrees with the criterion given after \cref{cor:period}.

\subsection{Main results}\label{sec:intro-results}

For $n\ge1$ let $g(n)$ and $p(n)$ be the least positive integer and the least prime not dividing $n$. Let $(x)_+ = \max(x,0)$, let $\Leb$ be Lebesgue measure on $\R$, and define
\begin{equation}\label{eq:Pm-Uk-S}
  P_m(d) = \frac{1}{m}\sum_{j=0}^{m-1} \Bigl(d - \frac{j}{m-1}\Bigr)_+ \;\; (m \ge 2),
  \quad
  U_k = \bigcup_{j \ge 1} \Bigl(\frac{j}{k+1}, \frac{j}{k}\Bigr),
  \quad
  S(d) = \sup_{k \ge 1} \Leb\bigl(U_k \cap [0,d]\bigr).
\end{equation}
For $0<d\le1$ the term $j=m-1$ of $P_m(d)$ vanishes; \cref{prop:S-formula} (\cref{fig:S}) gives $S$ explicitly (it is piecewise linear). Set $\Gamma_n(c) = c - 1/2$ for $c \ge 1$; for $0 < c < 1$, set $d = \min(c, 1-c)$ and
\begin{equation}\label{eq:main-term}
  M_n(d) = \max\Bigl\{ S(d),\ \frac{d}{g(n)},\ P_{p(n)}(d) \Bigr\},
  \qquad
  \Gamma_n(c) = (c - 1/2)_+ + M_n(d).
\end{equation}

\begin{theorem}[Main asymptotic formula]\label{thm:main}
For every fixed real number $c > 0$,
\[
  F_c(n) = n\Gamma_n(c) + o(n) \qquad (n \to \infty).
\]
Moreover, for all $c > 0$ and all integers $n \ge 1$,
\[
  F_c(n) \ge n\Gamma_n(c) - 2.
\]
\end{theorem}

The $o(n)$ term, depending on $c$, is effective: the removal lemma used in \cref{sec:reduction,sec:app-bridge} gives an error $\varepsilon n$ once $n$ exceeds a bound of tower type in $1/\varepsilon$; exact values for small $n$ suggest that the true error is much smaller (\cref{sec:questions}). For $1/2<c<1$, $S(1-c)$ enters, not $S(c)$. The three terms of $M_n(d)$ come from interval staircases $\{x : x/n \in U_k\}$, rays of multiples of $g(n)$, and prime staircases graded modulo $p(n)$; their open-interval versions give $F_c(n) \ge n\Gamma_n(c) - 7$ (\cref{prop:basic-lower}), and restoring distinct integer endpoints gives $-2$ (\cref{prop:sharp-lower}). The coefficient $\Gamma_n(1/2)$ is $1/4$ for odd $n$ (as $g(n)=p(n)=2$) and $S(1/2)=1/6$ for even $n$ (then $g(n),p(n)\ge3$, so $1/(2g(n))\le1/6$ and $P_{p(n)}(1/2)\le P_3(1/2)=1/6$ by \cref{lem:Pm-monotone}). \Cref{cor:three-quarters} answers Beyer de Ryke's question, dropping $5 \nmid n$.

\begin{corollary}\label{cor:three-quarters}
Let $c = 3/4$ and suppose $6 \mid n$. Then
\[
  F_{3/4}(n) =
  \begin{cases}
    \frac{5}{16}\,n + o(n) & \text{if } 4 \nmid n,\\[2pt]
    \frac{3}{10}\,n + o(n) & \text{if } 4 \mid n.
  \end{cases}
\]
\end{corollary}

For $0 < c < 1$ put
\begin{equation}\label{eq:period-weights}
  w(p) = P_p(d), \qquad w(p^e) = \frac{d}{p^e} \quad (e \ge 2),
  \qquad
  L(t) = \lcm\{ p^e : w(p^e) > t \} \quad (t \ge S(d)),
\end{equation}
with $\lcm\varnothing=1$; $L(t)$ is finite by \cref{lem:finite-selection}, as only finitely many $p^e$ have $w(p^e) > S(d)$.

\begin{corollary}[Minimal period and limiting distribution]\label{cor:period}
Fix $0 < c < 1$ and let $d = \min(c, 1-c)$.
\begin{enumerate}[label=\textup{(\roman*)},leftmargin=2em]
  \item For every $t \ge S(d)$ and every positive integer $n$,
  \begin{equation}\label{eq:period-equiv}
    M_n(d) \le t \iff L(t) \mid n.
  \end{equation}
  Consequently, $n \mapsto \Gamma_n(c)$ is periodic with minimal positive period $L(S(d))$, and attains its minimum $(c-1/2)_+ + S(d)$ precisely on multiples of $L(S(d))$.
  \item Along any sequence of integers $n$ with $g(n) \to \infty$, we have $M_n(d) = S(d)$ for all sufficiently large $n$, and therefore $F_c(n)/n \to (c-1/2)_+ + S(d)$.
  \item If $n$ is chosen uniformly at random from $\{1,\dots,N\}$, then as $N \to \infty$ the random variable $F_c(n)/n - (c-1/2)_+$ converges weakly to the discrete probability distribution whose cumulative distribution function is $0$ for $t < S(d)$ and $1/L(t)$ for $t \ge S(d)$.
\end{enumerate}
\end{corollary}

Part (iii) follows from periodicity and \cref{thm:main}; it does not assert convergence of the empirical distribution functions at jumps of the limit.

With \cref{thm:main}, \cref{cor:period}\,(i) answers Problem~9.3 of~\cite{Mat26}: $\liminf_nF_c(n)/n=(c-1/2)_++S(d)$, and the set of limit points of $F_c(n)/n$ is the finite set $\{\Gamma_n(c):1\le n\le L(S(d))\}$, since $F_c(n)/n-\Gamma_n(c)\to0$ and $n\mapsto\Gamma_n(c)$ has period $L(S(d))$: every sequence $n_k\to\infty$ has a subsequence in a single residue class modulo $L(S(d))$, along which $F_c(n)/n$ tends to the value of $\Gamma_n(c)$ on that class, and every residue class is infinite, so every such value is a limit point. It also answers Problem~9.1 there (convergence along $g(n)=q$ for a prime power $q$). If $q$ is prime, then $p(n)=q$, so $\Gamma_n(c)$ is constant on the class and $F_c(n)/n$ converges. If $q=\ell^e$ with $\ell$ prime and $e\ge2$, then every prime $p>q$ occurs as $p(n)$ for infinitely many $n$ in the class (take $n=\lcm(1,\dots,q-1)\prod_{q<r<p}r$, over primes $r$, times any integer prime to $\ell p$), the values $(c-1/2)_++\max\{S(d),d/q,P_p(d)\}$ are nonincreasing in $p$ (\cref{lem:Pm-monotone}) and equal $(c-1/2)_++\max\{S(d),d/q\}$ for large $p$ (\cref{lem:finite-selection}); so $F_c(n)/n$ converges along $g(n)=q$ if and only if all these values agree, that is, if and only if $P_{p'}(d)\le\max\{S(d),d/q\}$ for the least prime $p'>q$. For example, for $c=2/3$ and $q=4$, $P_5(1/3)=S(1/3)=1/12=d/q$, and the limit is $1/4$.

\begin{remark}\label{rem:periods}
For $c = 3/4$, $S(1/4) = P_5(1/4) = 1/20$, the prime powers of weight $>1/20$ are $2, 3, 4$, and the minimal period is $L(1/20)=12$; for $c = 3/10$, $S(3/10) = 3/55$, they are $2, 3, 4, 5, 7$, and $L(3/55)=420$ (\cref{tab:period-420}; a finite check).
\end{remark}

\begin{table}[htbp]
\centering
\caption{Values and frequencies of $\Gamma_n(3/10)$ over one minimal period of length $420$.}\label{tab:period-420}
\begin{tabular}{@{}lcccccc@{}}
\toprule
Coefficient & $3/20$ & $1/10$ & $3/40$ & $7/100$ & $13/210$ & $3/55$ \\
\midrule
Count per period & $210$ & $140$ & $35$ & $28$ & $6$ & $1$ \\
\bottomrule
\end{tabular}
\end{table}

The upper bound rests on an extremal theorem for finite abelian groups (only cyclic ones are needed: the reduction yields $\Z/m\Z$, and the induction passes only to quotients and subgroups).

\begin{definition}\label{def:admissible}
Let $G$ be a finite abelian group and $\nu \in G$. An \emph{admissible family} over $G$ with \emph{target} $\nu$ is a closed additive submonoid $\Omega \subseteq [0,\infty) \times G$ (with identity $(0,0)$ and coordinatewise addition) such that $(1,\nu) \notin \Omega$; here $G$ carries the discrete topology, so that $\Omega$ is closed if and only if every time set $\Omega_g$ below is closed in $[0,\infty)$. Writing $\Omega_g = \{t \ge 0 : (t,g) \in \Omega\}$ for the time set of label $g \in G$, define the \emph{area} up to cutoff $d > 0$ and the \emph{extremal capacity} by
\[
  \mu_G(\Omega; d) = \frac{1}{|G|} \sum_{g \in G} \Leb\bigl(\Omega_g \cap [0,d]\bigr),
  \qquad
  V_G(\nu; d) = \sup_{\Omega} \mu_G(\Omega; d),
\]
where the supremum runs over all admissible families $\Omega$ over $G$ with target $\nu$. For $G = \Z/q\Z$, we abbreviate the subscript $G$ to $q$. Define also
\[
  \delta_G(\nu) = \max_{\substack{H \le G \\ \nu \notin H}} [G:H]^{-1},
  \qquad
  \mathcal{P}_G(\nu) = \{ p \text{ prime} : p \mid |G|,\ \nu \notin pG \},
\]
with every empty maximum, here and in $B_G(\nu;d)$ below, taken to be $0$, and set the \emph{budget}
\[
  B_G(\nu; d) = \max\Bigl\{ S(d),\ d\,\delta_G(\nu),\ \max_{p \in \mathcal{P}_G(\nu)} P_p(d) \Bigr\}.
\]
\end{definition}

The condition $p\mid|G|$ in $\mathcal{P}_G(\nu)$ is redundant, as $pG=G$ for $p\nmid|G|$. The primes $2$, $3$ never matter in $B_G(\nu;d)$: if $p\in\{2,3\}$ and $\nu\notin pG$, some subgroup of $G/pG$ of index $p$ avoids the image of $\nu$; its preimage in $G$ has index $p$ and avoids $\nu$, so $\delta_G(\nu)\ge1/p$ and $P_p(d)=d/p\le d\,\delta_G(\nu)$ for $0<d\le1/2$.

\begin{theorem}[Extremal theorem on finite abelian groups]\label{thm:abelian}
For every finite abelian group $G$, every $\nu \in G$, and every real number $0 < d \le 1/2$,
\begin{equation}\label{eq:model-extremal}
  V_G(\nu; d) = B_G(\nu; d).
\end{equation}
\end{theorem}

\subsection{Ideas of the proof}\label{sec:intro-overview}

For the upper bound, an integer $a$ becomes $(a/n,a\bmod q)\in[0,\infty)\times G$, $G=\Z/q\Z$, and $n$ becomes $(1,n\bmod q)$; so $A\subseteq[1,dn]$ with $n\notin\langle A\rangle$ becomes approximately an admissible family, and $B_G(\nu;d)$ is $M_n(d)$ with subgroups avoiding $\nu$ and primes in $\mathcal{P}_G(\nu)$ replacing $g(n)$ and $p(n)$. One round of the arithmetic removal lemma~\cite{Green05,KSV09} for boundedly many equations makes this precise (\cref{sec:reduction,sec:app-bridge}), needing $n$ of tower type in $1/\varepsilon$ for error $\varepsilon n$.

\Cref{thm:abelian} is proved by induction on $|G|$, with four ideas that we believe are new: a \emph{window lemma}, based on Kneser's theorem on the circle, for the trivial group; an induction on a monoid together with its \emph{safe set}, linked by a \emph{transfer inequality}; a \emph{common slope} for the deficits of two prefixes of counting layers, giving bounds sharp for the prime staircase; and \emph{target halving} along kernels of order two, which reduces small cutoffs to $1/3\le d\le1/2$.

\subsection{Formalization}\label{sec:intro-formal}

\Cref{thm:main}, including $F_c(n) \ge n\Gamma_n(c) - 2$, has been formally verified in Lean~4~\cite{Lean4} with Mathlib~\cite{Mathlib}, starting from the statement of $F_c(n)$ in the \emph{formal-conjectures} repository~\cite{FC}; so have \cref{cor:three-quarters,cor:period} and \cref{thm:abelian} (for every finite abelian group). The Lean proof follows ours; \cref{sec:formalization} gives the repository, commit and differences of detail.

\subsection{Organization and notation}\label{sec:intro-org}

\Cref{sec:architecture} reduces the upper bound in \cref{thm:abelian} to results of \cref{sec:window,sec:relative,sec:prefixes,sec:upper,sec:up-three,sec:small,sec:large,sec:five-seven}, which use \cref{sec:staircases,sec:reduction,sec:area}; \cref{sec:corollaries} proves the corollaries, and \cref{sec:questions} lists exact values for small $n$ and open questions. Finite checks are exact rational verifications of stated inequalities (scripts in the ancillary files).

For Borel $A\subseteq\R\times G$ ($G$ finite abelian) let $A_g=\{t:(t,g)\in A\}$ and $\mu(A)=\mu_G(A)=|G|^{-1}\sum_{g}\Leb(A_g)$, the Haar measure with $\mu_G([0,1]\times G)=1$, invariant under translations and reflections $z\mapsto w-z$. For $X\subseteq[0,\infty)\times G$ and $t\in\R$ let $X[t]=X\cap([0,t]\times G)$ (empty if $t<0$), so $\mu_G(\Omega;d)=\mu_G(\Omega[d])$. For $E\subseteq\R\times G$, $jE=E+\dots+E$ ($j\ge1$ terms) and $0E=\{(0,0)\}$. When time is rescaled in a section, so are areas. \Cref{tab:notation} lists shared notation. Letters not in \cref{tab:notation} are local to the proof or paragraph where they are introduced.

\begin{table}[htbp]
\centering\small
\renewcommand{\arraystretch}{1.05}
\caption{Notation used in several sections.}\label{tab:notation}
\begin{tabular}{@{} >{\raggedright\arraybackslash}p{3.7cm} >{\raggedright\arraybackslash}p{8.3cm} >{\raggedright\arraybackslash}p{3.4cm} @{}}
\toprule
Symbol & Meaning & Reference \\
\midrule
$\Sigma(A)$, $\langle A \rangle$ & Subset sums of $A$; monoid generated by $A$ & \cref{sec:intro,sec:reduction} \\
$F_c(n)$, $\mathcal{G}(n,m)$ & Max.\ $|A|$: $A\subseteq[1,\lfloor cn\rfloor]$, $n\notin\Sigma(A)$; $A\subseteq[1,m]$, $n\notin\langle A\rangle$ & \cref{sec:intro,sec:reduction} \\
$g(n)$, $p(n)$ & Least integer, prime, not dividing $n$ & \cref{sec:intro-results} \\
$P_m(d)$, $U_k$, $S(d)$ & Prime, interval staircases; envelope & \eqref{eq:Pm-Uk-S} \\
$[e,f]$, $D$, $B$, $\sigma$ & $S$: rows, corners; $\sigma=B+(d-D)_+$; $t_m$, $B_m$ ($m\ge4$) & \cref{prop:S-formula} \\
$B_0(d)$, $W_0(r)$ & Lower bounds for $S(d)$, $2S(d)/d$ on $[1/3,1/2]$ & \cref{lem:S-lower-bounds} \\
$M_n(d)$, $\Gamma_n(c)$ & Staircase density at $d=\min(c,1-c)$; coefficient & \eqref{eq:main-term} \\
$\mu = \mu_G$, $X[t]$ & Haar measure on $\R\times G$; truncation at time $t$ & \cref{sec:intro-org} \\
$\Omega$, $V_G(\nu;d)$ & Admissible family; capacity & \cref{def:admissible} \\
$\delta_G(\nu)$, $\mathcal{P}_G(\nu)$, $B_G(\nu;d)$ & Max.\ $[G:H]^{-1}$, $\nu\notin H$; primes with $\nu\notin pG$; budget & \cref{def:admissible} \\
$\operatorname{def}_Y(t)$, $\Phi_x(u)$, $h_*(d)$ & Deficit $t-\mu(Y[t])$; $\sum_{j\ge 0}(u-jx)_+$; divisor bound & \cref{sec:area} \\
$M$, $J_\nu(M)$, $R_G^+(\nu;d)$ & Source; its safe set; relative capacity & \cref{def:relative-capacity} \\
$X_i$, $Y_i$, $L_i$, $V_i$ & Layers of $M$, $J$; masses ($\times1/d$ from \cref{sec:prefixes} on) & \cref{lem:complementary-transfer} \\
$r$, $\Theta$, $I$, $I'$, $x$, $z$ & $1/d$; $\sum_i(L_i+V_i)$; last $i$ with $L_i>0$, $V_i>0$; $L_0$; $1/m$ & \cref{sec:pre-setting} \\
$W$ & $2B/d$ & \cref{sec:arch-steps,sec:small-setup} \\
 $W_a$, $\widetilde W_A$ & Window of the shortest clock $a$; the same after rescaling time by $L$ (\cref{sec:window} and \cref{sec:app-corners} only; there written $\widetilde W$) & \cref{sec:window} \\
$\widehat W$ & $W$ for the budget $\max\{R_H^+(\eta;d),C\}$ (upper window) & \cref{sec:up-setup} \\
$D$ & A corner of $S$; $1-x$ in \cref{sec:prefixes,sec:upper,sec:large} & \cref{prop:S-formula} \\
$\beta_i$, $P_*$ & Deficit of $X_i$ up to the target time; pair bound & \cref{lem:pre-deficits,lem:pre-pair} \\
 $\bar y$, $\tau$; $\Sigma_{\mathrm L}$, $\Sigma_{\mathrm V}$ & Upper bound for $V_0$, weight in $(0,1]$ (parameters of the four inequalities); excess sums of the two prefixes & \cref{lem:pre-second,lem:pre-sums} \\
Achieving list, doubly positive & Layers, one safe, with indices summing to $\ge m$; complementary pair, both terms positive & \cref{def:achieving} \\
$H_x$, $\varphi_k$ & $\Phi_x(1-x)$; mass bound for achieving lists of $k$ layers & \cref{lem:sm-setup,lem:sm-L} \\
Valid budget & $B$ as in the hypotheses of \cref{thm:upper-window} & \cref{sec:up-three} \\
\bottomrule
\end{tabular}
\end{table}

\section{Proof architecture}\label{sec:architecture}

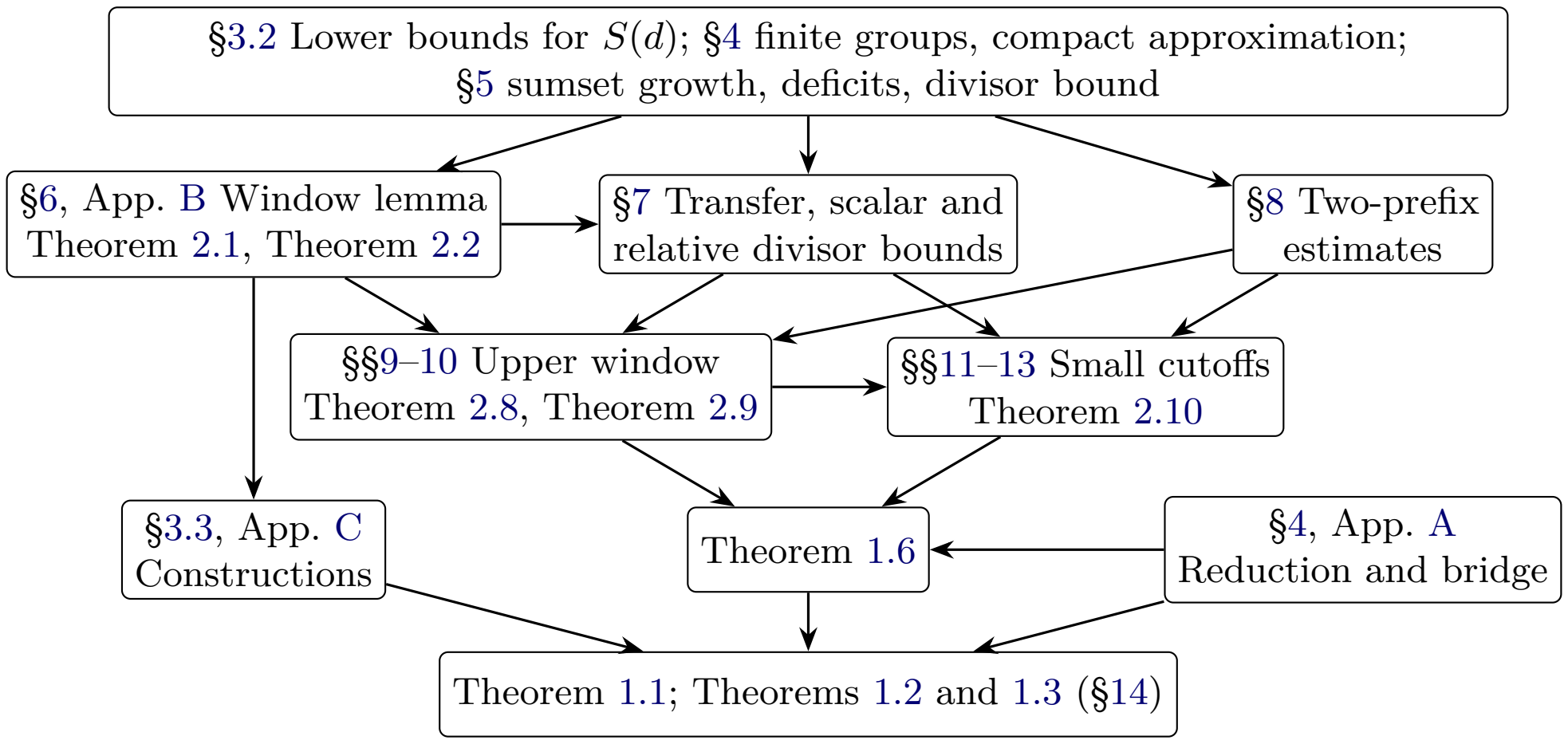
\begin{figure}[htbp]
\centering
\begin{tikzpicture}[
box/.style={draw,rounded corners=2pt,align=center,font=\footnotesize,inner sep=3pt,minimum height=7mm},
arr/.style={-{Stealth[length=2mm]},semithick}]
\node[box, minimum width=11.6cm] (T) at (0,0) {\S\ref{sec:staircases-finite} Lower bounds for $S(d)$; \S\ref{sec:reduction} finite groups, compact approximation;\\ \S\ref{sec:area} sumset growth, deficits, divisor bound};
\node[box] (W) at (-4.6,-1.35) {\S\ref{sec:window}, App.~\ref{sec:app-corners} Window lemma\\ \cref{thm:window}, \cref{cor:trivial-group}};
\node[box] (R) at (0,-1.35) {\S\ref{sec:relative} Transfer, scalar and\\ relative divisor bounds};
\node[box] (P) at (4.6,-1.35) {\S\ref{sec:prefixes} Two-prefix\\ estimates};
\node[box] (U) at (-2.3,-2.7) {\S\S\ref{sec:upper}--\ref{sec:up-three} Upper window\\ \cref{prop:upper-large-prime}, \cref{thm:upper-window}};
\node[box] (S) at (2.3,-2.7) {\S\S\ref{sec:small}--\ref{sec:five-seven} Small cutoffs\\ \cref{thm:small-cutoff}};
\node[box] (C) at (-4.6,-4.05) {\S\ref{sec:staircases-basic}, App.~\ref{sec:app-sharp}\\ Constructions};
\node[box] (A) at (0,-4.05) {\cref{thm:abelian}};
\node[box] (D) at (4.6,-4.05) {\S\ref{sec:reduction}, App.~\ref{sec:app-bridge}\\ Reduction and bridge};
\node[box] (M) at (0,-5.25) {\cref{thm:main}; \cref{cor:three-quarters,cor:period} (\S\ref{sec:corollaries})};
\foreach \a/\b in {T/W,T/R,T/P,W/R,W/U,W/C,R/U,R/S,P/U,P/S,U/S,U/A,S/A,D/A,C/M,A/M,D/M}
\draw[arr] (\a) -- (\b);
\end{tikzpicture}
\caption{Dependencies ($A \to B$: $B$ uses $A$). The top box is used throughout (only three arrows drawn). The window lemma uses only $\sigma\le S$ from \cref{sec:staircases} and supplies $S\le\sigma$. The small-cutoff induction uses \cref{thm:upper-window,cor:up-relative} for order $2$ and \cref{lem:up-R} for orders $5$, $7$. \Cref{sec:app-checks} lists the finite checks.}\label{fig:dependencies}
\end{figure}

We reduce the upper bound $V_G(\nu;d) \le B_G(\nu;d)$ of \cref{thm:abelian} to five main and two auxiliary statements (\cref{fig:dependencies}).

\subsection{The window lemma}\label{sec:arch-window}

Let $Q$ be a finite abelian group and $\nu \in Q$.

\begin{theorem}[Window lemma]\label{thm:window}
Let $X \subseteq [0,\infty) \times Q$ be a Borel set with $(0,0) \in X$, $X + X \subseteq X$ and $(1,\nu) \notin X$, such that
\begin{enumerate}[label=\textup{(\alph*)},leftmargin=2.4em]
  \item the set of positive times of points of $X$ has a minimum $a > 0$;
  \item for every $(t,g) \in [0,1] \times Q$ with $t \ne 1/2$, exactly one of $(t,g)$ and $(1-t, \nu-g)$ lies in $X$;
  \item $(1,\infty) \times Q \subseteq X$.
\end{enumerate}
Put $F(t) = \mu_Q(X[t])$, so that $F = 0$ on $(-\infty,0)$. Call every positive time $s$ of a point of $X$ a \emph{clock}, and put $W_s(t) = F(t) - F(t-s)$. Assume
\begin{enumerate}[label=\textup{(\alph*)},leftmargin=2.4em,start=4]
  \item $W_s(x+y) \ge W_s(x) + W_s(y)$ for every clock $s$ and all $x, y \ge 0$ with $x + y \le 1 + s$.
\end{enumerate}
Then $F(D) \le B$ for every corner $(D,B)$ of \cref{prop:S-formula}. Consequently $F(d) \le S(d)$ for all $0 < d \le 1/2$.
\end{theorem}

\begin{corollary}\label{cor:trivial-group}
If $M \subseteq [0,\infty)$ is a closed additive monoid with $1 \notin M$, then $\Leb(M \cap [0,d]) \le S(d)$ for all $0 < d \le 1/2$. In particular $V_{\{0\}}(0;d) = S(d)$, and equality holds in \eqref{eq:S-piecewise}: $S(d) = B + (d-D)_+$ on every row $[e,f]$ of \cref{prop:S-formula}.
\end{corollary}

Both are proved in \cref{sec:window,sec:app-corners}. At a corner $(D,B)$ a rising interval staircase $U_k$ meets a staircase constant $B$, so $S(d)=B+(d-D)_+$ near $D$. For a closed monoid $M\not\ni1$ with $M\cap(0,1/2]\ne\varnothing$, the \emph{completion} (keep $M\cap[0,1/2]$, add $t\in(1/2,1]$ exactly when $1-t\notin M$, and add $(1,\infty)$) satisfies (a)--(c), and (d) since $W_s(t)$ is the measure of the projection of $X[t]$ to $\R/s\Z$, superadditive by Kneser's theorem on the circle (\cref{lem:kneser}(a)). We keep (d) for the only other application ($Q=\Z/2\Z$, a source paired with its safe set), where it is checked directly.

\subsection{Safe points and relative capacity}\label{sec:arch-relative}

Projection does not preserve admissibility: $[0,\infty)\times\{0\}$ is admissible over $\Z/2\Z$ with target $1$ but projects to $[0,\infty)\ni1$. What survives is which points can never be completed to the target.

\begin{definition}\label{def:relative-capacity}
Let $G$ be a finite abelian group and $\nu \in G$. A \emph{source} is a closed additive monoid $M \subseteq [0,\infty) \times G$ containing $(0,0)$. Its \emph{safe set} is
\[
  J_\nu(M) = \{ z \in M : (1,\nu) - z \notin M \},
\]
and the \emph{score} of $M$ at cutoff $d > 0$ is $\frac12\bigl(\mu_G(M[d]) + \mu_G(J_\nu(M)[d])\bigr)$. For $0 < d \le 1/2$ the \emph{relative capacity} is
\[
  R_G^+(\nu; d) = \sup\Bigl\{ \tfrac12\bigl(\mu_G(M[d]) + \mu_G(J[d])\bigr) : M \text{ a source},\ J = J_\nu(M),\ \mu_G(J[d]) > 0 \Bigr\}.
\]
\end{definition}

The safe set $J = M \setminus ((1,\nu) - M)$ is Borel, and $J + M \subseteq J$: if $z \in J$, $w \in M$ and $(1,\nu) - z - w \in M$, then $(1,\nu) - z \in M + w \subseteq M$. Also $(1,\nu) \notin J$, as $(0,0) \in M$. An admissible family $\Omega$ is a source with $J_\nu(\Omega) = \Omega$ (if $z, (1,\nu) - z \in \Omega$ then $(1,\nu) \in \Omega$); so if $\mu_G(\Omega[d]) > 0$, its score is $\mu_G(\Omega[d])$, and
\begin{equation}\label{eq:arch-V-le-R}
  V_G(\nu;d) \le \max\{0, R_G^+(\nu;d)\}, \qquad R_G^+(\nu;d) \ge V_G(\nu;d) \ge S(d),
\end{equation}
the last inequality by \cref{prop:model-lower}.
Over $G\times\Z/2\Z$, the family $(M\times\{0\})\cup(J\times\{1\})$ is additively closed ($M+J\subseteq J$, $J+J\subseteq M$), avoids $(1,(\nu,1))$, and has area up to $d$ equal to the score. It is Borel but need not be closed (see \cref{lem:borel-approx}); for $G=\{0\}$ a completion of it brings the window lemma into Case~1 of the proof of \cref{thm:scalar-relative}, the base of the induction. The condition $\mu_G(J[d])>0$ excludes $M=[0,\infty)\times G$, whose safe set $(1,\infty)\times G$ is empty up to time $d$ and whose score is $d/2$.

\begin{theorem}[Relative bound on the trivial group]\label{thm:scalar-relative}
Let $M \subseteq [0,\infty)$ be a closed additive monoid containing $0$, let $J = \{t \in M : 1-t \notin M\}$, and put $F(t) = \Leb(M \cap [0,t])$ and $T(t) = \Leb(J \cap [0,t])$. If $0 < d \le 1/2$ and $T(d) > 0$, then $F(d) + T(d) \le 2S(d)$. Equivalently, $R_{\{0\}}^+(0;d) = S(d)$.
\end{theorem}

\begin{lemma}[Transfer]\label{lem:complementary-transfer}
Let $\pi : G \to H$ be a surjective homomorphism of finite abelian groups with $|\ker \pi| = m+1$, let $\nu \in G$, $\eta = \pi(\nu)$ and $0 < d \le 1/2$. Let $M$ be a source with safe set $J = J_\nu(M)$. For $0 \le i \le m$ let $X_i$ (resp.\ $Y_i$) be the set of $w \in [0,\infty) \times H$ having at least $i+1$ preimages under $\mathrm{id} \times \pi$ in $M$ (resp.\ in $J$), and put $L_i = \mu_H(X_i[d])$, $V_i = \mu_H(Y_i[d])$.
\begin{enumerate}[label=\textup{(\roman*)},leftmargin=2.4em]
  \item The sets $X_0 \supseteq \dots \supseteq X_m$ are closed, $Y_0 \supseteq \dots \supseteq Y_m$ are Borel, $Y_i \subseteq X_i$, and
  \[
    \tfrac12\bigl(\mu_G(M[d]) + \mu_G(J[d])\bigr) = \frac{1}{2(m+1)} \sum_{i=0}^m (L_i + V_i).
  \]
  \item If $0 \le i, j \le m$ and $i + j \ge m$, then
  \begin{equation}\label{eq:transfer}
    L_i + V_j \le \max\{ L_0,\ 2R_H^+(\eta;d) \}.
  \end{equation}
  If moreover $i \le j$ and $V_j > 0$, then $L_i + V_j \le 2R_H^+(\eta;d)$.
  \item If $B \ge R_H^+(\eta;d)$ and the score of $M$ exceeds $B$, then $L_0 > 2B$ and $V_m = 0$.
  \item If $m + 1 = p$ is prime, then $X_i + X_j \subseteq X_{\min(i+j,m)}$, $X_i + Y_j \subseteq Y_{\min(i+j,m)}$ and $(1,\eta) \notin Y_m$.
\end{enumerate}
\end{lemma}

Part (ii) rests on the fact that two subsets of $\ker\pi$ with sizes summing to more than $m+1$ have sumset $\ker\pi$: if $i+j\ge m$, $w\in X_i$, $w'\in Y_j$, the whole fibre over $w+w'$ lies in $M+J\subseteq J$; the proof is in \cref{sec:relative}. We also need a score version of the divisor bound \eqref{eq:divisor-bound}, $V_G(\nu;d)\le\max\{h_*(d),d\,\delta_G(\nu)\}$, $h_*(d)=\sup_{k\ge1}(2kd-1)/(k(k+1))$. \Cref{thm:scalar-relative,lem:complementary-transfer,prop:relative-divisor} are proved in \cref{sec:relative}.

\begin{proposition}[Relative divisor bound]\label{prop:relative-divisor}
Let $0 < d < 1$, and let $M$ be a source such that $\mu_G(J_\nu(M)[d]) > 0$. Let $K \le G$ be the subgroup generated by the labels of $M[d]$. If $\nu \notin K$, the score of $M$ at cutoff $d$ is at most $d/[G:K]$; if $\nu \in K$, it is at most $h_*(d)/[G:K]$. In particular $R_G^+(\nu;d) \le \max\{h_*(d),\, d\,\delta_G(\nu)\}$ for $0 < d \le 1/2$.
\end{proposition}

\begin{remark}[A worked example]\label{rem:example-Z2}
Let $G=\Z/2\Z$, $\nu=1$, $d=1/2$, and for $c>1/2$ let $M=([0,\infty)\times\{0\})\cup([c,\infty)\times\{1\})$, a source. As $(1,1)-(t,0)=(1-t,1)$ and $(1,1)-(t,1)=(1-t,0)$, the safe set is
\[
  J=\bigl((1-c,\infty)\times\{0\}\bigr)\cup\bigl((1,\infty)\times\{1\}\bigr)\qquad(c\le1),
\]
Borel but not closed. Up to time $d$, $M$ is $[0,\frac12]\times\{0\}$ and $J$ is $(1-c,\frac12]\times\{0\}$, so $\mu_G(M[d])=\frac14$, $\mu_G(J[d])=\frac{c-1/2}2>0$, and the score is $c/4$ for $\frac12<c\le1$ (and $\frac14$ for $c\ge1$).

Project to $H=\{0\}$ ($m=1$, $\eta=0$). The layers of \cref{lem:complementary-transfer} are $X_0=[0,\infty)$, $X_1=[c,\infty)$, $Y_0=(1-c,\infty)$, $Y_1=(1,\infty)$, so $(L_0,L_1,V_0,V_1)=(\frac12,0,c-\frac12,0)$, and (i) reads $c/4=\frac14(L_0+L_1+V_0+V_1)$, for $\frac12<c\le1$. (For $c>1$ every $(t,0)$ is safe, so $Y_0=[0,\infty)$, $V_0=\frac12$, and (i) reads $\frac14=\frac14(\frac12+0+\frac12+0)$.) The projection $X_0$ contains the target time $1$ (as in the example opening this subsection), but the doubly covered safe layer $Y_1$ does not, as (iv) asserts. By \cref{thm:scalar-relative}, $R_H^+(0;\frac12)=S(\frac12)=\frac16$, and (ii) holds, e.g.\ $L_0+V_1=\frac12=\max\{L_0,\frac13\}$. For $c>2/3$ the score exceeds $B=\frac16\ge R_H^+(0;\frac12)$, and (iii) gives what is observed: $L_0=\frac12>2B$ and $V_1=0$. This is the situation at the start of the induction: a source whose score exceeds the budget of the quotient has a large bottom layer and an empty top safe layer (\cref{lem:sm-setup} for $d<1/3$, \cref{sec:up-setup} for $1/3\le d\le1/2$).

Finally, the labels of $M[d]$ generate $K=\{0\}\not\ni\nu$, so \cref{prop:relative-divisor} bounds the score by $d/[G:K]=\frac14$; equality at $c=1$ shows $R_{\Z/2}^+(1;\frac12)=\frac14=B_{\Z/2}(1;\frac12)$, since $h_*(\frac12)=\frac16$ and $d\,\delta_{\Z/2}(1)=P_2(\frac12)=\frac14>S(\frac12)$.
\end{remark}

\subsection{The two ranges of the cutoff}\label{sec:arch-ranges}

In the \emph{upper window} $1/3\le d\le1/2$ we induct on $|G|$ and on the number of factors $3$ in $|G|$.

\begin{proposition}[Large prime kernels in the upper window]\label{prop:upper-large-prime}
Let $\pi : G \to H$ be surjective with $|\ker\pi| = p \ge 5$ prime, suppose $\gcd(|G|,6) = 1$, and let $\eta = \pi(\nu)$ and $1/3 \le d \le 1/2$. Then
\[
  R_G^+(\nu;d) \le \max\{ R_H^+(\eta;d),\ C \}, \qquad
  C = \begin{cases} S(d) & \text{if } \nu \in pG,\\ P_p(d) & \text{if } \nu \notin pG. \end{cases}
\]
\end{proposition}

\begin{theorem}[Upper window]\label{thm:upper-window}
Let $1/3 \le d \le 1/2$, and let $B$ be a real number with $B \ge S(d)$, $B \ge d\,\delta_G(\nu)$, and $B \ge P_p(d)$ for every prime $p \ge 5$ dividing $|G|$ with $\nu \notin pG$. Then $V_G(\nu;d) \le B$. If moreover $\nu \in 6G$, then $R_G^+(\nu;d) \le \max\{B,\ d/2 - 1/9\}$.
\end{theorem}

The primes $2$, $3$ are not needed: if $\nu\notin pG$ for $p\in\{2,3\}$, then a subgroup of index $p$ avoids $\nu$, so $d\,\delta_G(\nu)\ge d/3\ge h_*(d)$ (see after \cref{def:admissible}, and \cref{prop:divisor-bound} with $h=2$), and \eqref{eq:divisor-bound} gives $V_G(\nu;d)\le d\,\delta_G(\nu)\le B$. The constant $d/2-1/9=(3d-2/3)/6$ comes from a three-layer count along kernels of order three (\cref{lem:up-order3}). \Cref{sec:up-three} derives \cref{thm:upper-window} from \cref{prop:upper-large-prime} (proved in \cref{sec:upper}) by removing the factors $2$, $3$ of $|G|$. For $0 < d < 1/3$ the relative capacity itself obeys the budget (proof in \cref{sec:small,sec:large,sec:five-seven}):

\begin{theorem}[Small cutoffs]\label{thm:small-cutoff}
For every finite abelian group $G$, every $\nu \in G$ and every $0 < d < 1/3$,
\[
  R_G^+(\nu;d) \le B_G(\nu;d).
\]
\end{theorem}

\begin{proof}[Proof of \cref{thm:abelian}, assuming the results of this section]
The lower bound is \cref{prop:model-lower}. If $\Omega$ is admissible and $\mu_G(\Omega[d]) > 0$, then $\mu_G(\Omega[d]) \le R_G^+(\nu;d)$ by \eqref{eq:arch-V-le-R}, which is at most $B_G(\nu;d)$ by \cref{thm:small-cutoff} if $0 < d < 1/3$. If $1/3 \le d \le 1/2$, \cref{thm:upper-window} applies with $B = B_G(\nu;d)$.
\end{proof}

\subsection{How the inductive steps are organized}\label{sec:arch-steps}

A counterexample $M$ of minimal $|G|$ is projected along a kernel of prime order $p$. By \cref{lem:complementary-transfer} and induction, after dividing time and mass by $d$ (cutoff $1$, target $(r,\eta)$, $r = 1/d$), the layers have $x = L_0 > W=2B/d$, $V_0 > 0$, $V_m = 0$ and $\Theta = \sum_{i=0}^{m} (L_i + V_i) > pW$. Three facts bound $\Theta$. (1) \emph{Reflection}: if a sum of layers of large total index contains a safe layer, its full fibres are safe, so its reflection about the target lies in the gaps of $X_0$; with \eqref{eq:deficit} this bounds complementary pairs and short sums. (2) \emph{Two prefixes}: the unpaired layers form a prefix of each column, with subadditive deficits of common slope; \cref{sec:prefixes} reduces the bound to four scalar inequalities. (3) \emph{Short reflection}: if $\nu = p\xi$, $X_0 + Y_0$ avoids $(r/p, \pi(\xi))$ ($p$ times a lift of a hit would hit the target), bounding $L_0 + V_0$ for a heavy bottom layer.

The order is \emph{prime} because the inclusions of \cref{lem:complementary-transfer}\textup{(iv)} come from Cauchy--Davenport. At small cutoffs $p$ is the \emph{least} prime factor of $|G|$, so every proper subgroup of the quotient has index $\ge p$, as needed for \textup{(P5)} of \cref{sec:prefixes} and for \cref{lem:pre-pair}; and a minimal counterexample at a small cutoff has $\nu\in6G$, its budget being too small for a subgroup of index $2$ or $3$ to avoid $\nu$ (\cref{lem:sm-setup}(i)). For order two, with $\nu=2\xi$, the bottom layers avoid the halved target $(1/2,\pi(\xi))$ (unnormalized), and rescaling turns $d$ into $2d$: induction applies at $2d$ if $d<1/6$, the relative bound of \cref{thm:upper-window} at $2d$ if $1/6\le d\le1/4$, and \cref{cor:up-relative} at the reflected cutoff $1-2d$ if $1/4<d<1/3$. The two prefixes (sharp for the prime staircase) handle dense bottom layers ($x>1/2$) with $p\ge11$ and large kernels in the upper window, and, through their chord variant \cref{lem:lg-chord}, sparse layers with $p\ge11$ and $3<r\le7$; counting the terms of $\Theta$, or lists of layers whose sums would hit the target, with the centre reflection \cref{lem:up-R}, handles the other sparse cases and kernels of order $5$, $7$ (\cref{tab:regimes}).

\begin{table}[htbp]
\centering\small
\renewcommand{\arraystretch}{1.05}
\caption{Where the cases of the inductive step are treated.}\label{tab:regimes}
\begin{tabular}{@{} >{\raggedright\arraybackslash}p{2.9cm} >{\raggedright\arraybackslash}p{7.1cm} >{\raggedright\arraybackslash}p{5.3cm} @{}}
\toprule
Case & Upper window $1/3\le d\le1/2$ & Small cutoffs $0<d<1/3$ \\
\midrule
Bottom layer only & included in the rows below & \cref{lem:sm-bottom} \\
Dense, two prefixes & $p\ge5$, except $p=5,7$ with $\nu\in pG$: \cref{lem:up-dense} & $p\ge11$: \cref{prop:lg-dense-middle,prop:lg-dense-long} \\
Sparse & $p\ge5$: \cref{lem:up-sparse} & $p\ge11$: \cref{prop:lg-sparse-middle,prop:lg-sparse-long} \\
$p=5,7$ & dense, $\nu\in pG$: \cref{lem:up-short} & \cref{prop:fs-dense,prop:fs-sparse} \\
$p=2,3$ & \cref{lem:up-coprime3,lem:up-order3,lem:up-middle} & \cref{prop:sm-order-two,prop:sm-order-three} \\
\bottomrule
\end{tabular}
\end{table}

\section{Staircases, finite selection and explicit constructions}\label{sec:staircases}

\subsection{Monotonicity of prime staircases}\label{sec:staircases-mono}

By the following lemma, only $p(n)$ matters in \eqref{eq:main-term}.

\begin{lemma}\label{lem:Pm-monotone}
For every integer $m\ge2$ and every real $d\ge0$, $P_{m+1}(d)\le P_m(d)$.
\end{lemma}

\begin{proof}
Let $\varphi(t)=(d-t)_+$ (convex), so $P_{m+1}(d)=(1/(m+1))\sum_{j=0}^m\varphi(j/m)$ and $P_m(d)=(1/m)\sum_{k=0}^{m-1}\varphi(k/(m-1))$. For $0\le j\le m$,
\[
  \frac jm=\frac jm\cdot\frac{j-1}{m-1}+\Bigl(1-\frac jm\Bigr)\cdot\frac j{m-1},
\]
omitting the term of weight $0$ for $j=0,m$; by convexity $\varphi(j/m)\le(j/m)\,\varphi((j-1)/(m-1))+(1-j/m)\,\varphi(j/(m-1))$. Summing over $j$, $k/(m-1)$ gets weight $(k+1)/m+1-k/m=(m+1)/m$, so
\[
  P_{m+1}(d)\le\frac1{m+1}\cdot\frac{m+1}m\sum_{k=0}^{m-1}\varphi\Bigl(\frac k{m-1}\Bigr)=P_m(d).\qedhere
\]
\end{proof}

\begin{lemma}\label{lem:Pm-reflect}
For every integer $m\ge2$ and every real $v$, $P_m(v)=P_m(1-v)+v-\frac12$.
\end{lemma}

\begin{proof}
By $j\mapsto m-1-j$, $P_m(1-v)=(1/m)\sum_j(j/(m-1)-v)_+$, and $u_+-(-u)_+=u$ gives $P_m(v)-P_m(1-v)=(1/m)\sum_{j=0}^{m-1}(v-j/(m-1))=v-1/2$.
\end{proof}

\subsection{Interval staircases and the finite selection principle}\label{sec:staircases-finite}

\begin{figure}[htbp]
\centering
\begin{tikzpicture}
\begin{axis}[width=12cm,height=5cm,xmin=0.1,xmax=0.51,ymin=0,ymax=0.175,
  xlabel={$d$},xtick={0.125,0.2,0.25,0.3333,0.4,0.5},xticklabels={$\frac18$,$\frac15$,$\frac14$,$\frac13$,$\frac25$,$\frac12$},
  ytick={0.05,0.1,0.1667},yticklabels={$\frac1{20}$,$\frac1{10}$,$\frac16$},
  legend pos=north west,legend style={font=\footnotesize,draw=none},tick label style={font=\footnotesize}]
\addplot[thick,black] coordinates {(0.1111,0.0111) (0.1222,0.0111) (0.125,0.0138) (0.1388,0.0138) (0.1428,0.0178) (0.1607,0.0178) (0.1666,0.0238) (0.1904,0.0238) (0.2,0.0333) (0.2333,0.0333) (0.25,0.05) (0.2821,0.05) (0.2857,0.0535) (0.299,0.0535) (0.3,0.0545) (0.3045,0.0545) (0.3333,0.0833) (0.3833,0.0833) (0.4,0.1) (0.4214,0.1) (0.4285,0.1071) (0.4404,0.1071) (0.5,0.1666)};
\addlegendentry{$S(d)$}
\addplot[dashed,blue!60!black] coordinates {(0.1111,0.0222) (0.25,0.05) (0.5,0.15)};
\addlegendentry{$P_5(d)$}
\addplot[dotted,thick,red!60!black] coordinates {(0.1111,0.0277) (0.5,0.125)};
\addlegendentry{$d/4$}
\addplot[only marks,mark=*,mark size=1.3pt,black] coordinates {(0.1222,0.0111) (0.1388,0.0138) (0.1607,0.0178) (0.1904,0.0238) (0.2333,0.0333) (0.2821,0.05) (0.299,0.0535) (0.3045,0.0545) (0.3833,0.0833) (0.4214,0.1) (0.4404,0.1071)};
\addlegendentry{corners $(D,B)$}
\end{axis}
\end{tikzpicture}
\caption{The envelope $S(d)$ on $[\frac19,\frac12]$ (\cref{prop:S-formula}), with $P_5(d)$ and $d/4$, its competitors at $c=3/4$, $d=1/4$: there $S(1/4)=P_5(1/4)=1/20<1/16$, which gives the values $3/10$ and $5/16$ of \cref{cor:three-quarters}.}\label{fig:S}
\end{figure}
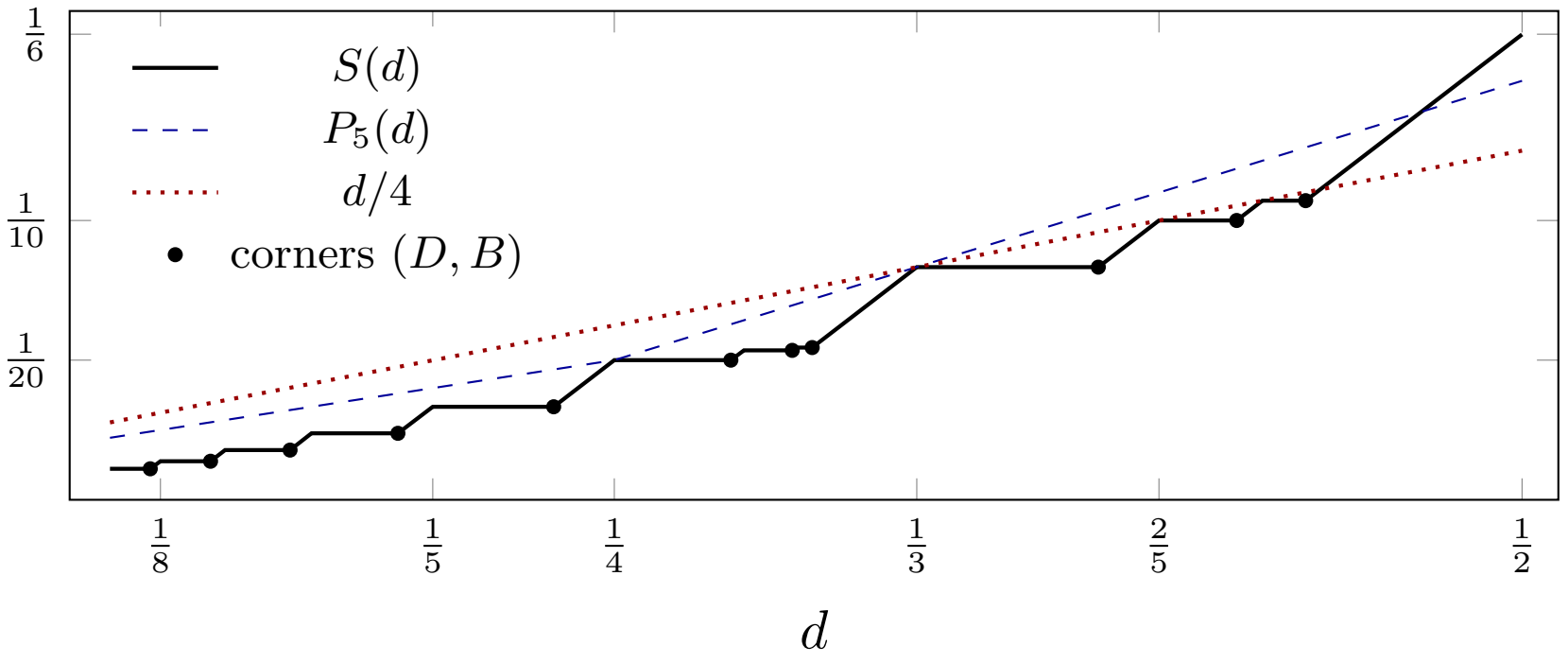

\begin{proposition}\label{prop:S-formula}
Cover $(0,1/2]$ by the intervals $[e,f]=[1/(m+1),1/m]$, $m\ge4$, and the six intervals of \cref{tab:S-intervals} (consecutive intervals share an endpoint); see \cref{fig:S}. For $m\ge4$ put
\[
  B=B_m=\frac{1}{(m+1)(m+2)},\qquad D=t_m=\frac1{m+1}+B_m,\qquad (k,\ell)=(m+1,m),
\]
and for the six rows take $D,B,k,\ell$ from \cref{tab:S-intervals}. Then on each interval $[e,f]$
\begin{equation}\label{eq:S-piecewise}
  S(d)=B+(d-D)_+\qquad(d\in[e,f]).
\end{equation}
\end{proposition}

The inequality $S(d)\ge B+(d-D)_+$ is proved below; equality is \cref{cor:trivial-group}, proved in \cref{sec:window} using only that inequality.

\begin{proof}[Proof of the lower bound in \cref{prop:S-formula}]
As $S$ is nondecreasing, it suffices that $\Leb(U_k\cap[0,e])=B$ and $\Leb(U_\ell\cap[0,d])=B+d-D$ for $d\in[D,f]$. For $m\ge4$, the first band of $U_{m+1}$ ends at $e$, of length $B_m$, the second starts at $2/(m+2)>e$; the first band of $U_m$ contains $(e,f)$, the second starts at $2/(m+1)>f$; so $\Leb(U_m\cap[0,d])=d-e=B_m+d-t_m$ on $[t_m,f]$. For the six rows, the band $(j/(i+1),j/i)$ of $U_i$ has length $j/(i(i+1))$, and the band sums in \cref{tab:S-intervals} give $\Leb(U_k\cap[0,e])=B=\Leb(U_\ell\cap[0,D])$; the last band of $U_\ell$ in that sum contains $(D,f)$, so $\Leb(U_\ell\cap[0,d])=B+d-D$ on $[D,f]$ (a finite check, \cref{sec:app-checks}).
\end{proof}

\begin{table}[htbp]
\centering\small
\caption{The six intervals covering $[1/4,1/2]$ in \eqref{eq:S-piecewise}, with the maximizing staircases $U_k$ ($d\le D$) and $U_\ell$ ($d\ge D$) and, in parentheses, the largest number of their bands meeting $(0,d)$ (used in \cref{prop:basic-lower}). The band sums use that the band $(j/(i+1),j/i)$ of $U_i$ has length $j/(i(i+1))$: the bands of $U_k$ in $[0,e]$ are full, the last ending at $e$, and the last band of $U_\ell$ meeting $[0,D]$ is cut at $D$ and contains $(D,f)$; both sums equal $B$. The last two columns give $q=\lceil1/D\rceil$ and $\max(1/(q(q+1)),D-1/q)$, used in \cref{sec:window}.}\label{tab:S-intervals}
\setlength{\tabcolsep}{3pt}
\begin{tabular}{@{}cccccccccc@{}}
\toprule
Row & $[e,f]$ & $D$ & $B$ & $k$ & $\ell$ & \multicolumn{2}{c}{band sums} & $q$ & $\max$ \\
 & & & & (bands) & (bands) & $U_k$ on $[0,e]$ & $U_\ell$ on $[0,D]$ & & \\
\midrule
$1$ & $[1/4,2/7]$ & $79/280$ & $1/20$ & $4$ ($1$) & $7$ ($2$) & $1/20$ & $1/56+(D-1/4)$ & $4$ & $1/20$ \\
$2$ & $[2/7,3/10]$ & $921/3080$ & $3/56$ & $7$ ($2$) & $10$ ($3$) & $(1+2)/56$ & $(1+2)/110+(D-3/11)$ & $4$ & $1/20$ \\
$3$ & $[3/10,1/3]$ & $67/220$ & $3/55$ & $10$ ($3$) & $3$ ($1$) & $(1+2+3)/110$ & $D-1/4$ & $4$ & $3/55$ \\
$4$ & $[1/3,2/5]$ & $23/60$ & $1/12$ & $3$ ($1$) & $5$ ($2$) & $1/12$ & $1/30+(D-1/3)$ & $3$ & $1/12$ \\
$5$ & $[2/5,3/7]$ & $59/140$ & $1/10$ & $5$ ($2$) & $7$ ($3$) & $(1+2)/30$ & $(1+2)/56+(D-3/8)$ & $3$ & $37/420$ \\
$6$ & $[3/7,1/2]$ & $37/84$ & $3/28$ & $7$ ($3$) & $2$ ($1$) & $(1+2+3)/56$ & $D-1/3$ & $3$ & $3/28$ \\
\bottomrule
\end{tabular}
\end{table}

\begin{remark}[Shape of $S$]\label{rem:S-shape}
For $m\ge4$ every interval $[1/(m+1),1/m]$ follows one pattern: only the first bands of two consecutive staircases matter, that of $U_{m+1}$, which ends at $e$ and gives the constant $B_m$, and that of $U_m$, which contains $(e,f)$ and gives slope $1$ after $t_m$. On $[1/4,1/3]$ and $[1/3,1/2]$ the same pattern ($m=3,2$) would give the corners $(t_3,B_3)=(3/10,1/20)$ and $(t_2,B_2)=(5/12,1/12)$. There, however, staircases with two or three bands before $d$ ($U_7$, $U_{10}$, resp.\ $U_5$, $U_7$) collect more for some $d$: $S$ leaves the plateau $B_m$ earlier (first corner $79/280<3/10$, resp.\ $23/60<5/12$) and rises through intermediate plateaus, so the two intervals split into the six rows of \cref{tab:S-intervals}, with $k\le10$. Their corners are recorded individually and confirmed by a finite check; we claim no closed form for them. The matching upper bound is \cref{cor:trivial-group}.
\end{remark}

\begin{corollary}\label{cor:S-middle}
On $[1/3,1/2]$, $S(v)=\max\{\frac1{12},\,\min(v,\frac25)-\frac3{10},\,\min(v,\frac37)-\frac9{28},\,v-\frac13\}$.
\end{corollary}

\begin{proof}
By rows $4$--$6$ of \cref{tab:S-intervals} and \cref{cor:trivial-group}, $S(v)$ is $\max(1/12,v-3/10)$ on $[1/3,2/5]$, $\max(1/10,v-9/28)$ on $[2/5,3/7]$ and $\max(3/28,v-1/3)$ on $[3/7,1/2]$; on each, the other terms of the maximum are no larger.
\end{proof}

Let $\sigma(d)=B+(d-D)_+$ be the right side of \eqref{eq:S-piecewise}. At the right end $f$ of an interval, $B+f-D$ is the $B$ of the next one: for $m\ge4$, $B_m+1/m-t_m=B_{m-1}$ ($B_3=1/20$ is row $1$'s $B$), and in rows $1$--$5$ it is $3/56$, $3/55$, $1/12$, $1/10$, $3/28$. So $\sigma$ is continuous, of slope $0$ on $[e,D]$ and $1$ on $[D,f]$.

\begin{lemma}[Finite selection principle]\label{lem:finite-selection}
Let $0<d\le1/2$ and $N=\lfloor1/d\rfloor$. For every integer $m\ge\max(16,2N+1)$,
\[
  d/m\le P_m(d)\le\sigma(d)\le S(d).
\]
In particular, every prime $p>\max(13,2N)$ satisfies $d/p\le P_p(d)\le S(d)$.
\end{lemma}

\begin{proof}
The bound $d/m\le P_m(d)$ is the $j=0$ term of \eqref{eq:Pm-Uk-S}. As $P_m$ is nondecreasing and $1$-Lipschitz, $P_{m_0}(D)\le B$ at the corner of $[e,f]$ gives $P_{m_0}\le B$ on $[e,D]$ and $P_{m_0}(d)\le B+d-D$ on $[D,f]$, i.e.\ $P_{m_0}\le\sigma$ on $[e,f]$, and by \cref{lem:Pm-monotone} so does $P_m$ for $m\ge m_0$. If $N\ge7$, then $d\in[1/(N+1),1/N]$ and $D=t_N=(N+3)/((N+1)(N+2))$; take $m_0=2N+1$. As $1/(2N)<t_N<1/N$ (the left as $(N+1)(N+2)<2N(N+3)$, the right as $N(N+3)<(N+1)(N+2)$), only $j=0,1$ contribute to $P_{2N+1}(t_N)$, and
\begin{align*}
  P_{2N+1}(t_N)=\frac{2t_N-1/(2N)}{2N+1}\le B_N
  &\iff\frac{2(N+3)-(2N+1)}{(N+1)(N+2)}\le\frac1{2N}\\
  &\iff\frac5{(N+1)(N+2)}\le\frac1{2N}
  \iff N^2-7N+2\ge0,
\end{align*}
true for $N\ge7$. If $N\le6$, take $m_0=16$: at $t_4,t_5,t_6$ and the six corners of \cref{tab:S-intervals}, $B-P_{16}(D)$ is
\[
  0,\ \tfrac1{1680},\ \tfrac1{4480},\ \tfrac{47}{13440},\ \tfrac{53}{29568},\ \tfrac1{960},\ \tfrac1{480},\ \tfrac1{320},\ \tfrac{13}{6720}\ \ (\text{a finite check}).
\] Finally, primes $p>\max(13,2N)$ satisfy $p\ge\max(17,2N+1)$.
\end{proof}

These minorants of $S$, from first bands and from chords through corners, make later comparisons affine or convex.

\begin{lemma}\label{lem:S-lower-bounds}
Let $0<d\le1/2$, $r=1/d$ and $N=\lfloor r\rfloor$.
\begin{enumerate}[label=\textup{(\alph*)},leftmargin=2.4em]
\item $\dfrac{2S(d)}{d}\ge2\max\Bigl(1-\dfrac r{N+1},\,\dfrac r{(N+1)(N+2)}\Bigr)\ge\dfrac2{N+3}$. In particular $2S(d)/d\ge\max(2-2r/5,\,r/15)$ for $4\le r\le5$ and $2S(d)/d\ge\max(2-r/3,\,r/21)$ for $5\le r\le6$.
\item If $1/3\le d\le1/2$, then $S(d)\ge B_0(d):=\max\{(60d-11)/144,\ d-1/3\}$ and $S(d)\ge1/12$; equivalently
\[
  \frac{2S(d)}d\ge W_0(r):=\max\Bigl(2-\frac{2r}3,\ \frac56-\frac{11r}{72},\ \frac r6\Bigr)\qquad(2\le r\le3).
\]
\item If $1/4\le d\le1/3$, then $\dfrac{2S(d)}d\ge\max\Bigl(2-\dfrac r2,\ \dfrac{28-r}{69},\ \dfrac{28}{79}\Bigr)$.
\end{enumerate}
\end{lemma}

\begin{proof}
(a) Here $1/(N+1)<d\le1/N$; the first band of $U_N$ meets $[0,d]$ in length $d-1/(N+1)$, and that of $U_{N+1}$ lies in $[0,d]$ and has length $1/((N+1)(N+2))$; multiply by $2r$. The two expressions are oppositely monotone in $r$ and coincide at $r=(N+1)(N+2)/(N+3)$, with value $1/(N+3)$. The special cases are $N=4$ and $N=5$. The stated ranges include $r=5$ and $r=6$, where $N$ is $5$ and $6$. There the two formulas agree (both give $1/3$ at $r=5$ and $2/7$ at $r=6$), so the bounds hold on the closed ranges. (b) Here $2\le r\le3$; the first bands of $U_2$, $U_3$ give $S(d)\ge d-1/3$ and $S(d)\ge1/12$. Let $\lambda_1(d)=(60d-11)/144$, so $2\lambda_1(d)/d=5/6-11r/72$; $\lambda_1$ has slope $5/12$, and $\lambda_1(23/60)=1/12$, $\lambda_1(37/84)=3/28$ are the $B$ of rows $4$ and $6$. So $\lambda_1\le1/12\le S$ on $[1/3,23/60]$, and $\lambda_1\le\sigma\le S$ on $[37/84,1/2]$, where $\sigma$ has slope $1$. On $[23/60,37/84]$, $\sigma-\lambda_1$ decreases where $\sigma$ is flat and increases elsewhere, so is minimal at a corner $23/60$, $59/140$, $37/84$, with values $0$, $1/10-25/252>0$, $0$. (c) Here $3\le r\le4$; the first band of $U_3$ gives $2S/d\ge2-r/2$. Let $\lambda_2(d)=(28d-1)/138$, of slope $14/69\in(0,1)$, so $2\lambda_2(d)/d=(28-r)/69$. As in (b), on $[1/4,1/3]$ (rows $1$--$3$; $\sigma$ starts flat and ends with slope $1$) $\sigma-\lambda_2$ is minimal at a corner, and $\lambda_2(79/280)=1/20$, $\lambda_2(921/3080)=811/15180<3/56$, $\lambda_2(67/220)=3/55$. Finally, $\sigma(d)/d$ decreases where $\sigma$ is flat and increases where $\sigma(d)=d-(D-B)$ (as $D>B$), so it is minimal on $[1/4,1/3]$ at a corner: $14/79$, $55/307$ or $12/67$, all $\ge14/79$, so $2S(d)/d\ge2\sigma(d)/d\ge28/79$.
\end{proof}

\subsection{Three constructions and a basic uniform lower bound}\label{sec:staircases-basic}

Let $\langle A\rangle$ be the additive monoid generated by $A$ (sums with repetition, including $0$).

\begin{proposition}\label{prop:basic-lower}
For every $0<d\le1/2$ and $n\ge1$ there is a set $A\subseteq\Z\cap[1,dn)$ with $|A|\ge nM_n(d)-6$ and $n\notin\langle A\rangle$. Consequently $F_c(n)\ge n\Gamma_n(c)-7$ for all $c>0$ and $n\ge1$.
\end{proposition}

\begin{proof}
We use \cref{prop:S-formula} with its upper bound \cref{cor:trivial-group} (proved independently), and a term attaining $M_n(d)$; there is one construction for each term of \eqref{eq:main-term}.

\emph{Ray.} Let $A$ be the multiples of $g=g(n)$ in $(0,dn)$. As $g\nmid n$, $n\notin\langle A\rangle$, and $|A|=\lceil dn/g\rceil-1\ge dn/g-1$.

\emph{Interval staircase.} With $[e,f]\ni d$ as in \cref{prop:S-formula}, replacing $k$ by $\ell$ if $d\ge D$, $S(d)=\Leb(U_k\cap[0,d])$. Let $A=\{x\in\Z:x/n\in U_k\cap(0,d)\}$. Here $t\in U_k$ iff $(kt,(k+1)t)$ contains an integer, and $kt_i<j_i<(k+1)t_i$ for all $i$ implies $k\sum t_i<\sum j_i<(k+1)\sum t_i$; so $U_k$ is closed under addition, $1\notin U_k$, and $n\notin\langle A\rangle$. The band $(j/(k+1),j/k)$ meets $(0,d)$ iff $j<(k+1)d$, so $\le\lceil(k+1)D\rceil-1$ bands meet $(0,d)$ if $d<D$, and $\le\lceil(\ell+1)f\rceil-1$ if $d\ge D$: at most three by \cref{tab:S-intervals}, and one for $m\ge4$, as $(m+2)t_m<(m+2)/m<2$ and $(m+1)/m<2$. So $|A|\ge nS(d)-3$, as an open interval of length $L$ contains $\ge L-1$ integers.

\emph{Prime staircase.} Let $p=p(n)$ and $A=A_0\cup\dots\cup A_{p-2}$, with the layers
\[
  A_j=\Bigl\{x\in\Z:\ \frac{jn}{p-1}<x<dn,\ x\equiv-jn\pmod p\Bigr\}\qquad(0\le j\le p-2);
\]
as $p\nmid n$ the layers are disjoint. If $\sum_rx_r=n$ with $x_r\in A_{j_r}$, then $n\equiv-(\sum_rj_r)n\pmod p$, so $\sum_rj_r\equiv-1\pmod p$ is $\ge p-1$, while $n=\sum_rx_r>(n/(p-1))\sum_rj_r$ gives $\sum_rj_r<p-1$. So $n\notin\langle A\rangle$. We may assume $p\le\max(13,2\lfloor1/d\rfloor)$: otherwise $P_p(d)\le S(d)$ by \cref{lem:finite-selection}, and the ray or the interval staircase attains $M_n(d)$. Then $(p-1)d\le6$ (if $p\le13$, as $d\le1/2$; if $p\le2\lfloor1/d\rfloor$, then $(p-1)d<2$), and only the $\lceil(p-1)d\rceil\le6$ layers with $j<(p-1)d$ are nonempty. An open interval of length $L$ contains $\ge L/p-1$ integers of a residue class, so $|A|\ge nP_p(d)-6$.

For the second assertion: if $0<c\le1/2$, then $d=c$ and, as $\Sigma(A)\subseteq\langle A\rangle$, $F_c(n)\ge|A|\ge n\Gamma_n(c)-6$. If $1/2<c<1$, then $d=1-c$ and $m'=\lfloor cn\rfloor$ satisfies $\lfloor n/2\rfloor\le m'<n$, and for integers $x$, $x<dn$ iff $x\le n-m'-1$. The construction in the proof of \cref{prop:dedup-refl} adjoins $m'-\lfloor n/2\rfloor$ elements of $[n-m',m']$ to $A$, keeping $n\notin\langle A\rangle$, so
\[
  F_c(n)\ge nM_n(d)-6+\lfloor cn\rfloor-\lfloor n/2\rfloor>nM_n(d)-7+(c-\tfrac12)n=n\Gamma_n(c)-7.
\]
For $c\ge1$, $F_c(n)=\lfloor cn\rfloor-\lceil n/2\rceil>cn-1-(n+1)/2=n\Gamma_n(c)-3/2$.
\end{proof}

As summands in $\Sigma(A)$ are distinct, integer endpoints of the staircases can be restored.

\begin{proposition}\label{prop:sharp-lower}
For every integer $n\ge1$ and real $c>0$, $F_c(n)\ge n\Gamma_n(c)-2$.
\end{proposition}

The proof, a case analysis on the term attaining $M_n(d)$, is in \cref{sec:app-sharp}.

\section{From integers to finite abelian groups}\label{sec:reduction}

We reduce the upper bound of \cref{thm:main} to \cref{thm:abelian} and prove $V_G(\nu;d)\ge B_G(\nu;d)$.

\subsection{Sums with repetition and reflection}\label{sec:reduction-rep}

For integers $n\ge1$ and $m\ge0$ let $\mathcal{G}(n,m)=\max\{|A|:A\subseteq\{1,\dots,m\},\ n\notin\langle A\rangle\}$, so $\mathcal{G}(n,0)=0$; as $\Sigma(A)\subseteq\langle A\rangle$, $\mathcal{G}(n,\lfloor cn\rfloor)\le F_c(n)$.

\begin{proposition}\label{prop:dedup-refl}
For every fixed $0<c\le1$, $F_c(n)=\mathcal{G}(n,\lfloor cn\rfloor)+o(n)$ as $n\to\infty$. Moreover, for every integer $m$ with $\lfloor n/2\rfloor\le m<n$,
\[
  \mathcal{G}(n,m)=m-\lfloor n/2\rfloor+\mathcal{G}(n,n-m-1).
\]
\end{proposition}

\begin{proof}
The first assertion is proved in \cref{sec:app-bridge}, with \cref{prop:bridge}. Let $\lfloor n/2\rfloor\le m<n$, $A\subseteq[1,m]$, $n\notin\langle A\rangle$. Each integer of $[n-m,m]$ is $n/2$ or in one of the $\lceil n/2\rceil-(n-m)=m-\lfloor n/2\rfloor$ pairs $\{y,n-y\}$, $n-m\le y<n/2$ (for example, if $n=10$ and $m=7$, then $[3,7]=\{3,7\}\cup\{4,6\}\cup\{5\}$, with $m-\lfloor n/2\rfloor=2$ pairs). The set $A$ contains at most one element of each pair, not $n/2$ (as $2\cdot(n/2)=n$), and $\le$ $\mathcal{G}(n,n-m-1)$ elements of $[1,n-m-1]$; this gives ``$\le$''. Conversely, let $A_0\subseteq[1,n-m-1]$ attain $\mathcal{G}(n,n-m-1)$ and put $\Lambda=\langle A_0\rangle$. For each integer $y\in[n-m,n/2)$ adjoin $y$ if $y\in\Lambda$ and $n-y$ otherwise. The resulting $A\subseteq[1,m]$ has $|A_0|+m-\lfloor n/2\rfloor$ elements, those below $n/2$ generating $\Lambda$. A representation of $n$ by $A$ uses exactly one element above $n/2$ (two exceed $n$, and $n\notin\Lambda$), so $n=(n-y)+h$ with $y\notin\Lambda$, $h\in\Lambda$, whence $y=h\in\Lambda$, a contradiction.
\end{proof}

Let $1/2<c<1$, $d=1-c$ and $m=\lfloor cn\rfloor$. Then $n-m-1=\lceil dn\rceil-1\in\{\lfloor dn\rfloor-1,\lfloor dn\rfloor\}$, and $\mathcal{G}(n,\cdot)$ is $1$-Lipschitz, so by \cref{prop:dedup-refl}, $F_c(n)=\lfloor cn\rfloor-\lfloor n/2\rfloor+\mathcal{G}(n,\lfloor dn\rfloor)+o(n)$. With \cref{prop:basic-lower} and the formula for $c\ge1$, \cref{thm:main} reduces to showing, for fixed $0<d\le1/2$,
\begin{equation}\label{eq:integer-upper}
  \frac{\mathcal{G}(n,\lfloor dn\rfloor)}{n}\le M_n(d)+o(1)\qquad(n\to\infty).
\end{equation}

\subsection{Measure, admissible families and group facts}\label{sec:reduction-model}

Notation is as in \cref{def:admissible,sec:intro-org}. The functions $d\mapsto\mu_G(\Omega;d)$ and $d\mapsto V_G(\nu;d)$ are nondecreasing and $1$-Lipschitz.

\begin{lemma}\label{lem:abelian-elementary}
Let $G$ be a finite abelian group and $\nu\in G$.
\begin{enumerate}[label=\textup{(\roman*)},leftmargin=2em]
\item If $\nu\ne0$ and $Q$ is a quotient of $G$ of minimal order in which the image $\bar\nu$ of $\nu$ is nonzero, then $Q$ is a cyclic $p$-group for some prime $p$ and $\bar\nu$ has order $p$.
\item For every integer $k\ge1$, $\nu\in kG$ iff the image of $\nu$ vanishes in every cyclic quotient of $G$ of order dividing $k$.
\end{enumerate}
\end{lemma}

\begin{proof}
(i) Write $Q$ as a product of cyclic groups of prime-power order. The projection to a factor $C$ in which $\bar\nu\ne0$ is a quotient of $G$ of order $|C|\le|Q|$, with equality only if $Q=C$; so $Q=C$ by minimality. If $\bar\nu$ had order $p^a$, $a\ge2$, it would survive in the smaller quotient by the subgroup of order $p$. (ii) If $\nu\in kG$, its image in a quotient $Q$ with $|Q|\mid k$ is in $kQ=0$. Conversely, for $G\cong\prod_i\Z/p_i^{e_i}\Z$ and $\nu=(\nu_i)$, $\nu\in kG$ iff each $\nu_i$ vanishes in the cyclic quotient $\Z/\gcd(k,p_i^{e_i})\Z$ of $G$, whose order divides $k$.
\end{proof}

\begin{lemma}[Compact approximation]\label{lem:borel-approx}
Let $B\subseteq[0,\infty)\times G$ be a Borel set no finite sum of whose elements (with repetition) equals $(1,\nu)$. Then $\mu_G(B[d])\le V_G(\nu;d)$ for every $d>0$. Moreover, the supremum defining $V_G(\nu;d)$ may be restricted to admissible families whose time-$0$ slice is $\{(0,0)\}$ and which, if nontrivial, have a least positive time.
\end{lemma}

\begin{proof}
Fix $d,\varepsilon>0$. As $\{0\}\times G$ is null, inner regularity on each fibre gives a compact $K\subseteq B\cap((0,d]\times G)$ with $\mu_G(K)\ge\mu_G(B[d])-\varepsilon$. If $K=\varnothing$, then $\mu_G(B[d])\le\varepsilon$ and $V_G(\nu;d)\ge0$ (take $\Omega=\{(0,0)\}$). Otherwise $\alpha=\min\{t:(t,g)\in K\}>0$, and $\Omega=\bigcup_{m\ge0}mK$ is closed, since $\Omega\cap([0,T]\times G)$ is $[0,T]\times G$ intersected with the finite union of the compact sets $mK$, $m\le T/\alpha$. By hypothesis $(1,\nu)\notin\Omega$, so $\Omega$ is admissible with time-$0$ slice $\{(0,0)\}$, least positive time $\alpha$ and $\mu_G(\Omega[d])\ge\mu_G(B[d])-\varepsilon$. Let $\varepsilon\to0$. For admissible $B$, $\Omega\subseteq B$; this gives the second assertion.
\end{proof}

\begin{proposition}\label{prop:model-lower}
For every finite abelian group $G$, $\nu\in G$ and $0<d\le1/2$, $V_G(\nu;d)\ge B_G(\nu;d)$.
\end{proposition}

\begin{proof}
If $H\le G$ and $\nu\notin H$, then $[0,\infty)\times H$ is admissible of area $d/[G:H]$; so $V_G(\nu;d)\ge d\,\delta_G(\nu)$. For $k\ge1$, $Y=([0,d]\cap U_k)\times G$ has no finite sum $(1,\nu)$, as $U_k$ is additively closed and $1\notin U_k$ (proof of \cref{prop:basic-lower}); by \cref{lem:borel-approx}, $\Leb(U_k\cap[0,d])=\mu_G(Y[d])\le V_G(\nu;d)$, so $V_G(\nu;d)\ge S(d)$. Let $p\in\mathcal P_G(\nu)$. As $\nu\ne0$ in the $\mathbb F_p$-space $G/pG$, there is a surjective homomorphism $\psi:G\to\Z/p\Z$ with $\psi(\nu)=-1$. Let $j(g)\in\{0,\dots,p-1\}$ represent $\psi(g)$ and $Y=\{(t,g)\in[0,d]\times G:t>j(g)/(p-1)\}$. If $\sum_r(t_r,g_r)=(1,\nu)$ with $(t_r,g_r)\in Y$, then $\sum_rj(g_r)\equiv-1\pmod p$, so $\sum_rj(g_r)\ge p-1$, whereas $1=\sum_rt_r>\sum_rj(g_r)/(p-1)$. Each value of $j$ is taken on $|G|/p$ labels; by \cref{lem:borel-approx} $V_G(\nu;d)\ge\mu_G(Y[d])=(1/p)\sum_{j=0}^{p-1}(d-j/(p-1))_+=P_p(d)$.
\end{proof}

\subsection{The removal bridge}\label{sec:reduction-bridge}

Let $G=\Z/q\Z$ and $\nu=n\bmod q$. The subgroup of index $a\mid q$ contains $\nu$ iff $a\mid n$, and $p\in\mathcal P_q(\nu)$ iff $p\mid q$ and $p\nmid n$. So subgroups avoiding $\nu$ have index $\ge g(n)$, each $p\in\mathcal P_q(\nu)$ is $\ge p(n)$, and by \cref{lem:Pm-monotone}
\begin{equation}\label{eq:cyclic-budget-le}
  B_{\Z/q\Z}(n\bmod q;d)\le M_n(d).
\end{equation}
So \cref{thm:abelian} implies \eqref{eq:integer-upper}, hence \cref{thm:main}, by the following result (proved in \cref{sec:app-bridge}).

\begin{proposition}[Removal bridge]\label{prop:bridge}
Fix $0<d\le1/2$. For every $\varepsilon>0$ there is $Q_0=Q_0(\varepsilon)$ such that for all sufficiently large $n$ there exist an integer $1\le q\le Q_0$ and an admissible family $\Omega$ over $\Z/q\Z$ with target $n\bmod q$ such that
\[
  \mathcal{G}(n,\lfloor dn\rfloor)/n\le\mu_q(\Omega;d)+\varepsilon.
\]
\end{proposition}

Passing to cyclic groups loses no first-order information: by reverse rounding (\cref{prop:reverse-rounding}; not used in the proof), $\mu_q(\Omega;d)\le\mathcal{G}(n,\lfloor dn\rfloor)/n+O_{q,\rho}(1/n)$ for $n\equiv\nu\pmod q$, if $[1,1+\rho]\cap\Omega_\nu=\varnothing$ with $0<\rho<1$.

\section{Sumset growth and area bounds}\label{sec:area}

Kneser's theorem in a cylinder quotient gives sumset growth, hence deficit bounds and the divisor bound. Throughout, $\mu=\mu_G$.

\subsection{Cylinder quotients and mixed growth}

\begin{lemma}\label{lem:real-line-sumset}
For nonempty compact sets $A,B\subset\R\times G$, $\mu(A+B)\ge\mu(A)+\mu(B)$.
\end{lemma}

\begin{proof}
Take $x=(t_A,g_A)\in A$ of minimal time and $y=(t_B,g_B)\in B$ of maximal time. Then $x+B\subseteq(-\infty,t_A+t_B]\times G$ and $A+y\subseteq[t_A+t_B,\infty)\times G$ lie in $A+B$ and meet in a null set; so $\mu(A+B)\ge\mu(x+B)+\mu(A+y)=\mu(B)+\mu(A)$.
\end{proof}

Fix $\omega=(\lambda,g)\in\R\times G$ with $\lambda>0$ and let $\pi_\omega:\R\times G\to T_\omega=(\R\times G)/\Z\omega$. Each element of $T_\omega$ has a unique representative in each strip $[t_0,t_0+\lambda)\times G$ (or $(t_0,t_0+\lambda]\times G$); the push-forward of $\mu|_{[0,\lambda)\times G}$ is a Haar measure $\mu$ of mass $\lambda$ on the compact group $T_\omega$. The image $\pi_\omega(\R\times\{0\})$ is compact, connected and open (its preimage is $\R\times\langle g\rangle$), hence equals the identity component $T_\omega^\circ$ of $T_\omega$ (the connected component of $0$). An open subgroup $U\le T_\omega$ is closed, hence contains $T_\omega^\circ$, so $\pi_\omega^{-1}(U)=\R\times K$ for a subgroup $K\le G$ with $g\in K$.

\begin{lemma}[Kneser, several summands]\label{lem:kneser}
\textup{(a)} If nonempty compact sets $A_1,\dots,A_m\subseteq T_\omega$ satisfy $\mu(A_1+\dots+A_m)<\sum_i\mu(A_i)$, then $A_1+\dots+A_m$ has an open stabilizer.
\textup{(b)} For nonempty subsets $A_1,\dots,A_m$ of a finite abelian group $G$ and $H=\Stab_G(\sum_iA_i)$,
\begin{equation}\label{eq:kneser-multi}
  \Bigl|\sum_{i=1}^mA_i\Bigr|\ge|H|+\sum_{i=1}^m\bigl(|A_i+H|-|H|\bigr).
\end{equation}
\end{lemma}

\begin{proof}
(a) For the least $r\ge2$ with $\mu(S_r)<\sum_{i\le r}\mu(A_i)$, where $S_r=A_1+\dots+A_r$, $\mu(S_{r-1}+A_r)<\mu(S_{r-1})+\mu(A_r)$, so by Kneser's theorem \cite{Kneser56} $S_r$ has an open stabilizer, which also stabilizes $S_r+A_{r+1}+\dots+A_m$. (b) If $x$ stabilizes a partial sum modulo $H$, it stabilizes $\sum_iA_i+H=\sum_iA_i$, so every partial sum of the images in $G/H$ has trivial stabilizer, and iterating Kneser's finite theorem \cite{Kneser53} in $G/H$ gives \eqref{eq:kneser-multi}.
\end{proof}

\begin{lemma}[Mixed growth]\label{lem:mixed-growth}
Let $E,A\subset[0,\lambda]\times G$ be nonempty compact sets with $(0,0)\in E$ and $\omega=(\lambda,g)\in E$ $(\lambda>0)$, and assume that the labels of $E$ generate $G$. Then for every integer $j\ge1$,
\[
  \mu(A+jE)-\mu(A+(j-1)E)\ge\min\{\lambda,\ \mu(A)+j\mu(E)\}.
\]
\end{lemma}

\begin{proof}
Let $C=A+jE$, $C'=A+(j-1)E\subseteq C$ (as $(0,0)\in E$) and $Z=\pi_\omega(C)$; we bound $\mu(C\setminus C')=\mu(C)-\mu(C')$.

\emph{Latest points.} Each $\pi_\omega$-fibre meets $C$ in a finite set, whose latest point is not in $C'$ (else adding $\omega\in E$ would give a later point of $C$ in that fibre). So $Z=\bigcup_{k=0}^{j+1}\pi_\omega((C\setminus C')\cap S_k)$ with $S_k=[k\lambda,(k+1)\lambda)\times G$, and as $\pi_\omega$ maps each $S_k$ measure-preservingly and bijectively onto $T_\omega$, $\mu(Z)\le\mu(C\setminus C')$. As $A,E\subseteq[0,\lambda]\times G$ and $\{\lambda\}\times G$ is null, $\mu(\pi_\omega(A))=\mu(A)$, $\mu(\pi_\omega(E))=\mu(E)$; and $Z=\pi_\omega(A)+j\pi_\omega(E)$. So we are done if $Z=T_\omega$ or $\mu(Z)\ge\mu(A)+j\mu(E)$.

\emph{One new coset.} Otherwise, by \cref{lem:kneser}(a), $H=\Stab(Z)$ is open and $\pi_\omega^{-1}(H)=\R\times K$ with $g\in K<G$ ($K\ne G$ as $Z\ne T_\omega$). Let $\bar X\subseteq G/K$ be the image of the labels of $X\subseteq\R\times G$, and $b=\lambda/[G:K]=\mu(H)$. For $w\in G/K$ the \emph{block} of $w$ is the set $\R\times w$ of points with labels in the coset $w$; as $g\in K$, $\pi_\omega$ maps each block onto an $H$-coset, and the part of a block in $[0,\lambda]\times G$ has measure $b$. We proceed in four steps.
\begin{enumerate}[label=\textup{(\arabic*)},leftmargin=2em]
\item As $Z$ is $H$-periodic, it is the union of the $H$-cosets $\pi_\omega(\R\times w)$, $w\in\bar C=\bar A+j\bar E$, and $\bar C$ has trivial stabilizer in $G/K$; so \eqref{eq:kneser-multi} in $G/K$ gives $|\bar C|-1\ge|\bar A|-1+j(|\bar E|-1)$.
\item The set $\bar C\setminus\bar C'$ is nonempty: otherwise $\bar C=\bar C'+\bar E$ would be closed under adding the generating set $\bar E$ of $G/K$, so $\bar C=G/K$ and $Z=T_\omega$. Fix $z=z_0+z_1+\dots+z_j\in\bar C\setminus\bar C'$ with $z_0\in\bar A$, $z_i\in\bar E$.
\item Let $w\in\bar C\setminus\{z\}$. Each point of the $H$-coset $\pi_\omega(\R\times w)\subseteq Z$ is the image of the latest point of $C$ in its fibre, which lies in $(C\setminus C')\cap(\R\times w)$; so, as in the paragraph on latest points, the block of $w$ contains measure $\ge\mu(H)=b$ of $C\setminus C'$. In total, $C\setminus C'$ has measure $\ge(|\bar C|-1)b$ outside the block of $z$.
\item The block of $z$ contains no point of $C'$. Let $A_0$ (resp.\ $E_i$) be the part of $A$ (resp.\ $E$) with labels in $z_0$ (resp.\ $z_i$); then $A_0+E_1+\dots+E_j\subseteq C\setminus C'$ lies in the block of $z$. As each block of $[0,\lambda]\times G$ has measure $b$, $\mu(A_0)\ge\mu(A)-(|\bar A|-1)b$ and $\mu(E_i)\ge\mu(E)-(|\bar E|-1)b$, and by \cref{lem:real-line-sumset} the block of $z$ contains measure at least $\mu(A)+j\mu(E)-(|\bar A|-1+j(|\bar E|-1))b$ of $C\setminus C'$.
\end{enumerate}
Adding (3) and (4) and using (1),
\[
  \mu(C\setminus C')\ \ge\ (|\bar C|-1)b+\mu(A)+j\mu(E)-\bigl(|\bar A|-1+j(|\bar E|-1)\bigr)b\ \ge\ \mu(A)+j\mu(E).\qedhere
\]
\end{proof}

\subsection{From deficits to the divisor bound}

For Borel $Y$ the \emph{deficit} $\operatorname{def}_Y(t)=t-\mu(Y[t])$, the measure of the part of $[0,t]\times G$ missed by $Y$, is nondecreasing, as $t\mapsto\mu(Y[t])$ is $1$-Lipschitz. For $x>0$ let $\Phi_x(u)=\sum_{j\ge0}(u-jx)_+$, nondecreasing in $u$.

\begin{lemma}[Deficit bound]\label{lem:deficit-bound}
Let $E,A$ satisfy the hypotheses of \cref{lem:mixed-growth}, and let $Y\subseteq[0,\infty)\times G$ be Borel with $A+jE\subseteq Y$ for all $j\ge0$. Write $x=\mu(E)>0$, $a=\mu(A)$. Then for every $t\ge0$
\begin{equation}\label{eq:deficit}
  \operatorname{def}_Y(t)=t-\mu(Y[t])\le\Phi_x(\lambda-a)=\sum_{j\ge0}(\lambda-a-jx)_+.
\end{equation}
In particular, if $A\subseteq E\subseteq[0,d]\times G$ are nonempty compact sets with $(0,0)\in E$, $\mu(E)=x>0$, the labels of $E$ generating $G$, and $A+jE\subseteq Y$ for all $j\ge0$, then $\operatorname{def}_Y(t)\le\Phi_x(d-a)$ for all $t\ge0$.
\end{lemma}

\begin{proof}
Take $N\ge0$ with $(N+1)\lambda\ge t$. As $A+NE\subseteq Y[(N+1)\lambda]$, monotonicity of $\operatorname{def}_Y$ and \cref{lem:mixed-growth} give
\begin{multline*}
  \operatorname{def}_Y(t)\le(N+1)\lambda-\mu(A+NE)=(\lambda-a)+\sum_{j=1}^N\Bigl(\lambda-\bigl(\mu(A+jE)-\mu(A+(j-1)E)\bigr)\Bigr)\\
  \le(\lambda-a)_++\sum_{j=1}^N(\lambda-a-jx)_+\le\Phi_x(\lambda-a).
\end{multline*}
For the second assertion let $\lambda\in(0,d]$ be the largest time on $E$; then $(\lambda,g)\in E$ for some $g$, $A\subseteq E\subseteq[0,\lambda]\times G$ and $\Phi_x(\lambda-a)\le\Phi_x(d-a)$.
\end{proof}

\begin{remark}[An example where \eqref{eq:deficit} is attained]\label{rem:deficit-example}
Let $G=\{0\}$ (identify $[0,\infty)\times G$ with $[0,\infty)$), $0<\alpha<d/2$, and $Y=\{0\}\cup[\alpha,\infty)$, an additive monoid. In the second part of \cref{lem:deficit-bound} take $A=E=Y[d]=\{0\}\cup[\alpha,d]$, which is compact, contains $0$ and satisfies $A+jE\subseteq Y$. Then $x=a=d-\alpha$, and as $\alpha-(d-\alpha)<0$ only the term $j=0$ of $\Phi_{d-\alpha}(\alpha)$ is positive, so the lemma gives $\operatorname{def}_Y(t)\le\Phi_{d-\alpha}(\alpha)=\alpha$. Indeed $\operatorname{def}_Y(t)=\min(t,\alpha)$, so the bound is attained for every $t\ge\alpha$.
\end{remark}

\begin{lemma}[Deficit monotonicity and subadditivity]\label{lem:deficit-subadd}
Let $X_0\supseteq X_1\supseteq\dots\supseteq X_m$ be closed subsets of $[0,\infty)\times G$ with $X_i+X_j\subseteq X_{\min(i+j,m)}$ for $0\le i,j\le m$. Fix $r>0$ and let $\beta_i=\operatorname{def}_{X_i}(r)=r-\mu_G(X_i[r])$. Then $\beta_0\le\beta_1\le\dots\le\beta_m$ and
\begin{equation}\label{eq:deficit-subadd}
  \beta_{i+j}\le\beta_i+\beta_j\qquad(i+j\le m).
\end{equation}
\end{lemma}

\begin{proof}
Monotonicity holds as the $X_i$ are nested. Let $i+j\le m$. If $X_i[r]$ or $X_j[r]$ is empty, $\beta_i+\beta_j\ge r\ge\beta_{i+j}$. Otherwise they are compact, $X_i[r]+X_j[r]\subseteq X_{i+j}[2r]$, and by monotonicity of $\operatorname{def}_{X_{i+j}}$ and \cref{lem:real-line-sumset},
\[
  \beta_{i+j}\le\operatorname{def}_{X_{i+j}}(2r)\le2r-\mu_G(X_i[r])-\mu_G(X_j[r])=\beta_i+\beta_j.\qedhere
\]
\end{proof}

\begin{proposition}[Divisor bound]\label{prop:divisor-bound}
For every finite abelian group $G$, $\nu\in G$ and $d>0$,
\begin{equation}\label{eq:divisor-bound}
  V_G(\nu;d)\le\max\bigl(h_*(d),\,d\,\delta_G(\nu)\bigr),\qquad h_*(d)=\sup_{k\ge1}h_k(d),\quad h_k(d)=\frac{2kd-1}{k(k+1)},
\end{equation}
the supremum running over integers $k\ge1$. Moreover, if $\Omega$ is admissible over $G$ with target $\nu$ and the labels of $\Omega[d]$ generate a subgroup $H\ni\nu$, then $\mu_G(\Omega[d])\le h_*(d)/[G:H]$. Finally, if an integer $h\ge1$ satisfies $hd\le1$, then $h_*(d)\le d/(h+1)$; if moreover every subgroup omitting $\nu$ has index $>h$, then $V_G(\nu;d)\le d/(h+1)$.
\end{proposition}

\begin{proof}
We prove a bound for sources (\cref{def:relative-capacity}), also giving \cref{prop:relative-divisor}: if $M$ is a source with safe set $J=J_\nu(M)$, $K$ the subgroup generated by the labels of $M[d]$, and $\mu_G(J[d])>0$, then
\begin{equation}\label{eq:divisor-joint}
  \tfrac12\bigl(\mu_G(M[d])+\mu_G(J[d])\bigr)\le
  \begin{cases} d/[G:K], & \nu\notin K,\\ h_*(d)/[G:K], & \nu\in K.\end{cases}
\end{equation}
If $\nu\notin K$, then $J[d]\subseteq M[d]\subseteq[0,d]\times K$, so both masses are at most $d/[G:K]$. Let $\nu\in K$ and $M_K=M\cap([0,\infty)\times K)$, a source in $[0,\infty)\times K$ with $M_K[d]=M[d]$. For $z\in M_K$, $(1,\nu)-z\in\R\times K$ (if its time is negative, it is in neither $M$ nor $M_K$), so $(1,\nu)-z\notin M$ iff $(1,\nu)-z\notin M_K$, and $J_\nu(M_K)=J\cap([0,\infty)\times K)$. As $\mu_G(X)=\mu_K(X)/[G:K]$ for $X\subseteq\R\times K$, we may assume $K=G$ and must bound the score by $h_*(d)$. Write $x=\mu(M[d])$, $y=\mu(J[d])$ and $b=(x+y)/2$ (the score), so $0<y\le x\le d$ and $0<b\le x$. If $z\in J[1]$, then $(1,\nu)-z\notin M$; so $M[1]$ is disjoint from $(1,\nu)-J[1]\subseteq[0,1]\times G$ and $\operatorname{def}_M(1)+\operatorname{def}_J(1)\ge1$. Both deficits are bounded by the second part of \cref{lem:deficit-bound} with $E=M[d]$: it is compact ($M$ is closed), contains $(0,0)$, has measure $x>0$ and labels generating $G$. With $A=E$, $Y=M$: $\operatorname{def}_M(1)\le\Phi_x(d-x)$. For $J$, let $0<\varepsilon<y$ and take by inner regularity a compact $C\subseteq J[d]$ with $\mu(C)>y-\varepsilon$; it is nonempty, $C\subseteq E$, and $C+jE\subseteq J+M\subseteq J$ for $j\ge0$. With $A=C$, $Y=J$: $\operatorname{def}_J(1)\le\Phi_x(d-y+\varepsilon)$, and as $\Phi_x$ is continuous, $\operatorname{def}_J(1)\le\Phi_x(d-y)$; no closure of $J$ is needed. Hence, using $y=2b-x$,
\[
  1\le\Phi_x(d-x)+\Phi_x(d-y)=\sum_{j\ge0}\bigl(d-(j+1)x\bigr)_++\sum_{j\ge0}\bigl(d-2b-(j-1)x\bigr)_+.
\]
The two terms with $j=0$ are $(d-x)+(d-y)=2(d-b)$, as $x,y\le d$. For $j\ge1$, the pair $(d-(j+1)x)_++(d-2b-(j-1)x)_+$ is nonincreasing in $x$ at fixed $b$ (the second term is constant for $j=1$), so as $x\ge b$ it is at most $2(d-(j+1)b)_+$. So
\[
  1\le2(d-b)+2\sum_{j\ge1}\bigl(d-(j+1)b\bigr)_+=2\sum_{k\ge1}(d-kb)_+=2\kappa d-\kappa(\kappa+1)b,\qquad \kappa=\lfloor d/b\rfloor\ge1,
\]
the last equality holding also for integral $d/b$, as the term $k=\kappa$ is then zero. Thus $b\le h_\kappa(d)\le h_*(d)$, proving \eqref{eq:divisor-joint}. Now let $\Omega$ be admissible over $G$ with target $\nu$ and $H$ generated by the labels of $\Omega[d]$. As $h_*(d)>0$ ($h_k(d)>0$ for $k>1/(2d)$), we may assume $\mu_G(\Omega[d])>0$. If $\nu\notin H$, then $\mu_G(\Omega[d])\le d/[G:H]\le d\,\delta_G(\nu)$. If $\nu\in H$, then $\Omega$ is a source with $J_\nu(\Omega)=\Omega$ (\cref{sec:arch-relative}) and score $\mu_G(\Omega[d])$, and \eqref{eq:divisor-joint} gives $\mu_G(\Omega[d])\le h_*(d)/[G:H]$. This proves \eqref{eq:divisor-bound} and the second assertion. Let $hd\le1$. For every integer $k\ge1$, using $h+1\ge h(h+1)d$,
\[
  \frac d{h+1}-h_k(d)=\frac{(k^2-(2h+1)k)d+(h+1)}{(h+1)k(k+1)}\ge\frac{(k-h)(k-h-1)d}{(h+1)k(k+1)}\ge0.
\]
So $h_*(d)\le d/(h+1)$; if every subgroup omitting $\nu$ has index $\ge h+1$, also $d\,\delta_G(\nu)\le d/(h+1)$.
\end{proof}

\begin{remark}[Reciprocal cutoffs]\label{rem:divisor-sharp}
The divisor bound is sharp at $d=1/m$, $m\ge2$. Here $h_m(1/m)=h_{m+1}(1/m)=1/(m(m+1))$. The last part of \cref{prop:divisor-bound} with $h=m$ (so $hd=1$ and $h+1=h(h+1)d$) gives $h_*(1/m)\le1/(m(m+1))$; more precisely, the first inequality in the last display of its proof is then an equality, $d/(m+1)-h_k(d)=(k-m)(k-m-1)d/((m+1)k(k+1))$, so the maximum of $h_k(1/m)$ is attained exactly at $k=m$ and $k=m+1$. On the trivial group no subgroup omits the target $0$, so by \cref{prop:model-lower} and \eqref{eq:divisor-bound}
\[
  \frac1{m(m+1)}=\Leb\Bigl(U_m\cap\Bigl[0,\frac1m\Bigr]\Bigr)\le S\Bigl(\frac1m\Bigr)\le V_{\{0\}}\Bigl(0;\frac1m\Bigr)\le h_*\Bigl(\frac1m\Bigr)=\frac1{m(m+1)},
\]
the first band $(1/(m+1),1/m)$ of $U_m$ giving the equality on the left. So $h_*(1/m)=S(1/m)$: the value $1/(m(m+1))$ of the interval staircase $U_m$, which closed admissible families approach as in \cref{prop:model-lower}, equals the divisor bound.
\end{remark}

\subsection{Half-density and rays}

\begin{lemma}[Half-density ray]\label{lem:half-density-ray}
Let $E\subseteq[0,\infty)\times G$ be a closed additive monoid, $d>0$ and $b=\mu_G(E[d])>d/2$. Then $[2(d-b),\infty)\times G\subseteq E$.
\end{lemma}

\begin{proof}
The labels of $E[d]$ generate $G$: otherwise $b\le d/[G:K]\le d/2$ for a proper subgroup $K$. The set $E[d]$ is compact ($E$ is closed), contains $(0,0)$, has measure $b>0$, and $E[d]+jE[d]\subseteq E$ for $j\ge0$; so \cref{lem:deficit-bound} (second part; both compact sets $E[d]$, and $Y=E$) gives $\operatorname{def}_E(t)\le\Phi_b(d-b)=d-b$ for all $t\ge0$, as $0\le d-b<b$. Suppose $(t,g)\notin E$ with $t>2(d-b)$. Then $E[t]$ is disjoint from its reflection $(t,g)-E[t]\subseteq[0,t]\times G$, of the same measure (a common point gives $(t,g)\in E+E\subseteq E$), so $\mu_G(E[t])\le t/2$, i.e.\ $\operatorname{def}_E(t)\ge t/2>d-b$, a contradiction. Thus $(2(d-b),\infty)\times G\subseteq E$, and as $E$ is closed, also $\{2(d-b)\}\times G\subseteq E$. This includes $b=d$, where closedness gives time $0$ for every label.
\end{proof}

\section{The window lemma and the staircase upper bound}\label{sec:window}

In \cref{sec:window,sec:app-corners}, $Q,\nu,X,a,F,W_s$ are as in \cref{thm:window}, $\mu=\mu_Q$, and $(a,g_a)\in X$ is fixed. For $(s,\tau)\in X$ with $s>0$, $X+(s,\tau)\subseteq X$, so every positive integer multiple of a clock is a clock.

\subsection{Slices, reflection and the centre bound}

\begin{lemma}\label{lem:win-slices}
Under the hypotheses \textup{(a)--(c)} of \cref{thm:window}, $a \le 1/2$, and $F$ is nondecreasing and $1$-Lipschitz with $F = 0$ on $(-\infty, a]$. Moreover:
\begin{enumerate}[label=\textup{(\roman*)},leftmargin=2.4em]
\item \emph{Reflection.} $F(1-t) - F(t) = \frac12 - t$ for all $t \in \R$.
\item \emph{Slices.} Write $\Delta[x,y] = F(y) - F(x)$ for $x \le y$ and $\Delta I = \Delta[x,y]$ for $I = [x,y]$. If closed intervals $I_1, \dots, I_r$ each contain the time of some point of $X$, then
\begin{equation}\label{eq:win-slice}
  \sum_{j=1}^r \Delta I_j \le \Delta\Bigl(\sum_{j=1}^r I_j\Bigr).
\end{equation}
This applies in particular to every interval $I$ with $\Delta I > 0$ and to every interval containing $ka$ for an integer $k \ge 0$. For all $x \le y$ and integers $n \ge 1$, $m \ge 0$,
\begin{equation}\label{eq:win-scale}
  n\,\Delta[x,y] \le \Delta[nx + ma,\, ny + ma].
\end{equation}
\item \emph{Windows.} For every clock $s$, $W_s$ is nondecreasing and $1$-Lipschitz, and $W_s(t) = s$ for $t \ge 1 + s$. The window $W_a$ of the shortest clock satisfies $W_a(t) + W_a(1 + a - t) = a$ for $t \in \R$.
\end{enumerate}
\end{lemma}

\begin{proof}
If $X$ had no time in $(0,1/2]$, then by (b) every $(1-t,\nu-g)$ with $0<t<1/2$ would lie in $X$, so the positive times of $X$ would have unattained infimum $1/2$, contrary to (a). So $a\le1/2$, and $F=0$ on $(-\infty,a]$ as $\{0\}\times Q$ is null; the rest is clear. (i) Let $\kappa(t)=|\{g\in Q:(t,g)\in X\}|$, a Borel function as $X$ is Borel; by Fubini, $\Delta[x,y]=|Q|^{-1}\int_x^y\kappa(u)\,du$ for $0\le x\le y$; (b) says $\kappa(u)+\kappa(1-u)=|Q|$ for $u\in[0,1]\setminus\{1/2\}$. For $0\le t\le1/2$, $u\mapsto1-u$ preserves $[t,1-t]$, so $2(F(1-t)-F(t))=|Q|^{-1}\int_t^{1-t}(\kappa(u)+\kappa(1-u))\,du=1-2t$. The identity is invariant under $t\mapsto1-t$, so holds on $[0,1]$, and $F(1)=1/2$. For $t<0$, $F(t)=0$ and (c) gives $F(1-t)=1/2-t$; $t>1$ follows by symmetry. (ii) By induction we may take $r=2$, as $I_1+I_2$ again contains a time of $X$. As $F=0$ on $(-\infty,0]$ and time slices are null, $\mu(X\cap(I_j\times Q))=\Delta I_j$. Given $\varepsilon>0$, inner regularity gives nonempty compact $K_j\subseteq X\cap(I_j\times Q)$ with $\mu(K_j)\ge\Delta I_j-\varepsilon$ (if $\Delta I_j\le\varepsilon$, let $K_j$ be a single point of $X$ with time in $I_j$). As $K_1+K_2\subseteq X\cap((I_1+I_2)\times Q)$, \cref{lem:real-line-sumset} gives $\Delta(I_1+I_2)\ge\mu(K_1+K_2)\ge\mu(K_1)+\mu(K_2)\ge\Delta I_1+\Delta I_2-2\varepsilon$; let $\varepsilon\to0$. An interval with $\Delta I>0$ meets the time set of $X$; $ka$ is the time of $k(a,g_a)\in X$. Inequality \eqref{eq:win-scale} is trivial if $\Delta[x,y]=0$; otherwise apply \eqref{eq:win-slice} to $n$ copies of $[x,y]$ and $\{ma\}$. (iii) Let $(s,\tau)\in X$ and $t<t'$. Translation by $(s,\tau)$ maps $X\cap((t-s,t'-s]\times Q)$ into $X\cap((t,t']\times Q)$, so $W_s(t)\le W_s(t')$, and $W_s(t')-W_s(t)\le\Delta[t,t']\le t'-t$. By (c) and $F(1)=1/2$, $F(u)=u-1/2$ for $u\ge1$, so $W_s(t)=s$ for $t\ge1+s$. By (i), $W_a(t)+W_a(1+a-t)=(F(1+a-t)-F(t-a))-(F(1-t)-F(t))=(1/2-t+a)-(1/2-t)=a$.
\end{proof}

\begin{lemma}[Centre bound]\label{lem:win-center}
Let $R > 0$ and let $B \subset [-R,R] \times Q$ be a Borel set with $\mu(B) > R$. Then $\{0\} \times Q \subseteq nB$ for every integer $n \ge 2$. Consequently, if $(t,g) \in X$, $n \ge 2$ is an integer and $c = (1-t)/n$, then $\Delta[u, v] \le \max(c - u, v - c)$ for all $u \le v$.
\end{lemma}

\begin{proof}
Take a compact $K\subseteq B$ with $\mu(K)>R$; we show $\{0\}\times Q\subseteq nK$. For $n=2$ and $h\in Q$, $K$ and $(0,h)-K$ lie in $[-R,R]\times Q$, of measure $2R<\mu(K)+\mu((0,h)-K)$; so they meet, and $(0,h)\in2K$. For $n=3$, take $(z,g)\in K$ with $|z|$ minimal, say $z\ge0$ (else use $-K$), and for $h\in Q$ put $K'=(-z,h-g)-K$. As $K$ has no time in $(-z,z)$, $K$ and $K'$ lie in $\bigl([-R-z,R]\setminus(-z,0)\bigr)\times Q$, of measure $2R$; so they meet. For $x\in K\cap K'$ the point $y=(-z,h-g)-x$ lies in $K$, and $x+y+(z,g)=(0,h)$; so $(0,h)\in3K$. Every integer $n\ge2$ is a sum of $2$'s and $3$'s. For the second assertion let $R=\max(c-u,v-c)$; if $R\le0$ then $u=v$. If $R>0$ and $\Delta[u,v]>R$, then $B=(X\cap([u,v]\times Q))-(c,0)\subseteq[-R,R]\times Q$ has measure $>R$, so $(0,\nu-g)\in nB$. Thus $(nc,\nu-g)$ is a sum of $n$ points of $X$, and adding $(t,g)$ gives $(1,\nu)\in X$.
\end{proof}

\subsection{Window averaging}

For $L>0$ we rescale: $\widetilde F(t)=LF(t/L)$, $A=La$, and $\widetilde W_S(t)=\widetilde F(t)-\widetilde F(t-S)$ for $S=Ls$ with $s$ a clock; in particular $\widetilde W_A$ is the rescaled window of the shortest clock. Rescaling changes no inequality, only the unit of time. Where \cref{sec:app-corners} does not take $L=1$, it chooses $L$ so that $LD$ and $LB$ are integers at the corner $(D,B)$ under study (for instance $L=(m+1)(m+2)$ gives $Lt_m=m+3$ and $LB_m=1$ in \cref{lem:win-low}), which keeps its arithmetic in integers. By \cref{lem:win-slices} and (d), $\widetilde F$ and every $\widetilde W_S$ are nondecreasing and $1$-Lipschitz, $\widetilde F=0$ on $(-\infty,A]$, $\widetilde W_A(t)+\widetilde W_A(L+A-t)=A$, $\widetilde W_S(t)=S$ for $t\ge L+S$, and $\widetilde W_S(x)+\widetilde W_S(y)\le \widetilde W_S(x+y)$ for $x,y\ge0$ with $x+y\le L+S$; \eqref{eq:win-slice}, \eqref{eq:win-scale} and the centre bound hold for $\widetilde F$ with times scaled by $L$. \emph{Reflection} means $\widetilde F(t)=t-L/2+\widetilde F(L-t)$.

\begin{lemma}\label{lem:win-avg}
Assume the hypotheses of \cref{thm:window} and let $L > 0$.
\begin{enumerate}[label=\textup{(\alph*)},leftmargin=2.4em]
\item For every clock $s$, with $S = Ls$, and all $t_1, \dots, t_k \ge 0$,
\begin{equation}\label{eq:Z1}
  \sum_{i=1}^k \widetilde W_S(t_i) \le \max\Bigl(S,\ \sum_{i=1}^k t_i - L\Bigr).
\end{equation}
\item Let $L = 1$ and $0 < d \le 1/2$. If $a \ge d/2$ and $q = \lceil 1/d \rceil$, then $F(d) \le \max\bigl(1/(q(q+1)),\, d - 1/q\bigr)$.
\item Let $x > 0$ and write $x = NA + \rho$ with an integer $N \ge 2$ and $0 \le \rho \le A$. Put $w_i = \widetilde W_A(x - iA)$ for $0 \le i < N$, so that $H := \widetilde F(x) = \sum_{i<N} w_i$. Then for every integer $p \ge 1$ with $px \le L$ and every $u \in [A, A + \rho]$,
\begin{equation}\label{eq:Z2}
  p\Bigl(p - \frac{p-1}{N}\Bigr) H \le \widetilde F(px) - \widetilde F(pu) + p\,\widetilde F(u).
\end{equation}
\end{enumerate}
\end{lemma}

\begin{proof}
(a) If $\sum_it_i\le L+S$, superadditivity and monotonicity give $\sum_i\widetilde W_S(t_i)\le \widetilde W_S(\sum_it_i)\le \widetilde W_S(L+S)=S$. Otherwise take $0\le t_i'\le t_i$ with $\sum_it_i'=L+S$; as $\widetilde W_S$ is $1$-Lipschitz, $\sum_i\widetilde W_S(t_i)\le S+\sum_i(t_i-t_i')=\sum_it_i-L$. (b) As $L=1$, $\widetilde F=F$ and $\widetilde W_S=W_s$. Assume $d/2\le a\le d$ (else $F(d)=0$), so $F(d)=W_a(d)$. If $a\le1/(q+1)$, \eqref{eq:Z1} ($q$ copies of $d$) gives $qF(d)\le\max(a,qd-1)\le\max(1/(q+1),qd-1)$. If $a>1/(q+1)$, then $q\ge2$ and \cref{lem:win-center} ($(t,g)=(0,0)$, centre $1/q$) gives $F(d)=\Delta[a,d]\le\max(1/q-a,\,d-1/q)\le\max(1/(q(q+1)),\,d-1/q)$. (c) Telescoping, $\sum_{i<N}w_i=\widetilde F(x)-\widetilde F(\rho)=H$ as $\rho\le A$. Put $K=p(N-1)$. Split $K$ distinct objects into $p$ groups of $N-1$, and arrange them, together with one marker, in a uniformly random order; let $J_i$ be the number of objects of group $i$ preceding the marker, and $J=\sum_iJ_i$. Then $J_i$ is uniform on $\{0,\dots,N-1\}$, and $J$ on $\{0,\dots,K\}$. If $J<K$, then $\sum_i(x-J_iA)=px-JA\le L<L+A$, so superadditivity gives $\sum_iw_{J_i}\le \widetilde W_A(px-JA)$. If $J=K$, then all $J_i=N-1$, $w_{N-1}=\widetilde F(A+\rho)$, and \eqref{eq:win-scale} with $n=p$, $m=0$ on $[u,A+\rho]$ gives
\[
  \sum_{i=1}^p w_{J_i}=p\widetilde F(A+\rho)
  \le\widetilde F(px-KA)-\widetilde F(pu)+p\widetilde F(u).
\]
Taking expectations times $K+1$, the left side becomes $(K+1)pH/N=p\bigl(p-(p-1)/N\bigr)H$, and the right side telescopes to $\sum_{j<K}\widetilde W_A(px-jA)+\widetilde F(px-KA)-\widetilde F(pu)+p\widetilde F(u)=\widetilde F(px)-\widetilde F(pu)+p\widetilde F(u)$.
\end{proof}

\subsection{Reduction to the corners}

Let $[e,f]$ be an interval of \cref{prop:S-formula} with corner $(D,B)$. As $F$ is nondecreasing and $1$-Lipschitz, $F(D)\le B$ implies $F(d)\le B+(d-D)_+$ on $[e,f]$; as $B+f-D$ is the $B'$ of the next interval (\cref{sec:staircases-finite}), this matching at the seams gives $F\le B'$ at the left end of that interval (used in \cref{sec:app-corners-reduction}). At every corner, $q=\lceil1/D\rceil$ satisfies $\max(1/(q(q+1)),D-1/q)\le B$: for $D=t_m$, $q=m+1$ and both terms equal $B_m$; for the six rows, the last two columns of \cref{tab:S-intervals} give $q$ and the left side (confirmed in \cref{sec:app-corners-checks}). So \cref{lem:win-avg}(b) gives $F(D)\le B$ if $a\ge D/2$; it remains to treat $a<D/2$, where $N=\lfloor LD/A\rfloor\ge2$, $x=LD=NA+\rho$ with $0\le\rho<A$, and $LD/(N+1)<A\le LD/N$.

For integers $b_i\ge0$ the \emph{bracket} $[b_0b_1\cdots b_{N-1}]$ is the instance $\sum_ib_iw_i\le\max\{A,\sum_ib_i(x-iA)-L\}$ of \eqref{eq:Z1}, and $c[\cdots]$ is $c$ times it. As $\sum_ib_i(x-iA)-L-A$ decreases in $A$, if the second entry is $\le A$ at the left end of an interval of values of $A$, then $\sum_ib_iw_i\le A$ on it.

\begin{proposition}[Corner inequalities]\label{prop:win-corners}
Under the hypotheses of \cref{thm:window}, $F(D) \le B$ at every corner $(D,B)$ of \cref{prop:S-formula}.
\end{proposition}

The proof (\cref{sec:app-corners}) uses only \cref{lem:win-slices,lem:win-center,lem:win-avg}, for the clocks $a$ and $2a$, except for one step in Row~$4$ (\cref{sec:app-corners-two}) using \eqref{eq:Z1} for a clock in $[1/5,1/4]$; hypothesis~\textup{(d)} of \cref{thm:window} directly, to merge windows; the bound $F(t_m)\le B_m$ at the low corners (\cref{lem:win-low}), also in the six rows; the seam bound $F(e)\le B$, which gives the hypothesis of the slices $[e,D]$; and the inequalities that define, or are proved in, the cases of its case distinctions.

\subsection{Proofs of the window lemma and of its corollary}

\begin{proof}[Proof of \cref{thm:window}]
The first assertion is \cref{prop:win-corners}, which gives $F(d)\le B+(d-D)_+$ on each $[e,f]$, these cover $(0,1/2]$, and $B+(d-D)_+\le S(d)$ by the lower bound in \cref{prop:S-formula}.
\end{proof}

\begin{proof}[Proof of \cref{cor:trivial-group}]
Let $M\subseteq[0,\infty)$ be a closed additive monoid with $1\notin M$ (so $0\in M$), $0<d\le1/2$, and $(D,B)$ the corner of the interval $[e,f]\ni d$; we show $\Leb(M\cap[0,d])\le B+(d-D)_+$. If $M\cap(0,1/2]=\varnothing$, then $\Leb(M\cap[0,d])=0$; so assume $M\cap(0,1/2]\neq\varnothing$.

\emph{Least element.} The number $\alpha=\min(M\cap(0,\infty))$ exists and $0<\alpha\le1/2$: if $M$ had positive elements $t_n\to0$, then $k_n=\lfloor1/t_n\rfloor$ would give $k_nt_n\in M$ with $1-t_n<k_nt_n\le1$, and closedness would force $1\in M$.

\emph{Completion and \textup{(a)--(c)}.} Take $Q=\{0\}$, $\nu=0$, and
\[
  X=\bigl(M\cap[0,\tfrac12]\bigr)\cup\bigl\{t\in(\tfrac12,1]:1-t\notin M\bigr\}\cup(1,\infty),
\]
a Borel set containing $0$ but not $1$ (as $0\in M$), satisfying (b) and (c) of \cref{thm:window}. As $X\cap[0,1/2]=M\cap[0,1/2]$ and $X\cap(1/2,\infty)$ lies above $\alpha$, the least positive time of $X$ is $a=\alpha$; this is (a).

\emph{Additivity.} Let $x,y\in X$ and $t=x+y$. If $t>1$, or $t\le1/2$ (so $x,y\in M$), clearly $t\in X$. Let $1/2<t\le1$. If $x,y\le1/2$, then $t\in M$, and $1-t\in M$ would give $1\in M$; so $t\in X$. If, say, $x>1/2$, then $y\in M$, and $t\notin X$ would give $1-t\in M$, so $1-x=(1-t)+y\in M$, contradicting $x\in X$. So $X+X\subseteq X$.

\emph{\textup{(d)} via the circle.} Let $s$ be a clock of $X$, $\pi:\R\to T=\R/s\Z$, with Haar measure of mass $s$ pushed forward from Lebesgue measure on half-open intervals of length $s$, and $\Pi_t=\pi(X\cap[0,t])$. If $u\in X\cap[0,t]$, then $u+ks\in X\cap(t-s,t]$ for $k=\lfloor(t-u)/s\rfloor\ge0$, as $s\in X$. Hence $\Pi_t=\pi(X\cap(t-s,t])$, a Borel set of measure $W_s(t)$, since $\pi$ maps $(t-s,t]$ bijectively and measure-preservingly onto $T$ with Borel inverse. Also $\Pi_x+\Pi_y\subseteq\Pi_{x+y}$. If $x+y<1+s$, then $\pi(1)\notin\Pi_{x+y}$: otherwise $u+ks=1$ with $u\in X\cap[0,x+y]$, $k\in\Z$, and $ks=1-u>-s$ forces $k\ge0$, whence $1\in X$. Now let $x,y\ge0$, $x+y<1+s$, and suppose $W_s(x)+W_s(y)>W_s(x+y)$. Then $W_s(x),W_s(y)>0$ by monotonicity, and inner regularity gives nonempty compact $K_1\subseteq\Pi_x$, $K_2\subseteq\Pi_y$ with $\mu(K_1)+\mu(K_2)>\mu(\Pi_{x+y})\ge\mu(K_1+K_2)$. By \cref{lem:kneser}(a) (trivial group), $K_1+K_2$ has an open stabilizer, which is $T$ as $T$ is connected; so $\pi(1)\in K_1+K_2\subseteq\Pi_{x+y}$, a contradiction. The case $x+y=1+s$ follows by continuity and monotonicity of $W_s$ ($x'\uparrow x$, $y'\uparrow y$); this is (d).

\emph{Conclusion.} By \cref{thm:window}, $\Leb(M\cap[0,d])=F(d)\le B+(d-D)_+\le S(d)$. Admissible families over the trivial group with target $0$ are these monoids; so by \cref{prop:model-lower} $S(d)\le V_{\{0\}}(0;d)\le B+(d-D)_+\le S(d)$; whence $V_{\{0\}}(0;d)=S(d)$ and \eqref{eq:S-piecewise}.
\end{proof}

\section{Relative capacity: transfer, base case and divisor bound}\label{sec:relative}

We prove \cref{lem:complementary-transfer}, \cref{thm:scalar-relative} and \cref{prop:relative-divisor}, with $0<d\le 1/2$ except in \cref{prop:relative-divisor} and its proof ($0<d<1$). For a source $M$ with safe set $J$, $J+M\subseteq J$ and $(1,\nu)\notin J$. The transfer inequality uses the next lemma for pairs of layers, Borel sets but not monoids.

\begin{lemma}[Borel approximation for relative sources]\label{lem:rel-approx}
Let $E_1\subseteq E_0$ be Borel subsets of $[0,d]\times G$ with $\mu(E_1)>0$. Suppose that no finite sum of elements of $E_0\cap((0,d]\times G)$ that uses at least one element of $E_1\cap((0,d]\times G)$ equals $(1,\nu)$. Then $\mu(E_0)+\mu(E_1)\le 2R_G^+(\nu;d)$.
\end{lemma}

\begin{proof}
As $\{0\}\times G$ is null, for $0<\delta<\mu(E_1)$ inner regularity gives $\varepsilon>0$ and compact $K_1\subseteq E_1\cap([\varepsilon,d]\times G)$, $K_0'\subseteq E_0\cap([\varepsilon,d]\times G)$ with $\mu(K_1)>\mu(E_1)-\delta>0$, $\mu(K_0')>\mu(E_0)-\delta$. The monoid $M$ generated by $K_0=K_0'\cup K_1$ and $(0,0)$ is closed (a source), as times in $K_0$ are $\ge\varepsilon$, so only finitely many $jK_0$ meet a bounded time strip. For $z\in K_1$, $(1,\nu)-z\notin M$ by hypothesis. So $K_1\subseteq J_\nu(M)[d]$ and $\mu(K_0)+\mu(K_1)\le\mu(M[d])+\mu(J_\nu(M)[d])\le 2R_G^+(\nu;d)$; let $\delta\downarrow0$.
\end{proof}

\subsection{Complementary layers and the divisor bound}\label{sec:rel-transfer}

\begin{proof}[Proof of \cref{lem:complementary-transfer}]
(i) Fix $g_h\in\pi^{-1}(h)$ ($h\in H$), put $M_g=\{t:(t,g)\in M\}$. The time set of $X_i$ at label $h$ is the union of $\bigcap_{\kappa\in S}M_{g_h+\kappa}$ over $S\subseteq\ker\pi$, $|S|=i+1$; so $X_i$ is closed and likewise $Y_i$ Borel. Nesting and $Y_i\subseteq X_i$ follow from $J\subseteq M$. As $\sum_i\ind_{X_i}(w)$ counts preimages of $w\in[0,d]\times H$ in $M$ (similarly for $Y_i,J$), averaging over $H$ and dividing by $m+1$ gives the score identity.

(ii) With $A=X_i[d]$ and $A'=Y_j[d]$ in $X_0[d]$, $L_i+V_j=\mu_H(A\cup A')+\mu_H(A\cap A')$. If $\mu_H(A\cap A')=0$, then $L_i+V_j\le\mu_H(X_0[d])=L_0$; otherwise apply \cref{lem:rel-approx} on $(H,\eta)$ to $(E_0,E_1)=(A\cup A',A\cap A')$. Suppose $w_1+\dots+w_k=(1,\eta)$ with all $w_s\in A\cup A'$ of positive time and $w_1\in A\cap A'$; as $d<1$, $k\ge2$. Taking $w_1$ in $Y_j$ if $w_2\in X_i$, and in $X_i$ otherwise ($w_2\in Y_j$), one of $w_1,w_2$ has $\ge i+1$ lifts in $M$ and the other $\ge j+1$ lifts in $J$. As $(i+1)+(j+1)>|\ker\pi|$, and two subsets of a finite group with sizes summing to more than its order have sumset the whole group, the kernel coset above $w_1+w_2$ lies in $M+J\subseteq J$. Adding lifts in $M$ of $w_3,\dots,w_k$, every lift of $(1,\eta)$, in particular $(1,\nu)$, lies in $J$, a contradiction. Hence $L_i+V_j\le2R_H^+(\eta;d)$. If $i\le j$ and $V_j>0$, then $A'\subseteq X_j[d]\subseteq A$, so $\mu_H(A\cap A')=V_j>0$ and the second alternative applies.

(iii) By (i), (ii) with $j=m-i$, $2(m+1)B<\sum_i(L_i+V_{m-i})\le(m+1)\max\{L_0,2R_H^+(\eta;d)\}$ and $2R_H^+(\eta;d)\le2B$, so $L_0>2B$. Also $V_m=0$, else (ii) with $(i,j)=(0,m)$ gives $L_0<L_0+V_m\le2B$.

(iv) As $\ker\pi\cong\Z/p\Z$, by the Cauchy--Davenport theorem \cite{Cauchy,Davenport} fibres of sizes $\ge i+1$ and $\ge j+1$ have a sumset of size $\ge\min(p,i+j+1)$; with $M+M\subseteq M$ and $M+J\subseteq J$ this gives both inclusions. Finally $(1,\eta)\in Y_m$ would put all $p$ lifts of $(1,\eta)$, among them $(1,\nu)$, into $J$.
\end{proof}

\begin{proof}[Proof of \cref{prop:relative-divisor}]
The first two assertions are \eqref{eq:divisor-joint}, shown in the proof of \cref{prop:divisor-bound} for every $d>0$, in particular for $0<d<1$. For the last, let $0<d\le1/2$ and $M$ be a source with $\mu_G(J_\nu(M)[d])>0$. If $\nu\notin K$, $K$ omits $\nu$, so $d/[G:K]\le d\,\delta_G(\nu)$; if $\nu\in K$, $h_*(d)/[G:K]\le h_*(d)$ as $h_*(d)>0$. Take $\sup_M$.
\end{proof}

\subsection{The relative bound on the trivial group}\label{sec:rel-base}

We first adapt the circle argument of \cref{sec:window}.

\begin{lemma}[Safe windows]\label{lem:rel-window}
Let $N\supseteq N_J$ be Borel subsets of $[0,\infty)$ with $N+N\subseteq N$, $N_J+N\subseteq N_J$, $N_J\neq\varnothing$ and $1\notin N_J$. Let $s_0\in N$, $s_0>0$, put $\ell=1+s_0$, $\tau=\inf N_J$, $f(t)=\Leb(N\cap(t-s_0,t])$ and $h(t)=\Leb(N_J\cap(t-s_0,t])$. Then for all $\tau\le s\le \ell$ and all $x_1,\dots,x_k\ge0$ \textup{(}$k\ge0$\textup{)},
\begin{equation}\label{eq:rel-J}
 h(s)+\sum_{i=1}^k f(x_i)\le\max\Bigl\{s_0,\ s+\sum_{i=1}^k x_i-1\Bigr\}.
\end{equation}
\end{lemma}

\begin{proof}
Here $f,h$ are $1$-Lipschitz, $0\le h\le f\le s_0$, $f(0)=0$, $h(\tau)=0$. First let $s>\tau$, $s+\sum x_i<\ell$; we show the left side of \eqref{eq:rel-J} is $\le s_0$. Discard the indices with $f(x_i)=0$. Some $b'=b+ns_0$ with $b\in N_J$, $b<s$, $n\ge0$ lies in $N_J\cap(s-s_0,s]$. Choose compact $A_0\subseteq N_J\cap(s-s_0,s]$ containing $b'$ and nonempty compact $A_i\subseteq N\cap(x_i-s_0,x_i]$ of measures close to $h(s)$, $f(x_i)$, and let $\bar A_i\subseteq\R/s_0\Z$ be their projections to the circle; the projection is bijective and measure-preserving on each window, so $\Leb(\bar A_i)=\Leb(A_i)$. The sum $\bar A_0+\bar A_1+\dots$ of the projections misses $1\bmod s_0$: otherwise $t_0+\sum t_i\equiv1\pmod{s_0}$ with $t_0\in A_0$, $t_i\in A_i$, and as $t_0+\sum t_i\le s+\sum x_i<1+s_0$, the integer $n=(1-t_0-\sum t_i)/s_0$ is $>-1$, so $1=t_0+(\sum t_i+ns_0)\in N_J+N\subseteq N_J$, impossible. By \cref{lem:kneser}(a) on the circle (trivial group), whose only open subgroup is the circle itself, $\Leb(A+A')\ge\min\{s_0,\Leb(A)+\Leb(A')\}$ for nonempty compact $A,A'$, and $A+A'$ is the circle if $\Leb(A)+\Leb(A')>s_0$. So if $u$ is least with $\sum_{i\le u}\Leb(\bar A_i)>s_0$, then $\Leb(\bar A_0+\dots+\bar A_{u-1})\ge\sum_{i<u}\Leb(\bar A_i)$ and $\bar A_0+\dots+\bar A_u$ is the circle, a contradiction. Hence $\sum_i\Leb(A_i)\le s_0$; use inner regularity. Both sides of \eqref{eq:rel-J} are continuous. If $\tau<\ell$, each point with $s\ge\tau$, $x_i\ge0$, $s+\sum x_i\le \ell$ is a limit of ones with $s>\tau$, $s+\sum x_i<\ell$, so the left side is $\le s_0$ there; if $\tau=\ell$, then $s=\ell$, $x_i=0$, and the claim is $h(\ell)\le s_0$. If $s+\sum x_i>\ell$, choose $0\le x_i'\le x_i$ with $s+\sum x_i'=\ell$; as $f$ is $1$-Lipschitz, the left side is $\le s_0+\sum(x_i-x_i')=s+\sum x_i-1$.
\end{proof}

\begin{proof}[Proof of \cref{thm:scalar-relative}]
If $1\notin M$, then $t,1-t\in M$ is impossible, so $J=M$ and \cref{cor:trivial-group} gives $F(d)+T(d)=2F(d)\le2S(d)$. Let $1\in M$; then $0\notin J$. If $M$ had arbitrarily small positive elements, then $M=[0,\infty)$ by closedness and $J=(1,\infty)$, so $T(d)=0$. Thus $M$ has a least positive element $a$. Put $\ell=1+a$ and $\tau=\inf J$; as $J\subseteq M\setminus\{0\}$ and $T(d)>0$, $a\le\tau<d\le1/2$. By \cref{lem:rel-window} with $(N,N_J,s_0)=(M,J,a)$, the size-$a$ windows $f,h$ of $M,J$ satisfy \eqref{eq:rel-J}.

\emph{Case 1: $3\tau\le \ell+a$} (e.g.\ $d\le1/3$, as then $3\tau<1<\ell+a$). We complete the pair $(M,J)$, placed on the two labels of $Q=\Z/2\Z$, to a set $X$ satisfying the hypotheses of \cref{thm:window} with target $1\in Q$.

\emph{\textup{(i)} The completion and conditions \textup{(a)--(c)}.} As $M+M\subseteq M$, $M+J\subseteq J$ and $J+J\subseteq J\subseteq M$, the set $\Omega=(M\times\{0\})\cup(J\times\{1\})$ is an additive Borel family containing $(0,0)$ and avoiding $(1,1)$. Let $X=(\widetilde M\times\{0\})\cup(\widetilde J\times\{1\})$ agree with $\Omega$ on $[0,1/2]\times Q$, contain $(1,\infty)\times Q$, and for $1/2<t\le1$ contain $(t,g)$ iff $(1-t,1-g)\notin\Omega$. The family $\Omega$ lies in $X$: as $M+J\subseteq J\not\ni1$, $t\in M$ forces $1-t\notin J$ and $t\in J$ forces $1-t\notin M$. The set $X$ is Borel, and $(1,1)\notin X$ as $(0,0)\in\Omega$. Conditions (b) and (c) hold by construction (for $t<1/2$, $(1-t,1-g)\in X$ iff $(t,g)\notin\Omega$), and (a) holds with minimum $a$, as the completion adds only times $>1/2>a$.

\emph{\textup{(ii)} Additivity.} Two points of $X$ of time $>1/2$ sum to time $>1$, and two of time $\le1/2$ to a point of $\Omega\subseteq X$. If $w_1\in X$ has time $\le1/2$, $w_2\in X$ has time in $(1/2,1]$, and $w_1+w_2\notin X$ has time $\le1$, then $(1,1)-w_1-w_2\in\Omega$, so $(1,1)-w_2=w_1+((1,1)-w_1-w_2)\in\Omega$, contradicting $w_2\in X$. So $X+X\subseteq X$; hence $\widetilde M+\widetilde M\subseteq\widetilde M$ and $\widetilde J+\widetilde M\subseteq\widetilde J$. Also $\widetilde J\subseteq\widetilde M$, $1\notin\widetilde J$, and $\inf\widetilde J=\tau$ as $\tau<1/2$.

\emph{\textup{(iii)} Condition \textup{(d)}.} Every clock of $X$ lies in $\widetilde M$, as $\widetilde J\subseteq\widetilde M$. Fix one, $s_0>0$, put $\ell_0=1+s_0$, and let $\tilde f,\tilde h$ be the size-$s_0$ windows of $\widetilde M,\widetilde J$. They satisfy \eqref{eq:rel-J} by \cref{lem:rel-window} with $(N,N_J)=(\widetilde M,\widetilde J)$, and, with $F_X(t)=\mu_Q(X[t])$, $W_{s_0}(t)=F_X(t)-F_X(t-s_0)=\bar w(t):=(\tilde f+\tilde h)(t)/2$. For $t\ne1/2$, $\ind_{\widetilde M}(1-t)+\ind_{\widetilde J}(t)=1=\ind_{\widetilde J}(1-t)+\ind_{\widetilde M}(t)$ (by (b) for $0\le t\le1$, by $(1,\infty)\times Q\subseteq X$ otherwise); integrating over $(u-s_0,u]$ gives the reflection law $\bar w(\ell_0-u)=s_0-\bar w(u)$. We claim
\begin{equation*}
 \bar w(t_1)+\bar w(t_2)+\bar w(t_3)\le s_0\qquad\text{for all }t_1,t_2,t_3\ge0\text{ with }t_1+t_2+t_3=\ell_0 .
\end{equation*}
Note that $3\tau\le1+2s_0=\ell_0+s_0$ as $s_0\ge a$, and that $\tilde h=0$ on $[0,\tau]$. After relabelling, one of three cases occurs.
\begin{itemize}
\item If $t_1,t_2\ge\tau$, then \eqref{eq:rel-J} with $s=t_1$, $(x_1,x_2)=(t_2,t_3)$, and with $s=t_2$, $(x_1,x_2)=(t_1,t_3)$, gives $\tilde h(t_1)+\tilde f(t_2)+\tilde f(t_3)\le s_0$ and $\tilde h(t_2)+\tilde f(t_1)+\tilde f(t_3)\le s_0$; adding them and using $\tilde h(t_3)\le\tilde f(t_3)$ gives $2\sum_i\bar w(t_i)\le2s_0$.
\item If $t_1\ge\tau>t_2,t_3$, then $\tilde h(t_2)=\tilde h(t_3)=0$, and \eqref{eq:rel-J} with $s=t_1$, $(x_1,x_2)=(t_2,t_3)$, together with $\tilde f(t_1)\le s_0$, gives $2\sum_i\bar w(t_i)\le2s_0$.
\item If all $t_i<\tau$, then $\tilde h(t_i)=0$, and \eqref{eq:rel-J} with $s=\tau$, $(x_1,x_2)=(t_i,t_j)$ gives $\tilde f(t_i)+\tilde f(t_j)\le\max\{s_0,\tau+\ell_0-t_k-1\}=s_0+\tau-t_k$ for $\{i,j,k\}=\{1,2,3\}$. Summing over the three pairs, $2\sum_i\tilde f(t_i)\le3s_0+3\tau-\ell_0\le4s_0$, i.e.\ $\sum_i\bar w(t_i)\le s_0$ (as $\bar w=\tilde f/2$ here).
\end{itemize}
For $u,v\ge0$ with $u+v\le \ell_0$, the claim for the triple $(u,v,\ell_0-u-v)$ and the reflection law give $\bar w(u)+\bar w(v)\le s_0-\bar w(\ell_0-u-v)=\bar w(u+v)$, which is (d).

\emph{Conclusion of Case 1.} \Cref{thm:window} yields $F_X(d)\le S(d)$, and $F_X(d)=(F(d)+T(d))/2$ as $X$ agrees with $\Omega$ up to time $d\le1/2$.

Otherwise $3\tau>\ell+a>1$, so $d>\tau>1/3$; we compare $F(d)+T(d)$ with $2B_0\le2S$, $B_0$ as in \cref{lem:S-lower-bounds}(b). \emph{Case 2: $3\tau>\ell+a$ and $a\le1/9$.} The idea is as follows. The function $U(t)$ defined below is the largest total window mass $\sum_if(t_i)$ of a list of total length at most $t$. Superadditivity of $U$ makes $I(t)/t^2$ nondecreasing, where $I(t)=\int_0^tU$, and this turns the single bound $U(y)\le a$ into the quadratic bound $I(t)\le at^2/(2y)$ for $0<t\le y$. We average $F+T$ over the interval $[x-a,x]=[d-a/3,d+2a/3]$ of length $a$, since $\int_{x-a}^x(F+T)=\int_0^x(f+h)$ is controlled by $U$ and \eqref{eq:rel-J}; placing $d$ at one third of this interval makes the Lipschitz loss only $a^2/9$.

Put $y=\ell-\tau$, $x=d+2a/3$. Then $\tau<x\le y$ (as $d+\tau<1$), $0<\ell-x<y$ and $y<2\ell/3$ (as $3\tau>\ell$). Let $U(t)=\sup\{\sum_i f(t_i):t_i\ge0,\ \sum_i t_i\le t\}$ (finite lists) and $I(t)=\int_0^tU$. By \eqref{eq:rel-J}, $U(y)\le a$ (take $s=\tau$) and $h(s)+U(\ell-s)\le a$ for $\tau\le s\le \ell$. By concatenation, $U$ is superadditive and nondecreasing, hence measurable; as $0\le U(t)\le t$, $I$ is locally Lipschitz with $I'=U$ a.e. By superadditivity, $2I(t)=\int_0^t(U(u)+U(t-u))\,du\le tU(t)$, so the locally absolutely continuous $I(t)/t^2$ on $(0,\infty)$ has derivative $(tU(t)-2I(t))/t^3\ge0$ a.e.\ and is nondecreasing. Put $z=I(y)/y^2\le U(y)/(2y)\le a/(2y)$. As $F+T$ is nondecreasing, $2$-Lipschitz and zero on $(-\infty,0]$, $\int_{x-a}^x(F+T)\ge a(F(d)+T(d))-2\int_0^{a/3}v\,dv=a(F(d)+T(d))-a^2/9$, and $\int_{x-a}^x(F+T)=\int_0^x(f+h)$. Using $f\le U$, $h=0$ on $[0,\tau]$, $h(u)\le a-U(\ell-u)$ on $[\tau,x]$, and $I(t)\le zt^2$ for $t\in\{x,\ell-x\}\subseteq(0,y]$,
\[
 a(F(d)+T(d))-\frac{a^2}9\le I(x)+a(x-\tau)-\bigl(I(y)-I(\ell-x)\bigr)\le a(x-\tau)+z\bigl[x^2+(\ell-x)^2-y^2\bigr].
\]
The bracket is at least $\ell^2/2-y^2>\ell^2/18>0$. Substituting $z\le a/(2y)$, dividing by $a$ and using $(\ell-x)^2-y^2=(x-\tau)^2-2y(x-\tau)$ (as $\ell-x=y-(x-\tau)$),
\begin{equation}\label{eq:rel-H}
 F(d)+T(d)\le H(\tau,a,d):=\frac{x^2+(x-\tau)^2}{2y}+\frac a9.
\end{equation}
With $x$ fixed and $y=\ell-\tau$, $\partial H/\partial\tau=[x^2+(\ell-x)^2-y^2]/(2y^2)>0$ (the positivity argument applies to every $\tau'\in[\tau,d]$, as $3\tau'>\ell+a$), so $H\le H(d,a,d)$. At $\tau=d$ each summand $u^2/(2y)$, $u\in\{d+2a/3,2a/3\}$, $y=1+a-d$, satisfies $0<u<y$ (as $y-d-2a/3=1-2d+a/3>0$), $u'=2/3$ and $y'=1$ in $a$, so its $a$-derivative $u(4y/3-u)/(2y^2)$ is positive. Hence $F(d)+T(d)\le H_1(d):=H(d,1/9,d)$, convex on $[1/3,1/2]$, being the sum of $1/81$, $(d+2/27)^2/(20/9-2d)$ and $(2/27)^2/(20/9-2d)$, the last two convex for $d<10/9$ (as $(d+c)^2/(K-d)=(K-d)-2(K+c)+(K+c)^2/(K-d)$). On $[1/3,1/2]$, $B_0=\max\{(60d-11)/144,\ d-1/3\}$, the lines meeting at $37/84$; as $H_1-2B_0$ is convex on $[1/3,37/84]$ and on $[37/84,1/2]$, it suffices that $H_1<2B_0$ at $d\in\{1/3,37/84,1/2\}$: \cref{lem:rel-checks}(a).

The fraction $2/3$ is a convenient choice, neither forced nor optimal. With $x=d+\beta a$, $1/2\le\beta<1$, the same steps give \eqref{eq:rel-H} with $a/9$ replaced by $(1-\beta)^2a$ (the Lipschitz loss is $(1-\beta)^2a^2$), and the $a$-derivative argument still applies, the derivative of $u^2/(2y)$ being $u(2\beta y-u)/(2y^2)$ with $u<y\le2\beta y$ (as $y-d-\beta a=1-2d+(1-\beta)a>0$). The resulting $H_1(d)=(1-\beta)^2/9+\bigl((d+\beta/9)^2+(\beta/9)^2\bigr)/(20/9-2d)$ is convex in $d$ on $[1/3,1/2]$ by the same identity, so again $d\in\{1/3,37/84,1/2\}$ suffice. These three checks hold for every $\beta\in[3/5,2/3]$, as they hold at both ends and $H_1$ is a convex quadratic in $\beta$; for $\beta=3/5$ the smallest of the three margins is $3067/2129400$, larger than the $347/766584$ for $\beta=2/3$. They fail for $\beta=1/2$ at $d=1/3$ and for $\beta=3/4$ at $d=37/84$, so not every fraction works.

\emph{Case 3: $3\tau>\ell+a$ and $a>1/9$.} Then $3\tau>1+2a>11/9$, so $d>\tau>11/27$. Take $b\in J$, $b<d$; then $c=1-b\notin M$ and $d<c<16/27<22/27<2d$, so $0<c-d<d$. As $t\in M\cap[c-d,d]$ implies $c-t\in[c-d,d]\setminus M$, $\Leb(M\cap[c-d,d])\le d-c/2$. The closed additive monoid $c^{-1}M$ avoids $1$; its area up to $v=1-d/c$ is $\Leb(M\cap[0,c-d])/c$, and $0<v<1-(11/27)/(16/27)=5/16$. Every closed additive monoid $N\subseteq[0,\infty)$ with $1\notin N$ satisfies
\begin{equation}\label{eq:rel-fifth}
 \Leb(N\cap[0,v])\le v/5\qquad(0<v\le5/16).
\end{equation}
For $v\le1/4$ this is the last assertion of \cref{prop:divisor-bound} on the trivial group with $h=4$ (no subgroup omits the target $0$). For $1/4\le v\le5/16$, the left side is $\le S(v)$ (\cref{cor:trivial-group}), and by rows $1$--$3$ of \cref{tab:S-intervals} (exact by \cref{cor:trivial-group}) $S$ is constant and then of slope $1$ on each of $[1/4,2/7]$, $[2/7,3/10]$, $[3/10,5/16]$, hence convex there; so it suffices that $S(v)\le v/5$ at the four endpoints: \cref{lem:rel-checks}(b). For $c^{-1}M$, \eqref{eq:rel-fifth} gives $\Leb(M\cap[0,c-d])\le cv/5=(c-d)/5$. With $T(d)\le d-\tau$,
\[
 F(d)+T(d)\le d-\frac c2+\frac{c-d}5+d-\tau .
\]
By continuity ($b\downarrow\tau$ along $J$) this holds for $c=1-\tau$; as $\tau>11/27$,
\[
 F(d)+T(d)\le\frac{9d}5-\frac3{10}-\frac{7\tau}{10}<\frac{9d}5-\frac{79}{135}.
\] Being affine on $[1/3,37/84]$ and on $[37/84,1/2]$ with slopes $-29/30$ and $1/5$, $2B_0(d)-(9d/5-79/135)$ has minimum $5/756$ over $[1/3,1/2]$, at $37/84$ (\cref{lem:rel-checks}(c)). Hence $F(d)+T(d)<2B_0(d)\le2S(d)$, also for $d=1/2$.
\end{proof}

\subsection{Finite checks}\label{sec:relative-checks}

\begin{lemma}\label{lem:rel-checks}
With $B_0$ as in \cref{lem:S-lower-bounds}\textup{(b)} and $H_1(d)=\dfrac{(d+2/27)^2+(2/27)^2}{2(10/9-d)}+\dfrac1{81}$:
\begin{enumerate}[label=\textup{(\alph*)}]
\item $2B_0(d)-H_1(d)$ equals $11/4536$, $347/766584$, $167/3564$ at $d=1/3,37/84,1/2$.
\item $S(v)$ equals $1/20$, $3/56$, $3/55$, $1/16$ at $v=1/4,2/7,3/10,5/16$, so that $v/5-S(v)$ equals $0$, $1/280$, $3/550$, $0$ there.
\item $2B_0(d)-\bigl(\frac{9d}5-\frac{79}{135}\bigr)$ equals $119/1080$, $5/756$, $1/54$ at $d=1/3,37/84,1/2$; its slopes are $-29/30$ on $[1/3,37/84]$ and $1/5$ on $[37/84,1/2]$, and $\frac3{10}+\frac7{10}\cdot\frac{11}{27}=\frac{79}{135}$.
\end{enumerate}
\end{lemma}

\begin{proof}
By \cref{prop:S-formula} (an equality by \cref{cor:trivial-group}) and rows $1$--$3$ of \cref{tab:S-intervals}, $S(v)=B+(v-D)_+$ in (b); each item is an exact rational evaluation (also run by the ancillary scripts).
\end{proof}

\section{Two-prefix estimates along a prime kernel}\label{sec:prefixes}

For \cref{sec:upper,sec:large} we bound the total mass $\Theta$ of the layers $X_i,Y_j$ of \cref{lem:complementary-transfer}, which bounds the score of a source. First, the $X$-layer of index $i$ and the $Y$-layer of index $m-i$ form a complementary pair, and every pair with two layers of positive mass is bounded by a constant $P$, a \emph{pair bound} (for instance that of \cref{lem:pre-pair}); after the pairing, only two initial segments of layers, the two \emph{prefixes}, are left unpaired (\cref{lem:pre-decomp}). Second, the layers of the prefixes are controlled through the \emph{deficit} of $X_i$ at the target time, that is, the measure it misses there, and subadditivity of the deficits yields a single number, a \emph{common slope}, that bounds both prefixes at once (\cref{lem:pre-slope}). Third, summing the resulting arithmetic progressions reduces the bound on $\Theta$ to four scalar inequalities \eqref{eq:pre-D} (\cref{lem:pre-sums}), which the callers check only at the vertices of parameter boxes (\cref{lem:pre-convex}). Finally, these inequalities are sharp: when $X_0$ has full measure up to the cutoff, with the parameters of \cref{rem:pre-sharp}, three of them become equalities exactly at the score $P_p(d)$ of the prime staircase. The symbols $F,f,\mathcal B,U,\mathcal M,P$ are local.

\subsection{Standing assumptions}\label{sec:pre-setting}

Throughout this section we assume:
\begin{enumerate}[label=\textup{(P\arabic*)},leftmargin=2.6em]
\item $H$ is a finite abelian group, $\eta\in H$, $m\ge1$ is an integer, $z=1/m$, and $r\ge2$ is real;
\item $X_0\supseteq\dots\supseteq X_m$ are closed subsets of $[0,\infty)\times H$ with $(0,0)\in X_0$, and $Y_0\supseteq\dots\supseteq Y_m$ are Borel sets with $Y_j\subseteq X_j$;
\item $X_i+X_j\subseteq X_{\min(i+j,m)}$, $X_i+Y_j\subseteq Y_{\min(i+j,m)}$, and $(r,\eta)\notin Y_m$;
\item with $L_i=\mu_H(X_i[1])$ and $V_j=\mu_H(Y_j[1])$, $V_0>0$ and $V_m=0$;
\item the labels of $X_0[1]$ generate $H$.
\end{enumerate}
We write
\begin{alignat*}{3}
 x&=L_0, &\qquad D&=1-x, &\qquad \beta_i&=r-\mu_H(X_i[r]),\\
 \Theta&=\sum_{i=0}^m(L_i+V_i), & I&=\max\{i:L_i>0\}, & I'&=\max\{j:V_j>0\};
\end{alignat*}
here $\beta_i$ is the \emph{deficit} of $X_i$ at the target time. By (P2)--(P4), $(L_i)$, $(V_j)$ are nonincreasing, $V_j\le L_j$, $0\le I'\le I\le m$, $I'\le m-1$, and $X_0$ is a closed additive monoid.

They arise as follows. Let $\pi:G\to H$ be surjective with $|\ker\pi|=p=m+1$ prime, $\eta=\pi(\nu)$, let $M$ be a source with safe set $J$ and $\mu(J[d])>0$, and let $X_i,Y_j$ be the layers of \cref{lem:complementary-transfer} with times divided by $d$ and $r=1/d$ (cutoff $1$, target $(r,\eta)$). Then (P2), (P3) are \cref{lem:complementary-transfer}(i),(iv); $V_0>0$ as $\mu(J[d])>0$; $V_m=0$ by \cref{lem:complementary-transfer}(iii) if the score of $M$ exceeds some $B\ge R_H^+(\eta;d)$; and (P5) holds if $x>1/2$, as proper subgroups have index $\ge2$ (for $x\le1/2$ it is verified in \cref{sec:up-setup} and \cref{lem:sm-setup}\textup{(ii)}). The score of $M$ is $d\Theta/(2m+2)$, so $\Theta\le(m+1)W$ means it is at most $dW/2$.

\begin{definition}\label{def:achieving}
A finite list $Z_1,\dots,Z_k$ (repetitions allowed) of layers, each equal to some $X_i$ or some $Y_j$ and with $\mu_H(Z_l[1])>0$, is \emph{achieving} if at least one $Z_l$ is a $Y$-layer and the indices sum to at least $m$.
\end{definition}

By (P3) (using further $Y$-layers as $X$-layers), the sumset of an achieving list lies in $Y_m$; as $X_0+Y_m\subseteq Y_m\not\ni(r,\eta)$, $(r,\eta)-w\notin X_0$ for every $w$ in it. A complementary pair $L_i,V_{m-i}$ with both terms positive is \emph{doubly positive}; then $X_i,Y_{m-i}$ is achieving.

\subsection{Reflection deficits and complementary pairs}

\begin{lemma}[Reflection deficits]\label{lem:pre-deficits} \textup{(i)} $0\le\beta_0\le\beta_1\le\dots\le\beta_m$, and $\beta_{i+j}\le\beta_i+\beta_j$ whenever $i+j\le m$. \textup{(ii)} If $L_i>0$, then $\beta_i\le\Phi_x(1-L_i)$. If moreover $x\ge1/2$, then $\beta_i\le1-L_i+(D-L_i)_+$; in particular $\beta_0\le D$. \textup{(iii)} $b_i:=\max(D,\beta_i)$ is nondecreasing in $i$. Hence, for every real $c$ and $n\ge1$, the indices $1\le i\le n$ with $c-b_i>0$ form an initial segment, and so do the indices $i\ge1$ with $L_i>c$.
\end{lemma}

\begin{proof}
(i) is \cref{lem:deficit-subadd} at time $r$ (by (P2), (P3)). (ii) \Cref{lem:deficit-bound} at time $r$ applies to the compact sets $E=X_0[1]$ and $X_i[1]$ (in this order) and the Borel set $X_i$ ($E\ni(0,0)$ is compact with a point of maximal time $\lambda\in(0,1]$ and generating labels by (P5); $X_i[1]\subseteq E$ is nonempty compact; $X_i[1]+jE\subseteq X_i$ by (P3)), so $\beta_i\le\Phi_x(\lambda-L_i)\le\Phi_x(1-L_i)$. If $x\ge1/2$, then $1-L_i-jx\le0$ for $j\ge2$, so $\Phi_x(1-L_i)=1-L_i+(D-L_i)_+$, which is $D$ for $i=0$. (iii) follows from (i) and the monotonicity of $(L_i)$.
\end{proof}

\begin{lemma}[Short reflection]\label{lem:pre-short}
In the situation described after \textup{(P5)}, suppose $\nu=p\xi$ for some $\xi\in G$, and put $q=r/p$ and $\theta=\pi(\xi)$. Then $(q,\theta)\notin X_0+Y_0$. If moreover $r\le p$, then $x+V_0\le2-q$; hence $\bar y=\min(x,2-q-x)$ is an upper bound for $V_0$.
\end{lemma}

\begin{proof}
If $w_1\in X_0$, $w_2\in Y_0$ and $w_1+w_2=(q,\theta)$, lifts $w_1'\in M$, $w_2'\in J$ (in normalized time) satisfy $w_1'+w_2'=(q,\xi+\varepsilon)$ with $\varepsilon\in\ker\pi$, so $p\varepsilon=0$ and $(r,\nu)=p(w_1'+w_2')=w_2'+\bigl((p-1)w_2'+pw_1'\bigr)\in J+M\subseteq J$, impossible as $(0,0)\in M$. If $q\le1$, then $X_0[q]$ and $(q,\theta)-Y_0[q]$ are disjoint in $[0,q]\times H$, so $\mu_H(X_0[q])+\mu_H(Y_0[q])\le q$ and $x+V_0\le q+2(1-q)=2-q$. Also $V_0\le L_0=x$.
\end{proof}

\begin{lemma}[Complementary pairs]\label{lem:pre-pair}
Assume $x\ge1/2$ and that every proper subgroup of $H$ has index at least $5$ \textup{(}e.g.\ $\gcd(|H|,6)=1$\textup{)}. Put $u=r-2$. If $i+j\ge m$ and $L_iV_j>0$, then $L_i+V_j\le P_*:=\max\{0,\ D-2u/3,\ 3(2D-u)/7\}$.
\end{lemma}

\begin{proof}
It suffices to bound the measure of the reflection of a pair of compact pieces of $X_i[1]$ and $Y_j[1]$; we do this in three steps.

\emph{Step 1: reflection.} Let $K_1\subseteq X_i[1]$, $K_2\subseteq Y_j[1]$ be nonempty and compact. Then $K_1+K_2\subseteq Y_m\cap([0,2]\times H)$, so $R=(r,\eta)-(K_1+K_2)$ is a compact subset of $[u,r]\times H$ disjoint from $X_0$ (as $X_i,Y_j$ is achieving; see after \cref{def:achieving}), and $\mu_R:=\mu_H(R)\ge\mu_H(K_1)+\mu_H(K_2)$ (\cref{lem:real-line-sumset}). As $D\ge\beta_0\ge(u-\mu_H(X_0[u]))+\mu_R$ (\cref{lem:pre-deficits}(ii)),
\begin{equation*}
 \mu_H(X_0[u])\ge u+\mu_R-D .
\end{equation*}
We show $\mu_R\le P_*$; then letting $\mu_H(K_1)\to L_i$, $\mu_H(K_2)\to V_j$ proves the lemma. If $u=0$, then $\mu_R\le D=P_*$.

\emph{Step 2: divisor bound.} Let $u>0$, and let $(t_R,g)\in R$ have maximal time, so $t_R$ is the latest time of $R$. Then $t_R\ge u+\mu_R$, as $R\subseteq[u,t_R]\times H$, and the closed monoid $X_0$ avoids $(t_R,g)$. We rescale time by $t_R$, after which $X_0$ is admissible with target $g$, and apply \cref{prop:divisor-bound} at cutoff $u/t_R$ (valid for every positive cutoff). With $\delta_H(g)\le1/5$ and $t_Rh_k(u/t_R)=(2ku-t_R)/(k(k+1))\le((2k-1)u-\mu_R)/(k(k+1))$, this gives
\begin{equation*}
 u+\mu_R-D\le\mu_H(X_0[u])\le\max\Bigl\{\frac u5,\ \sup_{k\ge1}\frac{(2k-1)u-\mu_R}{k(k+1)}\Bigr\}.
\end{equation*}

\emph{Step 3: optimization over $k$.} If the right side is $u/5$, then $\mu_R\le D-4u/5$. Otherwise the supremum exceeds $u/5>0$, so it is attained at some $k$ (its terms tend to $0$), and solving for $\mu_R$ gives
\begin{equation*}
 \mu_R\le\bar\mu_k:=D-\frac{D+(k^2-k+1)u}{k^2+k+1},\qquad\text{e.g.}\quad \bar\mu_1=\frac{2D-u}3,\quad \bar\mu_2=\frac{3(2D-u)}7 .
\end{equation*}
Now $\bar\mu_k\le D-2u/3$ iff $3D+(k^2-5k+1)u\ge0$, which holds if $u\le3D/5$, as $k^2-5k+1=(k-2)(k-3)-5\ge-5$; so $D-2u/3$ majorizes every $\bar\mu_k$ when $u\le3D/5$. Let $u\ge3D/5$. If $k\ge2$, then $\bar\mu_k$ is affine in $u$ with slope $-(k^2-k+1)/(k^2+k+1)\le-3/7$ and $\bar\mu_k\le3D/5$ at $u=3D/5$, so $\bar\mu_k\le3D/5-(3/7)(u-3D/5)=3(2D-u)/7=\bar\mu_2$; if $k=1$, then $\bar\mu_1=(2D-u)/3\le\max\{0,\bar\mu_2\}$. Finally $D-4u/5\le D-2u/3$, and $3(2D-u)/7-(D-4u/5)=(13u-5D)/35\ge0$ for $u\ge3D/5$. Thus $\mu_R\le P_*$.
\end{proof}

The three terms of $P_*$ thus come from Step~3: $D-2u/3$ is the bound for $u\le3D/5$, and $\bar\mu_2=3(2D-u)/7$, the case $k=2$ of the divisor bound, is the bound for $u\ge3D/5$. As $(D-2u/3)-\bar\mu_2=(3D-5u)/21$, the maximum $P_*$ equals $D-2u/3$ for $0\le u\le3D/5$, $\bar\mu_2$ for $3D/5\le u\le2D$, and $0$ for $u\ge2D$.

\subsection{Two prefixes and a common slope}

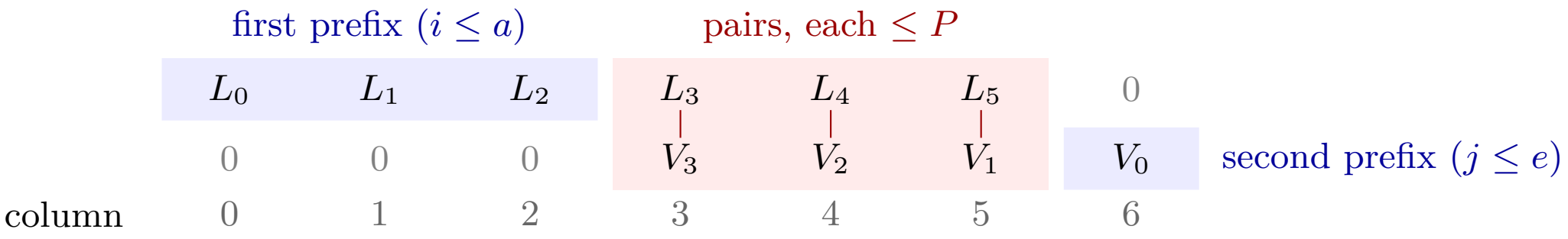
\begin{figure}[htbp]
\centering
\begin{tikzpicture}[x=13mm,y=6mm,font=\footnotesize]
\fill[blue!8] (-0.45,0.55) rectangle (2.45,1.45) (5.55,-0.45) rectangle (6.45,0.45);
\fill[red!8] (2.55,-0.45) rectangle (5.45,1.45);
\foreach \i in {0,...,5} {\node at (\i,1) {$L_{\i}$};}
\node[black!50] at (6,1) {$0$};
\foreach \i in {0,...,3} {\node at ({6-\i},0) {$V_{\i}$};}
\foreach \i in {0,1,2} {\node[black!50] at (\i,0) {$0$};}
\foreach \i in {3,4,5} {\draw[red!60!black] (\i,0.3)--(\i,0.7);}
\node[blue!60!black] at (1,1.9) {first prefix ($i\le a$)};
\node[red!60!black] at (4,1.9) {pairs, each $\le P$};
\node[blue!60!black,anchor=west] at (6.5,0) {second prefix ($j\le e$)};
\foreach \i in {0,...,6} {\node[black!60] at (\i,-0.8) {$\i$};}
\node[anchor=east] at (-0.6,-0.8) {column};
\end{tikzpicture}
\caption{The decomposition \eqref{eq:pre-decomp} for $p=7$ ($m=6$), $I=5$, $I'=3$, so $a=2$, $e=0$; columns with two positive entries contribute at most $P$, leaving $L_0,L_1,L_2$ and $V_0$.}\label{fig:prefix}
\end{figure}

From now on $P\ge0$ is a \emph{pair bound}: $L_i+V_j\le P$ whenever $i+j\ge m$ and $L_iV_j>0$ (e.g.\ $P_*$ of \cref{lem:pre-pair}). Put $a=\min(I,\,m-1-I')$ and $e=\min(I',\,m-1-I)$; as $I'\le I$ and $I'\le m-1$, $-1\le e\le a\le m-1$ and $a\ge0$. Pairing $L_i$ with $V_{m-i}$ leaves unpaired positive entries only in two prefixes, $L_0,\dots,L_a$ and $V_0,\dots,V_e$ (\cref{fig:prefix}).

\begin{lemma}[Two-prefix decomposition]\label{lem:pre-decomp}
For a pair bound $P$ \textup{(}an empty sum being zero\textup{)},
\begin{equation}\label{eq:pre-decomp}
 \textstyle\Theta\le(m+1)P+\sum_{i=0}^a(L_i-P)+\sum_{j=0}^e(V_j-P).
\end{equation}
\end{lemma}

\begin{proof}
In $\Theta=\sum_{i=0}^m(L_i+V_{m-i})$, the term is at most $P$ if $i\le I$ and $m-i\le I'$. If $i\le I$ and $m-i>I'$, i.e.\ $0\le i\le a$, then $V_{m-i}=0$ and the term is $P+(L_i-P)$. If $i>I$ and $j=m-i\le I'$, i.e.\ $0\le j\le e$, it is $P+(V_j-P)$. Otherwise it is $0\le P$.
\end{proof}

For $1\le n\le m$ let $\Sigma_n=\sum_{i=1}^n\beta_i$ and $A_n=2m\Sigma_n/(n(n+1))$. We call $A>0$ a \emph{common slope} if
\begin{equation}\label{eq:pre-B}
 \textstyle\sum_{i=1}^n\beta_i\ge\frac12Azn(n+1)\quad(0\le n\le a),\qquad
 V_j\le1-r+A(1-jz)\quad(0\le j\le e).
\end{equation}
As $Azn(n+1)/2=\sum_{i=1}^n izA$, the first condition says $A\le A_n$ for $1\le n\le a$: on average the deficits $\beta_1,\dots,\beta_n$ grow at least like $izA$. The second condition bounds the unpaired layers $V_j$ of the second prefix by the same slope. For $n=0$ the first one reads $0\ge0$, so empty prefixes need no separate treatment.

\begin{lemma}[Common slope]\label{lem:pre-slope} \textup{(i)} $A_{n+1}\le A_n$ for $1\le n\le m-1$. \textup{(ii)} If $a\ge1$, then $A=A_a$ is a common slope, and $V_0\le1-r+A$, i.e.\ $A\ge r-1+V_0>r-1$. \textup{(iii)} If $a=0$, then every $A\ge r-1+V_0$ is a common slope.
\end{lemma}

\begin{proof}
(i) By \cref{lem:pre-deficits}(i), $\beta_{n+1}\le\beta_i+\beta_{n+1-i}$ for $1\le i\le n$; summing, $n\beta_{n+1}\le2\Sigma_n$, i.e.\ $n(\Sigma_n+\beta_{n+1})\le(n+2)\Sigma_n$, which is $A_{n+1}\le A_n$ times $n(n+1)(n+2)/(2m)$. (ii) By (i), $A_n\ge A_a$ for $1\le n\le a$, the first half of \eqref{eq:pre-B}. Let $0\le j\le m-1$ with $V_j>0$ and $N:=m-j-1\ge a$; this holds for $0\le j\le e$ (as $e\le I'$ and $e\le m-1-I\le m-1-a$) and for $j=0$. Given $\delta>0$ pick $(s,g)\in Y_j[1]$ with $s\le1-V_j+\delta$. For $1\le i\le N$, (P3) gives $X_i+X_{N+1-i}+(s,g)\subseteq X_{N+1}+Y_j\subseteq Y_m\not\ni(r,\eta)$, so $X_i[r-s]$ and $(r-s,\eta-g)-X_{N+1-i}[r-s]$ are disjoint in $[0,r-s]\times H$. Hence the deficits of $X_i$, $X_{N+1-i}$ at time $r-s$ add up to at least $r-s$, and so do $\beta_i+\beta_{N+1-i}$, as the deficit $t\mapsto t-\mu_H(E[t])$ is nondecreasing for Borel $E$. Summing over $i$, as $A_N\le A_a$, $N(r-s)\le2\Sigma_N=N(N+1)A_N/m\le N(1-jz)A_a$. So $V_j\le1-s+\delta\le1-r+A_a(1-jz)+\delta$; let $\delta\downarrow0$. For $j=0$ this gives $0<V_0\le1-r+A_a$. (iii) As $a=0$ and $e\le0$, \eqref{eq:pre-B} only requires $V_0\le1-r+A$.
\end{proof}

\subsection{Arithmetic sums and the four inequalities}\label{sec:pre-sums}

For $A>0$ and real $b$ put $F(A,b)=z\sum_{i\ge1}(b-izA)_+$ and $f(A,b)=(b-zA/2)_+^2/(2A)$.

\begin{lemma}[Elementary properties]\label{lem:pre-elem} \textup{(i)} $F\le f$. Both are nonincreasing in $A$ and nondecreasing in $b$. \textup{(ii)} If $A(\lambda)>0$ and $b(\lambda)$ are affine in a real parameter $\lambda$, then $F(A(\lambda),b(\lambda))$ \textup{(}with $z$ fixed\textup{)} and $f(A(\lambda),b(\lambda))$ are convex in $\lambda$. For fixed $A>0$ and $b$, $f(A,b)$ is convex in $z$. \textup{(iii)} For $w\ge0$ and $t\ge0$: $F(A,w)+zw/2\ge tw-At^2/2$.
\end{lemma}

\begin{proof}
(i) For $s\ge0$ put $\ell_s(A,b)=sb-As(s+z)/2$. We claim
\begin{equation}\label{eq:pre-Fmax}
 F(A,b)=\max_{n\in\Z_{\ge0}}\ell_{nz}(A,b),\qquad f(A,b)=\sup_{s\ge0}\ell_s(A,b).
\end{equation}
Here $\ell_{nz}(A,b)=z\sum_{i=1}^n(b-izA)$ has increments $z(b-nzA)$, positive exactly for $n<b/(zA)$, so its maximum over $n\ge0$ keeps the positive terms (it is $\ell_0=0$ if $b\le0$); and $\ell_s(A,b)=s(b-zA/2)-As^2/2$ is concave in $s$ with supremum $f(A,b)$ over $s\ge0$, for every $z\ge0$. Hence $F\le f$, and $F,f$ inherit the monotonicities of the $\ell_s$. (ii) By \eqref{eq:pre-Fmax}, at fixed $z$, $F$ and $f$ are suprema of functions affine in $(A,b)$, so convex along affine paths; for fixed $A>0$ and $b$, each $\ell_s$ is affine in $z$, so $f(A,b)$ is convex in $z$. (iii) As $\psi(s)=(w-As)_+$ is convex with $\psi(0)=w$, $\int_{(i-1)z}^{iz}\psi\le(z/2)(\psi((i-1)z)+\psi(iz))$; summing over $i\ge1$, $tw-At^2/2\le\int_0^t(w-As)\,ds\le\int_0^\infty\psi\le zw/2+F(A,w)$.
\end{proof}

Fix $\tau\in(0,1]$. Below, each $\mathcal{B}$ is $F$ or $f$, independently (by \cref{lem:pre-elem}(i), bounds proved with $F$ hold with $f$). Put
\[
 U(A)=z(x-P)+\tfrac12\bigl\{\mathcal{B}(\tau A,\,x-(1-\tau)D)+\mathcal{B}(A,\,2-x-2P)\bigr\}.
\]
By \cref{lem:pre-elem}, $U$ is nonincreasing and convex on $(0,\infty)$, and $U\ge z(x-P)$. The weight $\tau$ enters only through the bound $b_i\ge(1-\tau)D+\tau\beta_i$ (a convex combination of the two terms of $b_i=\max(D,\beta_i)$) in the proof of \cref{lem:pre-first}: a smaller $\tau$ lowers the slope $\tau A$ in the first term of $U$, but also lowers its second argument by $(1-\tau)D$. The choice $\mathcal B=f$ is useful because $f(A,b)$ is convex in $z$ (\cref{lem:pre-elem}(ii)), so that one check at $z\in\{0,1/10\}$ covers every $z=1/m$ with $m\ge10$ (\cref{lem:pre-convex}(ii)); $\mathcal B=F$ is used where $f$ is too weak, for example at $x=1$, where in \cref{rem:pre-sharp} three of the inequalities below hold with equality for $F$, and in \cref{lem:up-checks}(a) at $p=7$, $r=2$, $x=1/2$, where the second inequality holds with margin $0$ for $F$ but fails for $f$.

\begin{lemma}[First prefix]\label{lem:pre-first}
Let $x\ge1/2$, let $P$ be a pair bound and $A$ a common slope. Then $z\sum_{i=0}^v(L_i-P)\le U(A)$ for every $0\le v\le a$.
\end{lemma}

\begin{proof}
By \cref{lem:pre-deficits}(iii), the $i\in[1,v]$ with $L_i>P$ are $1\le i\le n$ for some $n\le v$; dropping the others, $z\sum_{i=0}^v(L_i-P)\le z(x-P)+z\sum_{i=1}^n(L_i-P)$. For $1\le i\le n$, $L_i>0$; we claim $2(L_i-P)\le(x-b_i)_++(2-x-2P-b_i)$. If $L_i\ge D$, then $\beta_i\le1-L_i$ (\cref{lem:pre-deficits}(ii)) and $D\le1-L_i$ (as $L_i\le x$), so $b_i\le1-L_i\le x$ and the right side is $2-2P-2b_i\ge2(L_i-P)$. If $L_i<D$, then $\beta_i\le2-x-2L_i$ and $2L_i<2D\le1=2-x-D$ as $x\ge1/2$; so $2L_i\le2-x-b_i$, and the claim follows. By \cref{lem:pre-deficits}(iii), the $i\le n$ with $x-b_i>0$ are $1\le i\le n_1$ for some $n_1\le n\le a$. As $b_i\ge(1-\tau)D+\tau\beta_i$, \eqref{eq:pre-B} gives $\sum_{i\le n_1}b_i\ge(1-\tau)n_1D+\tau Azn_1(n_1+1)/2$, so $z\sum_{i=1}^{n}(x-b_i)_+\le z\sum_{i=1}^{n_1}(x-(1-\tau)D-iz\tau A)\le F(\tau A,x-(1-\tau)D)$. Likewise $z\sum_{i=1}^n(2-x-2P-b_i)\le z\sum_{i=1}^n(2-x-2P-izA)\le F(A,2-x-2P)$. Halve their sum and add $z(x-P)$.
\end{proof}

\begin{lemma}[Second prefix]\label{lem:pre-second}
Let $P$ be a pair bound, $A$ a common slope, and $\bar y\ge\max(V_0,P)$. Put $w'=1-r+A-P$ and $\Sigma_{\mathrm V}=z\sum_{j=0}^e(V_j-P)$. \textup{(i)} $\Sigma_{\mathrm V}\le zw'_++F(A,w')$, and the right side is $\ge0$. \textup{(ii)} If $w:=1-r+A-\bar y\ge0$, then for every $t\ge0$, $\Sigma_{\mathrm V}\le z(\bar y-P)+F(A,w')-F(A,w)\le z(\bar y-P)+F(A,w')+At^2/2-(t-z/2)w$, and the middle term is $\ge z(\bar y-P)\ge0$. \textup{(iii)} If $e\ge0$, then $\Sigma_{\mathrm V}\le z(\bar y-x)+z\sum_{j=0}^e(L_j-P)$.
\end{lemma}

\begin{proof}
In (ii) the middle term is $\ge z(\bar y-P)$ as $w'\ge w$, and the last is at least the middle one by \cref{lem:pre-elem}(iii); as all right sides are $\ge0$, let $e\ge0$. (i) By \eqref{eq:pre-B}, $V_j-P\le w'-jzA$ for $j\le e$; bound each term by its positive part. (ii) Also $V_j\le V_0\le \bar y$, so $V_j-P\le\min(\bar y-P,\,w'-jzA)$, and $\min(\bar y-P,w'-jzA)_+=(w'-jzA)_+-(w-jzA)_+$ for $j\ge0$, as $w'-(\bar y-P)=w\ge0$ (check $jzA\le w$ and $jzA>w$); summing gives the first bound; the second follows from \cref{lem:pre-elem}(iii). (iii) Use $V_0\le \bar y$, $V_j\le L_j$ and $L_0=x$.
\end{proof}

Fix also $t\ge0$, $W\in\R$, $\bar y$ with $V_0\le \bar y\le1$ and $\bar y\ge P$, and $A^*\ge r$. Put $A_0=r-1+\bar y$ (so $r-1<A_0\le A^*$), $\mathcal{Q}=(1+z)(W-P)$, and
\[
 \mathcal{M}(A)=z(\bar y-P)+\mathcal{B}(A,\,1-r+A-P)+\ind_{t>0}\bigl(At^2/2-(t-z/2)(1-r+A-\bar y)\bigr).
\]
The bound $A^*$ separates the steep slopes $A\ge A^*$, for which both prefixes are bounded through $U(A^*)$ (the first inequality in \eqref{eq:pre-D}), from the shallow ones $r-1<A<A^*$, which the other three inequalities treat. The parameter $t$ enters only through \cref{lem:pre-elem}(iii): with $w=1-r+A-\bar y$, the last term of $\mathcal M$ is the bound $-F(A,w)\le At^2/2-(t-z/2)w$ of \cref{lem:pre-second}(ii), which is affine in $A$; here $tw-At^2/2$ is the tangent at $w=At$ of $w\mapsto w^2/(2A)$. For $t=0$ the term is omitted.

\begin{lemma}[Four sufficient inequalities]\label{lem:pre-sums}
Let $x\ge1/2$ and let $P$ be a pair bound. With the notation above, if
\begin{equation}\label{eq:pre-D}
 2U(A^*)+z(\bar y-x)\le \mathcal{Q},\qquad U(r-1)\le \mathcal{Q},\qquad U(A_0)+\mathcal{M}(A_0)\le \mathcal{Q},\qquad U(A^*)+\mathcal{M}(A^*)\le \mathcal{Q},
\end{equation}
then $\Theta\le(m+1)W$.
\end{lemma}

\begin{proof}
Suppose $\Theta>(m+1)W$. By \eqref{eq:pre-decomp} times $z$ and $(m+1)z=1+z$, $\Sigma_{\mathrm L}+\Sigma_{\mathrm V}>\mathcal{Q}$ with $\Sigma_{\mathrm L}=z\sum_{i=0}^a(L_i-P)$ and $\Sigma_{\mathrm V}$ as in \cref{lem:pre-second}. Choose a common slope $A$: $A=A_a>r-1$ if $a\ge1$ (\cref{lem:pre-slope}(ii)), and $A=A^*$ if $a=0$ (\cref{lem:pre-slope}(iii), as $A^*\ge r\ge r-1+V_0$). By \cref{lem:pre-first}, $\Sigma_{\mathrm L}\le U(A)$. \emph{Case $A\ge A^*$.} If $e=-1$, then $\Sigma_{\mathrm L}+\Sigma_{\mathrm V}\le U(A^*)\le2U(A^*)+z(\bar y-x)$, as $U(A^*)+z(\bar y-x)\ge z(\bar y-P)\ge0$. If $e\ge0$, \cref{lem:pre-second}(iii) and \cref{lem:pre-first} ($v=e\le a$) give $\Sigma_{\mathrm L}+\Sigma_{\mathrm V}\le2U(A)+z(\bar y-x)\le2U(A^*)+z(\bar y-x)$. \emph{Case $r-1<A\le A_0$.} By \cref{lem:pre-second}(i), $\Sigma_{\mathrm L}+\Sigma_{\mathrm V}\le\Psi(A):=U(A)+z(1-r+A-P)_++\mathcal{B}(A,1-r+A-P)$, convex by \cref{lem:pre-elem}(ii), hence at most $\max\{\Psi(r-1),\Psi(A_0)\}$. At $A=r-1$, $1-r+A-P=-P\le0$, so $\Psi(r-1)=U(r-1)$; at $A_0$ it is $\bar y-P\ge0$, so $\Psi(A_0)=U(A_0)+z(\bar y-P)+\mathcal{B}(A_0,\bar y-P)\le U(A_0)+\mathcal{M}(A_0)$, as $\mathcal{M}(A_0)$ has last term $A_0t^2/2\ge0$. \emph{Case $A_0\le A\le A^*$.} Here $1-r+A-\bar y\ge0$; \cref{lem:pre-second}(ii) (for $t=0$ use $-F(A,w)\le0$ instead of the second bound) gives $\Sigma_{\mathrm V}\le \mathcal{M}(A)$. As $U+\mathcal{M}$ is convex on $[A_0,A^*]$ (the last term of $\mathcal{M}$ is affine in $A$), $\Sigma_{\mathrm L}+\Sigma_{\mathrm V}\le\max\{U(A_0)+\mathcal{M}(A_0),U(A^*)+\mathcal{M}(A^*)\}$. Each case thus contradicts \eqref{eq:pre-D}.
\end{proof}

\begin{remark}\label{rem:pre-usage}
In \cref{lem:pre-sums}, $P$ may be any pair bound $\le \bar y$, $\bar y$ any bound for $V_0$ in $[P,1]$ (e.g.\ by \cref{lem:pre-short}), and $W$ any real, e.g.\ a lower bound of the normalized double budget. \Cref{lem:pre-decomp,lem:pre-slope,lem:pre-second} do not use $x\ge1/2$ or \textup{(P5)}. The callers verify \eqref{eq:pre-D} only at vertices of parameter boxes.
\end{remark}

\begin{remark}[Sharpness at $x=1$]\label{rem:pre-sharp}
Let $x=1$, so $D=0$, and take $P=0$, $\bar y=1$, $\tau=1$, every $\mathcal B$ equal to $F$, $A^*=r$, $t=0$ and
\[
 W=\frac2{m+1}\sum_{j=0}^m\Bigl(1-\frac{jr}m\Bigr)_+ .
\]
Then all four inequalities of \eqref{eq:pre-D} hold, the first, third and fourth with equality. When $p=m+1$ is prime and $r=1/d$, this $W$ is $2P_p(d)/d$ by the formula for $P_p(d)$ in \cref{prop:model-lower}, so the conclusion $\Theta\le(m+1)W$ of \cref{lem:pre-sums}, i.e.\ score at most $dW/2$, is the score $P_p(d)$ of the prime staircase; with these parameters, \cref{lem:pre-sums} gives nothing for a smaller $W$, since then $\mathcal Q$ decreases and the first inequality fails.
\end{remark}

\begin{proof}
As $\tau=1$, $P=0$ and $x=1$, both arguments $x-(1-\tau)D$ and $2-x-2P$ equal $1$, so $U(A)=z+F(A,1)$ for every $A>0$. Also $A_0=r-1+\bar y=r=A^*$, and $\mathcal M(r)=z+F(r,1)=U(r)$, as $t=0$. Hence the left sides of the first, third and fourth inequalities are $2U(r)+z(\bar y-x)=2U(r)$, $U(A_0)+\mathcal M(A_0)=2U(r)$ and $U(A^*)+\mathcal M(A^*)=2U(r)$. Finally, $1-ir/m\le0$ for $i\ge m$ (as $r\ge2$), so
\[
 2U(r)=2z\sum_{i\ge0}\Bigl(1-\frac{ir}m\Bigr)_+=\frac2m\sum_{i=0}^m\Bigl(1-\frac{ir}m\Bigr)_+=(1+z)W=\mathcal Q,
\]
using $(1+z)\cdot2/(m+1)=2/m$. For the second inequality, $U$ is nonincreasing and $r-1\ge r/2$, so $U(r-1)\le U(r/2)=z\sum_{i\ge0}(1-ir/(2m))_+$; there the terms $i=2k$ and $i=2k+1$ are each at most $(1-kr/m)_+$, so $U(r/2)\le2U(r)=\mathcal Q$.
\end{proof}

\begin{lemma}[Vertex principle]\label{lem:pre-convex}
\leavevmode
\begin{enumerate}[label=\textup{(\roman*)}]
\item Let $\mathcal{C}=\prod_{k=1}^K[\alpha_k,\omega_k]$ and let $\phi:\mathcal{C}\to\R$ be convex in each coordinate separately. Then $\phi$ is bounded above by its multilinear interpolation from the $2^K$ vertex values; in particular $\max_{\mathcal{C}}\phi$ is attained at a vertex.
\item Let $r,x,\bar y,P,W,A^*$ be functions on $\mathcal{C}$, affine in each coordinate separately, with $r>1$, $\bar y\ge0$, $A^*>0$; let $\tau\in(0,1]$ and $t\ge0$ be constants; and let $z$ be a constant or a coordinate on which $r,x,\bar y,P,W,A^*$ do not depend, in which case every $\mathcal{B}$ in $U$ and $\mathcal{M}$ is $f$. Then the four differences ``left side minus $\mathcal{Q}$'' in \eqref{eq:pre-D} are convex in each coordinate separately, so \eqref{eq:pre-D} holds on $\mathcal{C}$ if it holds at the vertices.
\item Let the given configuration correspond to $\lambda^*\in\mathcal{C}$ (its $r,x,z,\dots$ are the values of the data at $\lambda^*$), and let $\widehat P:\mathcal{C}\to[0,\infty)$ be convex in each coordinate separately \textup{(}and independent of $z$ if $z$ is a coordinate\textup{)} with $\widehat P(\lambda^*)$ a pair bound (e.g.\ $\widehat P=P_*$ of \cref{lem:pre-pair}, jointly convex in $(r,x)$). Then the multilinear interpolation $\widetilde P$ of $\widehat P$ is affine in each coordinate and $\widetilde P(\lambda^*)$ is a pair bound. Hence, if $\widetilde P\le \bar y$ on $\mathcal{C}$, \textup{(ii)} applies with $P=\widetilde P$, and it suffices to check \eqref{eq:pre-D} at the vertices, where $\widetilde P=\widehat P$.
\end{enumerate}
\end{lemma}

\begin{proof}
(i) For $K=1$ a convex function lies below its chord; for $K>1$, apply the case $K-1$ at fixed last coordinate, then the case $K=1$ to each vertex value, a convex function of the last coordinate.
(ii) Fix all coordinates but one. The first arguments $\tau A^*,A^*,\tau(r-1),r-1,\tau A_0,A_0$ of $\mathcal{B}$ are affine and positive, the second ones affine, so all terms $\mathcal{B}(\cdot,\cdot)$ are convex by \cref{lem:pre-elem}(ii) (if the free coordinate is $z$, then $\mathcal{B}=f$ and its arguments are constant). The other terms, $z(x-P)$, $z(\bar y-x)$, $z(\bar y-P)$, $At^2/2-(t-z/2)(1-r+A-\bar y)$ with $A\in\{A_0,A^*\}$, and $-\mathcal{Q}=-(1+z)(W-P)$, are affine in the free coordinate, also when it is $z$. Apply (i).
(iii) By (i), $\widetilde P(\lambda^*)\ge\widehat P(\lambda^*)$, and any number larger than a pair bound is a pair bound; $P_*$ is a maximum of affine functions of $(r,x)$.
\end{proof}

\section{The upper window: large prime kernels}\label{sec:upper}

\subsection{Set-up for large prime kernels}\label{sec:up-setup}

We prove \cref{prop:upper-large-prime}; $D=1-x$, and $\kappa,\gamma,\rho,\zeta,\alpha$, $\omega,\chi,u_p,q_i$ are local. Until \cref{sec:upper-checks} we assume the situation of \cref{prop:upper-large-prime}, with $r=1/d\in[2,3]$, $m=p-1$, $z=1/m$, $\widehat W=(2/d)\max\{R^+_H(\eta;d),C\}$, and a source $M$ with $\mu_G(J_\nu(M)[d])>0$ and score $>d\widehat W/2$. Its layers $X_i,Y_j$ (\cref{lem:complementary-transfer}), normalized as in \cref{sec:pre-setting} (cutoff $1$, target $(r,\eta)$), have $L_i,V_j$, $x=L_0$, $\Theta$, $I$, $I'$ as there. As the score is $d\Theta/(2m+2)$,
\begin{equation}\label{eq:up-counter}
 \Theta>(m+1)\widehat W=p\widehat W .
\end{equation}
By \cref{lem:complementary-transfer}\textup{(iii)} (budget $d\widehat W/2\ge R^+_H(\eta;d)$), $x>\widehat W$ and $V_m=0$; also $V_0>0$. By \eqref{eq:arch-V-le-R} and \cref{lem:S-lower-bounds}\textup{(b)}, $\widehat W\ge2S(d)/d\ge W_0(r)$, where $W_0$ is convex, affine between the \emph{knots} $2,84/37,60/23,3$, with values $2/3,18/37,10/23,1/2$; so $W_0>1/3$. If $\nu\notin pG$, also $\widehat W\ge W_p$, where
\begin{equation}\label{eq:up-Pp}
 W_p:=\frac{2P_p(d)}d=\frac2p\sum_{j=0}^{m}\Bigl(1-\frac{jr}{m}\Bigr)_+ .
\end{equation}
As $\gcd(|H|,6)=1$, proper subgroups of $H$ have index $\ge5$; as $x>\widehat W>1/5$, the labels of $X_0[1]$ generate $H$, and \textup{(P1)--(P5)} hold.

\subsection{The dense case via two prefixes}\label{sec:up-dense}

\begin{lemma}\label{lem:up-dense}
In the set-up of \cref{sec:up-setup}, \eqref{eq:up-counter} is impossible if $x>1/2$, unless $p\in\{5,7\}$ and $\nu\in pG$.
\end{lemma}

\begin{table}[ht]
\centering
\caption{Data for \cref{lem:up-checks}\textup{(a)}, used in \cref{lem:up-dense}; ``knots'' means $r\in\{2,84/37,60/23,3\}$, the knots of $W_0$.}\label{tab:up-endpoints}
\small
\begin{tabular}{@{}clcccccccccl@{}}
\toprule
row & $p$ & $r$ & $x$ & $\bar y$ & $\mathcal{B}$ & $\tau$ & $A^*-r$ & $t$ & $\widehat W$ & $z$ & margin \\
\midrule
1 & $\ge11$ & knots & $\frac12,\frac35$ & $x$ & $f$ & $\frac14$ & $\frac D2$ & $\frac15$ & $W_0$ & $0,\frac1{10}$ & $\frac1{200}$ \\
2 & $\ge11$ & knots & $\frac35,\frac23$ & $x$ & $f$ & $\frac34$ & $\frac D2$ & $\frac15$ & $W_0$ & $0,\frac1{10}$ & $\frac1{200}$ \\
3 & $\ge11$ & knots & $\frac23$ & $x$ & $f$ & $1$ & $0$ & $0$ & $W_0$ & $0,\frac1{10}$ & $\frac1{1000}$ \\
4 & $5,7$, $\nu\notin pG$ & $2,3$ & $\frac12$ & $x$ & $F$ & $1$ & $0$ & $0$ & $W_p$ & $\frac1m$ & $0$ \\
5 & $11$, $\nu\in pG$ & knots & $1-\frac r{22},1$ & $2-\frac r{11}-x$ & $F$ & $1$ & $0$ & $0$ & $W_0$ & $\frac1{10}$ & $\frac1{200}$ \\
\bottomrule
\end{tabular}
\end{table}

\begin{proof}
By \cref{lem:pre-sums}, \eqref{eq:pre-D} gives $\Theta\le p\widehat W$, contradicting \eqref{eq:up-counter}; $\mathcal{Q}$ may use a lower bound for $\widehat W$ (\cref{rem:pre-usage}). The pair bound is $P_*$ of \cref{lem:pre-pair} ($x\ge1/2$, proper subgroups of index $\ge5$) or a dominating interpolation (\cref{lem:pre-convex}\textup{(iii)}). The bound for $V_0$ is $\bar y=x$, except in Step~3; $\mathcal{B}\in\{F,f\}$, $\tau$, $A^*\ge r$, $t\ge0$ are in \cref{tab:up-endpoints}.

\emph{Step 1: $p\ge11$, $1/2\le x\le2/3$.} Use $W_0$ for $\widehat W$, $\bar y=x$, $\mathcal{B}=f$, rows $1$--$3$. The point $(r,x,1/m)$ lies in a box $[r_k,r_{k+1}]\times[x_0,x_1]\times[0,1/10]$ ($r_k<r_{k+1}$ consecutive knots, $[x_0,x_1]$ one of $[1/2,3/5]$, $[3/5,2/3]$, $[2/3,2/3]$). There $W_0$, $\bar y=x\ge0$ and $A^*$ are affine and independent of $z$, and $P_*$ is jointly convex in $(r,x)$; by \cref{lem:pre-convex}\textup{(ii),(iii)} it suffices to check \eqref{eq:pre-D} and $P_*\le \bar y$ at the vertices, with $P=P_*$ (then $\widetilde P\le \bar y$ for the multilinear interpolation $\widetilde P$ of $P_*$, as $\bar y-\widetilde P$ is affine in each coordinate); this is \cref{lem:up-checks}\textup{(a)}. Thus $\widetilde P(r,2/3)\le2/3$ is a pair bound, affine in $r$ between knots, with \eqref{eq:pre-D} at $x=2/3$ for $(\mathcal{B},\tau,A^*,t)=(f,1,r,0)$ and all $z\in[0,1/10]$, hence for $\mathcal{B}=F$ at $z=1/m$ (\cref{lem:pre-elem}\textup{(i)}).

\emph{Step 2: $p\ge11$, $2/3\le x\le1$, not \textup{(}$p=11$, $\nu\in11G$\textup{)}.} Fix $r$; $\bar y=x$, $(\mathcal{B},\tau,A^*,t)=(F,1,r,0)$, $z=1/m$. At $x=1$: $D=0\le u$, so $P_*=0$; with $\bar y=1$, $P=0$, $U(A)=z+F(A,1)$, $A_0=r=A^*$ and $\mathcal{M}(r)=z+F(r,1)$, so the first, third and fourth inequalities of \eqref{eq:pre-D} read $2U(r)\le(1+z)\widehat W$, where $2U(r)=2z\sum_{i\ge0}(1-ir/m)_+=(1+z)W_p$. The second follows from $U(r-1)\le U(r/2)\le2U(r)$: $U$ is nonincreasing, $r-1\ge r/2$, and in $U(r/2)=z\sum_{i\ge0}(1-ir/(2m))_+$ the terms $i=2k,2k+1$ are each $\le(1-kr/m)_+$. And $W_p\le \widehat W$: by \cref{sec:up-setup} if $\nu\notin pG$; if $\nu\in pG$, then $p\ge13$ and $W_p\le W_{13}\le W_0\le \widehat W$ (\cref{lem:Pm-monotone}, \cref{lem:up-checks}\textup{(b)}). So \eqref{eq:pre-D} holds at $x=1$ with $P=0$ and (Step~1) at $x=2/3$ with $P=\widetilde P(r,2/3)$, both with the actual $\widehat W$ ($\mathcal{Q}$ increases with $\widehat W$; the left sides do not involve it). The affine interpolation $\widetilde P(r,\cdot)$ of these values dominates the convex $P_*(r,\cdot)$ and is $\le x$ (check the ends); \cref{lem:pre-convex}\textup{(ii)} in $x$ gives \eqref{eq:pre-D} on $[2/3,1]$.

\emph{Step 3: $p=11$, $\nu\in11G$, $2/3\le x\le1$.} Step~2 is not available here: at $x=1$ it reduces \eqref{eq:pre-D} to $W_{11}\le\widehat W$, but only $\widehat W\ge W_0$ is known, and $W_{11}(84/37)=202/407>18/37=W_0(84/37)$. Instead, for $x\ge1-r/22$ we use the bound $\bar y=2-r/11-x\ge V_0$ (\cref{lem:pre-short} with $q=r/11$, as $r\le3<11$), which is $\le x$ there. Now $z=1/10$, $(\mathcal{B},\tau,A^*,t)=(F,1,r,0)$, $W_0$ replaces $\widehat W$, and the curve $x=1-r/22$ (where $x=2-r/11-x$) splits the range: $\bar y=x$ left of it, $\bar y=2-r/11-x\ge1-r/11>0$ to its right. Row $5$ gives \eqref{eq:pre-D} and $P_*\le \bar y$ at $(r,1-r/22)$ and $(r,1)$ for the knots $r$; along the curve and along $x=1$ all data are affine in $r$ between knots, so \cref{lem:pre-convex} ($P_*$ interpolated linearly in $r$) gives \eqref{eq:pre-D} on both curves. For fixed $r$, interpolate in $x$ as in Step~2 on $[2/3,1-r/22]$ (left end from Step~1) and on $[1-r/22,1]$, on each of which $\bar y$ is affine.

\emph{Step 4: $p\in\{5,7\}$, $\nu\notin pG$, $1/2\le x\le1$.} Use $W_p\le\widehat W$, affine in $r\in[2,3]$ by \eqref{eq:up-Pp} (the positive terms are $j\le1$, resp.\ $j\le2$), $\bar y=x$, $(\mathcal{B},\tau,A^*,t)=(F,1,r,0)$, $z=1/m$. Row $4$ gives \eqref{eq:pre-D} and $P_*\le \bar y$ at $x=1/2$, $r\in\{2,3\}$, hence for $2\le r\le3$ (\cref{lem:pre-convex} with $\bar y=x\ge0$). At $x=1$, Step~2 applies with $W_p$ for $\widehat W$; interpolate in $x$ as there.
\end{proof}

\subsection{Common inequalities}\label{sec:up-common}

Put $y=V_0>0$, $\zeta=x+y$, $\kappa=2-r/2$, $\gamma=\max(1-r/4,(7-r)/12)$ and $\rho=\kappa-x+(1-2x)_+$; comparisons with $\widehat W$ use $\widehat W\ge W_0$ (\cref{lem:up-checks}\textup{(c)}).

\begin{lemma}\label{lem:up-common}
In the set-up of \cref{sec:up-setup}, for layers of positive mass:
\begin{enumerate}[label=\textup{(\roman*)}]
\item $L_i+V_j\le\rho$ if $i+j\ge m$, and $L_i+L_k+V_j\le\rho+\kappa$ if $i+k+j\ge m$;
\item $L_i+V_j\le \widehat W$ if $i\le j$ and $2i+j\ge m$.
\end{enumerate}
\end{lemma}

\begin{proof}
\textup{(i)} By \cref{lem:pre-deficits}\textup{(ii)}, $\beta_0\le\Phi_x(1-x)=1-x+(1-2x)_+$ (as $x>1/3$). For nonempty compact $K_1\subseteq X_i[1]$, $K_2\subseteq Y_j[1]$, $R=(r,\eta)-(K_1+K_2)\subseteq[r-2,r]\times H$ misses $X_0$ (as in \cref{lem:pre-pair}). If $(s,g)\in R$ has minimal time ($s\ge r-2$), then $X_0[s]$, $(s,g)-X_0[s]$ are disjoint, so $X_0$ has deficit $\ge s/2$ on $[0,s]$, while on $[s,r]$ it misses $R$, of measure $\ge\mu_H(K_1)+\mu_H(K_2)$ (\cref{lem:real-line-sumset}). So $(r-2)/2+\mu_H(K_1)+\mu_H(K_2)\le\beta_0$; exhausting the layers by compact sets gives $L_i+V_j\le\rho$. For three layers, nonempty compact $K_1,K_2,K_3$ in $X_i[1],X_k[1],Y_j[1]$ have sum in $Y_m\cap([0,3]\times H)$, whose part above time $r$ has measure $\le3-r$ and whose rest reflects about $(r,\eta)$ into the complement of $X_0$, of measure $\le\beta_0$; so $L_i+L_k+V_j\le3-r+\beta_0\le\rho+\kappa$.

\textup{(ii)} Let $E,E'$ be the parts of $X_i[1]$, $Y_j[1]$ in $(0,1)\times H$; then $E'\subseteq X_j\subseteq X_i$ and $\mu_H(E')=V_j>0$. A finite sum of elements of $E$ equal to $(r,\eta)$ has $\ge3$ terms (times $<1\le r/2$); if one lies in $E'$, the indices add up to $\ge j+2i\ge m$, so the sum lies in $Y_m\not\ni(r,\eta)$ (\textup{(P3)}). By \cref{lem:rel-approx} on $(H,\eta)$ (time rescaled by $d$), $L_i+V_j\le2R^+_H(\eta;d)/d\le \widehat W$.
\end{proof}

\begin{lemma}[Phase bound]\label{lem:up-phase}
If $0\le j\le I'$ and $k=m-j-1\ge0$, then $\sum_{i=1}^kL_i\le k\gamma$.
\end{lemma}

\begin{proof}
The idea is to colour each time $t\in(0,1)$ by its \emph{phase} $\{(N+\lambda)t/r'\}$, where $N$ is a large integer, $0<\lambda<1$ and $r'$ is the time of the target below, and to keep from the layer $X_i$ only the points whose phase lies in the $i$-th of $k$ equal subintervals of $(0,\lambda)$. The phases of kept points with index sum at most $k$ add up to a number in $(0,\lambda)$, whereas for a sum equal to the target they add up to $\lambda$ modulo $1$; so the divisor bound applies to the kept set, and as $N\to\infty$ equidistribution shows that the fraction $\lambda/k$ of each layer is kept.

If $k=0$, both sides vanish; let $k\ge1$. As $V_j>0$, pick $(s,g)\in Y_j$ with $0\le s<1$; then $r':=r-s\in(r-1,r]$, so $r'>1$. For an integer $N\ge1$ and $0<\lambda<1$ let $\mathcal A=\bigcup_{i=1}^k\mathcal A_i$, where $\mathcal A_i$ is the set of $(t,h)\in X_i$ with $0<t<1$ and $\{(N+\lambda)t/r'\}\in((i-1)\lambda/k,\,i\lambda/k)$. No finite sum of $w_e=(t_e,h_e)\in\mathcal A_{i_e}$ equals $(r',\eta-g)$: otherwise adding $(s,g)$ gives $(r,\eta)\in Y_{\min(m,j+\sum_e i_e)}$, so $\sum_ei_e\le m-1-j=k$, and the phases $\vartheta_e=\{(N+\lambda)t_e/r'\}$ satisfy $0<\sum_e\vartheta_e<\lambda\sum_ei_e/k\le\lambda$, whereas $\sum_e(N+\lambda)t_e/r'=N+\lambda$ forces $\sum_e\vartheta_e\equiv\lambda\pmod1$. So \cref{lem:borel-approx,prop:divisor-bound} bound $\mu_H(\mathcal A)$, with $\delta_H(\eta-g)\le1/5$. If $r'\ge2$, rescaling time by $1/r'$ gives cutoff $1/r'\le1/2$, $h_*(1/r')\le1/(3r')$ and $\mu_H(\mathcal A)\le r'\max\{1/(3r'),1/(5r')\}=1/3\le(7-r)/12\le\gamma$. If $r'<2$, the part of $\mathcal A$ in $[r'-1,1]\times H$ is disjoint from its reflection about $(r',\eta-g)$, which lies in the same strip, so has measure $\le(2-r')/2$; the part in $[0,r'-1]\times H$, rescaled by $1/r'$, has cutoff $(r'-1)/r'\le1/2$, hence measure at most the maximum in
\[
 \Upsilon(r'):=\frac{2-r'}2+\max\Bigl\{\frac{r'-1}5,\ \sup_{n\ge1}\frac{2n(r'-1)-r'}{n(n+1)}\Bigr\}\qquad(1\le r'\le2).
\]
So $\mu_H(\mathcal A)\le\Upsilon(r')$, the sum of these two bounds. Its branches are affine with slopes $-3/10$ and $-(n-1)(n-2)/(2n(n+1))\le0$, so $\Upsilon$ is convex and nonincreasing, equal to $1/2,3/8,1/3$ at $r'=1,3/2,2$ (the supremum is $0,1/8,1/3$, attained at $n=3,4$ and $n=2,3$ in the last two cases), and lies below its chords $(3-r')/4$ on $[1,3/2]$ and $(6-r')/12$ on $[3/2,2]$, which at $r'=r-1$ equal $1-r/4$ and $(7-r)/12$; as $r'>r-1$, $\mu_H(\mathcal A)\le\Upsilon(r-1)\le\gamma$. Finally let $N\to\infty$: for Borel $E\subseteq(0,1)$ and an interval $\mathcal I\subseteq[0,1)$, $\Leb\{t\in E:\{(N+\lambda)t/r'\}\in\mathcal I\}\to|\mathcal I|\Leb(E)$ (approximate $\ind_E$ in $L^1$ by step functions); the $\mathcal A_i$ being disjoint, $\mu_H(\mathcal A)\to(\lambda/k)\sum_{i=1}^kL_i$; let $\lambda\uparrow1$.
\end{proof}

\subsection{The sparse case}\label{sec:up-sparse}

\begin{lemma}\label{lem:up-sparse}
In the set-up of \cref{sec:up-setup}, \eqref{eq:up-counter} is impossible if $x\le1/2$.
\end{lemma}

\begin{proof}
We write $\Theta$ as a sum of $p$ terms, each $\le x$ or $\le T:=2\widehat W-x$, and count those exceeding $T$. Now $\rho=\kappa+1-3x$, and $\max(\rho,\gamma,\widehat W/2)\le T$, since by \cref{lem:up-checks}\textup{(c)} $\kappa+1\le4\widehat W<2\widehat W+2x$, $\gamma\le2\widehat W-1/2\le T$, and $x\le1/2<3\widehat W/2$. Put $q'_j=L_{m-j}+V_j$ and $k=m-I'-1\ge0$. As $V_j=0$ for $j>I'$, $\Theta=x+\sum_{i=1}^kL_i+\sum_{j=0}^{I'}q'_j$, with $1+k+(I'+1)=p$ terms if the middle sum, which is $\le k\gamma\le kT$ by \cref{lem:up-phase} ($j=I'$), counts as $k$ terms. By \eqref{eq:transfer} and $x>\widehat W\ge2R^+_H(\eta;d)/d$, each $q'_j\le x$. Also $q'_j\le T$ if $L_{m-j}>0$ (\cref{lem:up-common}\textup{(i)}, as $V_j>0$ for $j\le I'$), and if $L_{m-j}=0$ and $3j\ge m$ (\cref{lem:up-common}\textup{(ii)}, $i=j$: $q'_j=V_j$, $2V_j\le L_j+V_j\le \widehat W$). With $h=\#\{j\le I':L_{m-j}=0,\ j<m/3\}$, $n_x=1+h\le1+\lceil m/3\rceil$ and $\Theta\le x+kT+hx+(I'+1-h)T=n_xx+(p-n_x)T=p\widehat W+(2n_x-p)(x-\widehat W)$, which is $\le p\widehat W$ if $n_x\le p/2$ (as $x>\widehat W$), contradicting \eqref{eq:up-counter}. For $p\ge7$, $1+\lceil m/3\rceil\le p/2$ ($p=7$: $3\le7/2$; $p\ge11$: $1+(p+1)/3\le p/2$).

Let $p=5$, $m=4$; then $n_x\ge3$ forces $I'\ge1$ and $L_4=L_3=0$, so $\Theta=x+y+L_1+V_1+L_2+V_2$. If $L_2=0$, then $\Theta\le4x\le2$. If $L_2>0$, then $L_1+V_1+L_2\le\rho+\kappa$ by \cref{lem:up-common}\textup{(i)} (indices $1+2+1$), so $\Theta\le2x+\rho+\kappa=2\kappa+1-x$ if $V_2=0$. If $V_2>0$, then also $L_2+V_2\le\rho$, $L_1+V_2\le \widehat W$ (\cref{lem:up-common}\textup{(ii)}, $(i,j)=(1,2)$) and $V_1\le L_1$, so $3(L_1+V_1+L_2+V_2)=2(L_1+V_1+L_2)+(L_2+V_2)+2(L_1+V_2)+(V_1-L_1)\le3\rho+2\kappa+2\widehat W$ and $\Theta\le2x+\rho+(2\kappa+2\widehat W)/3=\kappa+1-x+(2\kappa+2\widehat W)/3$. As $x>\widehat W$, $\Theta\le\max\{2,\,2\kappa+1-\widehat W,\,\kappa+1-\widehat W+(2\kappa+2\widehat W)/3\}\le5\widehat W$ by \cref{lem:up-checks}\textup{(c)}, contradicting \eqref{eq:up-counter}.
\end{proof}

\subsection{Dense short reflections for kernels of order 5 and 7}\label{sec:up-short}

\begin{lemma}[Centre reflection]\label{lem:up-R}
Let $H$ be a finite abelian group, $\eta\in H$, $r>0$. Let $X_0\subseteq[0,\infty)\times H$ be a closed additive monoid with $x:=\mu_H(X_0[1])>1/2$, and let $Z\subseteq[0,\infty)\times H$ satisfy $X_0+Z\subseteq Z$ and $(r,\eta)\notin Z$. Let $n\ge2$ be an integer, let $\bar A\ge2-2x$, and let $E_1,E_2\subseteq[0,1]\times H$ be Borel sets with $\ell=\mu_H(E_1)>0$ and $v=\mu_H(E_2)>0$.
\begin{enumerate}[label=\textup{(\roman*)}]
\item If $nE_1+E_2\subseteq Z$, then
\begin{equation}\label{eq:up-R}
 v\le(\bar A-n\ell)_++(n+1-r-n\ell)_+ .
\end{equation}
Consequently $n\ell<\max(\bar A,n+1-r)$, and either $n\ell+v\le\max(\bar A,n+1-r)$ or $2n\ell+v\le\bar A+n+1-r$.
\item If $nE_1\subseteq Z$, then $n\ell\le\max(\bar A,n-r)$.
\end{enumerate}
\end{lemma}

\begin{proof}
By \cref{lem:half-density-ray} (cutoff $1$), $[2-2x,\infty)\times H\subseteq X_0$. Let $t_1,t_2$ be the infima of the times of $E_1,E_2$. Then $nt_1+t_2\ge r-\bar A$: else some $w_1\in E_1$, $w_2\in E_2$ have $nt(w_1)+t(w_2)<r-(2-2x)$; then $nw_1+w_2\in Z$, and $(r,\eta)-(nw_1+w_2)$ has time $>2-2x$, so lies in $X_0$, whence $(r,\eta)\in X_0+Z\subseteq Z$. Fix $(t,h)\in E_2$ and put $c=(r-t)/n$, $R=\max(c-t_1,1-c)$; then $E_1-(c,0)\subseteq[-R,R]\times H$, and $R>0$, as $R\le0$ would give $E_1\subseteq\{1\}\times H$, contradicting $\ell>0$. If $\ell>R$, then $\{0\}\times H\subseteq n(E_1-(c,0))$ by \cref{lem:win-center}, so $(r-t,\eta-h)\in nE_1$ and $(r,\eta)\in nE_1+E_2\subseteq Z$. Hence $n\ell\le\max(r-t-nt_1,\ n-r+t)$, i.e.\ $t\le r-nt_1-n\ell\le t_2+\bar A-n\ell$ or $t\ge r-n+n\ell$. So $E_2\subseteq([t_2,t_2+\bar A-n\ell]\cup[r-n+n\ell,1])\times H$, giving \eqref{eq:up-R}. As $v>0$, one of $\bar A-n\ell$, $n+1-r-n\ell$ is positive, whence $n\ell<\max(\bar A,n+1-r)$; and $v$ is at most the positive one if only one is, else at most their sum. For \textup{(ii)}, the same argument without $E_2$ gives $nt_1\ge r-\bar A$ and, with $c=r/n$, $n\ell\le\max(r-nt_1,n-r)\le\max(\bar A,n-r)$.
\end{proof}

We use \cref{lem:up-R} with $Z=Y_m$, $\bar A\ge2-2x$, and $E_1,E_2$ positive-mass layers $X_i[1]$, $Y_j[1]$; by \textup{(P3)}, $X_0+Z\subseteq Z\not\ni(r,\eta)$, and such a sum with a $Y$-layer and index sum $\ge m$ lies in $Y_m$.

\begin{lemma}\label{lem:up-short}
In the set-up of \cref{sec:up-setup}, \eqref{eq:up-counter} is impossible if $x>1/2$, $p\in\{5,7\}$ and $\nu\in pG$.
\end{lemma}

\begin{proof}
Now $\rho=\kappa-x$, and $\zeta\le\zeta_p:=2-r/p$ (\cref{lem:pre-short}, $r\le3<p$). Put $\alpha=2-\zeta$, $\omega=3-r$, $\chi=\kappa-\zeta/2$, $u_p=(p-r)/(p-1)$ and $q_i=L_i+V_{m-i}$, so that $\Theta=\sum_{i=0}^mq_i$. As $y\le x$, $\alpha\ge2-2x$. Also $\rho\le\chi$ (as $\zeta\le2x$) and $\rho<\kappa-1/2=(3-r)/2\le\min(1-r/4,u_p)$ (as $r\ge2$, $u_p-(3-r)/2=(r-1)(p-3)/(2(p-1))\ge0$), so $\rho<\min(\gamma,u_p)$. By \cref{lem:up-common}\textup{(i)} ($V_0=y$, $\rho+\kappa=2\kappa-x$), $L_i+L_k\le2\chi$ if $i+k\ge m$, $L_iL_k>0$.

\emph{Consequences of \cref{lem:up-R}.} For $n\ge3$, \eqref{eq:up-R} with $\bar A=2-2x$ and $v>0$ give
\begin{equation}\label{eq:up-R3}
 n\ell\le2-2x\quad\text{or}\quad n\ell+v\le n+1-r .
\end{equation}
For $n\ge4$ the second holds, as $n\ell\le2-2x$ gives $n\ell+v\le2-x\le n+1-r$. So $m$ copies of $X_1[1]$ with $Y_0[1]$ give $mL_1+y\le p-r$ if $L_1>0$, whence $L_1\le u_p$; for $p=7$ and $V_1>0$, $5$ copies of $X_1[1]$ with $Y_1[1]$ give $5L_1+V_1\le6-r$. If $I\ge m/2$, then $q_{m/2}\le\chi$ ($y+2L_{m/2}\le2\kappa-x$ if $V_{m/2}=0$; $q_{m/2}\le\rho$ if $V_{m/2}>0$).

\emph{The cases.} By \cref{sec:pre-setting}, $L_i>0$ exactly for $i\le I$ and $V_j>0$ exactly for $j\le I'$, where $I'\le I$; so $(I,I')$ determines which masses are positive. \Cref{tab:up-short-cases} lists the cases, one per row: long support, $I>m/2$ (rows 1--9), and short support, $I\le m/2$ (rows 10--21). For each $p$ the rows exhaust the pairs $(I,I')$ and, where the argument splits further, the alternatives given by \cref{lem:up-R}. The inequalities of each row are derived in the paragraph below that names the row, and they give the bound on $\Theta$ in the table; in rows 1--9 this bound is free of $\zeta$. In rows 10--21 each \emph{final} bound, that is, each bound in the table, which is an entry of \cref{lem:up-checks}\,\textup{(c)} or a term of the maximum in one, is nondecreasing in $\zeta$ after substituting $\alpha=2-\zeta$ and $\chi=\kappa-\zeta/2$ (the table gives the coefficient of $\zeta$), so we may put $\zeta=\zeta_p$; intermediate bounds need not be (e.g.\ $\kappa-\zeta/6+4/3$ in row~11, which is replaced by the $\zeta$-free $\max(2,\kappa+4/3)$). Hence in every row $\Theta$ is at most the listed entry of \cref{lem:up-checks}\textup{(c)} (numbered as in \cref{tab:up-checks-cd}), with $\zeta=\zeta_p$ and with the actual $\widehat W$, and that entry is $\le p\widehat W$, contradicting \eqref{eq:up-counter}. Indeed, write the entry as $L(\widehat W)$ (rows 5, 8 and 19 contain $\widehat W$, the others do not); then $L(w)-pw$ is nonincreasing in $w$, as the coefficient of $w$ in $L$ is at most $1<p$, and $L(W_0)\le pW_0$ by \cref{lem:up-checks}\textup{(c)}; as $\widehat W\ge W_0$, $L(\widehat W)-p\widehat W\le L(W_0)-pW_0\le0$. (The bound $pW_0\le p\widehat W$ alone would not suffice for the rows containing $\widehat W$.)

\begin{table}[htbp]
\centering
\caption{Proof by tabulation of \cref{lem:up-short}: the cases. Columns: the indices $I,I'$ of the last positive $L_i$, $V_j$; which of $V_1,V_2,L_3,V_4$ are positive ($+$), zero ($0$) or either ($\cdot$); the inequalities used (derived in the proof); the resulting bound on $\Theta$; its coefficient of $\zeta$ after substituting $\alpha=2-\zeta$, $\chi=\kappa-\zeta/2$; the entry of \cref{lem:up-checks}\textup{(c)} that it does not exceed at $\zeta=\zeta_p$ (numbered as in \cref{tab:up-checks-cd}).}\label{tab:up-short-cases}
\footnotesize
\setlength{\tabcolsep}{2.5pt}
\begin{tabular}{@{}rccccccc>{\raggedright\arraybackslash}p{4.3cm}>{$}l<{$}cc@{}}
\toprule
row & $p$ & $I$ & $I'$ & $V_1$ & $V_2$ & $L_3$ & $V_4$ & inequalities used & \text{bound on }\Theta & $\zeta$ & entry \\
\midrule
\multicolumn{12}{@{}l}{\emph{Long support}, $I>m/2$}\\
1 & $5,7$ & $m$ & any & $\cdot$ & $\cdot$ & $+$ & $\cdot$ & $L_{m-j}+V_j\le\rho\le\gamma$ ($j\le I'$); \cref{lem:up-phase} ($j=I'$) & \kappa+(p-2)\gamma & $0$ & c7, c15 \\
2 & $5,7$ & $m-1$ & $0$ & $0$ & $0$ & $+$ & $0$ & \cref{lem:up-phase} ($j=0$); $L_i+L_{m-i}\le2\chi$; weighted average & 2\kappa+(p-4)\gamma & $0$ & c8, c16 \\
3 & $5$ & $3$ & $\ge1$ & $+$ & $\cdot$ & $+$ & $0$ & $q_3\le\rho$, $q_1\le u_5$, $q_2\le\chi$ & 2\kappa+u_5 & $0$ & c9 \\
4 & $7$ & $5$ & $1$ & $+$ & $0$ & $+$ & $0$ & $q_5\le\rho$, $q_1\le x$, $q_3\le\chi$, $q_2+q_4\le2\chi$; $\zeta>1/2$ & 4\kappa-1/4 & $0$ & c17 \\
5 & $7$ & $5$ & $\ge2$ & $+$ & $+$ & $+$ & $\cdot$ & $q_5,q_4\le\rho$, $q_1\le u_7$, $q_3\le\chi$, $q_2\le\widehat W$; $x>1/2$ & 3\kappa+u_7+\widehat W-1/2 & $0$ & c18 \\
6 & $7$ & $4$ & $0$ & $0$ & $0$ & $+$ & $0$ & $L_2+L_4\le2\chi$, $L_3\le\chi$, $L_1\le x$; $x-y<1$ & 3\kappa+1/2 & $0$ & c19 \\
7 & $7$ & $4$ & $1$ & $+$ & $0$ & $+$ & $0$ & $L_1+V_1+L_4\le2\kappa-x$, $q_3\le\chi$, $L_2\le L_1\le u_7$ & 3\kappa+u_7 & $0$ & c20 \\
8 & $7$ & $4$ & $2,3$ & $+$ & $+$ & $+$ & $0$ & as row 7, but $L_2+V_2\le\widehat W$ & 3\kappa+\widehat W & $0$ & c20 \\
9 & $7$ & $4$ & $4$ & $+$ & $+$ & $+$ & $+$ & as row 7, but $L_2+V_4\le\rho$, $L_4+V_2\le\rho$; $x>1/2$ & 5\kappa-1 & $0$ & c20 \\
\midrule
\multicolumn{12}{@{}l}{\emph{Short support}, $I\le m/2$}\\
10 & $5$ & $\le2$ & $0$ & $0$ & $0$ & $0$ & $0$ & $L_1\le u_5$, $q_2\le\max(0,\chi)$ & \zeta+\max(0,\chi)+u_5 & $\ge\frac12$ & c10 \\
11 & $5$ & $\le2$ & $\ge1$ & $+$ & $\cdot$ & $0$ & $0$ & $3L_1\le\alpha$, $V_1\le L_1$, $q_2\le\max(0,\chi)$ & \max(2,\kappa+4/3) & $0$ & c11, c12 \\
12 & $5$ & $1$ & $1$ & $+$ & $0$ & $0$ & $0$ & $3L_1+V_1\le2\kappa$, $V_1\le L_1$ & \zeta+\kappa & $1$ & c13 \\
13 & $5$ & $2$ & $1$ & $+$ & $0$ & $0$ & $0$ & $3L_1+V_1\le2\kappa$, $2V_1<\alpha$, $q_2\le\chi$ & \zeta+\chi+(2\kappa+\alpha)/3 & $\frac16$ & c14 \\
14 & $5$ & $2$ & $1$ & $+$ & $0$ & $0$ & $0$ & $3L_1+V_1\le2\kappa$, $2V_1+L_2\le\omega$, $q_2=L_2\le\chi$ & \zeta+\chi+(2\kappa+\omega-\chi)/3 & $\frac23$ & c14 \\
15 & $5$ & $2$ & $2$ & $+$ & $+$ & $0$ & $0$ & $3L_1+V_1\le2\kappa$, $V_1\le L_1$, $2L_1<\alpha$, $q_2\le\chi$ & \zeta+\chi+(2\kappa+\alpha)/3 & $\frac16$ & c14 \\
16 & $5$ & $2$ & $2$ & $+$ & $+$ & $0$ & $0$ & $3L_1+V_1\le2\kappa$, $2L_1\le\omega$, $q_2\le\chi$ & \zeta+\chi+\omega & $\frac12$ & c14 \\
17 & $7$ & $\le3$ & $\le1$ & $\cdot$ & $0$ & $\cdot$ & $0$ & $L_1+V_1\le\varphi$, $3L_2\le\alpha$, $L_3\le\max(0,\chi)$ & \zeta+\max(0,\chi)+\varphi+\alpha/3 & $\ge\frac16$ & c21 \\
18 & $7$ & $\le3$ & $\le1$ & $\cdot$ & $0$ & $\cdot$ & $0$ & $L_1+\frac23V_1\le\frac56\varphi$, $3L_2+V_1\le2\kappa$, $L_3\le\max(0,\chi)$ & \zeta+\max(0,\chi)+5\varphi/6+2\kappa/3 & $\ge\frac12$ & c21 \\
19 & $7$ & $3$ & $\ge2$ & $+$ & $+$ & $+$ & $0$ & $3V_1\le2\kappa$, $5L_1+V_1\le6-r$, $L_2+V_2\le\widehat W$, $q_3\le\chi$ & \zeta+\chi+\widehat W+(6-r)/5+8\kappa/15 & $\frac12$ & c22 \\
20 & $7$ & $2$ & $2$ & $+$ & $+$ & $0$ & $0$ & $2L_2+V_2\le\psi$, $V_2\le L_2$, $4L_1+V_2\le5-r$, $4V_1+L_2\le5-r$ & \zeta+(5-r)/2+\psi/2 & $\ge\frac12$ & c23 \\
21 & $7$ & $2$ & $2$ & $+$ & $+$ & $0$ & $0$ & $4L_2+V_2\le\alpha+\omega$, $3V_2\le\psi$, $4L_1+V_2\le5-r$, $4V_1+L_2\le5-r$ & \zeta+(5-r)/2+3(\alpha+\omega+\psi)/16 & $\ge\frac58$ & c23 \\
\bottomrule
\end{tabular}
\end{table}

\emph{Rows 1--5.} Row~1: if $I=m$, the pairs $L_{m-j}+V_j$ ($j\le I'$) have both terms positive, so are $\le\rho\le\gamma$; with \cref{lem:up-phase} for $j=I'$, $\Theta\le x+\rho+(m-1)\gamma=\kappa+(p-2)\gamma$. Row~2: if $I=m-1$ and $I'=0$, then $\Theta=\zeta+\sum_{i=1}^{m-1}L_i$, the sum being $\le(m-1)\gamma$ (\cref{lem:up-phase}) and $\le(m-1)\chi$ (pairing $L_i+L_{m-i}\le2\chi$); as $m\ge4$, the weighted average of these two bounds with weights $2/(m-1)$ and $(m-3)/(m-1)$ gives
\[
 \sum_{i=1}^{m-1}L_i\le\frac2{m-1}\,(m-1)\chi+\frac{m-3}{m-1}\,(m-1)\gamma=2\chi+(m-3)\gamma ,
\]
so $\Theta\le2\kappa+(p-4)\gamma$. Rows~3--5: if $I=m-1$ and $I'\ge1$, then $q_0=x$, $q_m=y$, $q_{m-1}\le\rho$ (both terms positive), $q_1\le u_p$ ($q_1=L_1$ if $V_{m-1}=0$, else $q_1\le\rho$) and $q_{m/2}\le\chi$, so $q_0+q_m+q_1+q_{m-1}+q_{m/2}\le\zeta+u_p+\rho+\chi=2\kappa+u_p+(y-x)/2\le2\kappa+u_p$. For $p=5$ these are all the $q_i$ (row~3); for $p=7$ add $q_2+q_4$. Row~4: if $I'=1$, then $q_2+q_4=L_2+L_4\le2\chi$, and with $q_1=L_1\le x$ instead of $u_7$, $\Theta\le\zeta+x+\rho+3\chi=4\kappa-\zeta/2<4\kappa-1/4$. Row~5: if $I'\ge2$, then $q_4\le\rho$ (both terms positive) and $q_2\le L_2+V_2\le \widehat W$ (\cref{lem:up-common}\textup{(ii)}, $(i,j)=(2,2)$), so $\Theta\le2\kappa+u_7+\widehat W+\rho<3\kappa+u_7+\widehat W-1/2$.

\emph{Rows 6--9: $p=7$, $I=4$.} Here $\Theta=\zeta+L_1+V_1+(L_2+V_2)+q_3+L_4+V_4$ with $q_3\le\chi$. Row~6: if $V_1=0$, then $I'=0$, $\Theta=\zeta+L_1+L_2+L_3+L_4$, and $L_2+L_4\le2\chi$, $L_3=q_3\le\chi$, $L_1\le x$ give $\Theta\le3\kappa+(x-y)/2<3\kappa+1/2$. If $V_1>0$, then $L_1+V_1+L_4\le2\kappa-x$ (layers $1,4,1$), so $\Theta\le3\kappa+(y-x)/2+L_2+V_2+V_4\le3\kappa+L_2+V_2+V_4$, where $L_2+V_2+V_4$ is $L_2\le L_1\le u_7$ if $V_2=0$ (row~7), is $\le\widehat W$ if $V_2>0=V_4$ (row~8), and is $\le2\rho<2\kappa-1$ if $V_4>0$ ($L_2+V_4\le\rho$, $V_2\le L_4+V_2\le\rho$; row~9). So $\Theta\le3\kappa+\max(u_7,\widehat W,2\kappa-1)$.

\emph{Rows 10--16: $p=5$, $I\le2$.} Here $\Theta=\zeta+L_1+V_1+q_2$, where $q_2=L_2+V_2\le\chi$ if $L_2>0$ and $q_2=0$ otherwise. Row~10: if $V_1=0$, then $\Theta\le\zeta+\max(0,\chi)+u_5$. If $V_1>0$, \eqref{eq:up-R3} for $3$ copies of $X_1[1]$ with $Y_1[1]$ gives $3L_1\le2-2x\le\alpha$ or $3L_1+V_1\le2\kappa$. Row~11: in the first case, $\Theta\le\zeta+2L_1+\max(0,\chi)\le\max(\zeta/3+4/3,\kappa-\zeta/6+4/3)\le\max(2,\kappa+4/3)$. In the second case: row~12: if $L_2=0$, then $\Theta=\zeta+L_1+V_1\le\zeta+(3L_1+V_1)/2\le\zeta+\kappa$ (as $V_1\le L_1$). Let $L_2>0$, so $3(L_1+V_1)\le2\kappa+2V_1$. If $V_2=0$, \eqref{eq:up-R} for $2$ copies of $Y_1[1]$ with $X_2[1]$ and $\bar A=\alpha$ gives $L_2\le(\alpha-2V_1)_++(\omega-2V_1)_+$, so $2V_1<\alpha$ (row~13) or $2V_1+L_2\le\omega$ (row~14). If $V_2>0$, the same for $2$ copies of $X_1[1]$ with $Y_2[1]$ gives $2V_1\le2L_1<\alpha$ (row~15) or $2L_1\le\omega$ (row~16). These alternatives give, in turn, $L_1+V_1\le(2\kappa+\alpha)/3$ (rows 13 and 15); $3(L_1+V_1+L_2)\le2\kappa+(2V_1+L_2)+2L_2\le2\kappa+\omega+2\chi$ (row~14; here $q_2=L_2$); and $L_1+V_1\le2L_1\le\omega$ (row~16). Hence $\Theta\le\zeta+\chi+\max\{(2\kappa+\alpha)/3,(2\kappa+\omega-\chi)/3,\omega\}$.

\emph{Rows 17--21: $p=7$, $I\le3$.} Let $\varphi=(6-r)/3$. If $V_1>0$, $5L_1+V_1\le3\varphi$ and $V_1\le L_1$ give $L_1+V_1=(5L_1+V_1)/3+2(V_1-L_1)/3\le\varphi$ and $L_1+2V_1/3=5(5L_1+V_1)/18+7(V_1-L_1)/18\le5\varphi/6$; if $V_1=0$, both follow from $L_1\le u_7\le5\varphi/6$ (as $r\le9/2$). If $V_2=0$, then $V_3=0$, $\Theta=\zeta+L_1+V_1+L_2+L_3$ with $L_3=q_3\le\chi$ if $L_3>0$. If $L_2>0$, \eqref{eq:up-R3} for $3$ copies of $X_2[1]$ with $Y_1[1]$ ($Y_0[1]$ if $V_1=0$) gives $3L_2\le\alpha$ (row~17) or $3L_2+V_1\le2\kappa$ (row~18), so $L_1+V_1+L_2\le\max(\varphi+\alpha/3,\ 5\varphi/6+2\kappa/3)$, also if $L_2=0$ (row~17). So $\Theta\le\zeta+\max(0,\chi)+\max(\varphi+\alpha/3,5\varphi/6+2\kappa/3)$. Row~19: if $V_2,L_3>0$, \eqref{eq:up-R3} for $3$ copies of $Y_1[1]$ with $X_3[1]$ gives $3V_1\le2\kappa$ either way (as $2-2x<1\le2\kappa$). With $L_1+V_1\le(6-r)/5+4V_1/5$, $L_2+V_2\le \widehat W$ and $q_3\le\chi$, $\Theta\le\zeta+\chi+\widehat W+(6-r)/5+8\kappa/15$. Rows~20 and~21: if $V_2>0=L_3$, then $\Theta=\zeta+L_1+V_1+L_2+V_2$; let $\psi=\max(\alpha,\omega)$. \Cref{lem:up-R}\textup{(ii)} for $3$ copies of $Y_2[1]$ gives $3V_2\le\psi$, and \eqref{eq:up-R} for $2$ copies of $X_2[1]$ with $Y_2[1]$ gives $2L_2+V_2\le\psi$ (row~20) or $4L_2+V_2\le\alpha+\omega$ (row~21); so $L_2+V_2\le2(2L_2+V_2)/3\le2\psi/3$ (as $V_2\le L_2$) or $L_2+V_2=(4L_2+V_2)/4+3V_2/4\le(\alpha+\omega+\psi)/4$. The case $n=4$ of \eqref{eq:up-R3}, for $4$ copies of $X_1[1]$ with $Y_2[1]$ and of $Y_1[1]$ with $X_2[1]$, gives $4L_1+V_2\le5-r$ and $4V_1+L_2\le5-r$, whence $L_1+V_1\le(5-r)/2-(L_2+V_2)/4$. So $\Theta\le\zeta+(5-r)/2+(3/4)\max\{2\psi/3,(\alpha+\omega+\psi)/4\}$.
\end{proof}

\begin{proof}[Proof of \cref{prop:upper-large-prime}]
Otherwise some source has score $>d\widehat W/2=\max\{R^+_H(\eta;d),C\}$, giving the set-up of \cref{sec:up-setup}, which \cref{lem:up-dense,lem:up-sparse,lem:up-short} exclude.
\end{proof}

\subsection{Finite checks}\label{sec:upper-checks}

These are evaluations in exact rational arithmetic; scripts for \textup{(a)}--\textup{(d)} are in the ancillary files, and \textup{(e)} is done in the proof.

\begin{lemma}\label{lem:up-checks}
\begin{enumerate}[label=\textup{(\alph*)},leftmargin=2.2em]
\item For every row of \cref{tab:up-endpoints} and every listed point, $P_*\le\bar y\le x$, and the four differences ``$\mathcal{Q}$ minus left side'' in \eqref{eq:pre-D}, computed with $P=P_*$ of \cref{lem:pre-pair}, are at least the listed margin.
\item $W_{13}\le W_0$ on $[2,3]$, where $W_{13}=2P_{13}(d)/d$ as in \eqref{eq:up-Pp}.
\item At $\widehat W=W_0(r)$, with $\kappa,\gamma$ as in \cref{sec:up-common}: $\widehat W>\frac13$, $4\widehat W\ge1+\kappa$, $\gamma\le2\widehat W-\frac12$; the bounds $2$, $2\kappa+1-\widehat W$, $\kappa+1-\widehat W+\frac{2\kappa+2\widehat W}3$ are at most $5\widehat W$; and for $p\in\{5,7\}$, with $\zeta=\zeta_p=2-r/p$, $\alpha=2-\zeta_p$, $\omega=3-r$, $\chi=\kappa-\zeta_p/2$, $u_p=\frac{p-r}{p-1}$, $\psi=\max(\alpha,\omega)$, $\varphi=\frac{6-r}3$, the bounds
\begin{gather*}
 \kappa+(p-2)\gamma,\quad 2\kappa+(p-4)\gamma\quad(p=5,7);\\
 2\kappa+u_5,\ \ \zeta_5+\max(0,\chi)+u_5,\ \ 2,\ \ \kappa+\tfrac43,\ \ \zeta_5+\kappa,\ \ \zeta_5+\chi+\max\bigl\{\tfrac{2\kappa+\alpha}3,\tfrac{2\kappa+\omega-\chi}3,\omega\bigr\}\quad(p=5);\\
 4\kappa-\tfrac14,\ \ 3\kappa+u_7+\widehat W-\tfrac12,\ \ 3\kappa+\tfrac12,\ \ 3\kappa+\max(u_7,\widehat W,2\kappa-1),\\
 \zeta_7+\max(0,\chi)+\max\bigl(\varphi+\tfrac\alpha3,\tfrac56\varphi+\tfrac{2\kappa}3\bigr),\ \ \zeta_7+\chi+\widehat W+\tfrac{6-r}5+\tfrac{8\kappa}{15},\\
 \zeta_7+\tfrac{5-r}2+\tfrac34\max\bigl\{\tfrac{2\psi}3,\tfrac{\alpha+\omega+\psi}4\bigr\}\quad(p=7)
\end{gather*}
are at most $p\widehat W$, for all $r\in[2,3]$.
\item With $B=B_0(d)$, for all $d\in[\frac13,\frac12]$: $d<6B$; $\Lambda_2\le4B$; $\Lambda_2+d\le8B$; $\frac32d-\frac14\le4B$; $5d-1\le12B$; $\Lambda_2+\frac{\Lambda_3}3\le6B$; $\Lambda_s+\Lambda_*+\frac{\Lambda_*+\Lambda_2}2\le12B$; $3d-\frac23+\max\bigl(\frac{\Lambda_s}2,\frac{\Lambda_s/2+3d-1}2\bigr)\le9B$; $\frac{13}3d-\frac{17}{18}\le9B$.
\item $S(v)\le\max(v/4,\ v-\frac13)$ for $\frac13\le v\le\frac12$.
\end{enumerate}
\end{lemma}

\begin{table}[htbp]
\centering
\caption{The inequalities of \cref{lem:up-checks}\textup{(c)}, \textup{(d)}, one per row: where each is used, its minimum margin (right side minus left side) over $2\le r\le3$ at $\widehat W=W_0(r)$, resp.\ over $1/3\le d\le1/2$ at $B=B_0(d)$, and the points where this minimum is attained. In \textup{(c)}, $\zeta=\zeta_p$, $\alpha=2-\zeta_p$, $\chi=\kappa-\zeta_p/2$; ``row'' refers to \cref{tab:up-short-cases}.}\label{tab:up-checks-cd}
\footnotesize
\setlength{\tabcolsep}{4pt}
\begin{tabular}{@{}l>{$}l<{$}lcc@{}}
\toprule
 & \text{inequality} & where used & min.\ margin & attained at \\
\midrule
c1 & \widehat W>1/3 & \cref{lem:up-common,lem:up-sparse} & $7/69$ & $r=60/23$ \\
c2 & 1+\kappa\le4\widehat W & \cref{lem:up-sparse} & $1/23$ & $r=60/23$ \\
c3 & \gamma\le2\widehat W-1/2 & \cref{lem:up-sparse} & $1/276$ & $r=60/23$ \\
c4 & 2\le5\widehat W & \cref{lem:up-sparse}, $p=5$ & $4/23$ & $r=60/23$ \\
c5 & 2\kappa+1-\widehat W\le5\widehat W & \cref{lem:up-sparse}, $p=5$ & $7/37$ & $r=84/37$ \\
c6 & \kappa+1-\widehat W+\tfrac{2\kappa+2\widehat W}3\le5\widehat W & \cref{lem:up-sparse}, $p=5$ & $17/111$ & $r=84/37$ \\
\midrule
c7 & \kappa+3\gamma\le5\widehat W & row 1, $p=5$ & $10/37$ & $r=84/37$ \\
c8 & 2\kappa+\gamma\le5\widehat W & row 2, $p=5$ & $10/37$ & $r=84/37$ \\
c9 & 2\kappa+u_5\le5\widehat W & row 3 & $3/148$ & $r=84/37$ \\
c10 & \zeta_5+\max(0,\chi)+u_5\le5\widehat W & row 10 & $9/92$ & $r=60/23$ \\
c11 & 2\le5\widehat W & row 11 & $4/23$ & $r=60/23$ \\
c12 & \kappa+4/3\le5\widehat W & row 11 & $10/69$ & $r=60/23$ \\
c13 & \zeta_5+\kappa\le5\widehat W & row 12 & $0$ & $r=60/23$ \\
c14 & \zeta_5+\chi+\max\bigl\{\tfrac{2\kappa+\alpha}3,\tfrac{2\kappa+\omega-\chi}3,\omega\bigr\}\le5\widehat W & rows 13--16 & $1/185$ & $r=84/37$ \\
\midrule
c15 & \kappa+5\gamma\le7\widehat W & row 1, $p=7$ & $14/37$ & $r=84/37$ \\
c16 & 2\kappa+3\gamma\le7\widehat W & row 2, $p=7$ & $14/37$ & $r=84/37$ \\
c17 & 4\kappa-1/4\le7\widehat W & row 4 & $29/148$ & $r=84/37$ \\
c18 & 3\kappa+u_7+\widehat W-1/2\le7\widehat W & row 5 & $4/111$ & $r=84/37$ \\
c19 & 3\kappa+1/2\le7\widehat W & row 6 & $23/74$ & $r=84/37$ \\
c20 & 3\kappa+\max(u_7,\widehat W,2\kappa-1)\le7\widehat W & rows 7--9 & $5/222$ & $r=84/37$ \\
c21 & \zeta_7+\max(0,\chi)+\max\bigl(\varphi+\tfrac\alpha3,\tfrac56\varphi+\tfrac{2\kappa}3\bigr)\le7\widehat W & rows 17, 18 & $5/483$ & $r=60/23$ \\
c22 & \zeta_7+\chi+\widehat W+\tfrac{6-r}5+\tfrac{8\kappa}{15}\le7\widehat W & row 19 & $1/111$ & $r=84/37$ \\
c23 & \zeta_7+\tfrac{5-r}2+\tfrac34\max\bigl\{\tfrac{2\psi}3,\tfrac{\alpha+\omega+\psi}4\bigr\}\le7\widehat W & rows 20, 21 & $0$ & $r=84/37$ \\
\midrule
d1 & d<6B & \cref{lem:up-fullfibre,lem:up-order3,lem:up-middle} & $1/24$ & $d=1/3$ \\
d2 & \Lambda_2\le4B & \cref{lem:up-fullfibre,lem:up-coprime3} & $1/21$ & $d=37/84$ \\
d3 & \Lambda_2+d\le8B & \cref{lem:up-fullfibre,lem:up-coprime3,lem:up-order3} & $0$ & $d=1/3$ \\
d4 & \tfrac32d-\tfrac14\le4B & \cref{lem:up-coprime3} & $0$ & $d=1/3$ \\
d5 & 5d-1\le12B & \cref{lem:up-order3} & $1/12$ & $1/3\le d\le37/84$ \\
d6 & \Lambda_2+\Lambda_3/3\le6B & \cref{lem:up-order3} & $1/126$ & $d=37/84$ \\
d7 & \Lambda_s+\Lambda_*+\tfrac{\Lambda_*+\Lambda_2}2\le12B & \cref{lem:up-middle} & $0$ & $d=1/3$ \\
d8 & 3d-\tfrac23+\max\bigl(\tfrac{\Lambda_s}2,\tfrac{\Lambda_s/2+3d-1}2\bigr)\le9B & \cref{lem:up-middle} & $1/84$ & $d=37/84$ \\
d9 & \tfrac{13}3d-\tfrac{17}{18}\le9B & \cref{lem:up-middle} & $0$ & $d=37/84$ \\
\bottomrule
\end{tabular}
\end{table}

The inequalities with margin $0$ (c13, c23, d3, d4, d7, d9, and row~$4$ of \cref{tab:up-endpoints}) are used only in non-strict form: each enters a bound $\Theta\le p\widehat W$, or $\Theta\le kB$, that contradicts a strict inequality assumed for a counterexample.

\begin{proof}[Reduction to finitely many evaluations]
\textup{(a)} consists of $16+16+8+4+8$ evaluations of $P_*$ and of \eqref{eq:pre-D}, for rows $1$--$5$ of \cref{tab:up-endpoints} in turn; row~$4$ has margin $0$ ($p=7$, $r=2$, second inequality). \textup{(b)} By \eqref{eq:up-Pp}, $W_{13}$ is a sum of positive parts of affine functions of $r$, hence convex, while $W_0$ is affine between knots; so it suffices to compare at the knots, where $W_{13}=7/13,18/37,10/23,5/13$ (for $W_0$ see \cref{sec:up-setup}); thus \textup{(b)} holds with equality at $r=84/37$ and at $r=60/23$. \textup{(c)} The claims are at $\widehat W=W_0$. (They are used for the actual $\widehat W\ge W_0$: each listed quantity minus $p\widehat W$ is nonincreasing in $\widehat W$, its coefficient of $\widehat W$ being at most $1<p$, and the first three conditions are monotone in $\widehat W$; see \cref{sec:up-short}.) Each listed quantity is built from affine functions of $r$, $W_0$ and the convex $\gamma$ by sums, nonnegative multiples and maxima; so it minus $pW_0$, and $\gamma-2W_0+1/2$, are convex between knots, while $W_0-1/3$ and $4W_0-1-\kappa$ are affine there, and the knots suffice. Hence each margin in \cref{tab:up-checks-cd} is concave between knots, so its minimum over $[2,3]$ is attained at a knot; the table lists these minima, computed in exact arithmetic. \textup{(d)} With the terms in $B$ moved to the right, each left side is convex in $d$ ($\Lambda_*$ is convex, with a kink at $d=5/12$), and $B_0$ is affine on each side of $37/84$; so $d=1/3,37/84,1/2$ suffice, and give the minima in \cref{tab:up-checks-cd}. \textup{(e)} By \cref{cor:S-middle}, $S$ is piecewise affine on $[1/3,1/2]$ with breakpoints $23/60,2/5,59/140,3/7,37/84$, and the right side with breakpoint $4/9$. At these points and $v=1/3,1/2$, in increasing order, $\max(v/4,v-1/3)-S(v)=0,1/80,0,3/560,0,1/336,0,0$.
\end{proof}

\section{The upper window: kernels of order two and three}\label{sec:up-three}

Unlike \cref{sec:prefixes,sec:upper}, nothing in this section is normalized: the cutoff is $d$ and the target is $(1,\nu)$. Throughout, $1/3\le d\le1/2$. In each statement $P$ is a closed monoid (the bottom layer), and $b$, $b_*$ are masses of it. In \cref{lem:up-order3,lem:up-middle}, layers named $E_j$, $X_j$, $Y_j$ have masses $e_j$, $f_j$, $y_j$ at cutoff $d$; the layers $X_j$, $Y_j$ of \cref{lem:complementary-transfer} keep their masses $L_j$, $V_j$. These letters, $D(v)$, $N_j$, $\varpi$ and the $\Lambda$'s are local. Call $B$ a \emph{valid budget} for $(G,\nu,d)$ if it satisfies the hypotheses of \cref{thm:upper-window}. It is then valid for every quotient $(G/K,\nu+K,d)$: a subgroup of $G/K$ avoiding $\nu+K$ pulls back to one of $G$ of the same index avoiding $\nu$, and if $p\mid|G/K|$ and $\nu+K\notin p(G/K)$ then $p\mid|G|$ and $\nu\notin pG$. By \cref{lem:S-lower-bounds}\textup{(b)}, $B\ge B_0(d)$, where $B_0$ is affine on $[1/3,37/84]$ and on $[37/84,1/2]$, with values $1/16$, $3/28$, $1/6$ at $d=1/3$, $37/84$, $1/2$. Put
\[
  \Lambda_2=2d-\tfrac12,\quad \Lambda_3=4d-1,\quad \Lambda_s=2d-\tfrac13,\quad \varpi=1-2d,\quad \Lambda_*=3d-1+\max\Bigl(\frac\varpi3,\,\varpi-\frac19\Bigr);
\]
their comparisons with $B$ (via $B\ge B_0$) are \cref{lem:up-checks}\textup{(d)}.

\begin{lemma}[Full-fibre reflection]\label{lem:up-fullfibre}
Let $Q$ be a finite abelian group, $\bar\nu\in Q$, and $B\ge B_0(d)$ with $B\ge d\,\delta_Q(\bar\nu)$. Let $P\subseteq[0,\infty)\times Q$ be a closed additive monoid containing $(0,0)$ with $b_*:=\mu_Q(P[d])>2B$, and let $2B<b\le b_*$. Then $3b>d$, and if two \textup{(}resp.\ three\textup{)} Borel subsets of $P[d]$ of positive measure have a sumset whose reflection about $(1,\bar\nu)$ misses $P$, then their measures add up to at most $\Pi(b):=\max(\Lambda_2-b,\Lambda_2+d-3b)$ \textup{(}resp.\ $\Delta(b):=\max(\Lambda_3-b,\Lambda_3+d-3b)$\textup{)}; moreover $\Pi(b)<2B$.
\end{lemma}

\begin{proof}
We have $3b>6B>d$ by \cref{lem:up-checks}\textup{(d)}. Let $K'$ be the subgroup generated by the labels of $P[d]$ and $i=[Q:K']$. If $\bar\nu\notin K'$, then $b_*\le d/i\le d\,\delta_Q(\bar\nu)\le B$; so $\bar\nu\in K'$. Let $P'=P\cap([0,\infty)\times K')$; measures in $K'$ are $i$ times those in $Q$. As $ib_*\le d<3ib_*$, the second assertion of \cref{lem:deficit-bound} for $K'$, with both compact sets $P[d]$ (it contains $(0,0)$, and its labels generate $K'$) and the Borel set $P'$, gives $1-\mu_{K'}(P'[1])\le\Phi_{ib_*}(d-ib_*)=\max(d-ib_*,2d-3ib_*)\le\max(d-ib,2d-3ib)$. For $T_1,T_2$ the two sets of the statement and nonempty compact $C_k\subseteq T_k$, $(1,\bar\nu)-(C_1+C_2)\subseteq[1-2d,1]\times K'$ misses $P$. If $(s,g)$ in it has minimal time, $P'[s]$ and $(s,g)-P'[s]$ are disjoint, so $P'$ has deficit $\ge s/2\ge(1-2d)/2$ on $[0,s]$; on $[s,1]$ it misses $(1,\bar\nu)-(C_1+C_2)$, of measure $\ge\mu_{K'}(C_1)+\mu_{K'}(C_2)$ (\cref{lem:real-line-sumset}). Exhausting $T_k$ by such $C_k$ and dividing by $i$, $\mu_Q(T_1)+\mu_Q(T_2)\le\max(\Lambda_2/i-b,\ (\Lambda_2+d)/i-3b)\le\Pi(b)$, as $\Lambda_2>0$. For three sets, the part of $C_1+C_2+C_3\subseteq[0,3d]\times K'$ above time $1$ has measure $\le3d-1$, and the rest reflects into $([0,1]\times K')\setminus P'$; this gives $\Delta(b)$ likewise, as $\Lambda_3>0$. Finally $\Pi(b)<\max(\Lambda_2-2B,\Lambda_2+d-6B)\le2B$ by \cref{lem:up-checks}\textup{(d)}.
\end{proof}

\begin{lemma}[Quotients of order prime to $3$]\label{lem:up-coprime3}
Let $G'$ be a finite abelian group with $3\nmid|G'|$, let $\nu'\in2G'$, and let $B$ be a valid budget for $(G',\nu',d)$. Then $R^+_{G'}(\nu';d)\le B$.
\end{lemma}

\begin{proof}
Induct on $|G'|$. If $|G'|=1$, \cref{thm:scalar-relative} gives $R^+\le S(d)\le B$. If $\gcd(|G'|,6)=1<|G'|$, apply \cref{prop:upper-large-prime} to a subgroup of prime order $p\ge5$: $C\le B$ by validity, and $R^+$ of the quotient is $\le B$ by induction ($B$ is valid for it, and the image of $\nu'$ lies in twice the quotient).

Let $2\mid|G'|$, let $\pi:G'\to H$ be the quotient by a subgroup of order $2$, and $\eta=\pi(\nu')\in2H$; by induction $R^+_H(\eta;d)\le B$. Let a source $M$ with safe set $J$, $\mu(J[d])>0$, have score $>B$. In the notation of \cref{lem:complementary-transfer} ($m=1$, unnormalized) write $P=X_0$ and $J_0=Y_0$; then $V_0>0$, $L_0+L_1+V_0+V_1>4B$, $L_0>2B$ and $V_1=0$ (\cref{lem:complementary-transfer}\textup{(iii)}); $P$ is a closed additive monoid containing $(0,0)$, and $B\ge d\,\delta_H(\eta)$. If $L_1>0$, points of $X_1+J_0$ have both lifts in $M+J\subseteq J$, so lie in $Y_1$, whose reflection about $(1,\eta)$ misses $P$ (else $(1,\nu')\in J+M\subseteq J$); \cref{lem:up-fullfibre} ($b=b_*=L_0$) gives $L_1+V_0\le\Pi(L_0)$, so $L_0+L_1+V_0\le\max(\Lambda_2,\Lambda_2+d-4B)\le4B$ (\cref{lem:up-checks}\textup{(d)}), a contradiction. So $L_1=0$ and $L_0+V_0>4B$. Write $\nu'=2\xi$ and $\theta=\pi(\xi)$. Then $(1/2,\theta)\notin P+J_0$: otherwise some $z_1\in M$, $z_2\in J$ have $z_1+z_2=(1/2,\xi+\varepsilon)$ with $2\varepsilon=0$, and $(1,\nu')=2(z_1+z_2)=z_2+(z_2+2z_1)\in J+M\subseteq J$. If $B\ge d/4$, then $L_0>d/2$, so $[d,\infty)\times H\subseteq P$ by \cref{lem:half-density-ray}; hence $(1/2,\theta)-J_0[d]$, which misses $P$, lies in $([0,d)\times H)\setminus P$, and $L_0+V_0\le d\le4B$, a contradiction.

Let $B<d/4$. Then $d<1/2$ (as $S(1/2)=1/6>1/8$), so $s:=1/2-d\in(0,1/6]$. Also $\nu'\in4G'$: otherwise $\nu'$ has nonzero image in some cyclic factor (of order $2$ or $4$) of $G'/4G'$, and the kernel of the projection to it has index $2$ or $4$ and avoids $\nu'$, so $B\ge d/4$. So take $\xi\in2G'$, and $\theta\in2H=6H$ (as $3\nmid|H|$). We claim $\mu_H(P[s])+\mu_H(J_0[s])\le s/2$. If $\mu_H(J_0[s])=0$, pick $(t,g)\in J_0[d]$; then $(1/2-t,\theta-g)\notin P$ has time $\ge s$, so $\mu_H(P[s])\le s/2$ by \cref{lem:half-density-ray} (cutoff $s$). Let $\mu_H(J_0[s])>0$. The map $(t,\zeta)\mapsto(2t,\zeta)$ sends $P$ to a source $P'$ over $H$, and $J_0$ into $P'$ and into the safe set $J_\theta(P')$ for the target $(1,\theta)$, as $(1/2,\theta)\notin J_0+P$. As doubling time doubles measures, $\mu_H(J_\theta(P')[2s])>0$, and the score of $P'$ at cutoff $2s\le1/3$ is at least $\mu_H(P[s])+\mu_H(J_0[s])$. Subgroups of index $2$ contain $2H\ni\theta$, and $3\nmid|H|$, so subgroups omitting $\theta$ have index $\ge4$; as $3\cdot2s\le1$, \cref{prop:relative-divisor} and the last assertion of \cref{prop:divisor-bound} ($h=3$) give
\[
  \mu_H(P[s])+\mu_H(J_0[s])\le R_H^+(\theta;2s)\le\max\{h_*(2s),\,2s\,\delta_H(\theta)\}\le\frac{2s}4=\frac s2.
\]
On $[s,d]$, symmetric about $1/4$, the disjoint sets $P$ and $(1/2,\theta)-J_0$ contribute at most $d-s$. Thus $L_0+V_0\le s/2+d-s=3d/2-1/4\le4B$ (\cref{lem:up-checks}\textup{(d)}), a contradiction.
\end{proof}

\begin{lemma}[Order-$3$ kernels]\label{lem:up-order3}
Let $Q$, $\bar\nu$, $B$, $P$, $b_*$ be as in \cref{lem:up-fullfibre}. Let $E_0\supseteq E_1\supseteq E_2$ and $Y_0\supseteq Y_1\supseteq Y_2$ be Borel subsets of $P$ with $Y_j\subseteq E_j$, with masses $\mu_Q(\cdot[d])$ equal to $(e_0,e_1,e_2)$ and $(y_0,y_1,y_2)$, and $y_0>0$. Assume:
\begin{enumerate}[label=\textup{(\alph*)}]
\item for $i+j\ge2$, the reflection of $E_i[d]+Y_j[d]$ about $(1,\bar\nu)$ misses $P$, and so does that of $E_1[d]+E_1[d]+Y_0[d]$;
\item $(\frac13,\bar\xi)\notin E_0+Y_0$ for some $\bar\xi\in Q$.
\end{enumerate}
If $\Theta:=e_0+e_1+e_2+y_0+y_1+y_2>6B$, then $e_0>2B$, $y_2=0$, $e_0>d/2$, $e_2=0$, $\Theta\le3d-\frac23$, $e_0+y_0\le\Lambda_s$, $e_0+y_0+2e_1\le\Lambda_3$, and $e_0+e_1+y_1\le\Lambda_2$ if $y_1>0$.
\end{lemma}

\begin{proof}
By (b), $E_0[1/3]$ and $(1/3,\bar\xi)-Y_0[1/3]$ are disjoint, so $e_0+y_0\le1/3+2(d-1/3)=\Lambda_s$. Of the complementary pairs $(e_0,y_2)$, $(e_1,y_1)$, $(e_2,y_0)$, one with both terms positive has sum $\le\Pi(b_*)<2B$ (by (a) and \cref{lem:up-fullfibre}), and one with a single positive term has sum $\le e_0$, the largest mass; some pair exceeds $2B$, so $e_0>2B$ and $y_2=0$. By \cref{lem:up-fullfibre} and (a), $e_1+y_1\le\Pi(e_0)$ if $y_1>0$, $y_0+e_2\le\Pi(e_0)$ if $e_2>0$, and $y_0+2e_1\le\Delta(e_0)$ if $e_1>0$. Suppose $e_0\le d/2$; then $\Pi(e_0)=\Lambda_2+d-3e_0$ and $\Delta(e_0)=\Lambda_3+d-3e_0$. If $e_2+y_1>0$, one of $(e_2,y_0)$, $(e_1,y_1)$ has both terms positive ($e_1\ge y_1$), so $\Theta\le2e_0+\Pi(e_0)=\Lambda_2+d-e_0<\Lambda_2+d-2B\le6B$. If $e_2=y_1=e_1=0$, then $\Theta=e_0+y_0\le2e_0\le d<6B$. If $e_2=y_1=0<e_1$, then $2\Theta\le3e_0+y_0+2e_1\le3e_0+\Delta(e_0)=5d-1\le12B$ (as $y_0\le e_0$). Each contradicts $\Theta>6B$ (\cref{lem:up-checks}\textup{(d)}); so $e_0>d/2$, $\Pi(e_0)=\Lambda_2-e_0$, $\Delta(e_0)=\Lambda_3-e_0$, and $e_0+y_0+2e_1\le\Lambda_3$ (if $e_1=0$, use $e_0+y_0\le\Lambda_s\le\Lambda_3$), and $e_0+e_1+y_1\le\Lambda_2$ if $y_1>0$. Suppose $e_2>0$; then $e_0+y_0+e_2\le\Lambda_2$, and $e_1+y_1\le\Lambda_3/3$: if $y_1=0$, $3e_1\le e_0+2e_1\le\Lambda_3$; if $y_1>0$, $e_1+y_1\le\Lambda_2-e_0<\Lambda_2-d/2=(3d-1)/2\le(4d-1)/3$. Then $\Theta\le\Lambda_2+\Lambda_3/3\le6B$, which is absurd; so $e_2=0$. Finally $2y_0\le e_0+y_0\le\Lambda_s$; if $y_1>0$, $\Theta=(e_0+e_1+y_1)+y_0\le\Lambda_2+\Lambda_s/2$, and if $y_1=0$, $\Theta=e_0+y_0+e_1\le(e_0+y_0)/2+(e_0+y_0+2e_1)/2\le(\Lambda_s+\Lambda_3)/2$. Both bounds equal $3d-2/3$.
\end{proof}

\begin{proposition}[Relative bound]\label{prop:up-relative6}
If $B$ is a valid budget for $(G,\nu,d)$ and $\nu\in6G$, then $R^+_G(\nu;d)\le B^*:=\max(B,\ d/2-1/9)$.
\end{proposition}

\begin{proof}
The number $B^*$ is a valid budget. Induct on the exponent of $3$ in $|G|$. If $3\nmid|G|$, \cref{lem:up-coprime3} gives $R^+\le B\le B^*$. Otherwise let $\pi:G\to H$ be the quotient by a subgroup of order $3$; $\pi(\nu)\in6H$, so $R^+_H(\pi\nu;d)\le B^*$ by induction. Let a source $M$ with safe set $J$, $\mu(J[d])>0$, have score $>B^*$, and let $X_j,Y_j$ ($j\le2$) be the layers of \cref{lem:complementary-transfer} along $\pi$; then $V_0>0$, $\Theta=\sum_{j\le2}(L_j+V_j)>6B^*$, and $L_0>2B^*$ by \cref{lem:complementary-transfer}\textup{(iii)}. Apply \cref{lem:up-order3} with $B^*$, $Q=H$, $\bar\nu=\pi\nu$, $P=X_0$, $E_j=X_j$ (so $(e_j,y_j)=(L_j,V_j)$). Condition (a) holds: by \cref{lem:complementary-transfer}\textup{(iv)}, $X_i+Y_j\subseteq Y_2$ for $i+j\ge2$ and $X_1+X_1+Y_0\subseteq Y_2$, and points of $Y_2$ have all lifts in $J$, so their reflections miss $X_0$ (else $(1,\nu)\in J+M\subseteq J$). For (b), write $\nu=3\xi$, $\bar\xi=\pi(\xi)$: if $z_1\in M$, $z_2\in J$, $z_1+z_2=(1/3,\xi+\varepsilon)$ with $3\varepsilon=0$, then $(1,\nu)=3(z_1+z_2)\in J+M\subseteq J$. \Cref{lem:up-order3} gives $\Theta\le3d-2/3=6(d/2-1/9)\le6B^*$, a contradiction.
\end{proof}

\begin{lemma}[Middle layer]\label{lem:up-middle}
Let $B$ be a valid budget for $(G,\nu,d)$ with $\nu\in6G$, and suppose $V_{G/K}(\nu+K;d)\le B$ for every nontrivial subgroup $K\le G$. Then $V_G(\nu;d)\le B$.
\end{lemma}

\begin{proof}
Let an admissible family $\Omega$ have $\mu_G(\Omega[d])>B$. Let $S_3$ be the Sylow $3$-subgroup of $G$, $|S_3|=3^k$. If $k=0$, \cref{lem:up-coprime3} and \eqref{eq:arch-V-le-R} give $\mu_G(\Omega[d])\le B$; so $k\ge1$. Take a chain $0=K_0<\dots<K_k=S_3$ with $[K_j:K_{j-1}]=3$, and let $b_j$ be the mass at cutoff $d$ of the image of $\Omega$ in $G/K_j$. As $\Omega$ is a source with $J_\nu(\Omega)=\Omega$ and $R^+_{G/S_3}\le B$ (\cref{lem:up-coprime3}), \cref{lem:complementary-transfer}\textup{(iii)} along $G\to G/S_3$ gives $b_k>2B$. As $b_0\le\max(h_*(d),d\,\delta_G(\nu))\le\max(d/3,B)\le2B$ (\cref{prop:divisor-bound}, \cref{lem:up-checks}\textup{(d)}), the least $j_0$ with $b_{j_0}>2B$ is $\ge1$. Put $H=G/K_{j_0-1}$, $Q=G/K_{j_0}$, $n=|K_{j_0-1}|$, projections $\sigma:G\to H$, $\pi:H\to Q$, $P=\pi\sigma(\Omega)$ and $b_*=b_{j_0}>2B$. Then $P$ is a closed additive monoid containing $(0,0)$, and $B\ge d\,\delta_Q(\pi\sigma\nu)$.

\emph{Grouping.} We treat $K_{j_0-1}$ at once, grouping lift counts in triples. If $n=1$, put $E=X=Y=\Omega$. If $n=3n'$, let $N_j\subseteq[0,\infty)\times H$ ($1\le j\le n$) be the closed additive set of points with $\ge j$ lifts in $\Omega$, and for $1\le i\le n'$ put $(E^{(i)},X^{(i)},Y^{(i)})=(N_i,N_{2n'+1-i},N_{3n'+1-i})$, so $Y\subseteq X\subseteq E$. Then every point of $E+Y$ has all $n$ lifts in $\Omega$; $X+X\subseteq Y$; and every sum of three points of $X$ has all $n$ lifts in $\Omega$. The first is pigeonhole, as $i+(3n'+1-i)>n$. For the others, let $T_1,T_2,T_3\subseteq\ker\sigma$ be fibres of points of $X$, of sizes $\ge2n'+1-i\ge n'+1$. If $T_1+T_2\ne\ker\sigma$, its stabilizer is a proper subgroup of the $3$-group $\ker\sigma$ of order $3n'$, so has order $s\mid n'$, and $|T_2+\Stab|\ge n'+s$ (a multiple of $s$ exceeding $n'$); \cref{lem:kneser}(b) gives $|T_1+T_2|\ge(2n'+1-i)+(n'+s)-s=3n'+1-i$. Similarly, if $T_1+T_2+T_3\ne\ker\sigma$, with stabilizer of order $s\mid n'$, then $|T_1+T_2+T_3|\ge3(n'+s)-2s>n$, which is absurd. Let $e^{(i)},f^{(i)},y^{(i)}$ be the masses of $E^{(i)},X^{(i)},Y^{(i)}$ at cutoff $d$. The triples partition $N_1,\dots,N_n$, so $(1/n')\sum_i(e^{(i)}+f^{(i)}+y^{(i)})=3\mu_G(\Omega[d])>3B$. Moreover $e^{(i)}\le\mu_H(N_1[d])=b_{j_0-1}\le2B$, and $f^{(i)}\le B$: once the null set of times $0$ and $d$ is removed from $X^{(i)}[d]$, a finite sum equal to $(1,\sigma\nu)$ has at least three terms, hence all lifts in $\Omega$, giving $(1,\nu)\in\Omega$; so \cref{lem:borel-approx} and the hypothesis for the proper quotient $H$ give $f^{(i)}\le V_H(\sigma\nu;d)\le B$. Choose $i$ with $e+f+y>3B$ (dropping the index); then $e+y>2B$ and $y>0$. For $n=1$ these three inequalities hold as $e=f=y=\mu_G(\Omega[d])>B$, and the three fibre properties are trivial; nothing else is used below.

\emph{Layers along $\pi$.} Let $E_j,X_j,Y_j\subseteq[0,\infty)\times Q$ ($j\le2$) be the points with $\ge j+1$ lifts along $\pi$ in $E,X,Y$, with masses $(e_0,e_1,e_2)$, $(f_0,f_1,f_2)$, $(y_0,y_1,y_2)$ at cutoff $d$. By Cauchy--Davenport on $\ker\pi\cong\Z/3$, if points of these layers have $\pi$-indices adding up to $\ge2$, every lift of their sum is a sum of lifts in the corresponding sets in $H$. If the terms include one from $E$ and one from $Y$, or one from $E$ and two from $X$ (as $X+X\subseteq Y$), every such lift has all $n$ lifts in $\Omega$; so the sum has all $3n$ lifts along $\pi\sigma$ in $\Omega$, and its reflection about $(1,\pi\sigma\nu)$ misses $P$ (else $(1,\nu)\in\Omega+\Omega$). Write $\nu=3\xi$ with $\xi\in2G$, and $\bar\xi=\pi\sigma\xi\in2Q$. Then $(1/3,\bar\xi)\notin(E_0+Y_0)\cup X_0$: otherwise some $q=(1/3,\sigma\xi+\varepsilon)$, $\varepsilon\in\ker\pi$, lies in $E+Y$ (resp.\ $3q\in X+X+X$), so all lifts of $q$ (resp.\ $3q$) lie in $\Omega$; as $3\varepsilon=0$, $3q=(1,\sigma\nu)$, and sums of three lifts of $q$ cover all lifts of $3q$; either way $(1,\nu)\in\Omega$. So \cref{lem:up-order3} applies to $E_j,Y_j$ with $\Theta=3(e+y)>6B$; as $f_2\le e_2=0$, $\Theta+f_0+f_1=3(e+f+y)>9B$.

\emph{Prefix inequalities.} As $X_0$ is additive and avoids $(1/3,\bar\xi)$, $f_0\le1/6+(d-1/3)=\Lambda_s/2$. Let $\beta=\mu_Q(X_0[\varpi])$; then $\beta\le\max(\varpi/3,\varpi-1/9)$. Indeed, if $\varpi=0$ ($d=1/2$), then $\beta=0$, a single time slice being null. If $\varpi>0$: with time tripled, $X_0$ avoids $(1,\bar\xi)$; as $\bar\xi\in2Q$, no subgroup of index $2$ avoids $\bar\xi$, so $\delta_Q(\bar\xi)\le1/3$, and \cref{lem:borel-approx,prop:divisor-bound} at cutoff $3\min(\varpi,1/6)\le1/2$ give $\mu_Q(X_0[\min(\varpi,1/6)])\le\min(\varpi,1/6)/3$; bound the rest of $[0,\varpi]$ by its length. So $3d-1+\beta\le\Lambda_*$ in all cases (any $\varpi\ge0$ is allowed below). As $e_0>d/2$, \cref{lem:half-density-ray} for the closed monoid $E_0\cup\{(0,0)\}$ gives $[d,\infty)\times Q\subseteq E_0\subseteq P$. If $f_1>0$: every point of $X_1+X_1$ has all three lifts along $\pi$ in $X+X\subseteq Y$, so its reflection about $(1,\pi\sigma\nu)$ misses $E_0$ (a lift in $E$ of the reflected point and the complementary lift in $Y$ would sum to $(1,\sigma\nu)\in E+Y$, giving $(1,\nu)\in\Omega$). Hence $X_1[d]+X_1[d]$ reflects into $([\varpi,d)\times Q)\setminus X_0$ (as $X_0\subseteq E_0$), of measure $(3d-1)-(f_0-\beta)$, and \cref{lem:real-line-sumset} gives $2f_1\le3d-1-f_0+\beta$. If moreover $\beta>0$, then $X_0[\varpi]+X_1[d]+E_1[d]$ ($e_1\ge f_1>0$) has times $\le\varpi+2d=1$ and reflects into $([0,d)\times Q)\setminus P$ (times $<d$, as $[d,\infty)\times Q\subseteq P$), of measure $d-b_*\le d-e_0$, so $\beta+f_1+e_1\le d-e_0$. If $y_1>0$ (so $f_1\ge y_1>0$, as $Y\subseteq X$), $E_1[d]+Y_1[d]$ reflects into $([\varpi,d)\times Q)\setminus X_0$, so $e_1+y_1\le3d-1-f_0+\beta$. In sum: $f_0+2f_1\le3d-1+\beta\le\Lambda_*$ if $f_1>0$; $e_0+\beta+f_1+e_1\le d$ if $f_1\beta>0$; $f_0+e_1+y_1\le\Lambda_*$ if $y_1>0$.

\emph{Conclusion.} If $y_1>0$, then $f_0\ge y_0=\Theta-(e_0+e_1+y_1)>6B-\Lambda_2$, so $2f_1\le\Lambda_*-f_0<\Lambda_*-6B+\Lambda_2$ and $\Theta+f_0+f_1=(e_0+y_0)+(f_0+e_1+y_1)+f_1<\Lambda_s+\Lambda_*+(\Lambda_*-6B+\Lambda_2)/2\le9B$. If $y_1=0$ and $f_1\beta=0$, then $f_0+f_1\le\Lambda_s/2$ if $f_1=0$, and $f_0+f_1\le(\Lambda_s/2+3d-1)/2$ (average of $f_0\le\Lambda_s/2$ and $f_0+2f_1\le3d-1$) if $\beta=0<f_1$; with $\Theta\le3d-2/3$ this gives $\Theta+f_0+f_1\le9B$. If $y_1=0$ and $f_1\beta>0$, adding $f_0+2f_1-\beta\le3d-1$, $e_0+\beta+f_1+e_1\le d$, $e_0+y_0\le\Lambda_s$, $e_0+y_0+2e_1\le\Lambda_3$ and $y_0+2f_0\le3f_0\le3\Lambda_s/2$ gives $3(\Theta+f_0+f_1)\le13d-17/6\le27B$. Each contradicts $\Theta+f_0+f_1>9B$ (\cref{lem:up-checks}\textup{(d)}).
\end{proof}

\begin{proof}[Proof of \cref{thm:upper-window}]
The second assertion is \cref{prop:up-relative6}. For the first, let $(G,\nu,B)$ be a counterexample with $|G|$ minimal; as $B$ is valid for every quotient, $V_{G/K}(\nu+K;d)\le B$ for every nontrivial $K\le G$. If $\nu\notin pG$ for some $p\in\{2,3\}$, then by \cref{lem:abelian-elementary}\textup{(ii)} the kernel of some cyclic quotient of order $p$ avoids $\nu$, so $d\,\delta_G(\nu)\ge d/3\ge h_*(d)$ (\cref{prop:divisor-bound}, $2d\le1$), and \eqref{eq:divisor-bound} gives $V_G(\nu;d)\le d\,\delta_G(\nu)\le B$. Hence $\nu\in2G\cap3G=6G$ (if $x=2y\in3G$, then $y=2x-3y\in3G$), and \cref{lem:up-middle} gives $V_G(\nu;d)\le B$, a contradiction.
\end{proof}

\begin{corollary}\label{cor:up-relative}
Let $H$ be a finite abelian group, $\theta\in6H$ and $1/3\le v\le1/2$. Then $R^+_H(\theta;v)\le D(v):=\max\{\frac v4,\,v-\frac13,\,\max_{p\in\mathcal P_H(\theta)}P_p(v)\}$.
\end{corollary}

\begin{proof}
The number $B=D(v)$ is a valid budget for $(H,\theta,v)$: as $\theta\in6H$, subgroups of index $2$ or $3$ contain $\theta$, so $v\,\delta_H(\theta)\le v/4$; the terms $P_p(v)$ ($p\ge5$) are included; and $S(v)\le\max(v/4,v-1/3)$ (\cref{lem:up-checks}\textup{(e)}). \Cref{thm:upper-window} gives $R^+_H(\theta;v)\le\max(D(v),v/2-1/9)=D(v)$, as $v/2-1/9\le v/4$ for $v\le4/9$ and $v/2-1/9\le v-1/3$ for $v\ge4/9$.
\end{proof}

\section{Small cutoffs: the induction and kernels of order two and three}\label{sec:small}

We prove \cref{thm:small-cutoff} by strong induction on $|G|$, projecting a counterexample along a kernel of order the least prime factor $p$ of $|G|$; this reduces everything to a bound on the total score $\Theta$ of the counting layers. Here we treat $p\in\{2,3\}$ and the case where only the bottom layer is positive; \cref{sec:large,sec:five-seven}, in the notation of \cref{sec:small-setup}, treat $p\ge11$ and $p\in\{5,7\}$.

\subsection{The inductive set-up}\label{sec:small-setup}

We prove by induction on $|G|$: \emph{$R_G^+(\nu;d)\le B_G(\nu;d)$ for every $\nu\in G$ and every $0<d<1/3$.} For trivial $G$, $B_G(0;d)=S(d)$ as $\delta_G(0)=0$ and $\mathcal P_G(0)=\varnothing$, and the claim is \cref{thm:scalar-relative}. Let $|G|>1$ and assume it for smaller groups. For a source $N$ on $H$, $q>0$ and $\theta\in H$ put $J_{(q,\theta)}(N)=\{w\in N:(q,\theta)-w\notin N\}$; so $J_\nu(M)=J_{(1,\nu)}(M)$ and $J_{(q,\theta)}(N)+N\subseteq J_{(q,\theta)}(N)$ as $N+N\subseteq N$.

\begin{lemma}[Rescaling]\label{lem:sm-scaling}
Let $N$ be a source on $H$, $q>0$, $0<c<q$, and $J'=J_{(q,\theta)}(N)$ with $\mu_H(J'[c])>0$. The map $(t,h)\mapsto(t/q,h)$ sends $N$ to a source whose safe set with respect to $(1,\theta)$ is the image of $J'$, and multiplies $\mu_H$ by $1/q$. If the labels of $N[c]$ generate $K\le H$, then $\mu_H(N[c])+\mu_H(J'[c])$ is at most $2c/[H:K]$ when $\theta\notin K$ and at most $2q\,h_*(c/q)/[H:K]$ when $\theta\in K$. If moreover $c\le q/2$, then $\mu_H(N[c])+\mu_H(J'[c])\le 2q\,R_H^+(\theta;c/q)$.
\end{lemma}

\begin{proof}
For $w=(t,h)$ write $w'=(t/q,h)$, and let $N'=\{w':w\in N\}$. The map $w\mapsto w'$ is a homeomorphism of $[0,\infty)\times H$ that respects addition and fixes $(0,0)$, so $N'$ is a source. As $(1,\theta)-w'=((q,\theta)-w)'$, a point $w'\in N'$ satisfies $(1,\theta)-w'\notin N'$ if and only if $(q,\theta)-w\notin N$; so $J_{(1,\theta)}(N')$ is the image of $J'$. Scaling time by $1/q$ multiplies $\mu_H$ by $1/q$, and the images of $N[c]$, $J'[c]$ are $N'[c/q]$, $J_{(1,\theta)}(N')[c/q]$. Hence $\mu_H(J_{(1,\theta)}(N')[c/q])=\mu_H(J'[c])/q>0$, the labels of $N'[c/q]$ are those of $N[c]$, and the score of $N'$ at cutoff $c/q$ with target $\theta$ is $(\mu_H(N[c])+\mu_H(J'[c]))/(2q)$. As $0<c/q<1$, \cref{prop:relative-divisor} bounds this score by $(c/q)/[H:K]$ if $\theta\notin K$ and by $h_*(c/q)/[H:K]$ if $\theta\in K$; multiplying by $2q$ gives the first claim. If $c\le q/2$, then $0<c/q\le1/2$, and the score is at most $R_H^+(\theta;c/q)$ by the definition of $R_H^+$; multiplying by $2q$ gives the second claim.
\end{proof}

\begin{lemma}[The budget pulls back]\label{lem:sm-pullback}
Let $\pi:G\to H$ be surjective and $\eta=\pi(\nu)$. Then $\delta_H(\eta)\le\delta_G(\nu)$, $\mathcal P_H(\eta)\subseteq\mathcal P_G(\nu)$, and $B_H(\eta;d)\le B_G(\nu;d)$ for all $d$.
\end{lemma}

\begin{proof}
If $H'\le H$ omits $\eta$, then $\pi^{-1}(H')$ omits $\nu$, with the same index. If a prime $\ell\mid|H|$ has $\eta\notin\ell H$, then $\ell\mid|G|$ and $\nu\notin\ell G$ as $\pi(\ell G)=\ell H$. Hence $B_H(\eta;d)\le B_G(\nu;d)$ termwise.
\end{proof}

Fix $\nu\in G$ and $0<d<1/3$, and put $B=B_G(\nu;d)$, $r=1/d>3$, $n=\lfloor r\rfloor\ge3$ and $W=2B/d=2rB$. Since $B\ge S(d)$, \cref{lem:S-lower-bounds}(a), and (c) when $3\le r\le4$, give
\begin{equation}\label{eq:sm-W-lower}
  W\ge 2\max\Bigl(1-\frac r{n+1},\frac r{(n+1)(n+2)}\Bigr)\ge\frac2{n+3},\qquad
  W\ge\max\Bigl(2-\frac r2,\frac{28-r}{69},\frac{28}{79}\Bigr)\ (3\le r\le4).
\end{equation}
Suppose, for a contradiction, that a source $M$ on $G$ with $J=J_\nu(M)$, $\mu_G(J[d])>0$ has score exceeding $B$. Let $p$ be the least prime factor of $|G|$, $\pi:G\to H$ the quotient by a subgroup of order $p$, $\eta=\pi(\nu)$, $m=p-1$, and $X_i,Y_i$ ($0\le i\le m$) the layers of \cref{lem:complementary-transfer} for $M$. We \emph{normalize} by $(t,h)\mapsto(rt,h)$, keeping the names $X_i,Y_i$: this multiplies $\mu_H$ by $r$, the target becomes $(r,\eta)$ ($(r,\nu)$ upstairs), the cutoff $1$, and \cref{lem:complementary-transfer}(iv) holds with $(r,\eta)\notin Y_m$. Put $L_i=\mu_H(X_i[1])$, $V_i=\mu_H(Y_i[1])$ and
\[
  x=L_0,\quad y=V_0,\quad \Theta=\sum_{i=0}^m(L_i+V_i),\quad I=\max\{i:L_i>0\},\quad I'=\max\{j:V_j>0\}.
\]

\begin{lemma}[Standing situation]\label{lem:sm-setup}
In this situation:
\begin{enumerate}[label=\textup{(\roman*)}]
\item $W<2/(n+1)\le1/2$, $\delta_G(\nu)\le W/2$, and $\nu\in 6G$;
\item the labels of $M[d]$ generate $G$, and the labels of $X_0[1]$ generate $H$;
\item $R_H^+(\eta;d)\le B$; consequently $x>W$, $y>0$, $V_m=0$, $\Theta>pW$, and $0\le I'\le I$;
\item the deficit of $X_0$ up to time $r$ satisfies
\begin{equation}\label{eq:sm-deficit}
  r-\mu_H(X_0[r])\le H_x:=\Phi_x(1-x)=\textstyle\sum_{j\ge1}(1-jx)_+ .
\end{equation}
\end{enumerate}
\end{lemma}

\begin{proof}
(i) By \cref{prop:relative-divisor} the score is at most $\max\{h_*(d),d\delta_G(\nu)\}$ and exceeds $B\ge d\delta_G(\nu)$, so it is at most $h_*(d)\le d/(n+1)$ (\cref{prop:divisor-bound}, as $nd\le1$). So $W<2/(n+1)$ and $\delta_G(\nu)\le B/d=W/2$. If $\nu\notin2G$, then $2\in\mathcal P_G(\nu)$ and $B\ge P_2(d)=d/2$, i.e.\ $W\ge1$; if $\nu\notin3G$, likewise $B\ge P_3(d)=d/3$ (as $d<1/2$), $W\ge2/3$; either contradicts $W<1/2$, so $\nu\in2G\cap3G=6G$ (if $x=2y\in3G$, then $y=2x-3y\in3G$ and $x\in6G$).

(ii) If the labels of $M[d]$ generate $K\ne G$, then by \cref{prop:relative-divisor} the score is at most $d/[G:K]\le d\delta_G(\nu)\le B$ if $\nu\notin K$, and at most $h_*(d)/2\le d/(2n+2)\le d/(n+3)\le S(d)\le B$ if $\nu\in K$ (\cref{lem:S-lower-bounds}(a)), a contradiction. The labels of $X_0[1]$ are the images of those of $M[d]$.

(iii) By the induction hypothesis and \cref{lem:sm-pullback}, $R_H^+(\eta;d)\le B_H(\eta;d)\le B$. Before normalization, \cref{lem:complementary-transfer}(iii),(i) give $L_0>2B$, $V_m=0$ and $\Theta>2(m+1)B$, i.e.\ $x>W$ and $\Theta>pW$. As $Y_0$ (before normalization) is the image of $J$ and the fibres of $\mathrm{id}\times\pi$ have $p$ points, $y=r\mu_H(Y_0[d])\ge r\mu_G(J[d])>0$. Finally $V_j\le L_j$ gives $I'\le I$.

(iv) Use the second part of \cref{lem:deficit-bound} with cutoff $1$, $t=r$, both of its compact sets equal to $E=X_0[1]$, and its Borel set equal to $X_0$: $E$ is compact ($X_0$ is closed), contains $(0,0)$, has labels generating $H$ by (ii), and $E+jE\subseteq X_0$ for $j\ge0$.
\end{proof}

For integers $k\ge1$ put $\varphi_k=H_x+(k-r)/2+(k-r)_+/2$.

\begin{lemma}[Achieving lists]\label{lem:sm-L}
If $Z_1,\dots,Z_k$ is achieving, then
\begin{equation}\label{eq:sm-L}
  \textstyle\sum_{l=1}^k\mu_H(Z_l[1])\le\varphi_k .
\end{equation}
\end{lemma}

\begin{proof}
Choose nonempty compact $K_l\subseteq Z_l[1]$ and put $C=K_1+\dots+K_k$; then $\mu_H(C)\ge\sum_l\mu_H(K_l)$ by \cref{lem:real-line-sumset}. The reflection $R=(r,\eta)-C$ misses $X_0$, has measure $\mu_H(C)$, and lies in $[r-c,r]\times H$, where $c\le k$ is the largest time in $C$. If $c>r$, then $R\cap([0,r]\times H)$ has measure at least $\mu_H(C)-(c-r)$, so \eqref{eq:sm-deficit} gives $\mu_H(C)\le H_x+k-r$. If $c\le r$, some $(r-c,g)\notin X_0$ (reflect a point of $C$ at time $c$); as $X_0$ is additive, $X_0[r-c]$ misses its image under the measure-preserving involution $z\mapsto(r-c,g)-z$ of $[0,r-c]\times H$, so $\mu_H(X_0[r-c])\le(r-c)/2$; as $([0,r]\times H)\setminus X_0$ contains $R$ and $([0,r-c]\times H)\setminus X_0$, \eqref{eq:sm-deficit} gives $\mu_H(C)\le H_x-(r-c)/2\le H_x-(r-k)_+/2$. So $\mu_H(C)\le\varphi_k$ in both cases; let $\mu_H(K_l)\uparrow\mu_H(Z_l[1])$.
\end{proof}

\begin{lemma}[Marked pairs]\label{lem:sm-marked}
If $0\le i\le j\le m$, $V_j>0$ and $ni+j\ge m$, then $L_i+V_j\le W$.
\end{lemma}

\begin{proof}
Put $E_0=X_i\cap((0,1)\times H)\supseteq E_1=Y_j\cap((0,1)\times H)$ (as $Y_j\subseteq X_j\subseteq X_i$); the slices at times $0,1$ are null, so $\mu_H(E_0)=L_i$ and $\mu_H(E_1)=V_j>0$. A finite sum of elements of $E_0$ containing some $z\in E_1$ and equal to $(r,\eta)$ would have, all times being $<1$, at least $n$ further terms from $X_i$, hence index sum at least $j+ni\ge m$, so would lie in $Y_m$ by \cref{lem:complementary-transfer}(iv), which is impossible. Undoing the normalization (dividing $\mu_H$ by $r$), \cref{lem:rel-approx} on $(H,\eta)$ and \cref{lem:sm-setup}(iii) give $L_i+V_j\le2rR_H^+(\eta;d)\le2rB=W$.
\end{proof}

\begin{lemma}\label{lem:sm-HW}
If $W<x<1/2$, then
$H_x+2x\le 3W+(r-2)/2$ and $H_x+3x\le 6W+(r-3)/2$.
\end{lemma}

\begin{proof}
On $(0,1/2)$, $H_x$ is continuous and piecewise linear with slope $-\sum_{1\le j<1/x}j\le-3$, so $H_x+2x$ and $H_x+3x$ are nonincreasing; as $W<1/2$ (\cref{lem:sm-setup}(i)), it suffices to show $H_W\le W+(r-2)/2$ and $H_W\le 3W+(r-3)/2$.
If $n\ge4$, then $W\ge2/(n+3)$ by \eqref{eq:sm-W-lower}, $r\ge n$, and $H$ is nonincreasing; with $j_0=\lfloor(n+2)/2\rfloor$,
\[
  H_W\le H_{2/(n+3)}=\sum_{j=1}^{j_0}\frac{n+3-2j}{n+3}=\frac{j_0(n+2-j_0)}{n+3}\le\frac{(n+2)^2}{4(n+3)} .
\]
Multiplied by $4(n+3)$, the two inequalities follow from $(n-4)(n+2)\ge0$ and $n^2-4n+2\ge0$, true for $n\ge4$.
If $n=3$, then $W\ge28/79>1/3$ by \eqref{eq:sm-W-lower}, so $H_W=2-3W$, and the two inequalities become $8W\ge6-r$ and $12W\ge7-r$, which hold by \eqref{eq:sm-W-lower} and \cref{lem:sm-checks}\,(C1).
\end{proof}

\subsection{Short reflection and the bottom layer}\label{sec:small-short}

\begin{lemma}[Short reflection]\label{lem:sm-short-reflection}
Suppose $\nu=p\xi$ with $\xi\in G$, let $\theta=\pi(\xi)$ and $q=r/p$. Then $(q,\theta)\notin X_0+Y_0$, i.e.\ $Y_0\subseteq J_{(q,\theta)}(X_0)$. Consequently $x+y\le2-q$ if $q\le1$, and $x+y\le1$ if $q\ge1$.
\end{lemma}

\begin{proof}
The first assertion and the case $q\le1$ are \cref{lem:pre-short} (the layers are those of \cref{sec:prefixes}, see after \textup{(P5)}). Let $q\ge1$. If $x\le1/2$, then $x+y\le2x\le1$. If $x>1/2$, \cref{lem:half-density-ray} (cutoff $1$) gives $[2-2x,\infty)\times H\subseteq X_0$; for $w\in Y_0[1]$ the point $(q,\theta)-w\notin X_0$ has time in $[0,q]$, hence less than $2-2x<1$. Thus $(q,\theta)-Y_0[1]\subseteq([0,1]\times H)\setminus X_0$ and $y\le1-x$.
\end{proof}

\begin{lemma}[Bottom layer only]\label{lem:sm-bottom}
If $p\ge3$ and $I=0$, then $\Theta\le pW$.
\end{lemma}

\begin{proof}
As $I=0$, $V_i\le L_i=0$ for $i\ge1$, so $\Theta=x+y\le2$. If $\nu\notin pG$, then $p\in\mathcal P_G(\nu)$, $B\ge P_p(d)\ge d/p$ and $pW\ge2$. Otherwise let $\nu=p\xi$, $\theta=\pi(\xi)$, $q=r/p$, $k=\lfloor q\rfloor+1$ and $\Xi(q)=2(2k-q)/(k(k+1))$. First, $x+y\le\Xi(q)$: if $q\le1$, this is \cref{lem:sm-short-reflection} ($k=1$, $\Xi=2-q$ for $q<1$; $\Xi(1)=1$). If $q>1$, \cref{lem:sm-scaling} applies to $N=X_0$ with $c=1<q$, as the labels of $X_0[1]$ generate $H$ (\cref{lem:sm-setup}(ii)) and $Y_0\subseteq J_{(q,\theta)}(X_0)$; so
\[
  x+y\le 2q\,h_*(1/q)=2\sup_{j\ge1}\psi_j,\qquad \psi_j:=q\,h_j(1/q)=\frac{2j-q}{j(j+1)},
\]
with $h_j$ as in \eqref{eq:divisor-bound}. As $\psi_{j+1}-\psi_j=2(q-j)/(j(j+1)(j+2))$, the sequence $(\psi_j)$ increases while $j\le q$ and decreases after; so the supremum is $\psi_k$, and $x+y\le\Xi(q)$.

It remains to show $\Xi(r/p)\le pW$. For $r\in[n,n+1)$, \eqref{eq:sm-W-lower} gives $pW\ge p\,w(r)$ with $w(r)=2\max(1-r/(n+1),r/((n+1)(n+2)))$. The map $r\mapsto\Xi(r/p)$ is continuous and nonincreasing, with slope $-2/(pk(k+1))$. This slope is at least $-2p/(n+1)$, the slope of $p\,w$ on $[n,r_*]$, where the two lines in $w$ meet at $r_*=n+2/(n+3)$: as $k>q$, the integer $pk$ exceeds $pq=r\ge n$, so $pk\ge n+1$ and $p^2k(k+1)\ge p(n+1)\ge n+1$. So $p\,w(r)-\Xi(r/p)$ is nonincreasing on $[n,r_*]$ and nondecreasing on $[r_*,n+1)$, so it suffices to take $r=r_*$, where $w=2/(n+3)$ and $q=(n+1)(n+2)/((n+3)p)$. Multiplied by $pk(k+1)(n+3)/2$, $2p/(n+3)\ge2(2k-q)/(k(k+1))$ becomes $pk(p-3)+(pk-n-1)(pk-n-2)\ge0$, true as $p\ge3$ and the second term is a product of consecutive integers.
\end{proof}

\subsection{Kernels of order two}\label{sec:small-two}

For $p=2$ we replace $\nu$ by a half; $\ell$ denotes an odd prime, $q=r/2$.

\begin{lemma}\label{lem:sm-half-target}
Suppose $\delta_G(\nu)<1/4$. Then there is $\xi\in6G$ with $2\xi=\nu$ such that, for every surjection $\pi:G\to H$ and $\theta=\pi(\xi)$, we have $\theta\in6H$, $\delta_H(\theta)\le2\delta_G(\nu)$ and $\mathcal P_H(\theta)\subseteq\mathcal P_G(\nu)\setminus\{2,3\}$.
\end{lemma}

\begin{proof}
If $\nu=0$ take $\xi=0$. Otherwise $\{0\}$ omits $\nu$, so $k_0=1/\delta_G(\nu)\ge5$ is the least index of a subgroup omitting $\nu$. Let $T=\lcm(1,\dots,k_0-1)$, so $12\mid T$ and every prime power dividing $T$ is at most $k_0-1$. Then $\nu\in TG$: otherwise, by \cref{lem:abelian-elementary}(ii), $\nu$ has nonzero image in some cyclic quotient $\Z/c\Z$ with $c\mid T$, hence (by CRT) in one of order $\lambda^a\mid T$ for a prime $\lambda$, whose kernel omits $\nu$ with index $\lambda^a<k_0$. For $\nu=Tg$ put $\xi=(T/2)g$; then $2\xi=\nu$ and $\xi\in6G$ ($6\mid T/2$), so $\theta\in6H$.

Let $H'\le H$ omit $\theta$, of index $j$, and $K'=\pi^{-1}(H')$. Then $jG\subseteq K'$ and $\xi\notin K'$. If $j<k_0/2$, then $2j\le k_0-1$, so $2j\mid T$ and $\xi\in jG\subseteq K'$, a contradiction. Thus $j\ge k_0/2$ and $\delta_H(\theta)\le2/k_0=2\delta_G(\nu)$. Finally, let $\ell\in\mathcal P_H(\theta)$. Then $\ell\ge5$ as $\theta\in6H$, $\ell\mid|G|$, and $\nu\notin\ell G$: otherwise the image of $\nu=2\xi$ in the $\ell$-group $G/\ell G$ vanishes, hence so does that of $\xi$ ($\ell$ odd), giving $\theta\in\ell H$.
\end{proof}

\begin{lemma}\label{lem:sm-doubling}
For every integer $m'\ge2$ and real $d\ge0$, $P_{m'}(2d)\le4P_{m'}(d)$ and $S(2d)\le4S(d)$.
\end{lemma}

\begin{proof}
We have $P_{m'}(2d)=(2/m')\sum_{j=0}^{m'-1}(d-j/(2m'-2))_+$, and for $0\le i\le\lfloor(m'-1)/2\rfloor$ the terms with $j\in\{2i,2i+1\}$, $j\le m'-1$ (two terms, or only $j=2i$ when $2i=m'-1$), contribute at most $2(d-i/(m'-1))_+$, as each is at most $(d-i/(m'-1))_+$; so $P_{m'}(2d)\le(4/m')\sum_{i=0}^{m'-1}(d-i/(m'-1))_+=4P_{m'}(d)$. Also $\frac12U_k=\bigcup_j(j/(2k+2),j/(2k))$ equals $U_{2k}\cup U_{2k+1}$ up to the points $j/(2k+1)$, so $\Leb(U_k\cap[0,2d])=2\Leb(\frac12U_k\cap[0,d])\le2\Leb(U_{2k}\cap[0,d])+2\Leb(U_{2k+1}\cap[0,d])\le4S(d)$; take the supremum over $k$.
\end{proof}

\begin{proposition}[Kernels of order two]\label{prop:sm-order-two}
If $p=2$, then $\Theta\le2W$.
\end{proposition}

\begin{proof}
Here $m=1$, $V_1=0$ and $I\le1$. \emph{Case $I=1$.} The list $X_1,Y_0$ is achieving, so $L_1+y\le\varphi_2=H_x-(r-2)/2$ by \eqref{eq:sm-L}, and $\Theta\le x+H_x-(r-2)/2$. If $x\ge1/2$, then $H_x=1-x$ and $\Theta\le2-r/2\le2W$ (trivially for $r\ge4$, by \eqref{eq:sm-W-lower} for $3<r<4$). If $x<1/2$, \cref{lem:sm-HW} gives $x+H_x\le3W-x+(r-2)/2<2W+(r-2)/2$, so $\Theta<2W$.

\emph{Case $I=0$.} Now $\Theta=x+y$. Put $b:=W/2=rB$; then $b<1/4$ by \cref{lem:sm-setup}(i), and we must show $x+y\le4b=2W$. By \cref{lem:sm-setup}(i) also $\delta_G(\nu)\le W/2=b<1/4$; take $\xi$ from \cref{lem:sm-half-target} and $\theta=\pi(\xi)\in6H$, so $Y_0\subseteq J_{(q,\theta)}(X_0)$ by \cref{lem:sm-short-reflection}. For every $\ell\in\mathcal P_H(\theta)\subseteq\mathcal P_G(\nu)$, \cref{lem:Pm-reflect,lem:sm-doubling} give
\begin{equation}\label{eq:sm-prime-pay}
  rP_\ell(1-2d)+r\bigl(2d-\tfrac12\bigr)=rP_\ell(2d)\le4rP_\ell(d)\le4rB=4b .
\end{equation}

\emph{Range $r\ge4$.} Then $c=1\le q/2$, and \cref{lem:sm-scaling} gives $x+y\le rR_H^+(\theta;2d)$. Each term of the budget of $(H,\theta,2d)$ is at most $4B$, by \cref{lem:sm-doubling,lem:sm-half-target}. If $r>6$, then $2d<1/3$ and the induction hypothesis on $H$ gives $R_H^+(\theta;2d)\le B_H(\theta;2d)\le4B$. If $4\le r\le6$, then $2d\in[1/3,1/2]$ and $4B$ satisfies the hypotheses of \cref{thm:upper-window} for $(H,\theta,2d)$; as $\theta\in6H$, it gives $R_H^+(\theta;2d)\le\max(4B,\,d-1/9)$, so $x+y\le\max(4b,\,1-r/9)$. Finally $1-r/9\le2W$, as $2W\ge4/(n+3)$ by \eqref{eq:sm-W-lower}, and $4/7>5/9$, $1/2>4/9$, $4/9>1/3$ for $r\in[4,5)$, $[5,6)$, $\{6\}$.

\emph{Range $3<r<4$.} Put $s=q-1=r/2-1\in(1/2,1)$. The measure-preserving involution $z\mapsto(q,\theta)-z$ of $[s,1]\times H$ maps $Y_0$ off $X_0$, so their total mass there is at most $1-s$. On $[0,s]$: if $\mu_H(Y_0[s])>0$, \cref{lem:sm-scaling} with $c=s\le q/2$, $c/q=1-2d\in(1/3,1/2)$, and \cref{cor:up-relative} give at most $rD(1-2d)$; if $\mu_H(Y_0[s])=0$, reflecting a point of $Y_0[1]$ and \cref{lem:half-density-ray} give $\mu_H(X_0[s])\le s/2=r(1-2d)/4\le rD(1-2d)$. Hence $x+y\le1-s+rD(1-2d)$. By \eqref{eq:sm-prime-pay}, the prime terms give $1-s+rP_\ell(1-2d)=rP_\ell(2d)\le4b$; the other two give
\[
  \max\Bigl\{1-s+\frac{r-2}4,\ 1-s+\frac{2r}3-2\Bigr\}=\max\Bigl\{\frac32-\frac r4,\ \frac r6\Bigr\}\le4b
\]
by \eqref{eq:sm-W-lower} and \cref{lem:sm-checks}\,(C1).
\end{proof}

\subsection{Kernels of order three}\label{sec:small-three}

\begin{proposition}[Kernels of order three]\label{prop:sm-order-three}
If $p=3$, then $\Theta\le3W$.
\end{proposition}

\begin{proof}
Here $m=2$, $V_2=0$, and we may assume $I\ge1$ (if $I=0$, use \cref{lem:sm-bottom}). For a doubly positive pair $(L_i,V_{2-i})$, \eqref{eq:sm-L} gives $L_i+V_{2-i}\le\varphi_2=H_x-(r-2)/2$. If none is, then $L_1>0$ forces $V_1=0$, and $y>0$ forces $L_2=0$; so $I=1$, $I'=0$, and the achieving list $X_1,X_1,Y_0$ gives $2L_1+y\le\varphi_3=H_x-(r-3)/2$.

\emph{Case $x\ge1/2$.} Then $H_x=1-x$ and $\varphi_2=2-x-r/2<0$, so no pair is doubly positive; hence $0<2L_1+y\le\varphi_3=(5-r)/2-x$, so $r<4$, and $\Theta=x+y+L_1\le x+\varphi_3<1<3W$ by \eqref{eq:sm-W-lower}.

\emph{Case $x<1/2$.} Then $W<x<1/2$ and \cref{lem:sm-HW} applies. If some pair is doubly positive, its sum is at most $P:=H_x-(r-2)/2\le3W-2x<x$; every other pair is at most $x$, as one term vanishes and $V_j\le L_j\le x$. So $\Theta=\sum_{i=0}^2(L_i+V_{2-i})\le P+2x\le3W$. Otherwise $I=1$, $I'=0$, and by $y\le x$ and \cref{lem:sm-HW}, $2\Theta=2x+y+(2L_1+y)\le3x+H_x-(r-3)/2\le6W$.
\end{proof}

\subsection{What remains}\label{sec:small-remains}

\begin{lemma}\label{lem:sm-dense-remark}
Let $p\ge5$, $I\ge1$ and $x>1/2$. Then $H_x=1-x$, $I+I'<m$, and $r<p+1$.
\end{lemma}

\begin{proof}
As $2x>1$, $H_x=1-x$, so by \eqref{eq:sm-L} an achieving list of two layers has mass at most $\varphi_2=2-x-r/2<0$ (as $r>3$). So $I+I'<m$, else $X_I,Y_{I'}$ would be achieving with positive mass. Pick $w_1\in X_1$, $w_0\in Y_0$ with times $<1$ (as $L_1,V_0>0$); then $w=mw_1+w_0\in Y_m$ by \cref{lem:complementary-transfer}\textup{(iv)}, with time $<m+1=p$. If $r\ge p+1$, then $(r,\eta)-w$ has time $>1>2-2x$, so it lies in $X_0$ by \cref{lem:half-density-ray}, and $(r,\eta)\in Y_m+X_0\subseteq Y_m$, a contradiction.
\end{proof}

By \cref{lem:sm-bottom,prop:sm-order-two,prop:sm-order-three}, $\Theta\le pW$, contradicting \cref{lem:sm-setup}(iii), if $p\in\{2,3\}$ or $I=0$. \Cref{sec:large,sec:five-seven} prove $\Theta\le pW$ when $I\ge1$ and $p\ge11$, resp.\ $p\in\{5,7\}$ (so $\gcd(|G|,6)=1$); then no such $M$ exists, completing the induction and the proof of \cref{thm:small-cutoff}.

\subsection{Finite checks}\label{sec:small-checks}

\begin{lemma}[Finite checks]\label{lem:sm-checks}
\begin{enumerate}[label=\textup{(C\arabic*)},leftmargin=3em]
\item For $w_3(r)=\max(2-r/2,28/79)$ and $r\in\{3,\,260/79,\,4\}$:
$\max(3/2-r/4,\,r/6)\le2w_3(r)$, $6-r\le8w_3(r)$ and $7-r\le12w_3(r)$. Hence these hold on $[3,4]$, and also with $w_3$ replaced by any $W\ge w_3$.
\item (Consistency check of \cref{lem:sm-bottom}, whose proof is complete without it.) With $w$ as in that proof, $\Xi(r/p)\le p\,w(r)$, and $\frac12pk(k+1)(n+3)(p\,w(r)-\Xi(r/p))=pk(p-3)+(pk-n-1)(pk-n-2)$ at $r=r_*$, for $3\le n\le99$, odd $3\le p\le101$, $r\in\{n,r_*,n+1\}$.
\end{enumerate}
\end{lemma}

\begin{proof}
The values at the listed points are verified in exact rational arithmetic (scripts in the ancillary files). In (C1) the right sides are affine between consecutive listed points and the left sides convex, which gives the claims on $[3,4]$.
\end{proof}

\section{Large prime kernels at small cutoffs}\label{sec:large}

\emph{Standing assumptions.} This section treats $p\ge11$, and \cref{sec:five-seven} treats $p\in\{5,7\}$. In both we are in the situation of \cref{lem:sm-setup} with $p\ge5$ and $I\ge1$ (\cref{lem:sm-bottom}), put $z=1/m$, and show $\Theta\le pW$. By \cref{lem:complementary-transfer,lem:sm-setup}, \textup{(P1)--(P5)} of \cref{sec:pre-setting} hold, so \cref{sec:prefixes} applies with $\beta_i=r-\mu_H(X_i[r])$ and $D=1-x$.

\emph{Two tools.} First, by \eqref{eq:sm-L}, an achieving list (\cref{def:achieving}) of $k$ layers has mass at most $\varphi_k$, which is nondecreasing in $k$; for example, a doubly positive pair has $L_i+V_{m-i}\le\varphi_2$. Second, if $x>1/2$ (the \emph{dense} case), then $H_x=1-x$, $I+I'<m$ and $r<p+1$ by \cref{lem:sm-dense-remark}; so $L_iV_j=0$ whenever $i+j\ge m$, and $P=0$ is a pair bound.

\emph{Roadmap.} For $x>1/2$ the two-prefix estimate of \cref{sec:prefixes} is sharp for the prime staircase (\cref{rem:lg-prime-vertex}). We apply \cref{lem:pre-sums} directly for $r\le6$ (\cref{sec:large-dense-middle}); for $r\ge6$ we use a variant of it, \cref{lem:lg-Dstar}, whose right side we relax to a closed form (\cref{sec:large-dense-long}). For $W<x\le1/2$ we do not use the first-prefix bound \cref{lem:pre-first} (it needs $x\ge1/2$, so it is unavailable for $x<1/2$) and pairs are bounded only by $(\varphi_2)_+$; for $r\le7$ we replace the deficit bound by a chord of $\Phi_x$ (\cref{sec:large-sparse-middle}), and for $n\ge7$ we simply count the positive terms of $\Theta$ against achieving lists (\cref{sec:large-sparse-long}). The symbols $E,t,u,\Lambda_u,Z,\varrho,\hat f,P(x,r)$ below are local to their subsections.

\subsection{Dense layers and moderate targets}\label{sec:large-dense-middle}

\begin{proposition}\label{prop:lg-dense-middle}
If $p\ge11$, $3<r\le6$ and $x>1/2$, then $\Theta\le pW$.
\end{proposition}

\begin{proof}
We apply \cref{lem:pre-sums} with $P=0$, $A^*=r$, $t=0$, $\mathcal{B},\tau,\bar y$ as below and a lower bound for $W$ (\cref{rem:pre-usage}). By \cref{lem:S-lower-bounds}\,(c),(a), $W\ge W_*(r)$, where
\[
 W_*(r)=\begin{cases}
 \max\bigl(2-r/2,\ (28-r)/69\bigr),& 3\le r<4,\\
 \max\bigl(2-2r/5,\ r/15\bigr),& 4\le r\le5,\\
 \max\bigl(2-r/3,\ r/21\bigr),& 5<r\le6.
 \end{cases}
\]
Let $\mathcal R=\{3,220/67,4,30/7,5,21/4,6\}$. We use the lower bound $\widetilde W$ that is continuous, affine between consecutive knots of $\mathcal R$, and equal to $W_*$ at the knots except $\widetilde W(4)=8/23$ (the left limit); its values at the knots are listed in \cref{tab:lg-Wtilde}. At the interior knots $220/67$, $30/7$, $21/4$ of the three pieces the two lines in $W_*$ cross, and at $r=5$ the formulas of the two adjacent pieces agree.
\begin{table}[ht]
\centering
\small
\caption{The lower bound $\widetilde W$ at the knots of $\mathcal R$.}\label{tab:lg-Wtilde}
\begin{tabular}{@{}cccccccc@{}}
\toprule
$r$ & $3$ & $220/67$ & $4$ & $30/7$ & $5$ & $21/4$ & $6$\\
\midrule
$\widetilde W(r)$ & $1/2$ & $24/67$ & $8/23$ & $2/7$ & $1/3$ & $1/4$ & $2/7$\\
\bottomrule
\end{tabular}
\end{table}
Then $\widetilde W\le W_*$: off $[4,30/7]$, $W_*$ is affine on each piece and equals $\widetilde W$; on $[4,30/7]$, $\widetilde W$ joins $(4,8/23)$ to $(30/7,2/7)$, below the line $2-2r/5$ through $(4,2/5)$ and $(30/7,2/7)$. Put $x_p=1-r/(2p)>3/5$ (as $r/(2p)\le3/11$). We take:
\begin{enumerate}[label=\textup{(\roman*)}]
\item $1/2<x\le3/5$: $\mathcal{B}=f$, $\tau=1/3$, $\bar y=x$;
\item $3/5\le x\le1$, $p\ge17$: $\mathcal{B}=f$, $\tau=1$, $\bar y=x$;
\item $3/5\le x\le1$, $p\in\{11,13\}$, $\nu\in pG$: $\mathcal{B}=f$, $\tau=1$, $\bar y=\min(x,2-r/p-x)$, which is $x$ on $[3/5,x_p]$ and $2-r/p-x$ on $[x_p,1]$;
\item $3/5\le x\le1$, $p\in\{11,13\}$, $\nu\notin pG$: $\mathcal{B}=F$, $\tau=1$, $\bar y=x$.
\end{enumerate}
In each case $0=P\le\bar y\le1$ and $V_0\le\bar y$ (in (iii) by \cref{lem:sm-short-reflection}, as $r/p<1$; and $\bar y\ge\min(3/5,1-r/p)>0$).

\emph{Why four cases.} The inequalities \eqref{eq:pre-D} are sharp at $x=\bar y=1$, where $D=0$: with $\mathcal{B}=F$ and $\tau=1$, the first one at $A^*=r$ reads $2U(r)\le(1+z)W$, and $2U(r)=(1+z)\,2P_p(d)/d$ (see case (iv) below); here $2P_p(d)/d$ is $W$ with $B$ replaced by $P_p(d)$, the score of the prime staircase (\cref{rem:lg-prime-vertex}). For $p\ge17$ this costs nothing: as $N=\lfloor r\rfloor\le6$, we have $p>\max(13,2N)$, so \cref{lem:finite-selection} gives $P_p(d)\le S(d)\le B$, i.e.\ $2P_p(d)/d\le W$; hence $\bar y=x$ and the smooth bound $\mathcal{B}=f$ suffice (case (ii)). For $p\in\{11,13\}$ that lemma does not apply; if $\nu\notin pG$ we use the true budget, $W\ge2P_p(d)/d$ as $p\in\mathcal P_G(\nu)$, together with the exact sums $\mathcal{B}=F$ (case (iv)), and if $\nu\in pG$ we lower $\bar y$ by short reflection (case (iii)). Near $x=1/2$ a weight $\tau<1$ is needed: with $\mathcal{B}=f$ and $\tau=1$, at the vertex $x=\bar y=1/2$, $z=0$ the first inequality reads $5/(4r)\le\widetilde W(r)$, which fails at $r=220/67$ ($67/176>24/67$); the weight $\tau=1/3$ passes the checks (case (i)).

\emph{Cases \textup{(i)--(iii)}.} By \cref{lem:pre-convex}\,\textup{(ii)} ($\mathcal{B}=f$, $P=0\le\bar y$), each difference ``left side minus $\mathcal{Q}$'' in \eqref{eq:pre-D} is convex in each of $x$, $r$, $z$ on every segment along which $\widetilde W$ and $\bar y$ are affine ($r,x,\bar y,\widetilde W$ do not depend on $z$). In (i), convexity in $x$, $r$, $z\in[0,1/10]$ in turn reduces \eqref{eq:pre-D} to $x\in\{1/2,3/5\}$, $r\in\mathcal R$, $z\in\{0,1/10\}$; in (ii), as $z\le1/16$, to $r\in\mathcal R$ and $(x,z)\in\{3/5\}\times\{0,1/10\}$ or $\{1\}\times\{0,1/16\}$ (at $x=3/5$ the larger range $z\le1/10$ is checked because (iii) uses it). In (iii), convexity in $x$ on $[3/5,x_p]$ and $[x_p,1]$ reduces it to $x\in\{3/5,x_p,1\}$; at $x=3/5$ the check of (ii) covers all $z\in[0,1/10]$, and along $x=x_p$ (where $\bar y=x_p$) and $x=1$ (where $\bar y=1-r/p$) all data are affine in $r$, so $r\in\mathcal R$, $z=1/(p-1)$ suffice. These vertex inequalities are \cref{lem:lg-checks}\,(i).

\emph{Case \textup{(iv)}.} With $\mathcal{B}=F$, the left sides of \eqref{eq:pre-D} are convex in $x$ (\cref{lem:pre-elem}\,(ii)) and $\mathcal{Q}$ does not depend on $x$. At $x=3/5$ they are at most their versions with $\mathcal{B}=f$ (\cref{lem:pre-elem}\,(i)), checked in (ii) for $z\le1/10$. At $x=\bar y=1$, $D=0$ and $A_0=r$, so $U(A)=z\sum_{i\ge0}(1-izA)_+$ and $\mathcal{M}(r)=U(r)$; three of the inequalities read $2U(r)\le(1+z)W$, true as $2U(r)=(1+z)\,2P_p(d)/d$ (as $P_p(d)=(1/p)\sum_{j=0}^m(d-jz)_+$) and $\nu\notin pG$. The fourth, $U(r-1)\le(1+z)W$, follows as $U$ is nonincreasing, $r-1\ge r/2$, and $U(r/2)\le2U(r)$ (pair the terms $i=2k,2k+1$ of $U(r/2)$, each at most $(1-kzr)_+$). So \eqref{eq:pre-D}, with the true $W$, holds at both ends, hence on $[3/5,1]$.
\end{proof}

\subsection{Dense layers and long targets}\label{sec:large-dense-long}

Here $p\ge11$, $r\ge6$, $x>1/2$, and
\[
 E=1-y,\quad t=\frac rm,\quad \Lambda_u(c)=\sum_{i\ge1}(c-iu)_+,\quad Z(u)=\Lambda_u(1-D)+\Lambda_u(1+D),
\]
Each summand of $\Lambda_u(c)$ is the positive part of a function affine in $(u,c)$ and decreasing in $u$, so for $u>0$ the function $\Lambda_u(c)$ is jointly convex in $(u,c)$ and nonincreasing in $u$. As $0<y=V_0\le x$ and $x>1/2$, we have $0\le D\le E<1$ and $D<1/2$.

\begin{lemma}\label{lem:lg-Dstar}
With $u=(r-E)/m$,
\begin{equation}\label{eq:lg-Dstar}
 \Theta\le2-D-E+\max\bigl\{Z(t),\ Z(u)/2+\Lambda_u(1-E)\bigr\}.
\end{equation}
\end{lemma}

\begin{proof}
As $I+I'<m$, the prefixes of \cref{lem:pre-slope} are $a=I\ge1$ and $e=I'$, with common slope $A=A_a$. By \eqref{eq:pre-B}, $\sum_{i=1}^k\beta_i\ge\sum_{i=1}^k iA/m$ for $k\le I$, $V_j\le1-r+A(1-j/m)$ for $j\le I'$, and $A\ge r-1+y=r-E$. If $L_i>0$, then $2L_i\le(x-\beta_i)_++(2-x-\beta_i)$: if $L_i\ge D$, \cref{lem:pre-deficits}\,(ii) gives $\beta_i\le1-L_i$, so $2L_i\le2-2\beta_i$; if $L_i<D$, it gives $\beta_i\le1+D-2L_i=2-x-2L_i$. As $(\beta_i)$ is nondecreasing, the $i\ge1$ with $x>\beta_i$ form an initial segment $1\le i\le k_1$, possibly empty ($k_1=0$), and $k_1\le I$, since $L_i=0$ for $i>I$, so $X_i$ misses almost all of $[0,1]\times H$ and $\beta_i\ge1\ge x$. Summing over $i\le I$ with the prefix bound and $u_A=A/m$,
\[
 2\sum_{i\ge1}L_i\le\sum_{i=1}^{k_1}(1-D-iu_A)+\sum_{i=1}^I(1+D-iu_A)\le Z(u_A).
\]
If $A\ge r$, then $V_j\le L_j$ and $Z(u_A)\le Z(t)$ give $\Theta\le2-D-E+Z(t)$. If $r-E\le A\le r$, then $\sum_{j\ge1}V_j\le\Lambda_{u_A}(1-r+A)$, so $\Theta\le2-D-E+Z(A/m)/2+\Lambda_{A/m}(1-r+A)$. The right side is convex in $A$ (a sum of positive parts of affine functions); at $A=r-E$ it is the second entry of \eqref{eq:lg-Dstar}; at $A=r$ it is $2-D-E+Z(t)/2+\Lambda_t(1)\le2-D-E+Z(t)$ by convexity of $\Lambda_t$ ($1$ is the midpoint of $1\pm D$).
\end{proof}

\begin{remark}[The prime staircase at the vertex $(0,0)$]\label{rem:lg-prime-vertex}
Let $G=\Z/p\Z$, $\nu=-1$, and for $g\in G$ let $j(g)\in\{0,\dots,m\}$ represent $g$. The set $M=\{(s,g):s\ge j(g)/m\}$ is a source (it is closed, and additive as $j(g+g')\le j(g)+j(g')$), and up to the null set $\{s=j(g)/m\}$ it is the prime staircase of \cref{prop:model-lower}. As $j(\nu-g)=m-j(g)$, the point $(1,\nu)-(s,g)$ lies in $M$ iff $s\le j(g)/m$; so $J_\nu(M)=\{(s,g):s>j(g)/m\}$, and the score of $M$ at cutoff $d$ is $P_p(d)$. Project to $H=\{0\}$. A time $s\ge0$ has $\min\{p,\lfloor ms\rfloor+1\}$ preimages in $M$, so $X_i=[i/m,\infty)$ and likewise $Y_i=(i/m,\infty)$; after normalization, $L_i=V_i=(1-it)_+$ with $t=r/m$. Hence $x=y=1$, $D=E=0$, and
\[
 \Theta=2\sum_{i\ge0}(1-it)_+=2+Z(t)=p\cdot\frac{2P_p(d)}d,
\]
as $P_p(d)=(1/p)\sum_{j=0}^m(d-j/m)_+$. At $(D,E)=(0,0)$ we have $u=t$, so the right side of \eqref{eq:lg-Dstar} is $2+\max\{Z(t),\,Z(t)/2+\Lambda_t(1)\}=2+Z(t)$, which is this value of $\Theta$. So at the vertex $(0,0)$ of the proof of \cref{prop:lg-dense-long}, the bound \eqref{eq:lg-Dstar} is attained by the prime staircase, and comparing it with $pW$ needs the budget term $P_p(d)$, available when $\nu\notin pG$; when $\nu\in pG$, short reflection keeps $(D,E)$ away from $(0,0)$.
\end{remark}

\begin{proposition}\label{prop:lg-dense-long}
If $p\ge11$, $r\ge6$ and $x>1/2$, then $\Theta\le pW$.
\end{proposition}

\begin{proof}
The right side $\Theta^*$ of \eqref{eq:lg-Dstar} is jointly convex on $\mathcal K=\{(D,E):0\le D\le1/2,\ D\le E\le1\}$ (vertices $(0,0),(1/2,1/2),(1/2,1),(0,1)$), each summand being the positive part of an affine function of $(D,E)$. Put $\varrho=\min(1,r/p)$. If $\nu\notin pG$, $\Theta^*$ is maximal at a vertex; at $(0,0)$ it equals $2+Z(t)=2\sum_{i\ge0}(1-ir/m)_+=p\cdot2P_p(d)/d\le pW$, and the other vertices have $D+E\ge1\ge\varrho$. If $\nu\in pG$, then $D+E=2-x-y\ge\varrho$ by \cref{lem:sm-short-reflection}. So it remains to show $\Theta^*\le pW$ on $\mathcal K\cap\{D+E\ge\varrho\}$. As $r<p+1$, $t<(p+1)/(p-1)\le6/5$, and $r/p=t(1-1/p)\ge10t/11$; so $5t/6\le\varrho\le t\le6/5$. For $u>0$, relaxing the number $\sigma$ of positive terms to a real gives
\[
 \Lambda_u(c)\le\max_{\sigma\in\R}\bigl(\sigma c-u\sigma(\sigma+1)/2\bigr)=\frac{c^2}{2u}-\frac c2+\frac u8 .
\]
We show
\begin{equation}\label{eq:lg-long-goal}
 t\Theta^*\le\max\{5/4+t^2/4,\ 1+t-3t^2/8\}.
\end{equation}

\emph{First entry.} Here $Z(t)\le(1+D^2)/t-1+t/4$, so $t(2-D-E+Z(t))\le1+t+t^2/4+D^2-t(D+E)$. Put $s=\min(1,D+E)$. Then $5t/6\le\varrho\le s\le1$ and $D\le s/2$ (as $D\le1/2$, $D\le E$), so $D^2-t(D+E)\le s^2/4-ts$. This is convex in $s$, so on $[5t/6,1]$ (a single point if $t=6/5$) it is at most its larger endpoint value, and the first entry is at most $\max\{5/4+t^2/4,\ 1+t-59t^2/144\}$ (values at $s=1$, $s=5t/6$), with $1+t-59t^2/144\le1+t-3t^2/8$.

\emph{Second entry.} As $t/u=1/(1-E/r)$ and $u\le t$,
\[
 t\Bigl(2-D-E+\frac{Z(u)}2+\Lambda_u(1-E)\Bigr)\le t\Bigl(1-D-\frac E2\Bigr)+\frac{t^2}4+\frac N{1-E/r},\qquad N=1-E+\frac{D^2+E^2}2\ge0.
\]
As $1-E/r\ge1-E/6>0$ ($r\ge6$), the fraction is at most $N/(1-E/6)\le1-E/3+3D/10$, as
\[
 \Bigl(1-\frac E3+\frac{3D}{10}\Bigr)\Bigl(1-\frac E6\Bigr)-N=E\Bigl(\frac12-\frac{4E}9\Bigr)+\frac{3D}{10}-\frac{DE}{20}-\frac{D^2}2\ge\frac E{18}\ge0,
\]
where we used $E\le1$, $DE/20\le D/20$ and $D^2/2\le D/4$. As $E\ge D$ and $t\le6/5$, $E/3-3D/10-t(E-D)/4\ge E/30\ge0$; so the fraction is at most $1-t(E-D)/4$, and the second entry is at most $1+t+t^2/4-3t(D+E)/4\le1+t+t^2/4-5t^2/8=1+t-3t^2/8$, using $D+E\ge\varrho\ge5t/6$.

\emph{Comparison.} We have $r=tm$ and $m\ge\max(10,6/t)$. As $3-t>0$, $m\mapsto2(m+1)t/(tm+3)$ is increasing, so its values at $m=6/t$ and $m=10$ give
\[
 \frac{2pt}{r+3}\ge\max\Bigl\{\frac43+\frac{2t}9,\ \frac{22t}{10t+3}\Bigr\},
\]
which bounds the right side of \eqref{eq:lg-long-goal} by \cref{lem:lg-checks}\,(iii) (the first term on $(0,3/5]$, the second on $[3/5,6/5]$). Hence $\Theta\le\Theta^*\le2p/(r+3)\le2p/(n+3)\le pW$ by \eqref{eq:sm-W-lower}.
\end{proof}

\subsection{Sparse layers and moderate targets}\label{sec:large-sparse-middle}

Now $W<x\le1/2$. If $L_i>0$, \cref{lem:pre-deficits}\,(ii) and the chord of the convex $\Phi_x$ on $[1-x,1]$ (values $H_x$, $1+H_x$) give
\[
 \beta_i\le\Phi_x(1-L_i)\le1+H_x-L_i/x\qquad(L_i>0).
\]
Hence, for $0<\lambda\le x$, $\widetilde H\ge H_x$ and $L_i>0$,
\begin{equation}\label{eq:lg-chord}
 L_i\le x+\lambda(\widetilde H-\beta_i):
\end{equation}
if $\beta_i\ge H_x$ then $L_i\le x(1+H_x-\beta_i)\le x+\lambda(H_x-\beta_i)$, and otherwise the right side exceeds $x\ge L_i$. For $A>0$ and real $b$ put $\hat f(A,b)=(b-zA/2)^2/(2A)$, the function $f$ of \cref{sec:pre-sums} without the positive part; so $\hat f(A,b)\ge f(A,b)\ge F(A,b)$. \Cref{lem:lg-chord} modifies \cref{lem:pre-sums}, using \eqref{eq:lg-chord} instead of \cref{lem:pre-first} and $\hat f$ for arithmetic sums.

\begin{lemma}[Chord variant of the two-prefix estimate]\label{lem:lg-chord}
Let $0<\lambda\le x$, $c>0$, $t\ge0$, $\widetilde H\ge H_x$, $W'\le W$, and let $(\varphi_2)_+\le\widetilde P\le x$. Put $b_1=x+\lambda\widetilde H-\widetilde P$, $A^*=r+c$, $A_0=r-1+x$, $\mathcal{Q}=(1+z)(W'-\widetilde P)$ and
\begin{align*}
 \widehat U(A)&=z(x-\widetilde P)+\hat f(\lambda A,b_1),\qquad \mathcal{M}_0=z(x-\widetilde P)+\hat f(A_0,x-\widetilde P),\\
 \mathcal{M}_{A^*}&=z(x-\widetilde P)+\hat f(A^*,1+c-\widetilde P)+A^*t^2/2-(t-z/2)(1+c-x).
\end{align*}
If $2\widehat U(A^*)\le \mathcal{Q}$, $\widehat U(r-1)\le \mathcal{Q}$, $\widehat U(A_0)+\mathcal{M}_0\le \mathcal{Q}$ and $\widehat U(A^*)+\mathcal{M}_{A^*}\le \mathcal{Q}$, then $\Theta\le pW$.
\end{lemma}

\begin{proof}
Suppose $\Theta>pW$. By \eqref{eq:sm-L}, $\widetilde P\ge \varphi_2$ is a pair bound, so \cref{lem:pre-decomp} gives $\Sigma_{\mathrm L}+\Sigma_{\mathrm V}>(1+z)(W-\widetilde P)\ge \mathcal{Q}$, with $\Sigma_{\mathrm L}=z\sum_{i=0}^a(L_i-\widetilde P)$, $\Sigma_{\mathrm V}=z\sum_{j=0}^e(V_j-\widetilde P)$; and $A=A_a$ ($a\ge1$), resp.\ $A^*$ ($a=0$), is a common slope with $A>r-1$ (\cref{lem:pre-slope}).

\emph{First prefix.} Let $0\le v\le a$ and $0<A'\le A$; the $1\le i\le v$ with $L_i>\widetilde P$ form an initial segment $1\le i\le k$. By \eqref{eq:lg-chord} and \eqref{eq:pre-B}, with $s=kz$,
\[
 z\sum_{i=0}^v(L_i-\widetilde P)\le z(x-\widetilde P)+s\,b_1-\frac{\lambda A'}2s(s+z)\le\widehat U(A'),
\]
maximizing the concave quadratic over real $s$. In particular $\Sigma_{\mathrm L}\le\widehat U(A)$.

\emph{Case $A\ge A^*$.} The first-prefix bound with $v=a$ and $A'=A^*\le A$ gives $\Sigma_{\mathrm L}\le\widehat U(A^*)$ (note that $\widehat U$ need not be monotone, so $\Sigma_{\mathrm L}\le\widehat U(A)$ alone would not suffice). If $e\ge0$, \cref{lem:pre-second}\,(iii) with $\bar y=x$ and the first-prefix bound with $v=e$, $A'=A^*$ give $\Sigma_{\mathrm V}\le\widehat U(A^*)$; if $e=-1$, $\Sigma_{\mathrm V}=0$. So $\Sigma_{\mathrm L}+\Sigma_{\mathrm V}\le2\widehat U(A^*)\le \mathcal{Q}$.

\emph{Case $r-1<A\le A_0$.} Put $b_2=1-r+A-\widetilde P$. By \cref{lem:pre-second}\,(i), $\Sigma_{\mathrm V}\le N_1(A):=z(b_2)_++F(A,b_2)$, convex in $A$, zero at $A=r-1$, with $N_1(A_0)\le \mathcal{M}_0$ (as $F\le\hat f$); $\widehat U$ is convex ($\hat f(\lambda A,b_1)$ is a square of an affine function over a positive linear one). Hence $\Sigma_{\mathrm L}+\Sigma_{\mathrm V}\le\max\{\widehat U(r-1),\widehat U(A_0)+\mathcal{M}_0\}\le \mathcal{Q}$.

\emph{Case $A_0\le A<A^*$.} Put $w=1-r+A-x\ge0$. By \cref{lem:pre-second}\,(ii) with $\bar y=x$ (as $V_0,\widetilde P\le x$), $\Sigma_{\mathrm V}\le z(x-\widetilde P)+F(A,b_2)-F(A,w)$. By \cref{lem:pre-elem}\,(iii) with $t=w/A$, $F(A,w)+zw/2\ge w^2/(2A)$, and $F\le\hat f$, so
\[
 \Sigma_{\mathrm V}\le N_2(A):=z(x-\widetilde P)+\hat f(A,b_2)-\frac{w^2}{2A}+\frac{zw}2 .
\]
With $b_2=c_2+A$, $w=c_3+A$ ($c_2,c_3$ constant) and a constant $b_0$,
\[
 \widehat U(A)+N_2(A)=\frac lA+b_0+\kappa A,\qquad l=\frac{b_1^2}{2\lambda}+\frac{c_2^2-c_3^2}2,\qquad \kappa=\frac{(1+\lambda)z^2}8\ge0.
\]
Being convex if $l\ge0$ and increasing if $l<0$, it is maximal on $[A_0,A^*]$ at an endpoint. At $A_0$, $w=0$ and the value is $\widehat U(A_0)+\mathcal{M}_0$. At $A^*$, $w=1+c-x$, $b_2=1+c-\widetilde P$, and $w^2/(2A^*)\ge tw-A^*t^2/2$ gives $N_2(A^*)\le \mathcal{M}_{A^*}$. In every case $\Sigma_{\mathrm L}+\Sigma_{\mathrm V}\le \mathcal{Q}$, a contradiction.
\end{proof}

\begin{proposition}\label{prop:lg-sparse-middle}
If $p\ge11$, $3<r\le7$ and $W<x\le1/2$, then $\Theta\le pW$.
\end{proposition}

\begin{proof}
\emph{Step 1: the lower bound $W'$.} Let $3\le n'\le6$, $n'\le r\le n'+1$. By \cref{lem:S-lower-bounds}, $W\ge W'(r)$, where $W'=\max(2-r/2,(28-r)/69)$ if $n'=3$ and $W'=2\max(1-r/(n'+1),r/((n'+1)(n'+2)))$ if $n'\ge4$ (each is a lower bound on its closed interval; at the common endpoints $r=5,6$ adjacent formulas coincide, while at $r=4$ they give $8/23<2/5$). The function $W'$ is affine on $[n',r_{n'}]$ and $[r_{n'},n'+1]$, where $r_3=220/67$ and $r_{n'}=n'+2/(n'+3)$ for $n'\ge4$.

\emph{Step 2: the rows cover $(W,1/2]$.} We have $W'\ge8/23$ if $n'=3$ and $W'\ge2/(n'+3)$ if $n'\ge4$, so the rows of \cref{tab:lg-sparse} (first column $n'$) cover $x\in(W,1/2]$. Fix a row, with $x\in[x_1,x_2]$, and a piece $[r_1,r_2]$.

\emph{Step 3: interpolation.} Let $\widetilde H(x)$ be the linear interpolation of $H_x$ between $x_1,x_2$, and $\widetilde P(x,r)$ the bilinear interpolation of $P(x,r)=(H_x+1-r/2)_+=(\varphi_2)_+$ from the four corners. By convexity (\cref{lem:pre-convex}\,(i)), $\widetilde H\ge H_x$ and $\widetilde P\ge(\varphi_2)_+$. We apply \cref{lem:lg-chord} at the actual point with these interpolated values, $W'=W'(r)$ and the row's $(\lambda,c,t)$, where $\lambda\le x_1\le x$. Of these entries of \cref{tab:lg-sparse} the proof uses only $0<\lambda\le x_1$, $c>0$, $t\ge0$ and \cref{lem:lg-checks}\,(ii); any other values with these properties would do. We do not use $H_x$ and $(\varphi_2)_+$ themselves, because the four hypotheses of \cref{lem:lg-chord} are not monotone in $\widetilde P$: it enters $-\mathcal{Q}$ with coefficient $1+z$ and the terms $z(x-\widetilde P)$ with coefficient $-z$, and it enters $\hat f(\lambda A,b_1)$, $\hat f(A_0,x-\widetilde P)$, $\hat f(A^*,1+c-\widetilde P)$ through the second argument, in which $\hat f(A,b)$ decreases for $b<zA/2$ and increases for $b>zA/2$ (and $\widetilde H$ enters only through $b_1=x+\lambda\widetilde H-\widetilde P$). So $\widetilde P$ cannot simply be replaced by a convenient bound for $(\varphi_2)_+$, such as its maximum on the cell. Step~5 needs $\widetilde H$, $\widetilde P$ to be affine in each of $x$, $r$, while the convex, piecewise linear functions $H_x$, $(\varphi_2)_+$ need not be affine on the cell; the interpolations are affine and dominate them.

\emph{Step 4: the condition $\widetilde P\le x$.} As $\widetilde P-x$ is bilinear, $\widetilde P\le x$ on the cell follows from $P\le x$ at the corners, which holds except at $(r,x)=(3,8/23)$ (\cref{lem:lg-checks}\,(ii)). On the exceptional cell $[3,220/67]\times[8/23,3/8]$, $H_x=2-3x$ and $P=3-3x-r/2>0$ is affine, so $\widetilde P=P$; and $x>W\ge2-r/2$, $r\le10/3$ give $4x>8-2r\ge3-r/2$, i.e.\ $P<x$.

\emph{Step 5: reduction to the corners.} The four differences ``left side minus $\mathcal{Q}$'' in \cref{lem:lg-chord} are convex in each of $x$, $r$, $z$, as every $\hat f$-term is the square of an affine function over a positive affine one ($\lambda A^*$, $\lambda(r-1)$, $\lambda A_0$, $A_0$, $A^*$), the other terms being affine; so it suffices to check them at $x\in\{x_1,x_2\}$, $r\in\{r_1,r_2\}$, $z\in\{0,1/10\}$, where $\widetilde H=H_x$, $\widetilde P=P$: this is \cref{lem:lg-checks}\,(ii).
\end{proof}

\subsection{Sparse layers and long targets}\label{sec:large-sparse-long}

\begin{proposition}\label{prop:lg-sparse-long}
If $p\ge11$, $n\ge7$ and $W<x\le1/2$, then $\Theta\le pW$.
\end{proposition}

\begin{proof}
Let $j=\lfloor1/x\rfloor$, $q=n-j$, $u=I+I'$. As $x>W\ge2/(n+3)$, we have $2\le j<(n+3)/2$, so $q\ge3$. Also $H_x=j-j(j+1)x/2<j/2$ as $x>1/(j+1)$, so $\varphi_q<(n-r)/2\le0$, and no achieving list has at most $q$ layers; for $q-1$ copies of $X_I$ and $Y_{I'}$ this gives
\begin{equation}\label{eq:lg-p-count}
 p\ge(q-1)I+I'+2 .
\end{equation}
The $u+2$ positive terms of $\Theta$ are each at most $x\le1/j$, and $pW\ge2p/(n+3)$. The function $j\mapsto j(q+1)=j(n-j+1)$ is concave, and $2\le j\le(n+2)/2$, where $j(q+1)=n(n+2)/4$ at $j=(n+2)/2$. So $j(q+1)\ge n+3$, and $2j(q+1)\ge3(n+3)$ if $j\ge3$, follow from the values at the endpoints $j=2$ (resp.\ $j=3$) and $j=(n+2)/2$: for $n\ge7$,
\[
\begin{aligned}
 2(n-1)-(n+3)&=n-5\ge0, & \frac{n(n+2)}4-(n+3)&=\frac{(n-1)^2-13}4\ge0,\\
 6(n-2)-3(n+3)&=3(n-7)\ge0, & \frac{n(n+2)}2-3(n+3)&=\frac{(n-2)^2-22}2\ge0.
\end{aligned}
\]

\emph{Case $I=I'=1$.} If $p\ge n+3$, $\Theta\le4x\le2\le pW$. Else $m\le n+1$, so \cref{lem:sm-marked} ($i=j=1$) gives $L_1+V_1\le W$ and $\Theta\le2x+W$, where $2x\le2/j\le2(q+1)/(n+3)\le(p-1)W$ by \eqref{eq:lg-p-count}.

Henceforth $(I,I')\ne(1,1)$, so $2I\ge I'+2$. \emph{Case $j\ge3$.} By \eqref{eq:lg-p-count}, $3p-(u+2)(q+1)\ge(q-2)(2I-I'-2)\ge0$, so $\Theta\le(u+2)/j\le2(u+2)(q+1)/(3(n+3))\le2p/(n+3)$.

\emph{Case $j=2$.} Then $1/3<x\le1/2$, $H_x=2-3x$, $q=n-2$. If $qI+I'\ge m$, then $q$ copies of $X_I$ and $Y_{I'}$ form an achieving list of $n-1\le r$ layers, so $L_I+V_{I'}\le \varphi_{n-1}\le H_x-1/2=3/2-3x$, and
\[
 \Theta\le ux+3/2-3x\le\max(u/2,\ u/3+1/2).
\]
If $u\ge3$ the maximum is $u/2$, and $4p-u(n+3)\ge(3n-15)I-(n-1)I'+8\ge(2n-14)I+8>0$ by \eqref{eq:lg-p-count}. If $u\le2$ it is at most $7/6$, while $p\ge\max(11,n-1)$ by \eqref{eq:lg-p-count}, so $2p/(n+3)\ge22/15>7/6$ (use $p\ge11$ if $n\le12$, else $p\ge n-1$).

Otherwise $p\ge(n-2)I+I'+2$ and $\Theta\le(u+2)/2$, so $4p-(u+2)(n+3)\ge\Delta(I,I')=(3n-11)I-(n-1)(I'+2)$. As $(I,I')\ne(1,1)$ and $I'\le I$, the remaining pairs $(I,I')$ are: $I\ge3$, where $\Delta\ge0$; $I=2$ with $I'\le1$, where $\Delta\ge\Delta(2,1)>0$; $I=I'=2$, where $p\ge2n$, so $p\ge2n+1$ as $p\ge11$ is an odd prime, and $4p-6(n+3)\ge4(2n+1)-6(n+3)\ge0$ (equality at $n=7$ is allowed); and $(I,I')=(1,0)$, where $p\ge\max(n,11)$ and $4p-3(n+3)\ge4\max(n,11)-3(n+3)>0$. (See \cref{lem:lg-checks}\,(iv).) Thus $\Theta\le(u+2)/2\le2p/(n+3)\le pW$ in all cases.
\end{proof}

\begin{corollary}\label{cor:lg-done}
If $p\ge11$, then $\Theta\le pW$.
\end{corollary}

\begin{proof}
For $x>1/2$ use \cref{prop:lg-dense-middle} ($r\le6$) and \cref{prop:lg-dense-long} ($r\ge6$); for $x\le1/2$ use \cref{prop:lg-sparse-middle} ($r\le7$) and \cref{prop:lg-sparse-long} ($r\ge7$).
\end{proof}

\subsection{Finite checks}\label{sec:large-checks}

\begin{table}[ht]
\centering
\small
\caption{Parameters for \cref{prop:lg-sparse-middle}.}\label{tab:lg-sparse}
\begin{tabular}{@{}cccccc@{}}
\toprule
$n'$ & $[x_1,x_2]$ & $\lambda$ & $c$ & $t$ & pieces in $r$\\
\midrule
$3$ & $[8/23,3/8]$ & $1/8$ & $3/2$ & $3/7$ & $[3,220/67]$, $[220/67,4]$\\
$3$ & $[3/8,3/7]$ & $2/7$ & $6/5$ & $2/5$ & same\\
$4,5,6$ & $[2/(n'+3),1/3]$ & $1/6$ & $4/3$ & $3/10$ & $[n',r_{n'}]$, $[r_{n'},n'+1]$\\
$4,5,6$ & $[1/3,3/7]$ & $1/3$ & $3/5$ & $1/5$ & same\\
$3,4,5,6$ & $[3/7,1/2]$ & $3/7$ & $1/2$ & $1/6$ & same\\
\bottomrule
\end{tabular}
\end{table}

\begin{lemma}\label{lem:lg-checks}
The following hold. Items \textup{(iii)} and \textup{(iv)} are verified by hand in their statements; all four items are verified in exact rational arithmetic (the scripts are in the ancillary files).
\begin{enumerate}[label=\textup{(\roman*)}]
\item With $\mathcal{B}=f$, $P=0$, $A^*=r$, $t=0$, $W=\widetilde W(r)$, each of the four inequalities \eqref{eq:pre-D} holds with margin at least $1/4000$ for every $r\in\mathcal R$ at: $(x,\bar y,\tau)=(x,x,1/3)$, $x\in\{1/2,3/5\}$, $z\in\{0,1/10\}$; $(3/5,3/5,1)$, $z\in\{0,1/10\}$; $(1,1,1)$, $z\in\{0,1/16\}$; and $(x,2-r/p-x,1)$, $x\in\{1-r/(2p),1\}$, $z=1/(p-1)$, $p\in\{11,13\}$.
\item For each row of \cref{tab:lg-sparse}, $r\in\{n',r_{n'},n'+1\}$, $x\in\{x_1,x_2\}$, $z\in\{0,1/10\}$, with $\widetilde H=H_x$, $\widetilde P=(H_x+1-r/2)_+$, $W'=W'(r)$, the four inequalities of \cref{lem:lg-chord} hold with margin at least $1/400$. Moreover $\widetilde P\le x$ at all these points except $(r,x)=(3,8/23)$: for $n'\ge5$, $H_x\le H_{2/(n'+3)}\in\{3/2,16/9\}\le n'/2-1$, so $\widetilde P=0$; for $n'=4$, $\widetilde P\le(H_x-1)_+$, which is $2/7$ at $x=2/7$ and $0$ for $x\ge1/3$; for $n'=3$, $H_x=2-3x$ and $\widetilde P\le x$ means $3-r/2\le4x$, which fails among the corners only at $(3,8/23)$.
\item On $(0,3/5]$, $4/3+2t/9\ge\max\{5/4+t^2/4,\,1+t-3t^2/8\}$: the first difference is concave with values $1/12$, $19/150$ at the ends; the second has derivative $2/9-1+3t/4<0$ and value $1/600$ at $3/5$. On $[3/5,6/5]$, $22t/(10t+3)\ge\max\{5/4+t^2/4,\,1+t-3t^2/8\}$: $22t/(10t+3)-5/4-t^2/4$ is concave with values $19/150$, $3/20$ at the ends, and $8(10t+3)\bigl(\frac{22t}{10t+3}-1-t+\frac{3t^2}8\bigr)=30t^3-71t^2+72t-24$ has derivative $90t^2-142t+72>0$ (discriminant $-5756$) and value $3/25$ at $t=3/5$.
\item For $n\ge7$, with $\Delta(I,I')=(3n-11)I-(n-1)(I'+2)$: $\Delta(I,I')\ge(2n-10)I-2n+2\ge4n-28\ge0$ for $I\ge3$ and $0\le I'\le I$; $\Delta(2,1)=3n-19\ge2$ and $\Delta(2,0)=4n-20$; $4(2n+1)-6(n+3)=2n-14\ge0$; and $4\max(n,11)-3(n+3)$ equals $35-3n>0$ for $n\le11$ and $n-9>0$ for $n\ge11$. All these expressions are affine in $n$ on the stated ranges, so their signs follow from the values at the smallest $n$ and the slopes.
\end{enumerate}
\end{lemma}

\section{Kernels of order five and seven}\label{sec:five-seven}

In the last case of \cref{thm:small-cutoff} the least prime factor of $|G|$ is $p\in\{5,7\}$; as $m=p-1\in\{4,6\}$ is small, a few achieving lists and the centre reflection \cref{lem:up-R} suffice. In the setting of \cref{sec:large} (so $I\ge1$) put $s=x+y$; recall $V_j\le L_j$ and $y\le x$. The symbols $\bar A,\bar s,\gamma,\kappa$ are local. Lists of layers are written in brackets, an exponent denoting repetition: $[X_1^{m},Y_0]$ denotes the list of $m$ copies of $X_1$ followed by $Y_0$, and $[X_2^2,Y_2]=[X_2,X_2,Y_2]$. For reals $\ell,v$ and $\alpha\ge1$, as $\alpha\ell+v-(\alpha+1)(\ell+v)/2=(\alpha-1)(\ell-v)/2\ge0$,
\begin{equation}\label{eq:fs-weights}
 v\le\ell,\ \alpha\ell+v\le K\ \Longrightarrow\ \ell+v\le2K/(\alpha+1).
\end{equation}

\subsection{Dense bottom layer}\label{sec:five-seven-dense}

Let $x>1/2$ and $\bar A:=2-2x<1$. By \cref{lem:sm-dense-remark}, $H_x=1-x$, $I+I'\le m-1$, $r<p+1$, so by \eqref{eq:sm-L} an achieving list of $k$ layers of mass $\sigma$ has
\begin{equation}\label{eq:fs-k}
 x+\sigma\le1-(r-k)/2\quad(k\le r),\qquad x+\sigma\le1+k-r\quad(k\ge r).
\end{equation}
Let $\bar s=\max(1,2-r/p)$ if $\nu\in pG$, and $\bar s=2$ otherwise; this is an upper bound for $s$ (by \cref{lem:sm-short-reflection}, resp.\ as $s\le2x$). If, for an integer $h\ge2$, $h$ copies of a layer of mass $\ell>0$ and another layer of mass $v>0$ form an achieving list, \cref{lem:up-R}\,(i) with $Z=Y_m$ and this $\bar A$ gives
\begin{equation}\label{eq:fs-R}
 h\ell<\max(\bar A,h+1-r),\quad\text{and}\quad h\ell+v\le\max(\bar A,h+1-r)\ \text{ or }\ 2h\ell+v\le\bar A+h+1-r .
\end{equation}

\begin{proposition}\label{prop:fs-dense}
If $p\in\{5,7\}$ and $x>1/2$, then $\Theta\le pW$.
\end{proposition}

\begin{proof}
We bound $\Theta$ by functions of $r$, compared with $pW$ in \cref{lem:fs-checks}; note that $\bar A\le2-s$ (as $2x\ge s$) and $y\ge s-1$. For $p=7$ put $\kappa=(6-r)/3$.

\emph{Claim.} If $p=7$ and $3<r<4$, then $6L_1<7-r$, $3L_2\le\max(\bar A,4-r)\le1$, $L_1+V_1\le\kappa$ and $L_2\le1/3$. Indeed, as $\bar A<1$, \eqref{eq:fs-R} for $[X_1^6,Y_0]$ gives $6L_1<\max(\bar A,7-r)=7-r$, so $L_1\le(7-r)/6\le\kappa$ (as $r<5$) if $V_1=0$; if $V_1>0$, \eqref{eq:fs-R} for $[X_1^5,Y_1]$ and \eqref{eq:fs-weights} give $L_1+V_1\le\max\{\kappa,2(7-r)/11\}=\kappa$ (as $r<24/5$); and if $L_2>0$, \eqref{eq:fs-R} for $[X_2^3,Y_0]$ gives $3L_2<\max(\bar A,4-r)\le1$.

\emph{Case $I=1$.} If $I'=0$, then $\Theta=s+L_1$, and \eqref{eq:fs-R} for $[X_1^{m},Y_0]$ gives one of $mL_1\le3-2s$, $mL_1\le p+1-r-s$, $2mL_1\le p+3-r-2s$; these bounds on $\Theta$ increase with $s$ (as $m\ge4$), so
\begin{equation}\label{eq:fs-J0}
 \Theta\le\bar s+\max\Bigl\{\frac{3-2\bar s}m,\ \frac{p+1-r-\bar s}m,\ \frac{p+3-r-2\bar s}{2m}\Bigr\}.
\end{equation}
If $I'=1$, then $\Theta=s+L_1+V_1$, and \eqref{eq:fs-R} for $[X_1^{m-1},Y_1]$ with \eqref{eq:fs-weights} gives $L_1+V_1\le2\max(\bar A,m-r)/m$ or $L_1+V_1\le2(\bar A+m-r)/(2m-1)$; again increasing in $s$,
\begin{equation}\label{eq:fs-J1}
 \Theta\le\bar s+\max\Bigl\{\frac{2(2-\bar s)}m,\ \frac{2(m-r)}m,\ \frac{2(2-\bar s+m-r)}{2m-1}\Bigr\}.
\end{equation}
If also $\nu\in pG$ and $r\ge p-2$, then $n+1\ge m$ and \cref{lem:sm-marked} ($i=j=1$) gives $\Theta\le s+W\le\bar s+W$.

\emph{Case $I\ge m/2$.} By \eqref{eq:fs-k}, $[X_{m/2}^2,Y_0]$ gives $s+2L_{m/2}\le\gamma:=(5-r)/2$; as $s>1/2$, $r<4$, so $s<\gamma<1$, $y<1/2$ and $\bar A<1<5-r$. If $V_j>0$ with $4+j\ge m$, \eqref{eq:fs-R} for $[X_1^4,Y_j]$ gives $4L_1<5-r=2\gamma$. Let $p=5$, so $(I,I')\in\{(2,0),(3,0),(2,1)\}$. If $I'=0$, then $\Theta=s+L_1+L_2+L_3\le s+L_1+2L_2$ ($L_3\le L_2$, and $L_3=0$ if $I=2$), with $s+2L_2\le\gamma$ and $4L_1<2\gamma$ (from $[X_1^4,Y_0]$), so $\Theta\le3\gamma/2<3/2$. If $(I,I')=(2,1)$, $[Y_1,X_1,X_2]$ gives $x+V_1+L_1+L_2\le\gamma$, so $\Theta\le\gamma+y<3/2$.

Let $p=7$, so $I\ge3$; then $3<r<4$ and $I+I'\le5$. If $I'\le1$, then $V_2=0$ and $L_4\le L_3$, so $\Theta\le(s+2L_3)+L_2+(L_1+V_1+L_5)$ for $I=3,4,5$, with $s+2L_3\le\gamma<1$, $L_2\le1/3$ (Claim), and the last bracket $<1$: if $L_5=0$ it is $L_1+V_1\le\kappa<1$ (Claim); if $L_5>0$, then $I=5$ forces $I'=0$, $V_1=0$, and $[X_1,X_5,Y_0]$ gives $s+L_1+L_5\le\gamma$, so it is $\le\gamma-s<1$. Hence $\Theta<7/3$. If $I'\ge2$, the only pair is $(I,I')=(3,2)$: $[Y_1,X_2,X_3]$ gives $x+V_1+L_2+L_3\le\gamma$; with $y\le s/2\le\gamma/2$, $L_1\le\gamma/2$ (as $V_2>0$) and $V_2\le L_2\le1/3$, $\Theta\le2\gamma+1/3<7/3$.

\emph{Case $p=7$, $I=2$.} Suppose $r\ge4$. Then $I'\le1$, since $[X_2^2,Y_2]$ would give $x<\gamma\le1/2$. The list $[X_2^3,Y_0]$ gives $s+3L_2\le(6-r)/2\le1$, so $r<5$, $s<1$, $y<1/2$. If $I'=0$, $\Theta\le(s+3L_2)+L_1\le2$, as $L_1\le1$. If $I'=1$, $[X_1,Y_1,X_2^2]$ gives $x+L_1+V_1+2L_2\le1$, so $\Theta\le1+y\le2$.

Now let $3<r<4$. If $I'=0$, then $\Theta=s+L_1+L_2$ with $L_1\le(7-r)/6$ and $3L_2\le\max(\bar A,4-r)\le\max(2-s,4-r)$ (Claim), increasing in $s$. If $I'=1$, \eqref{eq:fs-k} for the $4>r$ layers $[X_1,Y_1,X_2^2]$ gives $x+L_1+V_1+2L_2\le5-r$; eliminating $L_2$ with $L_1+V_1\le\kappa$ (Claim) and $x/2+y\le3s/4$ gives $\Theta\le3s/4+(\kappa+5-r)/2$. If $I'=2$, $[X_2^2,Y_2]$ gives $x+2L_2+V_2\le\gamma$, so $L_2+V_2\le2(\gamma-x)/3$ by \eqref{eq:fs-weights}; as $2x\ge s$, $\Theta\le2(s+\gamma)/3+\kappa$. As $s\le\bar s$,
\begin{equation}\label{eq:fs-I2}
 \Theta\le\begin{cases}
 \bar s+\frac{7-r}6+\frac{\max(2-\bar s,4-r)}3,& I'=0,\\
 \frac{3\bar s}4+\frac{\kappa+5-r}2,& I'=1,\\
 \frac{2(\bar s+\gamma)}3+\kappa,& I'=2.
 \end{cases}
\end{equation}
So $\Theta$ is bounded by \eqref{eq:fs-J0}, \eqref{eq:fs-J1}, $\bar s+W$, \eqref{eq:fs-I2}, or $3/2$, $7/3$ (for $3<r<4$) or $2$ (for $p=7$, $4\le r<5$), each $\le pW$ by \cref{lem:fs-checks}\,(i),(ii).
\end{proof}

\subsection{Sparse bottom layer}\label{sec:five-seven-sparse}

Assume now $W<x\le1/2$. We use
\begin{equation}\label{eq:fs-six}
\begin{gathered}
 x+\varphi_2\le2W,\qquad 2x+\varphi_4\le7W,\\
 \max\Bigl\{(p-2)x+2\varphi_2,\ (p-3)x+\varphi_3,\ \Bigl(2-\frac1m\Bigr)x+\frac{\varphi_p}m,\ 2x+\frac{2\varphi_m}m\Bigr\}\le pW.
\end{gathered}
\end{equation}

\begin{lemma}\label{lem:fs-six}
If $p\in\{5,7\}$ and $W<x\le1/2$, then \eqref{eq:fs-six} holds.
\end{lemma}

\begin{proof}
The left sides are convex in $x$ ($x$, $H_x$ enter with nonnegative coefficients) and nonincreasing in $r$. If $n=3$, then $W\ge w:=\max(2-r/2,28/79)$ by \eqref{eq:sm-W-lower}, and $x>28/79>1/3$ gives $H_x=2-3x$. With $W$ replaced by $w$, each difference is affine in $x$ and convex in $r$ on $[3,260/79]$ and $[260/79,4]$, where $w$ is affine, also along the lower boundary $x=w(r)$; so $x\in\{w,1/2\}$, $r\in\{3,260/79,4\}$ suffice. If $n\ge4$, then $W\ge w:=2/(n+3)$, and we may replace $r$ by $n$. By convexity in $x$ we may take $x=w$, where $H_w\le(n+2)^2/(4(n+3))$ (proof of \cref{lem:sm-HW}), and $x=1/2$, where $H_x=1/2$; these are checked for $4\le n\le8$. For $n\ge8$ every $(k-n)_+$ with $k\le7$ vanishes, so each difference times $n+3$ is a polynomial in $n$ of degree $\le2$, nonpositive for integers $n\ge8$ as are its value and first difference at $n=8$ and its second difference (\cref{lem:fs-checks}\,(iii)).
\end{proof}

\begin{proposition}\label{prop:fs-sparse}
If $p\in\{5,7\}$ and $W<x\le1/2$, then $\Theta\le pW$.
\end{proposition}

\begin{proof}
By \eqref{eq:fs-six}, $\varphi_2\le2W-x<x$. Now $\Theta$ is the sum of $p$ complementary pairs, each with $L_i+V_{m-i}\le x$, and $\le\varphi_2$ if doubly positive; if two pairs are doubly positive, $\Theta\le(p-2)x+2\varphi_2\le pW$. As there are $\max(0,I+I'-m+1)$ such pairs, we may assume $I+I'\le m$. \emph{Case $I=1$.} If $I'=0$, $[X_1^{m},Y_0]$ gives $mL_1+y\le\varphi_p$, so $\Theta=x+y+L_1\le x+(1-1/m)y+\varphi_p/m\le(2-1/m)x+\varphi_p/m$. If $I'=1$, $[X_1^{m-1},Y_1]$ gives $(m-1)L_1+V_1\le\varphi_m$, so $\Theta\le2x+2\varphi_m/m$ by \eqref{eq:fs-weights}. Apply \eqref{eq:fs-six}.

\emph{Case $I=m$.} Then $I'=0$ and the doubly positive pair gives $L_m+y\le\varphi_2$, so $\varphi_2>0$. For $1\le i\le m-1$, $[X_i,X_{m-i},Y_0]$ gives $L_i+L_{m-i}\le\varphi_3$; pairing $i$ with $m-i$, $\sum_{i=1}^{m-1}L_i\le(m-1)\min(x,\varphi_3/2)$, so $\Theta\le x+\varphi_2+(p-2)\min(x,\varphi_3/2)$.
If $n=3$, then $H_x=2-3x$, $\varphi_2=3-3x-r/2$, $\varphi_3=(7-r)/2-3x$, and the right side increases for $x\le(7-r)/10$, then decreases, so it is $\le(p+1)(7-r)/10-1/2$. If $n\ge5$, then $\varphi_2\le H_x+1-n/2$ with $x>2/(n+3)$, and $H_x\le H_{1/4}=3/2$ for $n=5$, $H_x\le(n+2)^2/(4(n+3))\le n/2-1$ for $n\ge6$ (as $n^2-2n-16\ge0$); so $\varphi_2\le0$, a contradiction. If $n=4$, $\varphi_2>0$ forces $H_x>1$, i.e.\ $x<1/3$; as $x>W\ge2/7>1/4$, $H_x=3-6x$ and, as $r\ge4$, $\varphi_2\le2-6x$. Bounding the $p-2$ interior terms by $x$, $\Theta\le(p-1)x+\varphi_2\le2+(p-7)x$, i.e.\ $2-2x<10/7$ ($p=5$) and $2$ ($p=7$); see \cref{lem:fs-checks}\,(iv).

\emph{Case $2\le I<m$.} Put $\tau=m/2\in\{2,3\}$. If $I'\ge\tau-1$, then \cref{lem:sm-marked} ($i=j=\tau-1$) gives $L_{\tau-1}+V_{\tau-1}\le W$, since $(n+1)(\tau-1)\ge4(\tau-1)\ge m$. Suppose first $I\ge\tau$. Then $[X_\tau^2,Y_0]$ gives $y+2L_\tau\le\varphi_3$, so $y+L_I\le\varphi_3$. Each of the $I+I'+2$ positive terms of $\Theta$ is $\le x$; grouping some gives $\Theta\le(p-3)x+\varphi_3$: if $I+I'\le m-2$, group $y+L_I$; if $I+I'=m-1$, $[Y_{I'},X_I,X_{I-1}]$ (index sum $m+I-2\ge m$) bounds these three by $\varphi_3$; if $I+I'=m$ and $I'\ge\tau-1$, group $L_{\tau-1}+V_{\tau-1}\le W<x$ and $y+L_\tau+\max(L_{\tau+1},V_\tau)\le\varphi_3$ (lists $[Y_0,X_\tau,X_{\tau+1}]$ and $[Y_0,X_\tau,Y_\tau]$; the maximum is positive as $I+I'=2\tau$), leaving $p-4$ terms; if $I+I'=m$ and $I'<\tau-1$, then $p=7$, $(I,I')=(5,1)$; group $L_5+V_1\le\varphi_2<x$ and $y+L_3+L_4\le\varphi_3$, leaving $x,L_1,L_2$. Always $\Theta\le(p-3)x+\varphi_3\le pW$.

Finally let $I<\tau$; then $p=7$ and $I=2$. If $I'=0$ ($I'=1$), $[X_2^3,Y_0]$ ($[X_1,Y_1,X_2^2]$) gives $3L_2+y\le\varphi_4$ ($L_1+V_1+2L_2\le\varphi_4$), so $\Theta\le2x+\varphi_4$. If $I'=2$, $[X_2^2,Y_2]$ gives $L_2+V_2\le\varphi_3$, so $\Theta\le4x+\varphi_3$. All are at most $pW$ by \eqref{eq:fs-six}.
\end{proof}

By \cref{lem:sm-setup,lem:sm-bottom,prop:sm-order-two,prop:sm-order-three,cor:lg-done,prop:fs-dense,prop:fs-sparse}, \cref{thm:small-cutoff} has no counterexample.

\subsection{Finite checks}\label{sec:five-seven-checks}

\begin{lemma}\label{lem:fs-checks}
The following hold; \textup{(i)} and \textup{(iii)} are verified in exact rational arithmetic (the scripts are in the ancillary files), \textup{(ii)} and \textup{(iv)} by hand and also in exact rational arithmetic.
\begin{enumerate}[label=\textup{(\roman*)}]
\item Let $p\in\{5,7\}$. For $\nu\in pG$ use $W\ge\max(2-r/2,(28-r)/69)$ on $[3,4]$, $W\ge\max(2-2r/5,r/15)$ on $[4,5]$, $W\ge2/(j+3)$ on $[j,j+1]$, $j=5,6,7$ (\cref{lem:S-lower-bounds}); for $\nu\notin pG$ use $pW\ge p\cdot2P_p(d)/d\ge2+2(1-r/m)_+$. Then \eqref{eq:fs-J0} and \eqref{eq:fs-J1} (the latter replaced by $\bar s+W$ if $\nu\in pG$ and $r\ge p-2$) are at most $pW$ at $r\in\{3,220/67,4,30/7,5,6,7,8\}\cap[3,p+1]$ (so for $p=5$ only $r\le6$ occurs), and for $p=7$ the bounds \eqref{eq:fs-I2} are at most $pW$ at $r\in\{3,220/67,4\}$, for both kinds of $\nu$; here each closed interval between consecutive points is checked at its two ends with that interval's own lower bound for $W$. Between consecutive points the lower bound for $pW$ is affine and each upper bound is convex in $r$ (for the replaced bound the comparison $\bar s+W\le pW$ is $\bar s\le(p-1)W$, and $(p-1)W$ has the affine lower bound obtained from that of $W$; after the outer $\bar s+$ is distributed, every branch is affine in $(\bar s,r)$ with positive coefficient of $\bar s$, and $\bar s$ is convex with its kink at $r=p$), so the claims hold for all $r$. Equality occurs, e.g.\ $\bar s+2(2-\bar s+m-r)/(2m-1)=2=pW$ at $r=m$ for $\nu\notin pG$.
\item For $3<r<4$: if $\nu\in pG$ then $W\ge28/79$, so $5W\ge140/79>3/2$ and $7W\ge196/79>7/3$; if $\nu\notin pG$ then $5W\ge2$ for $p=5$ and $7W\ge2(2-r/6)>8/3$ for $p=7$. For $4\le r<5$ and $p=7$: $7W\ge2$, by $W\ge\max(2-2r/5,r/15)\ge2/7$ if $\nu\in pG$, and $pW\ge2$ if $\nu\notin pG$.
\item \eqref{eq:fs-six} holds with $W$ replaced by $w=\max(2-r/2,28/79)$ and $H_x=2-3x$, at $x\in\{w,1/2\}$, $r\in\{3,260/79,4\}$; and with $W$ replaced by $w=2/(n+3)$, $r=n$ and $(x,H_x)\in\{(w,(n+2)^2/(4(n+3))),(1/2,1/2)\}$ for $4\le n\le8$. For each of the six differences times $n+3$, the values $a_8,a_9,a_{10}$ at $n=8,9,10$ satisfy $a_8\le0$, $a_9-a_8\le0$, $a_{10}-2a_9+a_8\le0$.
\item For $n=3$, $(p+1)(7-r)/10-1/2\le pW$ with $W\ge\max(2-r/2,28/79)$: both sides are affine on $[3,260/79]$ and $[260/79,4]$, and at $r=3,260/79,4$ the pairs (left, right) are $(19/10,5/2)$, $(1363/790,140/79)$, $(13/10,140/79)$ for $p=5$ and $(27/10,7/2)$, $(1949/790,196/79)$, $(19/10,196/79)$ for $p=7$. For $n=4$, $W\ge2/7$, so $5W\ge10/7$ and $7W\ge2$.
\end{enumerate}
\end{lemma}

\section{Proof of the corollaries}\label{sec:corollaries}

Both corollaries come from describing how $M_n(d)$, and hence $\Gamma_n(c)$, depends on the arithmetic of $n$; \cref{thm:main} then transfers this to $F_c(n)$.

\begin{proof}[Proof of \cref{cor:three-quarters,cor:period}]
\emph{\Cref{cor:three-quarters}.} Here $d=1/4$, $(c-1/2)_+=1/4$, $S(1/4)=1/20$ (row $1$ of \cref{tab:S-intervals} at $d=e$) and $P_5(1/4)=1/20$, so $P_p(1/4)\le1/20$ for $p\ge5$ by \cref{lem:Pm-monotone}. Let $6\mid n$; then $p(n)\ge5$. If $4\nmid n$, then $g(n)=4$, $M_n(1/4)=1/16$ and $\Gamma_n(3/4)=5/16$; if $4\mid n$, then $12\mid n$, $g(n)\ge5$, $M_n(1/4)=1/20$ and $\Gamma_n(3/4)=3/10$. Apply \cref{thm:main}.

\emph{\Cref{cor:period}.} By \cref{lem:finite-selection}, only finitely many prime powers have $w(p^e)>S(d)$ (primes $p>\max(13,2\lfloor1/d\rfloor)$ have $w(p)\le S(d)$, and $d/p^e>S(d)>0$ bounds $p^e$), so $L(t)$ is finite for $t\ge S(d)$. Fix $n\ge1$; we first show
\begin{equation}\label{eq:period-max}
  M_n(d)=\max\bigl(\{S(d)\}\cup\{w(q): q\text{ a prime power},\ q\nmid n\}\bigr).
\end{equation}
The integer $g(n)$ is a prime power (if $g(n)=ab$ with coprime $a,b>1$, then $a,b<g(n)$ divide $n$, so $ab\mid n$), $p(n)$ is a prime not dividing $n$, and $d/p\le P_p(d)$ for primes $p$, so $w(g(n))\ge d/g(n)$ and the right side is $\ge M_n(d)$. Conversely, for a prime power $q\nmid n$: if $q=p$ is prime, then $p\ge p(n)$ and $w(p)=P_p(d)\le P_{p(n)}(d)$ by \cref{lem:Pm-monotone}; if $q=p^e$, $e\ge2$, then $q\ge g(n)$ and $w(q)=d/q\le d/g(n)$. Now let $t\ge S(d)$. By \eqref{eq:period-max}, $M_n(d)\le t$ iff every prime power $q$ with $w(q)>t$ divides $n$, i.e.\ iff $L(t)\mid n$; this is \eqref{eq:period-equiv}.

(i) For $t\ge S(d)$, $L(t)\mid L(S(d))$, so whether $L(t)\mid n$ depends only on $n\bmod L(S(d))$; as $M_n(d)\ge S(d)$, \eqref{eq:period-equiv} shows that $M_n(d)$ depends only on $n\bmod L(S(d))$ and equals $S(d)$ iff $L(S(d))\mid n$. So $L(S(d))$ is a period, the minimum is attained exactly at its multiples, and any period $T$ satisfies $L(S(d))\mid L(S(d))+T$, i.e.\ $L(S(d))\mid T$.

(ii) As $p(n)\ge g(n)$, once $g(n)\ge\max(16,2\lfloor1/d\rfloor+1)$ \cref{lem:finite-selection} gives $d/g(n)\le S(d)$ and $P_{p(n)}(d)\le S(d)$, so $M_n(d)=S(d)$; apply \cref{thm:main}.

(iii) By \eqref{eq:period-equiv} and (i), for $n$ uniform in $\{1,\dots,N\}$ and $t\ge S(d)$, $\Pr(M_n(d)\le t)\to1/L(t)$ (the density of multiples of $L(t)$, a divisor of the period $L(S(d))$), and $\Pr(M_n(d)<S(d))=0$. By \cref{thm:main}, $e_n:=F_c(n)/n-(c-1/2)_+-M_n(d)\to0$; for $\varepsilon>0$ and $n_0$ with $|e_n|\le\varepsilon$ for $n>n_0$, at most $n_0$ of the $N$ values of $n$ have $|e_n|>\varepsilon$, so $e_n\to0$ in probability as $N\to\infty$, and by Slutsky's lemma $F_c(n)/n-(c-1/2)_+=M_n(d)+e_n$ has the same weak limit.
\end{proof}

\section{Small cases and questions}\label{sec:questions}

\Cref{thm:main} determines $F_c(n)$ up to $o(n)$, and the $o(n)$ coming from the removal lemma is of tower type. We computed $F_c(n)$ exactly for all $n\le100$ when $c\in\{1/3,1/2\}$, all $n\le66$ when $c=2/3$, and all $n\le56$ when $c=3/4$, by an exact branch-and-bound search; each optimal set found was re-verified to avoid $n$, optimality rests on the pruning bound of the search, and for $n\le24$ the values were compared with exhaustive search (the ancillary script \texttt{check\_values.py}, \cref{sec:app-checks}). \Cref{tab:small} shows a stretch of consecutive values; the dependence on the divisors of $n$ is visible already here, e.g.\ for $41\le n\le56$ the table gives $F_{1/2}(n)=\lfloor n/4\rfloor$ for odd $n$ but $\lceil n/6\rceil+1$ for even $n$.

\begin{table}[ht]
\centering\small
\caption{Exact values of $F_c(n)$, each followed by $n\Gamma_n(c)$, for $41\le n\le56$.}\label{tab:small}
\renewcommand{\arraystretch}{1.1}
\begin{tabular}{r|rr|rr|rr}
 & \multicolumn{2}{c|}{$c=1/2$} & \multicolumn{2}{c|}{$c=2/3$} & \multicolumn{2}{c}{$c=3/4$}\\
$n$ & $F_c(n)$ & $n\Gamma_n(c)$ & $F_c(n)$ & $n\Gamma_n(c)$ & $F_c(n)$ & $n\Gamma_n(c)$\\ \hline
$41$ & $10$ & $41/4$ & $13$ & $41/3$ & $15$ & $123/8$\\
$42$ & $8$ & $7$ & $12$ & $21/2$ & $15$ & $105/8$\\
$43$ & $10$ & $43/4$ & $14$ & $43/3$ & $16$ & $129/8$\\
$44$ & $9$ & $22/3$ & $12$ & $110/9$ & $16$ & $44/3$\\
$45$ & $11$ & $45/4$ & $15$ & $15$ & $16$ & $135/8$\\
$46$ & $9$ & $23/3$ & $13$ & $115/9$ & $16$ & $46/3$\\
$47$ & $11$ & $47/4$ & $15$ & $47/3$ & $17$ & $141/8$\\
$48$ & $9$ & $8$ & $14$ & $12$ & $17$ & $72/5$\\
$49$ & $12$ & $49/4$ & $16$ & $49/3$ & $18$ & $147/8$\\
$50$ & $10$ & $25/3$ & $14$ & $125/9$ & $17$ & $50/3$\\
$51$ & $12$ & $51/4$ & $17$ & $17$ & $19$ & $153/8$\\
$52$ & $10$ & $26/3$ & $14$ & $130/9$ & $18$ & $52/3$\\
$53$ & $13$ & $53/4$ & $17$ & $53/3$ & $19$ & $159/8$\\
$54$ & $10$ & $9$ & $15$ & $27/2$ & $18$ & $135/8$\\
$55$ & $13$ & $55/4$ & $18$ & $55/3$ & $20$ & $165/8$\\
$56$ & $11$ & $28/3$ & $16$ & $140/9$ & $19$ & $56/3$\\
\end{tabular}
\end{table}

Small $n$ need care: the integers $1,\dots,k$ with $k(k+1)/2<n$ avoid $n$ trivially, and these $T(n)\approx\sqrt{2n}$ integers can outnumber $n\Gamma_n(c)$. For $c=1/3$ and even $n$ this happens throughout our range: $F_{1/3}(n)=\min\{T(n),\lfloor n/3\rfloor\}$ for every even $n\le100$ (the minimum matters only for $n=2,4,8$), while for even $n$, $T(n)<n/12\le n\Gamma_n(1/3)$ only for $n>264$. So these values say nothing about the asymptotic regime, and we leave $c=1/3$ out of the table. For $c\in\{1/2,2/3,3/4\}$ in the range above,
\[
  -\tfrac78\;\le\;F_c(n)-n\Gamma_n(c)\;\le\;\tfrac{13}5 ,
\]
the lower value being attained for $c=3/4$ and $n=21,29,37,45,53$, the upper one only for $c=3/4$, $n=48$. For all four values of $c$ we found $F_c(n)\ge\lfloor n\Gamma_n(c)\rfloor$, while \cref{prop:sharp-lower} gives $n\Gamma_n(c)-2$ for all $n$.

For $c=1/2$ and even $n\ge4$ the data have a closed form. The integers in $[\lceil (n-2)/3\rceil,\,n/2]$ avoid $n$: a single one is at most $n/2$, two distinct ones sum to at most $n-1$, and three or more distinct ones to at least $3\lceil(n-2)/3\rceil+3>n$. There are $\lceil n/6\rceil+1$ of them, and the search shows
\begin{equation}\label{eq:half-even}
  F_{1/2}(n)=\lceil n/6\rceil+1\qquad\text{for every even } n \text{ with } 32\le n\le100
\end{equation}
(for $n=30$ the value is $7$). These observations suggest the following questions.

\begin{enumerate}[label=(\arabic*)]
  \item Is $F_c(n)\ge\lfloor n\Gamma_n(c)\rfloor$ for all $0<c<1$ and all $n$?
  \item Is $F_c(n)-n\Gamma_n(c)$ bounded for each fixed $c$? Our argument gives only an error of tower type, through the removal lemma in \cref{sec:reduction}; even a bound $O_c(n^{1-\delta})$ for some $\delta>0$ would be of interest.
  \item Does \eqref{eq:half-even} hold for all even $n\ge32$? This would refine Alon's $F_{1/2}(n)=n/6+o(n)$ for even $n$ to an exact formula. The project of Davis~\cite{Dav26} states a formula for $F_{1/k}(n)$ valid for all sufficiently large $n$, with no explicit threshold, which for $k=2$ and even $n$ reads $F_{1/2}(n)=n/2-\lfloor(n-3)/3\rfloor=\lceil n/6\rceil+1$; if it is correct, the open part of this question is the threshold $32$.
  \item Is there a conceptual description of the six exceptional rows of \cref{tab:S-intervals} on $[1/4,1/2]$, which would explain their corners such as $921/3080$?
\end{enumerate}

\section{Formalization}\label{sec:formalization}

\Cref{thm:main}, with both assertions, \cref{cor:three-quarters,cor:period} and \cref{thm:abelian} have been formally verified in Lean~4~\cite{Lean4} with Mathlib~\cite{Mathlib}. This section records what is proved, how it was checked, and how the Lean proof corresponds to the proof in this paper. The development is available at
\begin{center}
  \url{https://github.com/daizisheng/erdos-361},\\ commit \leancommit.
\end{center}

\subsection{The formal statement}\label{sec:formal-statement}

The final theorem has no hypotheses:
\begin{center}
  \lean{Erdos361.Paper.thm_main : Erdos361.Paper.MainTheorem}.
\end{center}
Here \lean{MainTheorem} is the conjunction of \lean{AsymptoticFormula}, which says that $F_c(n)-n\Gamma_n(c)=o(n)$ for every real $c>0$, and \lean{SharpLowerBound}, which says that $F_c(n)\ge n\Gamma_n(c)-2$ for all real $c>0$ and all integers $n\ge1$. In these statements (the definitions below are in the namespace \lean{Erdos361.Final}, except \lean{envelope}, which is in \lean{Erdos361.W0Contract}) $F_c(n)$ is \lean{subsetSumAvoidanceNumber c n}, the largest cardinality of a subset of $\{1,\dots,\lfloor cn\rfloor\}$ none of whose subsets has sum $n$; this definition and the two it uses, \lean{AvoidsSubsetSum} and \lean{maxSubsetSumAvoidingCard}, agree with those of the \emph{formal-conjectures} repository~\cite{FC}. The coefficient $\Gamma_n(c)$ is \lean{finalMainTerm c n}, which equals $M_n(c)$ for $c\le1/2$, $c-\frac12+M_n(1-c)$ for $1/2<c<1$, and $c-\frac12$ for $c\ge1$. The function $M_n$ is \lean{mPrime}, built from \lean{snd} (the least positive integer $g(n)$ not dividing $n$), \lean{stair} ($P_p$) and \lean{envelope} ($S$). There are two differences of form. First, \lean{stair p d} omits the term $j=p-1$ of $P_p(d)$, which vanishes for $d\le1$; only $d\le1/2$ is used. Second, \lean{mPrime} takes the supremum of $P_p(d)$ over all primes $p\nmid n$, whereas \eqref{eq:main-term} uses only the least such prime $p(n)$. The two agree by \cref{lem:Pm-monotone}; this is also proved in Lean, where \lean{finalMainTerm_eq} gives $\Gamma_n(c)$ for $0<c<1$ exactly as in \eqref{eq:main-term}.

\subsection{Build and audit}\label{sec:formal-audit}

The development uses Lean~4.36.0 and Mathlib at commit
\begin{center}
  \lean{fc4f59e577feb1a4956671bc04ac18aaaf8cd842}.
\end{center}
It consists of $137$ modules in the directory \texttt{Erdos361}, with $34{,}906$ lines ($1.7\,\mathrm{MB}$), and a root file that only imports them.

\Cref{thm:main,thm:abelian} and the corollaries depend on the three standard axioms \lean{propext}, \lean{Classical.choice} and \mbox{\lean{Quot.sound}} and on no others. In particular the proofs contain no \lean{sorry} and do not use \lean{native_decide}, so every numerical comparison is checked by the Lean kernel. The build collects the axioms of these results and fails if any other axiom occurs. In addition, the compiled modules were replayed through the kernel with \lean{leanchecker}, one module at a time; all $137$ were accepted.

\subsection{Correspondence with the paper}\label{sec:formal-scope}

The Lean proof follows the structure of the proof given here: the window lemma and its corners, relative capacity and the transfer inequality, the two-prefix estimates, the upper window, and the induction for small cutoffs with the same case distinction by the order of the kernel. \Cref{tab:formal-map} lists the main correspondences; a complete list, in the order of the text, is the file \lean{Erdos361/Paper/Index.lean} of the repository. One organizational device is not visible in the text. The facts about the normalized masses $L_i$, $V_i$ and the deficits $\beta_i$ which a hypothetical counterexample provides are collected in three structures, \lean{Rows}, \lean{UpperRows} and \lean{LowRows}. The measure-theoretic part proves that a counterexample satisfies them, and the counting arguments of \cref{sec:prefixes,sec:upper,sec:small,sec:large,sec:five-seven} are then statements about finitely many real numbers. Similarly, the hypotheses of \cref{thm:window} are collected in a structure \lean{Window.Win}.

\begin{table}[tp]
\centering\footnotesize
\renewcommand{\arraystretch}{1}
\caption{Results of the paper and the corresponding Lean declarations.}\label{tab:formal-map}
\begin{tabular}{@{} >{\raggedright\arraybackslash}p{6.6cm} >{\raggedright\arraybackslash}p{8.5cm} @{}}
\toprule
Paper & Lean \\
\midrule
\cref{thm:main} & \lean{thm_main} \\
\cref{thm:main}, asymptotic formula & \lean{erdos361_paper}, \lean{erdos361_of_paper} \\
\cref{cor:three-quarters} & \lean{three_quarters_not_four}, \lean{three_quarters_four} \\
\cref{cor:period} & \lean{period_i}, \lean{period_ii}, \lean{period_iii} \\
\cref{rem:periods,tab:period-420} & \lean{period_quarter}, \lean{period_three_tenths}, \lean{three_tenths_value}, \lean{three_tenths_count} \\
\cref{lem:Pm-monotone,lem:Pm-reflect} & \lean{stair_anti}, \lean{stair_reflect} \\
\cref{lem:finite-selection} & \lean{finite_selection} \\
\cref{prop:basic-lower,prop:sharp-lower} & \lean{basic_lower}, \lean{basic_lower_F}, \lean{sharp_lower} \\
\cref{prop:dedup-refl} & \lean{Index.prop_dedup}, \lean{Index.prop_refl} \\
\cref{prop:bridge,prop:reverse-rounding} & \lean{Index.prop_bridge}, \lean{reverse_rounding} \\
\cref{lem:mixed-growth,lem:deficit-bound} & \lean{Index.lem_mixed_growth}, \lean{vacancy_phi} \\
\cref{lem:deficit-subadd,lem:pre-deficits} & \lean{row_beta_mono}, \lean{row_beta_add}, \lean{row_beta_le}, \lean{row_beta_reflect} \\
\cref{prop:divisor-bound,prop:relative-divisor} & \lean{joint_divisor}, \lean{divisor_bound}, \lean{safe_divisor} \\
\cref{lem:win-slices,lem:win-center,lem:win-avg} & \lean{Window.win_of_model}, \lean{Window.center_bound}, \lean{Window.Win.z2}, \lean{Window.single_band} \\
\cref{lem:win-low,prop:win-corners} & \lean{Window.low_corners}, \lean{Window.corners} \\
\cref{thm:window,cor:trivial-group}, upper bounds & \lean{Window.win_bound}, \lean{Window.w0} \\
\cref{prop:S-formula,cor:S-middle} & \lean{Window.corners_envelope}, \lean{S_formula_low}, \lean{S_formula_rows}, \lean{S_middle} \\
\cref{lem:rel-window,thm:scalar-relative} & \lean{Scalar.WPair.window}, \lean{scalarRelative} \\
\cref{lem:complementary-transfer,lem:sm-marked} & \lean{Index.lem_complementary_transfer_i}, \lean{row_l0}, \lean{row_v_top}, \lean{row_transfer} \\
\cref{lem:pre-short,lem:pre-pair} & \lean{row_short}, \lean{row_pair} \\
\cref{lem:pre-decomp,lem:pre-slope,lem:pre-sums} & \lean{two_prefix_split}, \lean{Rows.gap_slope}, \lean{two_prefix_dense} \\
\cref{lem:up-dense,lem:up-phase,lem:up-sparse} & \lean{upperCount_dense_large}, \lean{Index.lem_up_phase}, \lean{upperCount_sparse} \\
\cref{lem:up-R,lem:up-short} & \lean{row_center}, \lean{row_center_self}, \lean{upperCount_dense_small} \\
\cref{prop:upper-large-prime} & \lean{upperKernel} \\
\cref{lem:up-fullfibre} & \lean{Index.lem_up_fullfibre_two}, \lean{Index.lem_up_fullfibre_three} \\
\cref{lem:up-coprime3,lem:up-order3} & \lean{relSup_coprime_three}, \lean{order_three} \\
\cref{prop:up-relative6,lem:up-middle} & \lean{relSup_six}, \lean{upper_middle} \\
\cref{thm:upper-window} & \lean{upperOrdinary_of_kernel}, \lean{upperRelative_of_kernel} \\
\cref{lem:sm-pullback,lem:sm-setup,lem:sm-L} & \lean{Pays.map}, \lean{lowRowsOfFailure}, \lean{row_word} \\
\cref{lem:sm-short-reflection,lem:sm-bottom} & \lean{row_short_low}, \lean{lowCount_bottom} \\
\cref{lem:sm-half-target,lem:sm-doubling,prop:sm-order-two} & \lean{half_target}, \lean{envelope_double}, \lean{stair_double}, \lean{lowKernelTwo} \\
\cref{prop:sm-order-three} & \lean{lowKernelThree} \\
\cref{prop:lg-dense-middle,prop:lg-dense-long} & \lean{lowCount_mid_dense}, \lean{lowCount_long_dense} \\
\cref{prop:lg-sparse-middle,prop:lg-sparse-long} & \lean{lowCount_mid_sparse}, \lean{lowCount_long_sparse} \\
\cref{prop:fs-dense,prop:fs-sparse} & \lean{lowCount_five_seven_dense}, \lean{lowCount_five_seven_sparse} \\
\cref{thm:small-cutoff} & \lean{lowRelative_of_kernels}, \lean{lowRelative} \\
\cref{prop:model-lower} & \lean{budget_le_ordinarySup} \\
\cref{thm:abelian} & \lean{ordinarySup_eq_budget} \\
\bottomrule
\end{tabular}

\smallskip
{\footnotesize Names are in the namespace \lean{Erdos361.Paper}. Those beginning with \lean{Index} are in the file \lean{Erdos361/Paper/Index.lean}, which restates the numbered results of the text under names formed from their labels.\par}
\end{table}

The formal proofs follow the derivations given in the text, including the shorter arguments for \cref{prop:divisor-bound,prop:relative-divisor} (one joint argument), \cref{lem:half-density-ray}, Case~3 of the proof of \cref{thm:scalar-relative}, \cref{lem:pre-elem}\textup{(i),(ii)}, \cref{lem:up-coprime3}, \cref{prop:sm-order-two}, \cref{prop:lg-dense-long,prop:lg-sparse-long,prop:fs-dense,prop:fs-sparse}, the tabulated certificates of \cref{sec:app-corners-low,sec:app-corners-reduction,sec:app-corners-r123,sec:app-corners-two} and of Row~$5$ with $51\le a\le105/2$ in \cref{sec:app-corners-three} (same split points, case distinctions and rows), and Case~2 of the proof of \cref{prop:sharp-lower}. They differ from the text in the following details.
\begin{itemize}[leftmargin=2em]
  \item \emph{Staircases.} The constant $7$ in \cref{prop:basic-lower} is deduced from \cref{prop:sharp-lower}; the set $A$ with at least $nM_n(d)-6$ elements is constructed as in the text.
  \item \emph{Middle layer.} In \cref{lem:up-middle}, the statement that a sum of three points of $X$ has all lifts is deduced from $X+X\subseteq Y$, $X\subseteq E$ and the corresponding statement for $E+Y$, without a second application of Kneser's theorem. The bound for $\beta$ applies the divisor bound directly to the closed monoid $X_0\cup\{(0,0)\}$.
  \item \emph{Corners.} In \cref{sec:app-corners-three,sec:app-corners-four}, i.e.\ rows $4$--$6$ with three windows and row $6$ with four, the Lean proof uses other linear combinations of the same window, reflection and centre inequalities, except for Row~$5$ with $51\le a\le105/2$, where it uses the certificate of the text. They were found by linear programming, and the ranges of $a$ are subdivided differently.
  \item \emph{Phase bound.} \Cref{lem:up-phase} is proved with a closed additive source, consisting of $X_{k+1}$ and the points of $X_s$ $(s\le k)$ with phase at most a fixed multiple of $s$, instead of open phase strips and compact approximation; the underlying \lean{row_phase} assumes $k\ge1$, and \lean{Index.lem_up_phase} adds the trivial case $k=0$.
  \item \emph{Numerical comparisons.} Some elementary comparisons are arranged differently. For $S(v)\le v/5$ in Case~3 of the proof of \cref{thm:scalar-relative}, Lean uses the monotonicity of $S$, the bound $S(v)\le S(u)+v-u$ for $0\le u\le v$, and the values of $S$ at $79/280$, $921/3080$ and $67/220$ instead of the values in \cref{lem:rel-checks}\textup{(b)}. The integer inequalities in the last case of \cref{prop:lg-sparse-long} are proved directly, without the function $\Delta$ of \cref{lem:lg-checks}\textup{(iv)}.
  \item \emph{Forms of two statements.} \Cref{cor:period}\textup{(iii)} is stated as weak convergence, in the space of probability measures on the line, of the law of $F_c(n)/n$ for $n$ uniform on $\{1,\dots,N+1\}$; this is equivalent to the formulation in the text. \Cref{prop:reverse-rounding} is proved without the hypotheses $d\le1/2$ and $\rho<1$.
  \item \emph{Discrete inputs.} The finite form of Kneser's theorem is taken from the Lean proof of M.~Bak\v{s}ys and Y.~Dillies~\cite{BD23}, which is included in the development; what is needed for a circle times a finite group is derived from it by discretization. The removal statement needed for \cref{prop:bridge} is proved there from Szemer\'edi's regularity lemma~\cite{Szemeredi78}, which is in Mathlib. The relation $F_c(n)=\mathcal{G}(n,\lfloor cn\rfloor)+o(n)$ is deduced separately from Roth's theorem~\cite{Roth53}, also in Mathlib, and not from the same removal step.
\end{itemize}

\emph{Finite checks.} Every finite check on which the formalized results depend is proved inside Lean: the values of $S$, the corner inequalities, the numerical comparisons of \cref{sec:relative-checks,sec:upper-checks,sec:small-checks,sec:large-checks,sec:five-seven-checks}, the checks for \cref{lem:finite-selection,prop:sharp-lower}, and the periods and frequencies in \cref{rem:periods,tab:period-420}. Where the Lean argument differs in detail from the text, the inequalities proved there replace those listed in the text. The Lean proof does not use the scripts in the ancillary files. The consistency check (C2) of \cref{lem:sm-checks}, which no proof uses, has no counterpart in Lean.

\appendix
\counterwithin{table}{section}
\section{The removal step and the two-way bridge}\label{sec:app-bridge}

\begin{proof}[Proof of the first part of \cref{prop:dedup-refl} and of \cref{prop:bridge}]
Fix $0<\varepsilon<1$, let $h=\lceil4/\varepsilon\rceil$, $\widetilde n=(h+1)n$, and for $0<c\le1$ let $A\subseteq\{1,\dots,\lfloor cn\rfloor\}$ with $n\notin\Sigma(A)$. In $\Z/\widetilde n\Z$ let $f=\ind_A$, $e_{\widetilde n}(t)=e^{2\pi\mathrm{i}t/\widetilde n}$, $\widehat f(\xi)=(1/\widetilde n)\sum_xf(x)e_{\widetilde n}(-\xi x)$, and for $j\ge1$, $b\in\Z/\widetilde n\Z$,
\[
  C_j(b):=\widetilde n^{1-j}\#\{(a_1,\dots,a_j)\in A^j:a_1+\dots+a_j\equiv b\ (\mathrm{mod}\ \widetilde n)\}=\sum_{\xi\in\Z/\widetilde n\Z}\widehat f(\xi)^je_{\widetilde n}(\xi b).
\]
For $3\le j\le h$, sums of $j$-tuples in $A^j$ lie in $[j,jn]$ and $jn<\widetilde n$, so a solution of $a_1+\dots+a_j\equiv n$ has sum $n$, hence $a_u=a_v$ for some $u<v$ (as $n\notin\Sigma(A)$). For each $\{u,v\}$ fix $w\notin\{u,v\}$; the $j-2$ coordinates other than $a_v,a_w$ determine $a_v=a_u$ and $a_w=n-\sum_{i\ne w}a_i$. So $C_j(n)\le\binom j2\widetilde n^{j-2}\widetilde n^{1-j}=\binom j2/\widetilde n$.

Let $\varepsilon'=\varepsilon/(4(h+1)^3)$. The removal lemma (\cite[Theorem~1.5]{Green05}; \cite[Theorem~2]{KSV09} allows any finite group and any right-hand side) states: for $j\ge3$ and $\varepsilon''>0$ there is $\delta'>0$, depending only on $j,\varepsilon''$, such that for every finite abelian group $\Gamma$ and $A_1,\dots,A_j\subseteq\Gamma$, if $x_1+\dots+x_j=0$ has at most $\delta'|\Gamma|^{j-1}$ solutions with $x_i\in A_i$, then deleting at most $\varepsilon''|\Gamma|$ elements from each $A_i$ removes all solutions. With $\varepsilon''=\varepsilon'/j$, $A_1=\dots=A_{j-1}=A$, $A_j=A-b$ (shift the set removed from $A_j$ by $+b$, take the union) this gives, with $\delta=\min\bigl(1,\min_{3\le j\le h}\delta'(j,\varepsilon'/j)\bigr)$, a single threshold $0<\delta\le1$ depending only on $h,\varepsilon'$ (hence only on $\varepsilon$; by~\cite{Green05} of tower type in $1/\varepsilon$, which is how the tower-type size of $Q_0(\varepsilon)$ below arises), such that for $3\le j\le h$, $b\in\Z/\widetilde n\Z$: if $C_j(b)\le\delta$, deleting at most $\varepsilon' \widetilde n$ elements of $A$ removes all solutions in $A^j$ of $\sum_ia_i\equiv b$.

By Parseval, $\sum_\xi|\widehat f(\xi)|^2=|A|/\widetilde n\le1$, so $\mathcal L=\{\xi:|\widehat f(\xi)|\ge\delta/8\}$ has $|\mathcal L|\le64/\delta^2$. Cut the unit circle into $K=\lceil8\pi h/\delta\rceil$ equal arcs; by pigeonhole two of the vectors $(e_{\widetilde n}(\xi u))_{\xi\in\mathcal L}$, $0\le u\le K^{|\mathcal L|}$, lie in the same cell; their indices $u_1<u_2$ give $q=u_2-u_1$ with
\[
  1\le q\le K^{64/\delta^2}=:Q_0(\varepsilon),\qquad|e_{\widetilde n}(\xi q)-1|\le2\pi/K\quad(\xi\in\mathcal L).
\]
So $q$ is a common near-period of the large Fourier coefficients: shifting the target $n$ by a small multiple $kq$ of $q$ barely changes $C_j$. Indeed, for $3\le j\le h$ and $0\le k\le j$, $|e_{\widetilde n}(-\xi kq)-1|\le k|e_{\widetilde n}(\xi q)-1|\le2\pi h/K$ for $\xi\in\mathcal L$, $|\widehat f(\xi)|^j\le|\widehat f(\xi)|^2$, and $|\widehat f(\xi)|^j\le(\delta/8)|\widehat f(\xi)|^2$ for $\xi\notin\mathcal L$, so
\[
  |C_j(n-kq)-C_j(n)|\le\frac{2\pi h}K\sum_{\xi\in\mathcal L}|\widehat f(\xi)|^j+2\sum_{\xi\notin\mathcal L}|\widehat f(\xi)|^j\le\frac{2\pi h}K+\frac\delta4\le\frac\delta2.
\]
Once $\binom h2/\widetilde n\le\delta/2$, all $C_j(n-kq)\le\delta$ ($3\le j\le h$, $0\le k\le j$); the union of the sets removed for these $\sum_{j=3}^h(j+1)\le(h+1)^2$ equations (from the original $A$) has $\le(h+1)^2\varepsilon' \widetilde n=\varepsilon n/4$ elements.

Delete this union, the elements $a\le n/h$, those with $a+q\ge cn$ (needed only for \cref{prop:bridge}, to keep generator intervals in $[0,d]$), and $n/2$ if $n$ is even; let $B$ be the rest. Then $|A|-|B|\le\varepsilon n/4+n/h+(q+1)+1\le\varepsilon n$ for large $n$ (as $1/h\le\varepsilon/4$, $q\le Q_0(\varepsilon)$). If $n=\sum_{i=1}^jb_i$ with $b_i\in B$, then $j<h$ (each $b_i>n/h$); $j=1$ fails as $n\notin A$; $j=2$ as $b_1\ne b_2$ contradicts $n\notin\Sigma(A)$ and $n/2\notin B$; and $3\le j<h$ was removed with $k=0$. So $n\notin\langle B\rangle$, $\mathcal{G}(n,\lfloor cn\rfloor)\ge|A|-\varepsilon n$; with $A$ optimal for $F_c(n)$ and $\varepsilon\downarrow0$, $F_c(n)=\mathcal{G}(n,\lfloor cn\rfloor)+o(n)$.

For \cref{prop:bridge}, take $c=d\le1/2$, $A\subseteq\{1,\dots,\lfloor dn\rfloor\}$ with $n\notin\langle A\rangle$ (so $n\notin\Sigma(A)$) and $|A|=\mathcal{G}(n,\lfloor dn\rfloor)$, and $B$, $q\le Q_0(\varepsilon)$ as above. Let $\Omega\subseteq[0,\infty)\times\Z/q\Z$ be the additive monoid generated by $[b/n,(b+q)/n]\times\{b\bmod q\}$, $b\in B$. As all generators have times $>1/h$, only finitely many sums of generators meet $[0,T]\times\Z/q\Z$, so $\Omega$ is closed. Suppose $(1,n\bmod q)=\sum_{i=1}^j(t_i,b_i\bmod q)$ with $b_i\in B$, $b_i/n\le t_i\le(b_i+q)/n$. As $b_i+q<dn\le n/2$, each $t_i<1/2$, so $j\ge3$; as $t_i>1/h$, $j<h$. Also $\sum_ib_i\le n\le\sum_ib_i+jq$ and $\sum_ib_i\equiv n\pmod q$, so $n-\sum_ib_i=kq$ with $0\le k\le j$, contradicting the removal. So $\Omega$ is admissible over $\Z/q\Z$ with target $n\bmod q$. The generator intervals lie in $[0,d]$, have length $q/n$, and for distinct $b\equiv b'\pmod q$ in $B$ have disjoint interiors, as $|b-b'|\ge q$. Hence
\[
  \mu_q(\Omega;d)\ge\frac1q\cdot|B|\cdot\frac qn=\frac{|B|}n\ge\frac{\mathcal{G}(n,\lfloor dn\rfloor)}n-\varepsilon.\qedhere
\]
\end{proof}

\begin{proposition}[Reverse rounding]\label{prop:reverse-rounding}
Let $\Omega$ be admissible over $\Z/q\Z$ with target $\nu$, let $0<d\le1/2$, and let $0<\rho<1$ with $[1,1+\rho]\cap\Omega_\nu=\varnothing$ (it exists as $\Omega$ is closed and $(1,\nu)\notin\Omega$). Then for every integer $n\ge1$ with $n\equiv\nu\pmod q$,
\[
  \mu_q(\Omega;d)\le\frac{\mathcal{G}(n,\lfloor dn\rfloor)}n+\frac{q/\rho+q}n.
\]
In particular, \eqref{eq:integer-upper} implies $V_q(\nu;d)\le B_{\Z/q\Z}(\nu;d)$.
\end{proposition}

\begin{proof}
Here $q\ge1$ and $n\ge1$, so the denominators are positive. For $g\in\Z/q\Z$ and $s\in\Omega_g\cap[(q/\rho+q)/n,d]$ let $x\le ns$ be the largest integer $\equiv g\pmod q$; let $A$ be the set of these $x$. Then $x>ns-q\ge q/\rho>0$ and $x\le dn$, so $A\subseteq\{1,\dots,\lfloor dn\rfloor\}$, and $q<\rho x$ gives $x\le ns<x+q<(1+\rho)x$. If $\sum_ix_i=n$ with $x_i\in A$ coming from $(s_i,g_i)\in\Omega$, then $\sum_ig_i\equiv n\equiv\nu\pmod q$ and, by $x_i\le ns_i<(1+\rho)x_i$, $1\le\sum_is_i<1+\rho$, so $(\sum_is_i,\nu)\in\Omega$ contradicts the choice of $\rho$. Thus $n\notin\langle A\rangle$ and $|A|\le \mathcal{G}(n,\lfloor dn\rfloor)$. Each $x\in A$ comes only from times $s\in[x/n,(x+q)/n)$ on the label $x\bmod q$, a set of measure $\le q/n$; summing over $x$ and dividing by $q$ gives $\mu_q(\Omega;d)-(q/\rho+q)/n\le|A|/n$.

For the last claim fix $q,\nu,d$, let $\bar k=\max(16,2\lfloor1/d\rfloor+1)$ and $\bar L=\lcm\{1\le k\le\bar k:\gcd(k,q)\mid\nu\}$. If a prime power $p^a$ divides $\gcd(q,\bar L)$, then $p^a\mid k$ for some $k\le\bar k$ with $\gcd(k,q)\mid\nu$, so $p^a\mid\gcd(k,q)\mid\nu$; thus $\gcd(q,\bar L)\mid\nu$, and by the Chinese remainder theorem there are arbitrarily large $n$ with $n\equiv\nu\pmod q$ and $\bar L\mid n$. For such $n$ we claim $M_n(d)=B_{\Z/q\Z}(\nu;d)$; ``$\ge$'' is \eqref{eq:cyclic-budget-le}. By \cref{lem:finite-selection} (with $m=g(n)$ or $m=p(n)$ if these exceed $\bar k$), $M_n(d)$ is $S(d)$, or $d/k$ for some $k\le\bar k$ with $k\nmid n$, or $P_p(d)$ for a prime $p\le\bar k$ with $p\nmid n$. If $k\le\bar k$ and $k\nmid n$, then $k\nmid\bar L$, so $j=\gcd(k,q)\nmid\nu$, and the subgroup of index $j\le k$ of $\Z/q\Z$ avoids $\nu$: $d\,\delta_{\Z/q\Z}(\nu)\ge d/k$. If $p\le\bar k$ is prime and $p\nmid n$, then $\gcd(p,q)\nmid\nu$ forces $p\mid q$, $p\nmid\nu$, so $p\in\mathcal P_q(\nu)$. Letting $n\to\infty$ along these integers in the reverse rounding inequality and using \eqref{eq:integer-upper} gives $\mu_q(\Omega;d)\le B_{\Z/q\Z}(\nu;d)$.
\end{proof}

\section{Proof of the corner inequalities}\label{sec:app-corners}
% Generated by anc/check_certificates.py --write-tex from anc/corner_certificates.json.
% Do not edit by hand: change the JSON and regenerate.
% \certtables{<id>} typesets the terms table (if the certificate owns it) and the
% tabulation table of certificate <id>. The tables are not floating, so that they
% stay at their place in the argument; each is typeset at \normalsize if it fits the
% line width, else at \small, else at \footnotesize with narrower columns.
\makeatletter
\newsavebox\cert@box
\newcommand\certcaption{\def\@captype{table}\caption}
\newcommand\certfloat[2]{%
  \par\begingroup\centering
  \sbox\cert@box{#2}%
  \ifdim\wd\cert@box>\linewidth\sbox\cert@box{\small #2}\fi
  \ifdim\wd\cert@box>\linewidth\sbox\cert@box{\footnotesize\setlength\tabcolsep{3pt}#2}\fi
  \typeout{certtable width: \the\wd\cert@box\space of \the\linewidth}%
  \medskip #1\par\nopagebreak\smallskip
  \usebox\cert@box\par\medskip
  \endgroup}
\newcommand\certtables[1]{%
  \@ifundefined{certtables@#1}{\PackageError{certtables}{Unknown certificate #1}{}}%
  {\csname certtables@#1\endcsname}}
\makeatother

% ---- certificate r4-n3-c-lo ----
\expandafter\def\csname certtables@r4-n3-c-lo\endcsname{%
\certfloat{\certcaption{Terms of the certificate for Row~$4$, $N=3$, $\tfrac{20}{3}\le a\le\tfrac{23}{3}$ (units $L=60$).}\label{tab:cert-r4-n3-c-lo-terms}}{%
\begin{tabular}{@{}ll@{\qquad}ll@{}}
\toprule
$P$ & $F(23)$ & $T_{5}$ & $F(46-2a)$ \\
$T_{1}$ & $F(23-a)$ & $T_{6}$ & $F(46-3a)$ \\
$T_{2}$ & $F(23-2a)$ & $T_{7}$ & $F(46-4a)$ \\
$T_{3}$ & $F(46)$ & $T_{8}$ & $F(2a)$ \\
$T_{4}$ & $F(46-a)$ & $T_{9}$ & $F(14)$ \\
\midrule
\multicolumn{4}{@{}l@{}}{$F(23-3a)=F(a)=0$ (arguments $\le a$ on every range).} \\
\bottomrule
\end{tabular}}%
\certfloat{\certcaption{Proof by tabulation of $4P\le 30-\tfrac{3}{2}a$ on $\tfrac{20}{3}\le a\le 7$ (with row~(7)) and of $4P\le 16+\tfrac{1}{2}a$ on $7\le a\le \tfrac{23}{3}$ (with row~(7$'$) instead), with terms from \cref{tab:cert-r4-n3-c-lo-terms}.}\label{tab:cert-r4-n3-c-lo}\label{tab:cert-r4-n3-c-hi}}{%
\begin{tabular}{@{}rrrrrrrrrrrr@{\qquad}l@{\quad}r@{}}
\toprule
$P$ & $T_{1}$ & $T_{2}$ & $T_{3}$ & $T_{4}$ & $T_{5}$ & $T_{6}$ & $T_{7}$ & $T_{8}$ & $T_{9}$ & $1$ & $a$ &  &  \\
\midrule
$2$ & $-2$ &  & $-1$ & $1$ &  &  &  &  &  &  &  & merge $(23, 23)$ & (1) \\
$1$ &  & $-1$ &  & $-1$ & $1$ &  &  &  &  &  &  & merge $(23, 23-a)$ & (2) \\
$1$ & $-1$ & $1$ &  &  & $-1$ & $1$ &  &  &  &  &  & merge $(23, 23-2a)$ & (3) \\
 & $1$ &  &  &  &  & $-1$ & $1$ &  &  &  &  & merge $(23-a, 23-2a)$ & (4) \\
 &  & $2$ &  &  &  &  & $-1$ & $1$ &  &  &  & \eqref{eq:win-scale}, $n=2$, $m=0$, $[a, 23-2a]$ & (5) \\
 &  &  & $1$ &  &  &  &  &  & $-1$ & $-16$ &  & reflection at $46$ $(=)$ & (6) \\
 &  &  &  &  &  &  &  & $-1$ & $1$ & $-14$ & $2$ & Lipschitz, $[2a, 14]$, $\tfrac{20}{3}\le a\le 7$ & (7) \\
 &  &  &  &  &  &  &  & $-1$ & $1$ &  &  & monotone, $[14, 2a]$, $7\le a\le \tfrac{23}{3}$ & (7$'$) \\
 & $2$ & $-2$ &  &  &  &  &  &  &  &  & $-\tfrac{1}{2}$ & $\tfrac{1}{2}\times{}$ bracket $[040]$ & (8) \\
\midrule
$4$ &  &  &  &  &  &  &  &  &  & $-30$ & $\tfrac{3}{2}$ & $4P\le 30-\tfrac{3}{2}a$, sum with (7), $\tfrac{20}{3}\le a\le 7$ &  \\
$4$ &  &  &  &  &  &  &  &  &  & $-16$ & $-\tfrac{1}{2}$ & $4P\le 16+\tfrac{1}{2}a$, sum with (7$'$), $7\le a\le \tfrac{23}{3}$ &  \\
\bottomrule
\end{tabular}}%
}
% ---- certificate r4-n3-c-hi ----
\expandafter\def\csname certtables@r4-n3-c-hi\endcsname{\PackageError{certtables}{Certificate r4-n3-c-hi is typeset in the table of r4-n3-c-lo}{}}
% ---- certificate r5-mid-lo ----
\expandafter\def\csname certtables@r5-mid-lo\endcsname{%
\certfloat{\certcaption{Terms of the certificate for Row~$5$, $N=3$, $51\le a\le\tfrac{105}{2}$ (units $L=420$).}\label{tab:cert-r5-mid-lo-terms}}{%
\begin{tabular}{@{}ll@{\qquad}ll@{}}
\toprule
$P$ & $F(177)$ & $T_{4}$ & $F(3a-66)$ \\
$T_{1}$ & $F(243-a)$ & $T_{5}$ & $F(4a-66)$ \\
$T_{2}$ & $F(243-2a)$ & $T_{6}$ & $F(5a-66)$ \\
$T_{3}$ & $F(243-3a)$ & $T_{7}$ & $F(486-6a)$ \\
\midrule
\multicolumn{4}{@{}l@{}}{$F(243-4a)=F(2a-66)=0$ (arguments $\le a$ on every range).} \\
\bottomrule
\end{tabular}}%
\certfloat{\certcaption{Proof by tabulation of $7P\le 387-2a$ on $51\le a\le \tfrac{103}{2}$ (with row~(7)) and of $7P\le 10a-231$ on $\tfrac{103}{2}\le a\le \tfrac{105}{2}$ (with row~(7$'$) instead), with terms from \cref{tab:cert-r5-mid-lo-terms}.}\label{tab:cert-r5-mid-lo}\label{tab:cert-r5-mid-hi}}{%
\begin{tabular}{@{}rrrrrrrrrr@{\qquad}l@{\quad}r@{}}
\toprule
$P$ & $T_{1}$ & $T_{2}$ & $T_{3}$ & $T_{4}$ & $T_{5}$ & $T_{6}$ & $T_{7}$ & $1$ & $a$ &  &  \\
\midrule
 &  & $2$ &  &  &  & $-2$ & $2$ & $-552$ & $10$ & $2\times{}$ merge $(243-3a, 243-2a)$, refl.\ $486-5a$ & (1) \\
$1$ & $-1$ &  & $1$ & $-1$ & $1$ &  &  & $33$ & $-1$ & merge $(243-3a, 4a-66)$, refl.\ $177+a$ & (2) \\
 & $2$ & $-2$ & $2$ &  & $-2$ & $2$ &  &  & $-2$ & $2\times{}$ merge $(243-3a, 243-a)$, refl.\ $486-4a, 486-5a$ & (3) \\
$2$ & $-2$ & $2$ & $-2$ & $2$ &  &  &  & $66$ & $-2$ & $2\times{}$ merge $(3a-66, 243-2a)$, refl.\ $177+a$ & (4) \\
 & $1$ &  & $-1$ & $-1$ & $1$ &  &  &  & $-1$ & merge $(243-2a, 4a-66)$, refl.\ $177+2a, 177+a$ & (5) \\
$2$ &  & $-2$ &  &  &  &  &  & $66$ & $-2$ & merge $(2a-66, 243)$, clock $2a$, refl.\ $243, 177+2a$ & (6) \\
$2$ &  &  &  &  &  &  & $-2$ &  &  & $2\times{}$ monotone, $[177, 486-6a]$, $51\le a\le \tfrac{103}{2}$ & (7) \\
$2$ &  &  &  &  &  &  & $-2$ & $618$ & $-12$ & $2\times{}$ Lipschitz, $[486-6a, 177]$, $\tfrac{103}{2}\le a\le \tfrac{105}{2}$ & (7$'$) \\
\midrule
$7$ &  &  &  &  &  &  &  & $-387$ & $2$ & $7P\le 387-2a$, sum with (7), $51\le a\le \tfrac{103}{2}$ &  \\
$7$ &  &  &  &  &  &  &  & $231$ & $-10$ & $7P\le 10a-231$, sum with (7$'$), $\tfrac{103}{2}\le a\le \tfrac{105}{2}$ &  \\
\bottomrule
\end{tabular}}%
}
% ---- certificate r5-mid-hi ----
\expandafter\def\csname certtables@r5-mid-hi\endcsname{\PackageError{certtables}{Certificate r5-mid-hi is typeset in the table of r5-mid-lo}{}}
% ---- certificate low-n9 ----
\expandafter\def\csname certtables@low-n9\endcsname{\PackageError{certtables}{Certificate low-n9 is typeset in the table of pw-low}{}}
% ---- certificate low-n8-a ----
\expandafter\def\csname certtables@low-n8-a\endcsname{\PackageError{certtables}{Certificate low-n8-a is typeset in the table of pw-low}{}}
% ---- certificate low-n8-b ----
\expandafter\def\csname certtables@low-n8-b\endcsname{\PackageError{certtables}{Certificate low-n8-b is typeset in the table of pw-low}{}}
% ---- certificate low-n7-a ----
\expandafter\def\csname certtables@low-n7-a\endcsname{\PackageError{certtables}{Certificate low-n7-a is typeset in the table of pw-low}{}}
% ---- certificate low-n7-b ----
\expandafter\def\csname certtables@low-n7-b\endcsname{\PackageError{certtables}{Certificate low-n7-b is typeset in the table of pw-low}{}}
% ---- certificate low-n7-c ----
\expandafter\def\csname certtables@low-n7-c\endcsname{%
\certfloat{\certcaption{Terms of the certificate for the low corner $n=7$, $\tfrac83\le a\le 3$ (units $L=30$).}\label{tab:cert-low-n7-c-terms}}{%
\begin{tabular}{@{}ll@{\qquad}ll@{}}
\toprule
$P$ & $F(7)$ & $T_{7}$ & $F(9)$ \\
$T_{1}$ & $F(4)$ & $T_{8}$ & $F(12-a)$ \\
$T_{2}$ & $F(7-a)$ & $T_{9}$ & $F(12)$ \\
$T_{3}$ & $F(8-a)$ & $T_{10}$ & $F(14)$ \\
$T_{4}$ & $F(2a)$ & $T_{11}$ & $F(22-2a)$ \\
$T_{5}$ & $F(8)$ & $T_{12}$ & $F(22-a)$ \\
$T_{6}$ & $F(11-a)$ &  &  \\
\midrule
\multicolumn{4}{@{}l@{}}{$F(7-2a)=F(4-a)=F(a)=0$ (arguments $\le a$ on the range).} \\
\bottomrule
\end{tabular}}%
\certfloat{\certcaption{Proof by tabulation of $12P\le 12$ on $\tfrac{8}{3}\le a\le 3$, with terms from \cref{tab:cert-low-n7-c-terms}.}\label{tab:cert-low-n7-c}}{%
\begin{tabular}{@{}rrrrrrrrrrrrrrr@{\qquad}l@{\quad}r@{}}
\toprule
$P$ & $T_{1}$ & $T_{2}$ & $T_{3}$ & $T_{4}$ & $T_{5}$ & $T_{6}$ & $T_{7}$ & $T_{8}$ & $T_{9}$ & $T_{10}$ & $T_{11}$ & $T_{12}$ & $1$ & $a$ &  &  \\
\midrule
$6$ & $-3$ &  &  &  &  &  & $-1$ &  & $1$ &  &  &  & $-6$ &  & \eqref{eq:Z2}, $p=3$, $u=4$, refl.\ $21$ & (1) \\
 &  &  &  &  &  &  & $1$ & $-1$ &  &  &  &  &  &  & monotone, $[9, 12-a]$ & (2) \\
 & $1$ &  & $-1$ &  & $1$ &  &  & $1$ & $-1$ &  &  &  &  &  & merge $(8, 4)$ & (3) \\
 & $2$ & $2$ &  & $2$ &  & $-2$ &  &  &  &  &  &  &  &  & $2\times{}$ \eqref{eq:win-slice}, $[a,4]$, $[a,7-a]$ & (4) \\
 &  &  & $3$ & $-3$ &  &  &  &  &  &  &  &  &  &  & $3\times{}$ monotone, $[8-a, 2a]$ & (5) \\
 &  &  &  &  & $-2$ & $2$ &  &  &  & $1$ & $-1$ &  & $1$ &  & \eqref{eq:win-scale}, $n=2$, $m=0$, $[8, 11-a]$, refl.\ $16$ & (6) \\
$2$ &  & $-2$ & $-1$ &  &  &  &  &  &  &  &  & $1$ & $-7$ &  & merges $(7,7)$, $(14,8)$, refl.\ $22$ & (7) \\
$1$ &  &  & $-1$ &  & $1$ &  &  &  &  &  & $1$ & $-1$ &  &  & merges $(7,7-a)$, $(14-a,8)$ & (8) \\
$3$ &  &  &  & $1$ &  &  &  &  &  & $-1$ &  &  &  &  & \eqref{eq:Z2}, $p=2$, $u=a$ & (9) \\
\midrule
$12$ &  &  &  &  &  &  &  &  &  &  &  &  & $-12$ &  & $12P\le 12$ &  \\
\bottomrule
\end{tabular}}%
}
% ---- certificate red-r4-n4-lo ----
\expandafter\def\csname certtables@red-r4-n4-lo\endcsname{%
\certfloat{\certcaption{Terms of the certificate for Row~$4$, $N=4$, $\tfrac{23}{5}\le a\le\tfrac{23}{4}$ (units $L=60$).}\label{tab:cert-red-r4-n4-lo-terms}}{%
\begin{tabular}{@{}ll@{}}
\toprule
$P$ & $F(23)$ \\
$T_{1}$ & $F(46)$ \\
$T_{2}$ & $F(14)$ \\
$T_{3}$ & $F(14-a)$ \\
$T_{4}$ & $F(2a)$ \\
\midrule
\multicolumn{2}{@{}l@{}}{$F(a)=0$ (arguments $\le a$ on every range).} \\
\bottomrule
\end{tabular}}%
\certfloat{\certcaption{Proof by tabulation of $7P\le 60-\tfrac{11}{2}a$ on $\tfrac{23}{5}\le a\le \tfrac{14}{3}$ (with row~(4)) and of $7P\le 32+\tfrac{1}{2}a$ on $\tfrac{14}{3}\le a\le \tfrac{23}{4}$ (with row~(4$'$) instead), with terms from \cref{tab:cert-red-r4-n4-lo-terms}.}\label{tab:cert-red-r4-n4-lo}\label{tab:cert-red-r4-n4-hi}}{%
\begin{tabular}{@{}rrrrrrr@{\qquad}l@{\quad}r@{}}
\toprule
$P$ & $T_{1}$ & $T_{2}$ & $T_{3}$ & $T_{4}$ & $1$ & $a$ &  &  \\
\midrule
$7$ & $-2$ &  &  & $2$ &  &  & $2\times{}$ \eqref{eq:Z2}, $p=2$, $u=a$ & (1) \\
 & $2$ & $-2$ &  &  & $-32$ &  & $2\times{}$ reflection at $46$ $(=)$ & (2) \\
 &  & $2$ & $-2$ &  &  & $-\tfrac{1}{2}$ & $\tfrac{1}{2}\times{}$ \eqref{eq:Z1} for $(14, 14, 14, 14)$ & (3) \\
 &  &  & $2$ & $-2$ & $-28$ & $6$ & $2\times{}$ Lipschitz, $[2a, 14-a]$, $\tfrac{23}{5}\le a\le \tfrac{14}{3}$ & (4) \\
 &  &  & $2$ & $-2$ &  &  & $2\times{}$ monotone, $[14-a, 2a]$, $\tfrac{14}{3}\le a\le \tfrac{23}{4}$ & (4$'$) \\
\midrule
$7$ &  &  &  &  & $-60$ & $\tfrac{11}{2}$ & $7P\le 60-\tfrac{11}{2}a$, sum with (4), $\tfrac{23}{5}\le a\le \tfrac{14}{3}$ &  \\
$7$ &  &  &  &  & $-32$ & $-\tfrac{1}{2}$ & $7P\le 32+\tfrac{1}{2}a$, sum with (4$'$), $\tfrac{14}{3}\le a\le \tfrac{23}{4}$ &  \\
\bottomrule
\end{tabular}}%
}
% ---- certificate red-r4-n4-hi ----
\expandafter\def\csname certtables@red-r4-n4-hi\endcsname{\PackageError{certtables}{Certificate red-r4-n4-hi is typeset in the table of red-r4-n4-lo}{}}
% ---- certificate lp-r1-n2-1 ----
\expandafter\def\csname certtables@lp-r1-n2-1\endcsname{\PackageError{certtables}{Certificate lp-r1-n2-1 is typeset in the table of pw-r1-n2}{}}
% ---- certificate lp-r1-n2-2 ----
\expandafter\def\csname certtables@lp-r1-n2-2\endcsname{\PackageError{certtables}{Certificate lp-r1-n2-2 is typeset in the table of pw-r1-n2}{}}
% ---- certificate lp-r1-n2-3 ----
\expandafter\def\csname certtables@lp-r1-n2-3\endcsname{%
\certfloat{\certcaption{Terms of the certificate for Row~$1$, $N=2$, $\tfrac{98}{3}\le a\le \tfrac{273}{8}$ (units $L=280$).}\label{tab:cert-lp-r1-n2-3-terms}}{%
\begin{tabular}{@{}lll@{}}
\toprule
$P$ & $F(79)$ &  \\
$T_{1}$ & $F(79-a)$ & $y$ \\
\midrule
\multicolumn{3}{@{}l@{}}{$F(79-2a)=0$ (arguments $\le a$ on the range).} \\
\bottomrule
\end{tabular}}%
\certfloat{\certcaption{Proof by tabulation of $168P\le 2352$ on $\tfrac{98}{3}\le a\le \tfrac{273}{8}$, with terms from \cref{tab:cert-lp-r1-n2-3-terms}.}\label{tab:cert-lp-r1-n2-3}}{%
\begin{tabular}{@{}rrrr@{\qquad}l@{\quad}r@{}}
\toprule
$P$ & $T_{1}$ & $1$ & $a$ &  &  \\
\midrule
$140$ & $-140$ & $-1260$ &  & $35\times{}$ bracket $[40]$ & (1) \\
$28$ & $112$ &  & $-28$ & $28\times{}$ bracket $[15]$ & (2) \\
 & $28$ & $-1092$ & $28$ & $4\times{}$ bracket $[07]$ & (3) \\
\midrule
$168$ &  & $-2352$ &  & $168P\le 2352$ &  \\
\bottomrule
\end{tabular}}%
}
% ---- certificate lp-r1-n2-4 ----
\expandafter\def\csname certtables@lp-r1-n2-4\endcsname{%
\certfloat{\certcaption{Terms of the certificate for Row~$1$, $N=2$, $\tfrac{273}{8}\le a\le 36$ (units $L=280$).}\label{tab:cert-lp-r1-n2-4-terms}}{%
\begin{tabular}{@{}lll@{}}
\toprule
$P$ & $F(79)$ &  \\
$T_{1}$ & $F(79-a)$ & $y$ \\
\midrule
\multicolumn{3}{@{}l@{}}{$F(201-5a)=F(79-2a)=F(a)=0$ (arguments $\le a$ on the range).} \\
\bottomrule
\end{tabular}}%
\certfloat{\certcaption{Proof by tabulation of $56P\le 784$ on $\tfrac{273}{8}\le a\le 36$, with terms from \cref{tab:cert-lp-r1-n2-4-terms}.}\label{tab:cert-lp-r1-n2-4}}{%
\begin{tabular}{@{}rrrr@{\qquad}l@{\quad}r@{}}
\toprule
$P$ & $T_{1}$ & $1$ & $a$ &  &  \\
\midrule
$52$ & $-52$ & $-468$ &  & $13\times{}$ bracket $[40]$ & (1) \\
 & $28$ &  & $-4$ & $4\times{}$ bracket $[07]$ & (2) \\
$4$ & $24$ & $-316$ & $4$ & $4\times{}$ \eqref{eq:win-five} & (3) \\
\midrule
$56$ &  & $-784$ &  & $56P\le 784$ &  \\
\bottomrule
\end{tabular}}%
}
% ---- certificate lp-r1-n2-5 ----
\expandafter\def\csname certtables@lp-r1-n2-5\endcsname{%
\certfloat{\certcaption{Terms of the certificate for Row~$1$, $N=2$, $36\le a\le \tfrac{79}{2}$ (units $L=280$).}\label{tab:cert-lp-r1-n2-5-terms}}{%
\begin{tabular}{@{}lll@{}}
\toprule
$P$ & $F(79)$ &  \\
$T_{1}$ & $F(79-a)$ & $y$ \\
\midrule
\multicolumn{3}{@{}l@{}}{$F(201-5a)=F(79-2a)=F(a)=0$ (arguments $\le a$ on the range).} \\
\bottomrule
\end{tabular}}%
\certfloat{\certcaption{Proof by tabulation of $37P\le 553-a$ on $36\le a\le \tfrac{79}{2}$, with terms from \cref{tab:cert-lp-r1-n2-5-terms}.}\label{tab:cert-lp-r1-n2-5}}{%
\begin{tabular}{@{}rrrr@{\qquad}l@{\quad}r@{}}
\toprule
$P$ & $T_{1}$ & $1$ & $a$ &  &  \\
\midrule
$32$ & $-32$ &  & $-8$ & $8\times{}$ bracket $[40]$ & (1) \\
$5$ & $30$ & $-395$ & $5$ & $5\times{}$ \eqref{eq:win-five} & (2) \\
 & $2$ & $-158$ & $4$ & $2\times{}$ Lipschitz, $[a, 79-a]$ & (3) \\
\midrule
$37$ &  & $-553$ & $1$ & $37P\le 553-a$ &  \\
\bottomrule
\end{tabular}}%
}
% ---- certificate lp-r2-n2-1 ----
\expandafter\def\csname certtables@lp-r2-n2-1\endcsname{\PackageError{certtables}{Certificate lp-r2-n2-1 is typeset in the table of pw-r2-n2}{}}
% ---- certificate lp-r2-n2-2 ----
\expandafter\def\csname certtables@lp-r2-n2-2\endcsname{\PackageError{certtables}{Certificate lp-r2-n2-2 is typeset in the table of pw-r2-n2}{}}
% ---- certificate lp-r2-n2-3 ----
\expandafter\def\csname certtables@lp-r2-n2-3\endcsname{%
\certfloat{\certcaption{Terms of the certificate for Row~$2$, $N=2$, $\tfrac{1485}{4}\le a\le \tfrac{1525}{4}$ (units $L=3080$).}\label{tab:cert-lp-r2-n2-3-terms}}{%
\begin{tabular}{@{}lll@{}}
\toprule
$P$ & $F(921)$ &  \\
$T_{1}$ & $F(1238-2a)$ & $b$ \\
$T_{2}$ & $F(2763-2a)$ &  \\
$T_{3}$ & $F(921-a)$ & $y$ \\
$T_{4}$ & $F(1842-a)$ & $P_1$ \\
$T_{5}$ & $F(2763-a)$ &  \\
$T_{6}$ & $F(1842)$ & $P_0$ \\
$T_{7}$ & $F(2763)$ &  \\
$T_{8}$ & $F(2a)$ & $A$ \\
$T_{9}$ & $F(317+2a)$ &  \\
$T_{10}$ & $F(3a-604)$ & $F(t)$ \\
\midrule
\multicolumn{3}{@{}l@{}}{$F(2159-5a)=F(921-2a)=F(317)=F(a)=0$ (arguments $\le a$ on the range).} \\
\bottomrule
\end{tabular}}%
\certfloat{\certcaption{Proof by tabulation of $26P\le 2748+4a$ on $\tfrac{1485}{4}\le a\le \tfrac{1525}{4}$, with terms from \cref{tab:cert-lp-r2-n2-3-terms}.}\label{tab:cert-lp-r2-n2-3}}{%
\begin{tabular}{@{}rrrrrrrrrrrrr@{\qquad}l@{\quad}r@{}}
\toprule
$P$ & $T_{1}$ & $T_{2}$ & $T_{3}$ & $T_{4}$ & $T_{5}$ & $T_{6}$ & $T_{7}$ & $T_{8}$ & $T_{9}$ & $T_{10}$ & $1$ & $a$ &  &  \\
\midrule
$12$ &  &  & $-12$ & $6$ &  & $-6$ &  &  &  &  &  &  & $6\times{}$ merge $(921, 921)$ & (1) \\
$3$ &  &  & $-3$ & $-3$ & $3$ & $3$ & $-3$ &  &  &  &  &  & $3\times{}$ merge $(1842, 921)$ & (2) \\
 &  & $3$ & $3$ & $-3$ & $-3$ & $3$ &  &  &  &  &  &  & $3\times{}$ merge $(1842, 921-a)$ & (3) \\
 &  &  &  &  &  &  & $3$ &  &  &  & $-3669$ &  & $3\times{}$ reflection at $2763$ $(=)$ & (4) \\
 &  & $-3$ &  &  &  &  &  &  & $3$ &  & $3669$ & $-6$ & $(-3)\times{}$ reflection at $2763-2a$ $(=)$ & (5) \\
 &  &  & $3$ &  &  &  &  & $3$ & $-3$ & $3$ &  &  & $3\times{}$ \eqref{eq:win-slice}, $[a, 921-a]$, $[a, 3a-604]$ & (6) \\
$9$ & $-3$ &  & $-3$ &  &  &  &  & $-3$ &  &  & $-906$ &  & $3\times{}$ \eqref{eq:win-star} & (7) \\
 & $3$ &  &  &  &  &  &  &  &  & $-3$ &  &  & $3\times{}$ monotone, $[1238-2a, 3a-604]$ & (8) \\
$2$ &  &  & $12$ &  &  &  &  &  &  &  & $-1842$ & $2$ & $2\times{}$ \eqref{eq:win-five} & (9) \\
\midrule
$26$ &  &  &  &  &  &  &  &  &  &  & $-2748$ & $-4$ & $26P\le 2748+4a$ &  \\
\bottomrule
\end{tabular}}%
}
% ---- certificate lp-r2-n2-4 ----
\expandafter\def\csname certtables@lp-r2-n2-4\endcsname{%
\certfloat{\certcaption{Terms of the certificate for Row~$2$, $N=2$, $\tfrac{1525}{4}\le a\le \tfrac{1238}{3}$ (units $L=3080$).}\label{tab:cert-lp-r2-n2-4-terms}}{%
\begin{tabular}{@{}lll@{}}
\toprule
$P$ & $F(921)$ &  \\
$T_{1}$ & $F(1238-2a)$ & $b$ \\
$T_{2}$ & $F(2763-2a)$ &  \\
$T_{3}$ & $F(921-a)$ & $y$ \\
$T_{4}$ & $F(1842-a)$ & $P_1$ \\
$T_{5}$ & $F(2763-a)$ &  \\
$T_{6}$ & $F(1842)$ & $P_0$ \\
$T_{7}$ & $F(2763)$ &  \\
$T_{8}$ & $F(2a)$ & $A$ \\
$T_{9}$ & $F(317+2a)$ &  \\
$T_{10}$ & $F(3a-604)$ & $F(t)$ \\
\midrule
\multicolumn{3}{@{}l@{}}{$F(2159-5a)=F(921-2a)=F(317)=F(a)=0$ (arguments $\le a$ on the range).} \\
\bottomrule
\end{tabular}}%
\certfloat{\certcaption{Proof by tabulation of $34P\le 5608$ on $\tfrac{1525}{4}\le a\le \tfrac{1238}{3}$, with terms from \cref{tab:cert-lp-r2-n2-4-terms}.}\label{tab:cert-lp-r2-n2-4}}{%
\begin{tabular}{@{}rrrrrrrrrrrrr@{\qquad}l@{\quad}r@{}}
\toprule
$P$ & $T_{1}$ & $T_{2}$ & $T_{3}$ & $T_{4}$ & $T_{5}$ & $T_{6}$ & $T_{7}$ & $T_{8}$ & $T_{9}$ & $T_{10}$ & $1$ & $a$ &  &  \\
\midrule
$16$ &  &  & $-16$ & $8$ &  & $-8$ &  &  &  &  &  &  & $8\times{}$ merge $(921, 921)$ & (1) \\
$4$ &  &  & $-4$ & $-4$ & $4$ & $4$ & $-4$ &  &  &  &  &  & $4\times{}$ merge $(1842, 921)$ & (2) \\
 &  & $4$ & $4$ & $-4$ & $-4$ & $4$ &  &  &  &  &  &  & $4\times{}$ merge $(1842, 921-a)$ & (3) \\
 &  &  &  &  &  &  & $4$ &  &  &  & $-4892$ &  & $4\times{}$ reflection at $2763$ $(=)$ & (4) \\
 &  & $-4$ &  &  &  &  &  &  & $4$ &  & $4892$ & $-8$ & $(-4)\times{}$ reflection at $2763-2a$ $(=)$ & (5) \\
 &  &  & $4$ &  &  &  &  & $4$ & $-4$ & $4$ &  &  & $4\times{}$ \eqref{eq:win-slice}, $[a, 921-a]$, $[a, 3a-604]$ & (6) \\
$12$ & $-4$ &  & $-4$ &  &  &  &  & $-4$ &  &  & $-1208$ &  & $4\times{}$ \eqref{eq:win-star} & (7) \\
$2$ &  &  & $12$ &  &  &  &  &  &  &  & $-1842$ & $2$ & $2\times{}$ \eqref{eq:win-five} & (8) \\
 & $3$ &  &  &  &  &  &  &  &  &  & $-1320$ & $3$ & $3\times{}$ centre $440$, $[a,1238-2a]$ & (9) \\
 & $1$ &  &  &  &  &  &  &  &  &  & $-1238$ & $3$ & Lipschitz, $[a, 1238-2a]$ & (10) \\
 &  &  & $4$ &  &  &  &  &  &  & $-4$ &  &  & $4\times{}$ monotone, $[921-a, 3a-604]$ & (11) \\
\midrule
$34$ &  &  &  &  &  &  &  &  &  &  & $-5608$ &  & $34P\le 5608$ &  \\
\bottomrule
\end{tabular}}%
}
% ---- certificate lp-r2-n2-5 ----
\expandafter\def\csname certtables@lp-r2-n2-5\endcsname{%
\certfloat{\certcaption{Terms of the certificate for Row~$2$, $N=2$, $\tfrac{1238}{3}\le a\le \tfrac{921}{2}$ (units $L=3080$).}\label{tab:cert-lp-r2-n2-5-terms}}{%
\begin{tabular}{@{}lll@{}}
\toprule
$P$ & $F(921)$ &  \\
$T_{1}$ & $F(1842-2a)$ & $P_2$ \\
$T_{2}$ & $F(921-a)$ & $y$ \\
$T_{3}$ & $F(1842-a)$ & $P_1$ \\
$T_{4}$ & $F(1238)$ & $\Lambda$ \\
$T_{5}$ & $F(1842)$ & $P_0$ \\
$T_{6}$ & $F(2a)$ & $A$ \\
$T_{7}$ & $F(3a)$ & $G_3$ \\
\midrule
\multicolumn{3}{@{}l@{}}{$F(1842-4a)=F(a)=0$ (arguments $\le a$ on the range).} \\
\bottomrule
\end{tabular}}%
\certfloat{\certcaption{Proof by tabulation of $2P\le 302$ on $\tfrac{1238}{3}\le a\le \tfrac{921}{2}$, with terms from \cref{tab:cert-lp-r2-n2-5-terms}.}\label{tab:cert-lp-r2-n2-5}}{%
\begin{tabular}{@{}rrrrrrrrrr@{\qquad}l@{\quad}r@{}}
\toprule
$P$ & $T_{1}$ & $T_{2}$ & $T_{3}$ & $T_{4}$ & $T_{5}$ & $T_{6}$ & $T_{7}$ & $1$ & $a$ &  &  \\
\midrule
$2$ &  & $-2$ & $1$ &  & $-1$ &  &  &  &  & merge $(921, 921)$ & (1) \\
 & $1$ &  & $-1$ &  &  & $-1$ & $1$ &  &  & merge $(3a, 1842-4a)$ & (2) \\
 & $-1$ & $2$ &  &  &  & $1$ &  &  &  & \eqref{eq:win-scale}, $n=2$, $m=0$, $[a, 921-a]$ & (3) \\
 &  &  &  & $-1$ & $1$ &  &  & $-302$ &  & reflection at $1842$ $(=)$ & (4) \\
 &  &  &  & $1$ &  &  & $-1$ &  &  & monotone, $[1238, 3a]$ & (5) \\
\midrule
$2$ &  &  &  &  &  &  &  & $-302$ &  & $2P\le 302$ &  \\
\bottomrule
\end{tabular}}%
}
% ---- certificate lp-r2-n3-1 ----
\expandafter\def\csname certtables@lp-r2-n3-1\endcsname{\PackageError{certtables}{Certificate lp-r2-n3-1 is typeset in the table of pw-r2-n3}{}}
% ---- certificate lp-r2-n3-2 ----
\expandafter\def\csname certtables@lp-r2-n3-2\endcsname{\PackageError{certtables}{Certificate lp-r2-n3-2 is typeset in the table of pw-r2-n3}{}}
% ---- certificate r123-r2-n3-top ----
\expandafter\def\csname certtables@r123-r2-n3-top\endcsname{%
\certfloat{\certcaption{Terms of the certificate for Row~$2$, $N=3$, $285\le a\le 307$ (units $L=3080$).}\label{tab:cert-r123-r2-n3-top-terms}}{%
\begin{tabular}{@{}ll@{}}
\toprule
$P$ & $F(921)$ \\
$T_{1}$ & $F(2763)$ \\
$T_{2}$ & $F(3a)$ \\
$T_{3}$ & $F(317)$ \\
\midrule
\multicolumn{2}{@{}l@{}}{$F(317-a)=F(a)=0$ (arguments $\le a$ on the range).} \\
\bottomrule
\end{tabular}}%
\certfloat{\certcaption{Proof by tabulation of $8P\le 2144-\tfrac{29}{10}a$ on $285\le a\le 307$, with terms from \cref{tab:cert-r123-r2-n3-top-terms}.}\label{tab:cert-r123-r2-n3-top}}{%
\begin{tabular}{@{}rrrrrr@{\qquad}l@{\quad}r@{}}
\toprule
$P$ & $T_{1}$ & $T_{2}$ & $T_{3}$ & $1$ & $a$ &  &  \\
\midrule
$7$ & $-1$ & $1$ &  &  &  & \eqref{eq:Z2}, $p=3$, $u=a$ & (1) \\
 & $1$ &  & $-1$ & $-1223$ &  & reflection at $2763$ $(=)$ & (2) \\
$1$ &  & $-1$ &  & $-921$ & $3$ & Lipschitz, $[3a, 921]$ & (3) \\
 &  &  & $1$ &  & $-\tfrac{1}{10}$ & $\tfrac{1}{10}\times{}$ \eqref{eq:Z1} for ten copies of $317$ & (4) \\
\midrule
$8$ &  &  &  & $-2144$ & $\tfrac{29}{10}$ & $8P\le 2144-\tfrac{29}{10}a$ &  \\
\bottomrule
\end{tabular}}%
}
% ---- certificate r123-r2-n3-mid-a ----
\expandafter\def\csname certtables@r123-r2-n3-mid-a\endcsname{%
\certfloat{\certcaption{Terms of the certificate for Row~$2$, $N=3$, $275\le a\le 285$ (units $L=3080$).}\label{tab:cert-r123-r2-n3-mid-a-terms}}{%
\begin{tabular}{@{}lll@{}}
\toprule
$P$ & $F(921)$ &  \\
$T_{1}$ & $F(921-a)$ & $y+z$ \\
$T_{2}$ & $F(921-2a)$ & $z$ \\
$T_{3}$ & $F(2a)$ & $A$ \\
$T_{4}$ & $F(3a)$ & $G_3$ \\
$T_{5}$ & $F(7a)$ & $G_7$ \\
$T_{6}$ & $F(921+7a)$ & $H_7$ \\
$T_{7}$ & $F(307)$ & $b$ \\
$T_{8}$ & $F(614)$ & $c$ \\
$T_{9}$ & $F(336)$ &  \\
$T_{10}$ & $F(510)$ &  \\
$T_{11}$ & $F(817)$ &  \\
$T_{12}$ & $F(336+a)$ &  \\
\midrule
\multicolumn{3}{@{}l@{}}{$F(2159-7a)=F(921-3a)=F(a)=0$ (arguments $\le a$ on the range).} \\
\bottomrule
\end{tabular}}%
\certfloat{\certcaption{Proof by tabulation of $22P\le 2772+3a$ on $275\le a\le 285$, with terms from \cref{tab:cert-r123-r2-n3-mid-a-terms}.}\label{tab:cert-r123-r2-n3-mid-a}}{%
\begin{tabular}{@{}rrrrrrrrrrrrrrr@{\qquad}l@{\quad}r@{}}
\toprule
$P$ & $T_{1}$ & $T_{2}$ & $T_{3}$ & $T_{4}$ & $T_{5}$ & $T_{6}$ & $T_{7}$ & $T_{8}$ & $T_{9}$ & $T_{10}$ & $T_{11}$ & $T_{12}$ & $1$ & $a$ &  &  \\
\midrule
$19$ & $-12$ & $-3$ & $-3$ & $3$ & $3$ & $-3$ &  &  &  &  &  &  &  &  & columns of \eqref{eq:Z5} & (1) \\
 &  &  &  &  &  & $3$ &  &  &  &  &  &  & $1857$ & $-21$ & $3\times{}$ reflection at $921+7a$ $(=)$ & (2) \\
$3$ &  & $9$ &  &  & $-3$ &  & $-9$ &  &  &  &  &  & $-4620$ & $21$ & $3\times{}$ \eqref{eq:Z7} & (3) \\
 &  &  &  &  &  &  & $3$ &  & $-3$ & $3$ & $-3$ & $3$ &  &  & $3\times{}$ \eqref{eq:win-slice}, $[336, 510]$, $[a, 307]$ & (4) \\
 &  &  &  &  &  &  &  &  & $3$ & $-3$ &  &  &  &  & $3\times{}$ monotone, $[336, 510]$ & (5) \\
 &  &  &  & $-3$ &  &  &  &  &  &  & $3$ &  &  &  & $3\times{}$ monotone, $[817, 3a]$ & (6) \\
 &  &  &  &  &  &  &  & $3$ &  &  &  & $-3$ & $-9$ &  & $3\times{}$ $F(614)\le F(336+a)+3$ & (7) \\
 &  &  & $3$ &  &  &  & $6$ & $-3$ &  &  &  &  &  &  & $3\times{}$ \eqref{eq:win-scale}, $n=2$, $m=0$, $[a, 307]$ & (8) \\
 & $12$ & $-6$ &  &  &  &  &  &  &  &  &  &  &  & $-3$ & $3\times{}$ bracket $[042]$ & (9) \\
\midrule
$22$ &  &  &  &  &  &  &  &  &  &  &  &  & $-2772$ & $-3$ & $22P\le 2772+3a$ &  \\
\bottomrule
\end{tabular}}%
}
% ---- certificate r123-r2-n3-mid-b ----
\expandafter\def\csname certtables@r123-r2-n3-mid-b\endcsname{%
\certfloat{\certcaption{Terms of the certificate for Row~$2$, $N=3$, $275\le a\le 285$ (units $L=3080$).}\label{tab:cert-r123-r2-n3-mid-b-terms}}{%
\begin{tabular}{@{}lll@{}}
\toprule
$P$ & $F(921)$ &  \\
$T_{1}$ & $F(921-a)$ & $y+z$ \\
$T_{2}$ & $F(921-2a)$ & $z$ \\
$T_{3}$ & $F(2a)$ & $A$ \\
$T_{4}$ & $F(307)$ & $b$ \\
$T_{5}$ & $F(614)$ & $c$ \\
$T_{6}$ & $F(614-a)$ &  \\
$T_{7}$ & $F(1020)$ &  \\
$T_{8}$ & $F(921+6a)$ & $H_6$ \\
$T_{9}$ & $F(7a)$ & $G_7$ \\
\midrule
\multicolumn{3}{@{}l@{}}{$F(921-3a)=F(a)=0$ (arguments $\le a$ on the range).} \\
\bottomrule
\end{tabular}}%
\certfloat{\certcaption{Proof by tabulation of $246P\le 40590$ on $275\le a\le 285$, with terms from \cref{tab:cert-r123-r2-n3-mid-b-terms}.}\label{tab:cert-r123-r2-n3-mid-b}}{%
\begin{tabular}{@{}rrrrrrrrrrrr@{\qquad}l@{\quad}r@{}}
\toprule
$P$ & $T_{1}$ & $T_{2}$ & $T_{3}$ & $T_{4}$ & $T_{5}$ & $T_{6}$ & $T_{7}$ & $T_{8}$ & $T_{9}$ & $1$ & $a$ &  &  \\
\midrule
$171$ & $-171$ &  &  &  & $57$ & $-57$ &  &  &  & $-16929$ &  & $57\times{}$ \eqref{eq:Z1}, $(921,921,921,614)$ & (1) \\
 &  &  & $57$ & $114$ & $-57$ &  &  &  &  &  &  & $57\times{}$ \eqref{eq:win-scale}, $n=2$, $[a,307]$ & (2) \\
 &  & $-57$ &  &  &  & $57$ &  &  &  &  &  & $57\times{}$ $F(614-a)\le z$ & (3) \\
 & $112$ & $-96$ & $-16$ &  &  &  & $16$ &  &  &  & $-32$ & $16\times{}$ $7y+z\le 2a+A-F(1020)$ & (4) \\
$16$ &  & $48$ &  & $-48$ &  &  & $-16$ &  &  &  &  & $16\times{}$ $F(1020)\ge P+3(z-b)$ & (5) \\
$16$ & $24$ & $16$ & $-16$ &  &  &  &  & $-8$ & $8$ & $-7368$ & $24$ & $8\times{}$ (C), Lipschitz & (6) \\
$21$ & $35$ & $28$ & $-21$ &  &  &  &  & $-14$ & $14$ & $4333$ & $-14$ & $7\times{}$ (C$'$), refl., mon. & (7) \\
 &  & $-22$ &  &  &  &  &  & $22$ &  & $13618$ & $-132$ & $22\times{}$ $H_6\le 6a-619+z$ & (8) \\
$22$ &  & $66$ &  & $-66$ &  &  &  &  & $-22$ & $-33880$ & $154$ & $22\times{}$ \eqref{eq:Z7} & (9) \\
 &  & $13$ &  &  &  &  &  &  &  & $-364$ &  & $13\times{}$ $z\le 28$ & (10) \\
 &  & $4$ & $-4$ &  &  &  &  &  &  &  &  & $4\times{}$ monotone, $[921-2a, 2a]$ & (11) \\
\midrule
$246$ &  &  &  &  &  &  &  &  &  & $-40590$ &  & $246P\le 40590$ &  \\
\bottomrule
\end{tabular}}%
}
% ---- certificate r123-r3-n2-init-b ----
\expandafter\def\csname certtables@r123-r3-n2-init-b\endcsname{\PackageError{certtables}{Certificate r123-r3-n2-init-b is typeset in the table of pw-r3-n2}{}}
% ---- certificate r123-r3-n2-init-c ----
\expandafter\def\csname certtables@r123-r3-n2-init-c\endcsname{\PackageError{certtables}{Certificate r123-r3-n2-init-c is typeset in the table of pw-r3-n2}{}}
% ---- certificate r123-r3-n3-init-a ----
\expandafter\def\csname certtables@r123-r3-n3-init-a\endcsname{\PackageError{certtables}{Certificate r123-r3-n3-init-a is typeset in the table of pw-r3-n3}{}}
% ---- certificate r123-r3-n3-init-b ----
\expandafter\def\csname certtables@r123-r3-n3-init-b\endcsname{\PackageError{certtables}{Certificate r123-r3-n3-init-b is typeset in the table of pw-r3-n3}{}}
% ---- certificate r123-r3-n3-init-c ----
\expandafter\def\csname certtables@r123-r3-n3-init-c\endcsname{\PackageError{certtables}{Certificate r123-r3-n3-init-c is typeset in the table of pw-r3-n3}{}}
% ---- certificate r123-r3-n2-top ----
\expandafter\def\csname certtables@r123-r3-n2-top\endcsname{%
\certfloat{\certcaption{Terms of the certificate for Row~$3$, $N=2$, $\tfrac{86}{3}\le a\le \tfrac{67}{2}$ (units $L=220$).}\label{tab:cert-r123-r3-n2-top-terms}}{%
\begin{tabular}{@{}lll@{}}
\toprule
$P$ & $F(67)$ &  \\
$T_{1}$ & $F(67-a)$ & $y$ \\
$T_{2}$ & $F(134)$ & $P_0$ \\
$T_{3}$ & $F(134-a)$ & $P_1$ \\
$T_{4}$ & $F(134-2a)$ & $P_2$ \\
$T_{5}$ & $F(2a)$ & $A$ \\
$T_{6}$ & $F(3a)$ & $G_3$ \\
$T_{7}$ & $F(86)$ & $\Lambda$ \\
\midrule
\multicolumn{3}{@{}l@{}}{$F(134-4a)=F(a)=0$ (arguments $\le a$ on the range).} \\
\bottomrule
\end{tabular}}%
\certfloat{\certcaption{Proof by tabulation of $2P\le 24$ on $\tfrac{86}{3}\le a\le \tfrac{67}{2}$, with terms from \cref{tab:cert-r123-r3-n2-top-terms}.}\label{tab:cert-r123-r3-n2-top}}{%
\begin{tabular}{@{}rrrrrrrrrr@{\qquad}l@{\quad}r@{}}
\toprule
$P$ & $T_{1}$ & $T_{2}$ & $T_{3}$ & $T_{4}$ & $T_{5}$ & $T_{6}$ & $T_{7}$ & $1$ & $a$ &  &  \\
\midrule
$2$ & $-2$ & $-1$ & $1$ &  &  &  &  &  &  & merge $(67, 67)$ & (1) \\
 &  &  & $-1$ & $1$ & $-1$ & $1$ &  &  &  & merge $(3a, 134-4a)$ & (2) \\
 & $2$ &  &  & $-1$ & $1$ &  &  &  &  & \eqref{eq:win-scale}, $n=2$, $m=0$, $[a, 67-a]$ & (3) \\
 &  & $1$ &  &  &  &  & $-1$ & $-24$ &  & reflection at $134$ $(=)$ & (4) \\
 &  &  &  &  &  & $-1$ & $1$ &  &  & monotone, $[86, 3a]$ & (5) \\
\midrule
$2$ &  &  &  &  &  &  &  & $-24$ &  & $2P\le 24$ &  \\
\bottomrule
\end{tabular}}%
}
% ---- certificate r123-r3-n3-top ----
\expandafter\def\csname certtables@r123-r3-n3-top\endcsname{%
\certfloat{\certcaption{Terms of the certificate for Row~$3$, $N=3$, $\tfrac{62}{3}\le a\le \tfrac{67}{3}$ (units $L=220$).}\label{tab:cert-r123-r3-n3-top-terms}}{%
\begin{tabular}{@{}ll@{}}
\toprule
$P$ & $F(67)$ \\
$T_{1}$ & $F(201)$ \\
$T_{2}$ & $F(3a)$ \\
\midrule
\multicolumn{2}{@{}l@{}}{$F(19)=F(a)=0$ (arguments $\le a$ on the range).} \\
\bottomrule
\end{tabular}}%
\certfloat{\certcaption{Proof by tabulation of $8P\le 158-3a$ on $\tfrac{62}{3}\le a\le \tfrac{67}{3}$, with terms from \cref{tab:cert-r123-r3-n3-top-terms}.}\label{tab:cert-r123-r3-n3-top}}{%
\begin{tabular}{@{}rrrrr@{\qquad}l@{\quad}r@{}}
\toprule
$P$ & $T_{1}$ & $T_{2}$ & $1$ & $a$ &  &  \\
\midrule
$7$ & $-1$ & $1$ &  &  & \eqref{eq:Z2}, $p=3$, $u=a$ & (1) \\
 & $1$ &  & $-91$ &  & reflection at $201$ $(=)$ & (2) \\
$1$ &  & $-1$ & $-67$ & $3$ & Lipschitz, $[3a, 67]$ & (3) \\
\midrule
$8$ &  &  & $-158$ & $3$ & $8P\le 158-3a$ &  \\
\bottomrule
\end{tabular}}%
}
% ---- certificate r123-r3-n4 ----
\expandafter\def\csname certtables@r123-r3-n4\endcsname{%
\certfloat{\certcaption{Terms of the certificate for Row~$3$, $N=4$, $\tfrac{67}{5}\le a\le \tfrac{67}{4}$ (units $L=220$).}\label{tab:cert-r123-r3-n4-terms}}{%
\begin{tabular}{@{}ll@{\qquad}ll@{}}
\toprule
$P$ & $F(67)$ & $T_{4}$ & $F(2a)$ \\
$T_{1}$ & $F(67-a)$ & $T_{5}$ & $F(3a)$ \\
$T_{2}$ & $F(67-2a)$ & $T_{6}$ & $F(201)$ \\
$T_{3}$ & $F(67-3a)$ & $T_{7}$ & $F(19)$ \\
\midrule
\multicolumn{4}{@{}l@{}}{$F(67-4a)=F(a)=F(5a-67)=0$ (arguments $\le a$ on the range).} \\
\bottomrule
\end{tabular}}%
\certfloat{\certcaption{Proof by tabulation of $8P\le 91+\tfrac{7}{24}a$ on $\tfrac{67}{5}\le a\le \tfrac{67}{4}$, with terms from \cref{tab:cert-r123-r3-n4-terms}.}\label{tab:cert-r123-r3-n4}}{%
\begin{tabular}{@{}rrrrrrrrrr@{\qquad}l@{\quad}r@{}}
\toprule
$P$ & $T_{1}$ & $T_{2}$ & $T_{3}$ & $T_{4}$ & $T_{5}$ & $T_{6}$ & $T_{7}$ & $1$ & $a$ &  &  \\
\midrule
$\tfrac{15}{2}$ &  &  &  &  & $1$ & $-1$ &  &  &  & \eqref{eq:Z2}, $p=3$, $u=a$ & (1) \\
 &  &  &  &  &  & $1$ & $-1$ & $-91$ &  & reflection at $201$ $(=)$ & (2) \\
 &  &  &  & $-1$ &  &  & $1$ &  &  & monotone, $[19, 2a]$ & (3) \\
 &  & $1$ & $-1$ & $1$ & $-1$ &  &  &  &  & merge $(67-2a, 5a-67)$ & (4) \\
 &  & $-\tfrac{1}{2}$ & $1$ &  &  &  &  &  &  & $\tfrac{1}{2}\times{}$ merge $(67-3a, a)$ & (5) \\
$\tfrac{1}{2}$ & $-\tfrac{1}{2}$ &  &  &  &  &  &  &  & $-\tfrac{1}{6}$ & $\tfrac{1}{6}\times{}$ bracket $[3000]$ & (6) \\
 & $\tfrac{1}{2}$ & $-\tfrac{1}{2}$ &  &  &  &  &  &  & $-\tfrac{1}{8}$ & $\tfrac{1}{8}\times{}$ bracket $[0400]$ & (7) \\
\midrule
$8$ &  &  &  &  &  &  &  & $-91$ & $-\tfrac{7}{24}$ & $8P\le 91+\tfrac{7}{24}a$ &  \\
\bottomrule
\end{tabular}}%
}
% ---- certificate r123-r3-n3-mid ----
\expandafter\def\csname certtables@r123-r3-n3-mid\endcsname{%
\certfloat{\certcaption{Terms of the certificate for Row~$3$, $N=3$, $20\le a\le \tfrac{62}{3}$ (units $L=220$).}\label{tab:cert-r123-r3-n3-mid-terms}}{%
\begin{tabular}{@{}lll@{}}
\toprule
$P$ & $F(67)$ &  \\
$T_{1}$ & $F(67-a)$ & $y+z$ \\
$T_{2}$ & $F(67-2a)$ & $z$ \\
$T_{3}$ & $F(2a)$ & $A$ \\
$T_{4}$ & $F(3a)$ & $G_3$ \\
$T_{5}$ & $F(87)$ &  \\
$T_{6}$ & $F(67+a)$ & $H_1$ \\
$T_{7}$ & $F(154-3a)$ &  \\
$T_{8}$ & $F(134-2a)$ & $P_2$ \\
$T_{9}$ & $F(134-3a)$ & $P_3$ \\
$T_{10}$ & $F(134-4a)$ & $P_4$ \\
$T_{11}$ & $F(220-7a)$ &  \\
\midrule
\multicolumn{3}{@{}l@{}}{$F(153-7a)=F(67-3a)=F(a)=0$ (arguments $\le a$ on the range).} \\
\bottomrule
\end{tabular}}%
\certfloat{\certcaption{Proof by tabulation of $7P\le 114-\tfrac{3}{2}a$ on $20\le a\le \tfrac{62}{3}$, with terms from \cref{tab:cert-r123-r3-n3-mid-terms}.}\label{tab:cert-r123-r3-n3-mid}}{%
\begin{tabular}{@{}rrrrrrrrrrrrrr@{\qquad}l@{\quad}r@{}}
\toprule
$P$ & $T_{1}$ & $T_{2}$ & $T_{3}$ & $T_{4}$ & $T_{5}$ & $T_{6}$ & $T_{7}$ & $T_{8}$ & $T_{9}$ & $T_{10}$ & $T_{11}$ & $1$ & $a$ &  &  \\
\midrule
$1$ &  &  &  & $-1$ & $-1$ &  & $1$ &  &  &  &  & $-67$ & $3$ & \eqref{eq:win-slice}, $[66, 67]$, $[3a, 66]$, refl.\ $133, 66+3a$ & (1) \\
 &  &  &  &  & $1$ & $-1$ &  &  &  &  &  &  &  & monotone, $[87, 67+a]$ & (2) \\
 &  &  &  &  &  &  & $-1$ & $1$ &  &  &  & $20$ & $-1$ & Lipschitz, $[154-3a, 134-2a]$ & (3) \\
$5$ & $-4$ & $-1$ & $-2$ & $1$ &  & $1$ &  &  &  &  & $1$ & $-67$ &  & columns of \eqref{eq:Z5}, refl.\ $67+7a$, $7a$ & (4) \\
 &  &  &  &  &  &  &  &  & $1$ &  & $-1$ &  &  & monotone, $[134-3a, 220-7a]$ & (5) \\
 &  & $4$ & $2$ &  &  &  &  &  &  & $-2$ &  &  &  & $2\times{}$ \eqref{eq:win-scale}, $n=2$, $m=0$, $[a, 67-2a]$ & (6) \\
 & $2$ &  &  &  &  &  &  &  & $-2$ & $2$ &  &  &  & $2\times{}$ merge $(67-a, 67-2a)$ & (7) \\
 & $2$ & $-2$ &  &  &  &  &  & $-1$ & $1$ &  &  &  &  & merge $(67-a, 67-a)$ & (8) \\
$1$ &  & $-1$ &  &  &  &  &  &  &  &  &  &  & $-\tfrac{1}{2}$ & $\tfrac{1}{2}\times{}$ bracket $[220]$ & (9) \\
\midrule
$7$ &  &  &  &  &  &  &  &  &  &  &  & $-114$ & $\tfrac{3}{2}$ & $7P\le 114-\tfrac{3}{2}a$ &  \\
\bottomrule
\end{tabular}}%
}
% ---- certificate r123-r3-n2 ----
\expandafter\def\csname certtables@r123-r3-n2\endcsname{%
\certfloat{\certcaption{Terms of the certificate for Row~$3$, $N=2$, $27\le a\le \tfrac{86}{3}$ (units $L=220$).}\label{tab:cert-r123-r3-n2-terms}}{%
\begin{tabular}{@{}lll@{}}
\toprule
$P$ & $F(67)$ &  \\
$T_{1}$ & $F(67-a)$ & $y$ \\
$T_{2}$ & $F(2a)$ & $A$ \\
$T_{3}$ & $F(3a)$ & $G_3$ \\
$T_{4}$ & $F(86-2a)$ & $b$ \\
$T_{5}$ & $F(33)$ & $u$ \\
$T_{6}$ & $F(66)$ & $h$ \\
$T_{7}$ & $F(100)$ &  \\
$T_{8}$ & $F(67+a)$ & $H_1$ \\
$T_{9}$ & $F(67+2a)$ & $H_2$ \\
$T_{10}$ & $F(134-a)$ & $P_1$ \\
$T_{11}$ & $F(134-2a)$ & $P_2$ \\
\midrule
\multicolumn{3}{@{}l@{}}{$F(153-5a)=F(67-2a)=F(19)=F(a)=0$ (arguments $\le a$ on the range).} \\
\bottomrule
\end{tabular}}%
\certfloat{\certcaption{Proof by tabulation of $88P\le 1056$ on $27\le a\le \tfrac{86}{3}$, with terms from \cref{tab:cert-r123-r3-n2-terms}.}\label{tab:cert-r123-r3-n2}}{%
\begin{tabular}{@{}rrrrrrrrrrrrrr@{\qquad}l@{\quad}r@{}}
\toprule
$P$ & $T_{1}$ & $T_{2}$ & $T_{3}$ & $T_{4}$ & $T_{5}$ & $T_{6}$ & $T_{7}$ & $T_{8}$ & $T_{9}$ & $T_{10}$ & $T_{11}$ & $1$ & $a$ &  &  \\
\midrule
$36$ & $-18$ &  &  &  &  &  & $6$ &  &  &  &  &  & $-18$ & $6\times{}$ (a) & (1) \\
$12$ &  &  & $2$ & $4$ &  &  &  &  &  &  &  & $-182$ &  & $2\times{}$ (b) & (2) \\
$15$ & $-5$ & $-5$ &  & $-5$ &  &  &  &  &  &  &  & $-120$ &  & $5\times{}$ \eqref{eq:win-star} & (3) \\
 & $12$ & $6$ &  &  &  &  &  &  &  &  & $-6$ &  &  & $6\times{}$ \eqref{eq:win-scale}, $n=2$, $m=0$, $[a, 67-a]$ & (4) \\
 & $6$ &  &  &  & $-6$ & $3$ &  &  &  &  & $-3$ &  &  & $3\times{}$ \eqref{eq:win-scale}, $n=2$, $m=0$, $[33, 67-a]$ & (5) \\
$3$ &  & $-3$ & $3$ &  & $3$ &  & $-3$ &  &  &  &  &  &  & $3\times{}$ \eqref{eq:win-slice}, $[a, 33]$, $[2a, 67]$ & (6) \\
$3$ &  &  &  &  & $3$ & $-3$ & $-3$ & $3$ &  &  &  & $-3$ &  & $3\times{}$ \eqref{eq:win-slice}, $[a,33]$, $[66,67]$; Lipschitz & (7) \\
$6$ & $6$ & $6$ &  &  &  &  &  & $-6$ &  &  &  &  &  & $6\times{}$ merge $(67-a, 2a)$ & (8) \\
 & $3$ & $-3$ & $3$ &  &  &  &  & $3$ & $-3$ &  &  &  &  & $3\times{}$ merge $(67-a, 3a)$ & (9) \\
$1$ &  & $-1$ & $1$ & $1$ &  &  &  &  & $-1$ &  &  & $-43$ & $2$ & \eqref{eq:win-slice}, $[a,s]$, $[2a,67]$; refl. & (10) \\
$8$ & $-4$ &  & $-8$ &  &  &  &  &  & $4$ & $4$ & $4$ & $-708$ & $16$ & $4\times{}$ columns of \eqref{eq:Z5}, refl., mon. & (11) \\
$4$ &  &  &  &  &  &  &  &  &  & $-4$ & $4$ &  &  & $4\times{}$ merge $(67, 67-a)$ & (12) \\
 &  &  & $-1$ &  &  &  &  &  &  &  & $1$ &  &  & monotone, $[134-2a, 3a]$ & (13) \\
\midrule
$88$ &  &  &  &  &  &  &  &  &  &  &  & $-1056$ &  & $88P\le 1056$ &  \\
\bottomrule
\end{tabular}}%
}
% ---- certificate r6-four-a ----
\expandafter\def\csname certtables@r6-four-a\endcsname{%
\certfloat{\certcaption{Terms of the certificate for Row~$6$, $N=4$, $\tfrac{37}{5}\le a\le\tfrac{47}{6}$.}\label{tab:cert-r6-four-a-terms}}{%
\begin{tabular}{@{}ll@{}}
\toprule
$P$ & $F(37)$ \\
$T_{1}$ & $F(37-2a)$ \\
$T_{2}$ & $F(37-3a)$ \\
\midrule
\multicolumn{2}{@{}l@{}}{$F(37-4a)=F(a)=F(2a-11)=0$ (arguments $\le a$ on the range).} \\
\bottomrule
\end{tabular}}%
\certfloat{\certcaption{Proof by tabulation of $4P\le 37-\tfrac{1}{6}a$ on $\tfrac{37}{5}\le a\le \tfrac{47}{6}$, with terms from \cref{tab:cert-r6-four-a-terms}.}\label{tab:cert-r6-four-a}}{%
\begin{tabular}{@{}rrrrr@{\qquad}l@{\quad}r@{}}
\toprule
$P$ & $T_{1}$ & $T_{2}$ & $1$ & $a$ &  &  \\
\midrule
$4$ & $-2$ &  & $-37$ & $1$ & \eqref{eq:Z4}, $(k,j)=(5,2)$ & (1) \\
 & $2$ & $-2$ &  & $-\tfrac{1}{2}$ & $\tfrac{1}{2}\times{}$ bracket $[0040]$ & (2) \\
 &  & $2$ &  & $-\tfrac{1}{3}$ & $\tfrac{1}{3}\times{}$ bracket $[0006]$ & (3) \\
\midrule
$4$ &  &  & $-37$ & $\tfrac{1}{6}$ & $4P\le 37-\tfrac{1}{6}a$ &  \\
\bottomrule
\end{tabular}}%
}
% ---- certificate r6-four-b-lo ----
\expandafter\def\csname certtables@r6-four-b-lo\endcsname{%
\certfloat{\certcaption{Terms of the certificate for Row~$6$, $N=4$, $\tfrac{47}{6}\le a\le\tfrac{42}{5}$.}\label{tab:cert-r6-four-b-lo-terms}}{%
\begin{tabular}{@{}ll@{\qquad}ll@{}}
\toprule
$P$ & $F(37)$ & $T_{5}$ & $F(94-3a)$ \\
$T_{1}$ & $F(47-a)$ & $T_{6}$ & $F(94-4a)$ \\
$T_{2}$ & $F(47-2a)$ & $T_{7}$ & $F(94-5a)$ \\
$T_{3}$ & $F(47-3a)$ & $T_{8}$ & $F(94-6a)$ \\
$T_{4}$ & $F(47-4a)$ & $T_{9}$ & $F(94-7a)$ \\
\midrule
\multicolumn{4}{@{}l@{}}{$F(47-5a)=F(2a-10)=0$ (arguments $\le a$ on every range).} \\
\bottomrule
\end{tabular}}%
\certfloat{\certcaption{Proof by tabulation of $3P\le 42-2a$ on $\tfrac{47}{6}\le a\le \tfrac{57}{7}$ (with row~(6)) and of $3P\le 5a-15$ on $\tfrac{57}{7}\le a\le \tfrac{42}{5}$ (with row~(6$'$) instead), with terms from \cref{tab:cert-r6-four-b-lo-terms}.}\label{tab:cert-r6-four-b-lo}\label{tab:cert-r6-four-b-hi}}{%
\begin{tabular}{@{}rrrrrrrrrrrr@{\qquad}l@{\quad}r@{}}
\toprule
$P$ & $T_{1}$ & $T_{2}$ & $T_{3}$ & $T_{4}$ & $T_{5}$ & $T_{6}$ & $T_{7}$ & $T_{8}$ & $T_{9}$ & $1$ & $a$ &  &  \\
\midrule
 &  & $1$ & $-1$ & $1$ &  &  &  & $-1$ & $1$ &  &  & merge $(47-4a, 47-2a)$ & (1) \\
 &  & $1$ &  & $-1$ &  &  & $-1$ & $1$ &  &  &  & merge $(47-3a, 47-2a)$ & (2) \\
$1$ & $-1$ &  &  & $1$ &  & $-1$ & $1$ &  &  & $5$ &  & merge $(47-4a, 47)$, refl.\ $47$ & (3) \\
$1$ & $-1$ &  & $1$ & $-1$ & $-1$ & $1$ &  &  &  & $5$ &  & merge $(47-3a, 47)$, refl.\ $47$ & (4) \\
 & $2$ & $-2$ &  &  & $1$ &  &  &  &  & $-52$ & $2$ & merge $(47-a, 47-a)$, refl.\ $94-2a$ & (5) \\
$1$ &  &  &  &  &  &  &  &  & $-1$ &  &  & monotone, $[37, 94-7a]$, $\tfrac{47}{6}\le a\le \tfrac{57}{7}$ & (6) \\
$1$ &  &  &  &  &  &  &  &  & $-1$ & $57$ & $-7$ & Lipschitz, $[94-7a, 37]$, $\tfrac{57}{7}\le a\le \tfrac{42}{5}$ & (6$'$) \\
\midrule
$3$ &  &  &  &  &  &  &  &  &  & $-42$ & $2$ & $3P\le 42-2a$, sum with (6), $\tfrac{47}{6}\le a\le \tfrac{57}{7}$ &  \\
$3$ &  &  &  &  &  &  &  &  &  & $15$ & $-5$ & $3P\le 5a-15$, sum with (6$'$), $\tfrac{57}{7}\le a\le \tfrac{42}{5}$ &  \\
\bottomrule
\end{tabular}}%
}
% ---- certificate r6-four-b-hi ----
\expandafter\def\csname certtables@r6-four-b-hi\endcsname{\PackageError{certtables}{Certificate r6-four-b-hi is typeset in the table of r6-four-b-lo}{}}
% ---- certificate r6-four-c ----
\expandafter\def\csname certtables@r6-four-c\endcsname{%
\certfloat{\certcaption{Terms of the certificate for Row~$6$, $N=4$, $\tfrac{42}{5}\le a\le\tfrac{17}{2}$.}\label{tab:cert-r6-four-c-terms}}{%
\begin{tabular}{@{}lll@{}}
\toprule
$P$ & $F(37)$ &  \\
$T_{1}$ & $F(37-a)$ &  \\
$T_{2}$ & $F(37-2a)$ & $F(X_1)$ \\
$T_{3}$ & $F(37-3a)$ &  \\
$T_{4}$ & $F(10)$ & $M$ \\
$T_{5}$ & $F(2a)$ & $H$ \\
$T_{6}$ & $F(47-3a)$ & $F(Y_1)$ \\
$T_{7}$ & $F(74-4a)$ & $F(2X_1)$ \\
$T_{8}$ & $F(74-6a)$ & $F(2u)$ \\
$T_{9}$ & $F(6a-10)$ & $F(q+2a)$ \\
$T_{10}$ & $F(4a-10)$ & $F(q)$ \\
$T_{11}$ & $F(20+2a)$ &  \\
$T_{12}$ & $F(10+a)$ &  \\
\midrule
\multicolumn{3}{@{}l@{}}{$F(47-5a)=F(37-4a)=F(a)=F(10a-84)=0$ (arguments $\le a$ on the range).} \\
\bottomrule
\end{tabular}}%
\certfloat{\certcaption{Proof by tabulation of $6P\le 54$ on $\tfrac{42}{5}\le a\le \tfrac{17}{2}$, with terms from \cref{tab:cert-r6-four-c-terms}.}\label{tab:cert-r6-four-c}}{%
\begin{tabular}{@{}rrrrrrrrrrrrrrr@{\qquad}l@{\quad}r@{}}
\toprule
$P$ & $T_{1}$ & $T_{2}$ & $T_{3}$ & $T_{4}$ & $T_{5}$ & $T_{6}$ & $T_{7}$ & $T_{8}$ & $T_{9}$ & $T_{10}$ & $T_{11}$ & $T_{12}$ & $1$ & $a$ &  &  \\
\midrule
$1$ & $2$ & $-1$ & $-1$ & $1$ & $-1$ & $1$ &  & $1$ & $1$ & $-1$ &  &  & $-37$ & $1$ & (a)${}+{}$(b)${}+{}$anchor $(1,2)$ & (1) \\
 &  &  &  &  &  &  & $1$ & $-1$ & $-1$ & $1$ &  &  &  &  & merge $(74-4a, 10a-84)$, clock $2a$ & (2) \\
$4$ & $-4$ &  &  & $-2$ &  &  &  &  &  &  &  & $2$ &  & $-2$ & $2\times{}$ \eqref{eq:Z1} for $(37, 37, 10+a)$ & (3) \\
 &  & $2$ &  &  &  &  & $-1$ &  &  &  & $1$ & $-2$ &  &  & \eqref{eq:win-scale} on $[10+a, 37-2a]$ & (4) \\
 &  &  & $1$ & $1$ & $1$ & $-1$ &  &  &  &  &  &  &  &  & anchor $(1,1)$ on $(10, 37-3a)$ & (5) \\
$1$ &  &  &  &  &  &  &  &  &  &  & $-1$ &  & $-17$ & $2$ & Lipschitz, $[20+2a, 37]$ & (6) \\
 & $2$ & $-1$ &  &  &  &  &  &  &  &  &  &  &  & $-1$ & bracket $[0211]$ & (7) \\
\midrule
$6$ &  &  &  &  &  &  &  &  &  &  &  &  & $-54$ &  & $6P\le 54$ &  \\
\bottomrule
\end{tabular}}%
}
% ---- certificate r6-four-d-lo ----
\expandafter\def\csname certtables@r6-four-d-lo\endcsname{%
\certfloat{\certcaption{Terms of the certificate for Row~$6$, $N=4$, $\tfrac{17}{2}\le a\le\tfrac{37}{4}$.}\label{tab:cert-r6-four-d-lo-terms}}{%
\begin{tabular}{@{}lll@{}}
\toprule
$P$ & $F(37)$ &  \\
$T_{1}$ & $F(37-a)$ &  \\
$T_{2}$ & $F(37-2a)$ & $F(X_1)$ \\
$T_{3}$ & $F(37-3a)$ &  \\
$T_{4}$ & $F(10)$ & $M$ \\
$T_{5}$ & $F(2a)$ & $H$ \\
$T_{6}$ & $F(10+a)$ &  \\
$T_{7}$ & $F(20)$ &  \\
$T_{8}$ & $F(20+2a)$ &  \\
$T_{9}$ & $F(74-4a)$ & $F(2X_1)$ \\
\midrule
\multicolumn{3}{@{}l@{}}{$F(37-4a)=F(10-a)=F(a)=0$ (arguments $\le a$ on every range).} \\
\bottomrule
\end{tabular}}%
\certfloat{\certcaption{Proof by tabulation of $47P\le 624-\tfrac{71}{3}a$ on $\tfrac{17}{2}\le a\le 9$, with terms from \cref{tab:cert-r6-four-d-lo-terms}.}\label{tab:cert-r6-four-d-lo}}{%
\begin{tabular}{@{}rrrrrrrrrrrr@{\qquad}l@{\quad}r@{}}
\toprule
$P$ & $T_{1}$ & $T_{2}$ & $T_{3}$ & $T_{4}$ & $T_{5}$ & $T_{6}$ & $T_{7}$ & $T_{8}$ & $T_{9}$ & $1$ & $a$ &  &  \\
\midrule
 & $4$ & $4$ &  & $8$ & $-12$ &  &  &  & $4$ & $-336$ & $32$ & $4\times{}$ (c) & (1) \\
$3$ &  & $-3$ &  &  &  &  & $3$ & $-3$ &  &  &  & $3\times{}$ \eqref{eq:win-scale}, $n=1$, $m=2$, $[37-2a, 20]$ & (2) \\
$1$ &  &  &  &  &  &  &  & $-1$ &  &  &  & monotone, $[37, 20+2a]$ & (3) \\
 &  &  &  & $6$ & $3$ &  & $-3$ &  &  &  &  & $3\times{}$ \eqref{eq:win-scale} on $[a, 10]$ & (4) \\
$16$ & $-16$ &  &  & $-8$ &  & $8$ &  &  &  &  & $-8$ & $8\times{}$ \eqref{eq:Z1} for $(37, 37, 10+a)$ & (5) \\
 &  & $8$ &  &  &  & $-8$ &  & $4$ & $-4$ &  &  & $4\times{}$ \eqref{eq:win-scale} on $[10+a, 37-2a]$ & (6) \\
$18$ & $6$ &  & $-6$ & $-6$ & $6$ &  &  &  &  & $-192$ &  & $6\times{}$ (d), pairs $00,01,11,12,22,23$ & (7) \\
$9$ & $6$ & $-9$ & $6$ & $-3$ & $3$ &  &  &  &  & $-96$ &  & $3\times{}$ (d), pairs $00,01,11,12,13,23$ & (8) \\
 &  &  &  & $3$ &  &  &  &  &  &  & $-\tfrac{1}{3}$ & $\tfrac{1}{3}\times{}$ \eqref{eq:Z1}, $9M\le a$ & (9) \\
\midrule
$47$ &  &  &  &  &  &  &  &  &  & $-624$ & $\tfrac{71}{3}$ & $47P\le 624-\tfrac{71}{3}a$ &  \\
\bottomrule
\end{tabular}}%
}
% ---- certificate r6-four-d-hi ----
\expandafter\def\csname certtables@r6-four-d-hi\endcsname{%
\certfloat{\certcaption{Proof by tabulation of $47P\le 408+\tfrac{1}{3}a$ on $9\le a\le \tfrac{37}{4}$, with terms from \cref{tab:cert-r6-four-d-lo-terms}.}\label{tab:cert-r6-four-d-hi}}{%
\begin{tabular}{@{}rrrrrrrrrrrr@{\qquad}l@{\quad}r@{}}
\toprule
$P$ & $T_{1}$ & $T_{2}$ & $T_{3}$ & $T_{4}$ & $T_{5}$ & $T_{6}$ & $T_{7}$ & $T_{8}$ & $T_{9}$ & $1$ & $a$ &  &  \\
\midrule
 & $4$ & $4$ &  & $8$ & $-12$ &  &  &  & $4$ & $-336$ & $32$ & $4\times{}$ (c) & (1) \\
$3$ &  & $-3$ &  &  &  &  & $3$ & $-3$ &  &  &  & $3\times{}$ \eqref{eq:win-scale}, $n=1$, $m=2$, $[37-2a, 20]$ & (2) \\
$1$ &  &  &  &  &  &  &  & $-1$ &  &  &  & monotone, $[37, 20+2a]$ & (3) \\
 &  &  &  & $6$ & $3$ &  & $-3$ &  &  &  &  & $3\times{}$ \eqref{eq:win-scale} on $[a, 10]$ & (4) \\
$16$ & $-16$ &  &  & $-8$ &  & $8$ &  &  &  &  & $-8$ & $8\times{}$ \eqref{eq:Z1} for $(37, 37, 10+a)$ & (5) \\
 &  & $8$ &  &  &  & $-8$ &  &  &  &  &  & $8\times{}$ monotone, $[37-2a, 10+a]$ & (6) \\
 &  &  &  &  &  &  &  & $4$ & $-4$ & $216$ & $-24$ & $4\times{}$ Lipschitz, $[74-4a, 20+2a]$ & (7) \\
$18$ & $6$ &  & $-6$ & $-6$ & $6$ &  &  &  &  & $-192$ &  & $6\times{}$ (d), pairs $00,01,11,12,22,23$ & (8) \\
$9$ & $6$ & $-9$ & $6$ & $-3$ & $3$ &  &  &  &  & $-96$ &  & $3\times{}$ (d), pairs $00,01,11,12,13,23$ & (9) \\
 &  &  &  & $3$ &  &  &  &  &  &  & $-\tfrac{1}{3}$ & $\tfrac{1}{3}\times{}$ \eqref{eq:Z1}, $9M\le a$ & (10) \\
\midrule
$47$ &  &  &  &  &  &  &  &  &  & $-408$ & $-\tfrac{1}{3}$ & $47P\le 408+\tfrac{1}{3}a$ &  \\
\bottomrule
\end{tabular}}%
}
% ---- certificate lp-r6-n3-1 ----
\expandafter\def\csname certtables@lp-r6-n3-1\endcsname{%
\certfloat{\certcaption{Terms of the certificate for Row~$6$, $N=3$, $\tfrac{37}{4}\le a\le 10$ (units $L=84$).}\label{tab:cert-lp-r6-n3-1-terms}}{%
\begin{tabular}{@{}lll@{}}
\toprule
$P$ & $F(37)$ &  \\
$T_{1}$ & $F(148-10a)$ & $F(2U)$ \\
$T_{2}$ & $F(74-5a)$ & $F(U)$ \\
$T_{3}$ & $F(74-4a)$ & $J$ \\
$T_{4}$ & $F(37-2a)$ & $r$ \\
$T_{5}$ & $F(74-2a)$ & $K$ \\
$T_{6}$ & $F(37-a)$ & $q+r$ \\
$T_{7}$ & $F(10)$ & $T$ \\
\midrule
\multicolumn{3}{@{}l@{}}{$F(37-3a)=F(a)=0$ (arguments $\le a$ on the range).} \\
\bottomrule
\end{tabular}}%
\certfloat{\certcaption{Proof by tabulation of $14P\le 126$ on $\tfrac{37}{4}\le a\le 10$, with terms from \cref{tab:cert-lp-r6-n3-1-terms}.}\label{tab:cert-lp-r6-n3-1}}{%
\begin{tabular}{@{}rrrrrrrrrr@{\qquad}l@{\quad}r@{}}
\toprule
$P$ & $T_{1}$ & $T_{2}$ & $T_{3}$ & $T_{4}$ & $T_{5}$ & $T_{6}$ & $T_{7}$ & $1$ & $a$ &  &  \\
\midrule
 &  &  & $3$ &  & $-3$ & $6$ &  &  &  & $3\times{}$ merge $(Y, Y)$, clock $2a$ & (1) \\
$12$ &  &  &  & $-4$ & $4$ & $-8$ & $-4$ & $-128$ &  & $4\times{}$ \eqref{eq:Z8} & (2) \\
 &  & $2$ & $-2$ & $4$ &  &  &  &  &  & $2\times{}$ merge $(Z, Z)$ & (3) \\
 & $1$ & $-2$ &  &  & $-1$ & $2$ &  &  &  & \eqref{eq:win-scale} on $[U, Y]$ & (4) \\
$1$ & $-1$ &  &  &  &  &  &  & $5$ &  & monotone, $[47, 2U]$, refl.\ $47$ & (5) \\
 &  &  &  &  &  &  & $4$ & $-40$ & $4$ & $4\times{}$ Lipschitz, $[a, 10]$ & (6) \\
$1$ &  &  & $-1$ &  &  &  &  & $37$ & $-4$ & Lipschitz, $[74-4a, 37]$ & (7) \\
\midrule
$14$ &  &  &  &  &  &  &  & $-126$ &  & $14P\le 126$ &  \\
\bottomrule
\end{tabular}}%
}
% ---- certificate lp-r6-n3-2 ----
\expandafter\def\csname certtables@lp-r6-n3-2\endcsname{%
\certfloat{\certcaption{Terms of the certificate for Row~$6$, $N=3$, $10\le a\le 11$, $F(14)<F(16)$ (units $L=84$).}\label{tab:cert-lp-r6-n3-2-terms}}{%
\begin{tabular}{@{}lll@{}}
\toprule
$P$ & $F(37)$ &  \\
$T_{1}$ & $F(74-4a)$ & $J$ \\
$T_{2}$ & $F(74-3a)$ & $M$ \\
$T_{3}$ & $F(37-2a)$ & $r$ \\
$T_{4}$ & $F(74-2a)$ & $K$ \\
$T_{5}$ & $F(37-a)$ & $q+r$ \\
$T_{6}$ & $F(74-a)$ &  \\
$T_{7}$ & $F(12)$ & $u$ \\
$T_{8}$ & $F(14)$ & $v$ \\
$T_{9}$ & $F(24)$ & $C$ \\
$T_{10}$ & $F(36)$ & $T'$ \\
$T_{11}$ & $F(2a)$ & $A$ \\
\midrule
\multicolumn{3}{@{}l@{}}{$F(37-3a)=F(10)=F(a)=0$ (arguments $\le a$ on the range).} \\
\bottomrule
\end{tabular}}%
\certfloat{\certcaption{Proof by tabulation of $82P\le 738$ on $10\le a\le 11$, with terms from \cref{tab:cert-lp-r6-n3-2-terms}.}\label{tab:cert-lp-r6-n3-2}}{%
\begin{tabular}{@{}rrrrrrrrrrrrrr@{\qquad}l@{\quad}r@{}}
\toprule
$P$ & $T_{1}$ & $T_{2}$ & $T_{3}$ & $T_{4}$ & $T_{5}$ & $T_{6}$ & $T_{7}$ & $T_{8}$ & $T_{9}$ & $T_{10}$ & $T_{11}$ & $1$ & $a$ &  &  \\
\midrule
$54$ &  &  & $-18$ & $18$ & $-36$ &  &  &  &  &  &  & $-576$ &  & $18\times{}$ \eqref{eq:Z8} & (1) \\
 & $18$ & $-18$ &  &  & $18$ &  &  &  &  &  &  &  &  & $18\times{}$ merge $(Z, Y)$ & (2) \\
 &  & $8$ & $-16$ & $-8$ & $16$ &  &  &  &  &  &  &  &  & $8\times{}$ merge $(Y, Y)$ & (3) \\
 & $-12$ &  & $24$ &  &  &  &  &  &  &  & $12$ &  &  & $12\times{}$ \eqref{eq:win-scale} on $[a, Z]$ & (4) \\
 & $-3$ &  & $6$ &  &  &  & $-6$ &  & $3$ &  &  &  &  & $3\times{}$ \eqref{eq:win-scale} on $[12, Z]$ & (5) \\
 & $-3$ &  & $6$ &  &  &  & $3$ & $-6$ & $3$ &  &  &  &  & $3\times{}$ $2(r-v)\le J-C-u$ & (6) \\
 &  &  &  & $-6$ & $12$ &  &  &  & $-12$ & $6$ &  & $36$ &  & $6\times{}$ \eqref{eq:win-scale}, $[24, Y]$, refl.\ $48$ & (7) \\
 &  &  &  & $-6$ &  &  &  & $6$ & $6$ &  &  & $192$ & $-12$ & $6\times{}$ $K\ge 32-2a+C+v$ & (8) \\
$6$ &  &  &  &  &  &  & $3$ &  &  & $-6$ &  & $-6$ &  & $3\times{}$ \eqref{eq:win-scale}, $[e, D]$, refl.\ $74, 72$ & (9) \\
$12$ &  &  & $-12$ & $12$ &  & $-12$ &  &  &  &  &  &  &  & $12\times{}$ merge $(D, Y)$ & (10) \\
$10$ &  & $10$ & $10$ & $-10$ & $-10$ &  &  &  &  &  &  &  &  & $10\times{}$ merge $(D, Z)$ & (11) \\
 &  &  &  &  &  & $12$ &  &  &  &  & $-12$ & $-384$ & $12$ & $12\times{}$ $F(74-a)\le 32-a+A$ & (12) \\
\midrule
$82$ &  &  &  &  &  &  &  &  &  &  &  & $-738$ &  & $82P\le 738$ &  \\
\bottomrule
\end{tabular}}%
}
% ---- certificate r6-three-d1 ----
\expandafter\def\csname certtables@r6-three-d1\endcsname{%
\certfloat{\certcaption{Terms of the certificate for Row~$6$, $N=3$, $\tfrac{21}{2}\le a\le 11$, $F(14)=F(16)$.}\label{tab:cert-r6-three-d1-terms}}{%
\begin{tabular}{@{}lll@{}}
\toprule
$P$ & $F(37)$ &  \\
$T_{1}$ & $F(37-a)$ & $F(Y)=q+r$ \\
$T_{2}$ & $F(37-2a)$ & $F(Z)=r$ \\
$T_{3}$ & $F(74-4a)$ & $J=F(2Z)$ \\
$T_{4}$ & $F(74-2a)$ & $K=F(2Y)$ \\
$T_{5}$ & $F(74-3a)$ &  \\
$T_{6}$ & $F(74-5a)$ & $U$ \\
$T_{7}$ & $F(36-a)$ & $S$ \\
$T_{8}$ & $F(36-2a)$ & $E$ \\
$T_{9}$ & $F(11+a)$ & $\Upsilon$ \\
$T_{10}$ & $F(2a)$ &  \\
$T_{11}$ & $F(14)$ & $C$ \\
\midrule
\multicolumn{3}{@{}l@{}}{$F(37-3a)=F(10)=F(a)=F(3a-26)=0$ (arguments $\le a$ on the range).} \\
\bottomrule
\end{tabular}}%
\certfloat{\certcaption{Proof by tabulation of $16P\le 144$ on $\tfrac{21}{2}\le a\le 11$, with terms from \cref{tab:cert-r6-three-d1-terms}.}\label{tab:cert-r6-three-d1}}{%
\begin{tabular}{@{}rrrrrrrrrrrrrr@{\qquad}l@{\quad}r@{}}
\toprule
$P$ & $T_{1}$ & $T_{2}$ & $T_{3}$ & $T_{4}$ & $T_{5}$ & $T_{6}$ & $T_{7}$ & $T_{8}$ & $T_{9}$ & $T_{10}$ & $T_{11}$ & $1$ & $a$ &  &  \\
\midrule
$6$ & $3$ & $-3$ &  &  &  &  & $-3$ & $3$ & $-3$ &  &  & $-111$ & $6$ & $3\times{}$ \eqref{eq:Z12} & (1) \\
$1$ &  &  &  & $1$ &  & $-1$ & $3$ & $-3$ &  &  &  &  & $-3$ & $3(S-E)+K-U\le 3a-P$ & (2) \\
 & $2$ & $-2$ &  & $-1$ & $1$ &  &  &  &  &  &  &  &  & merge $(37-a, 37-a)$ & (3) \\
 & $1$ &  & $1$ &  & $-1$ &  &  &  &  &  &  &  &  & merge $(37-a, 37-2a)$ & (4) \\
 &  & $2$ & $-1$ &  &  & $1$ &  &  &  &  &  &  &  & merge $(37-2a, 37-2a)$ & (5) \\
 &  &  &  &  &  &  &  &  & $3$ & $-3$ &  & $-33$ & $3$ & $3\times{}$ Lipschitz, $[2a, 11+a]$ & (6) \\
$9$ & $-6$ & $-3$ &  & $3$ &  &  &  &  &  &  &  & $-96$ &  & $3\times{}$ \eqref{eq:Z8} & (7) \\
 &  &  &  & $-3$ &  &  &  &  &  & $3$ & $6$ & $96$ & $-6$ & $3\times{}$ $K\ge 32-2a+2C+F(2a)$ & (8) \\
 &  & $6$ &  &  &  &  &  &  &  &  & $-6$ &  &  & $6\times{}$ $F(37-2a)\le F(16)=C$ & (9) \\
\midrule
$16$ &  &  &  &  &  &  &  &  &  &  &  & $-144$ &  & $16P\le 144$ &  \\
\bottomrule
\end{tabular}}%
}
% ---- certificate r6-three-d2 ----
\expandafter\def\csname certtables@r6-three-d2\endcsname{%
\certfloat{\certcaption{Terms of the certificate for Row~$6$, $N=3$, $10\le a\le\tfrac{21}{2}$, $F(14)=F(16)$.}\label{tab:cert-r6-three-d2-terms}}{%
\begin{tabular}{@{}lll@{}}
\toprule
$P$ & $F(37)$ &  \\
$T_{1}$ & $F(37-a)$ & $F(Y)=q+r$ \\
$T_{2}$ & $F(37-2a)$ & $F(Z)=r$ \\
$T_{3}$ & $F(74-4a)$ & $J=F(2Z)$ \\
$T_{4}$ & $F(74-2a)$ & $K=F(2Y)$ \\
$T_{5}$ & $F(74-3a)$ &  \\
$T_{6}$ & $F(74-5a)$ & $U$ \\
$T_{7}$ & $F(36-a)$ & $S$ \\
$T_{8}$ & $F(36-2a)$ & $E$ \\
$T_{9}$ & $F(36)$ & $T'$ \\
$T_{10}$ & $F(11+a)$ & $\Upsilon$ \\
$T_{11}$ & $F(14)$ & $C$ \\
\midrule
\multicolumn{3}{@{}l@{}}{$F(37-3a)=F(10)=F(a)=F(3a-26)=0$ (arguments $\le a$ on the range).} \\
\bottomrule
\end{tabular}}%
\certfloat{\certcaption{Proof by tabulation of $66P\le 594$ on $10\le a\le \tfrac{21}{2}$, with terms from \cref{tab:cert-r6-three-d2-terms}.}\label{tab:cert-r6-three-d2}}{%
\begin{tabular}{@{}rrrrrrrrrrrrrr@{\qquad}l@{\quad}r@{}}
\toprule
$P$ & $T_{1}$ & $T_{2}$ & $T_{3}$ & $T_{4}$ & $T_{5}$ & $T_{6}$ & $T_{7}$ & $T_{8}$ & $T_{9}$ & $T_{10}$ & $T_{11}$ & $1$ & $a$ &  &  \\
\midrule
$6$ & $3$ & $-3$ &  &  &  &  & $-3$ & $3$ &  & $-3$ &  & $-111$ & $6$ & $3\times{}$ \eqref{eq:Z12} & (1) \\
 &  &  &  &  &  & $-3$ &  &  &  & $3$ &  &  &  & $3\times{}$ monotone, $[11+a, 74-5a]$ & (2) \\
 &  &  &  &  &  &  &  & $-3$ &  &  & $3$ &  &  & $3\times{}$ monotone, $[14, 36-2a]$ & (3) \\
$10$ &  & $5$ & $-5$ &  &  &  &  &  & $-5$ &  &  & $-80$ & $5$ & $5\times{}$ (a) & (4) \\
$1$ & $1$ &  & $2$ &  &  & $-2$ & $-1$ &  & $2$ &  & $-1$ & $-63$ & $3$ & (b) & (5) \\
$2$ &  &  &  &  &  & $-6$ & $4$ &  & $2$ &  & $-2$ & $108$ & $-14$ & $2\times{}$ (c) & (6) \\
$-1$ &  &  &  &  &  &  &  &  & $1$ &  &  &  &  & monotone, $[36, 37]$ & (7) \\
 &  & $22$ & $-11$ &  &  & $11$ &  &  &  &  &  &  &  & $11\times{}$ merge $(37-2a, 37-2a)$ & (8) \\
 & $14$ &  & $14$ &  & $-14$ &  &  &  &  &  &  &  &  & $14\times{}$ merge $(37-a, 37-2a)$ & (9) \\
 & $16$ & $-16$ &  & $-8$ & $8$ &  &  &  &  &  &  &  &  & $8\times{}$ merge $(37-a, 37-a)$ & (10) \\
$6$ & $-6$ & $6$ &  & $-6$ & $6$ &  &  &  &  &  &  &  &  & $6\times{}$ merge $(37, 37-2a)$ & (11) \\
$42$ & $-28$ & $-14$ &  & $14$ &  &  &  &  &  &  &  & $-448$ &  & $14\times{}$ \eqref{eq:Z8} & (12) \\
\midrule
$66$ &  &  &  &  &  &  &  &  &  &  &  & $-594$ &  & $66P\le 594$ &  \\
\bottomrule
\end{tabular}}%
}
% ---- certificate lp-r6-n3-3 ----
\expandafter\def\csname certtables@lp-r6-n3-3\endcsname{%
\certfloat{\certcaption{Terms of the certificate for Row~$6$, $N=3$, $11\le a\le \tfrac{37}{3}$ (units $L=84$).}\label{tab:cert-lp-r6-n3-3-terms}}{%
\begin{tabular}{@{}lll@{}}
\toprule
$P$ & $F(37)$ &  \\
$T_{1}$ & $F(74-4a)$ & $J$ \\
$T_{2}$ & $F(74-3a)$ & $M$ \\
$T_{3}$ & $F(37-2a)$ & $r$ \\
$T_{4}$ & $F(74-2a)$ & $K$ \\
$T_{5}$ & $F(37-a)$ & $q+r$ \\
$T_{6}$ & $F(74-a)$ &  \\
$T_{7}$ & $F(12)$ & $u$ \\
$T_{8}$ & $F(24)$ & $C$ \\
$T_{9}$ & $F(36)$ & $T'$ \\
$T_{10}$ & $F(11+a)$ & $\Upsilon$ \\
$T_{11}$ & $F(2a)$ & $A$ \\
\midrule
\multicolumn{3}{@{}l@{}}{$F(37-3a)=F(10)=F(a)=0$ (arguments $\le a$ on the range).} \\
\bottomrule
\end{tabular}}%
\certfloat{\certcaption{Proof by tabulation of $140P\le 1557-27a$ on $11\le a\le \tfrac{37}{3}$, with terms from \cref{tab:cert-lp-r6-n3-3-terms}.}\label{tab:cert-lp-r6-n3-3}}{%
\begin{tabular}{@{}rrrrrrrrrrrrrr@{\qquad}l@{\quad}r@{}}
\toprule
$P$ & $T_{1}$ & $T_{2}$ & $T_{3}$ & $T_{4}$ & $T_{5}$ & $T_{6}$ & $T_{7}$ & $T_{8}$ & $T_{9}$ & $T_{10}$ & $T_{11}$ & $1$ & $a$ &  &  \\
\midrule
$108$ &  &  & $-36$ & $36$ & $-72$ &  &  &  &  &  &  & $-1152$ &  & $36\times{}$ \eqref{eq:Z8} & (1) \\
 & $30$ & $-30$ &  &  & $30$ &  &  &  &  &  &  &  &  & $30\times{}$ merge $(Z, Y)$ & (2) \\
 &  & $16$ & $-32$ & $-16$ & $32$ &  &  &  &  &  &  &  &  & $16\times{}$ merge $(Y, Y)$ & (3) \\
 & $-27$ &  & $54$ &  &  &  &  &  &  &  & $27$ &  &  & $27\times{}$ \eqref{eq:win-scale} on $[a, Z]$ & (4) \\
 & $-3$ &  & $6$ &  &  &  & $-6$ & $3$ &  &  &  &  &  & $3\times{}$ \eqref{eq:win-scale} on $[12, Z]$ & (5) \\
 &  &  &  & $-12$ & $24$ &  &  & $-24$ & $12$ &  &  & $72$ &  & $12\times{}$ \eqref{eq:win-scale}, $[24, Y]$, refl.\ $48$ & (6) \\
$12$ &  &  &  &  &  &  & $6$ &  & $-12$ &  &  & $-12$ &  & $6\times{}$ \eqref{eq:win-scale}, $[e, D]$, refl.\ $74, 72$ & (7) \\
$6$ &  &  & $-6$ & $6$ &  & $-6$ &  &  &  &  &  &  &  & $6\times{}$ merge $(D, Y)$ & (8) \\
$14$ &  & $14$ & $14$ & $-14$ & $-14$ &  &  &  &  &  &  &  &  & $14\times{}$ merge $(D, Z)$ & (9) \\
 &  &  &  &  &  & $6$ &  &  &  &  & $-6$ & $-192$ & $6$ & $6\times{}$ $F(74-a)\le 32-a+A$ & (10) \\
 &  &  &  &  &  &  &  &  &  & $21$ & $-21$ &  &  & $21\times{}$ monotone, $[11+a, 2a]$ & (11) \\
 &  &  &  &  &  &  &  & $21$ &  & $-21$ &  & $-273$ & $21$ & $21\times{}$ Lipschitz, $[11+a, 24]$ & (12) \\
\midrule
$140$ &  &  &  &  &  &  &  &  &  &  &  & $-1557$ & $27$ & $140P\le 1557-27a$ &  \\
\bottomrule
\end{tabular}}%
}
% ---- certificate r4-n3-a-lo ----
\expandafter\def\csname certtables@r4-n3-a-lo\endcsname{\PackageError{certtables}{Certificate r4-n3-a-lo is typeset in the table of pw-r4-n3}{}}
% ---- certificate r4-n3-a-hi ----
\expandafter\def\csname certtables@r4-n3-a-hi\endcsname{\PackageError{certtables}{Certificate r4-n3-a-hi is typeset in the table of pw-r4-n3}{}}
% ---- certificate r4-n3-b-lo ----
\expandafter\def\csname certtables@r4-n3-b-lo\endcsname{\PackageError{certtables}{Certificate r4-n3-b-lo is typeset in the table of pw-r4-n3}{}}
% ---- certificate r4-n3-b-hi ----
\expandafter\def\csname certtables@r4-n3-b-hi\endcsname{\PackageError{certtables}{Certificate r4-n3-b-hi is typeset in the table of pw-r4-n3}{}}
% ---- certificate r5-out-1 ----
\expandafter\def\csname certtables@r5-out-1\endcsname{%
\certfloat{\certcaption{Terms of the certificate for Row~$5$, $N=3$, $\tfrac{177}{4}\le a\le 49$ (units $L=420$).}\label{tab:cert-r5-out-1-terms}}{%
\begin{tabular}{@{}lll@{}}
\toprule
$P$ & $F(177)$ &  \\
$T_{1}$ & $F(177-a)$ & $q+r$ \\
$T_{2}$ & $F(177-2a)$ & $r$ \\
$T_{3}$ & $F(354-2a)$ & $F(2Y)$ \\
$T_{4}$ & $F(354-3a)$ &  \\
$T_{5}$ & $F(354-4a)$ & $F(2Z)$ \\
$T_{6}$ & $F(354-5a)$ &  \\
$T_{7}$ & $F(243-3a)$ & $H_3$ \\
$T_{8}$ & $F(4a)$ &  \\
$T_{11}$ & $F(66)$ & $T$ \\
\midrule
\multicolumn{3}{@{}l@{}}{$F(177-3a)=F(66-a)=F(a)=0$ (arguments $\le a$ on the range).} \\
\bottomrule
\end{tabular}}%
\certfloat{\certcaption{Proof by tabulation of $19P\le 333+\tfrac{66}{7}a$ on $\tfrac{177}{4}\le a\le 49$, with terms from \cref{tab:cert-r5-out-1-terms}.}\label{tab:cert-r5-out-1}}{%
\begin{tabular}{@{}rrrrrrrrrrrr@{\qquad}l@{\quad}r@{}}
\toprule
$P$ & $T_{1}$ & $T_{2}$ & $T_{3}$ & $T_{4}$ & $T_{5}$ & $T_{6}$ & $T_{7}$ & $T_{8}$ & $T_{11}$ & $1$ & $a$ &  &  \\
\midrule
 &  & $6$ &  &  & $-3$ & $3$ &  &  &  &  &  & $3\times{}$ merge $(177-2a, 177-2a)$ & (1) \\
 & $3$ &  &  & $-3$ & $3$ &  &  &  &  &  &  & $3\times{}$ merge $(177-2a, 177-a)$ & (2) \\
$1$ & $-1$ & $1$ & $-1$ & $1$ &  &  &  &  &  &  &  & merge $(177, 177-2a)$ & (3) \\
 & $4$ & $-4$ & $-2$ & $2$ &  &  &  &  &  &  &  & $2\times{}$ merge $(177-a, 177-a)$ & (4) \\
 &  &  &  &  &  & $-3$ & $3$ &  &  &  &  & $3\times{}$ monotone, $[243-3a, 354-5a]$ & (5) \\
$9$ & $-6$ & $-3$ & $3$ &  &  &  &  &  & $-3$ & $-432$ &  & $3\times{}$ \eqref{eq:Z8} & (6) \\
$6$ &  &  &  &  &  &  & $-3$ & $3$ &  & $99$ & $-9$ & $3\times{}$ \eqref{eq:Z9} with $P$ & (7) \\
$3$ &  &  &  &  &  &  &  & $-3$ &  &  &  & $3\times{}$ monotone, $[177, 4a]$ & (8) \\
 &  &  &  &  &  &  &  &  & $3$ &  & $-\tfrac{3}{7}$ & $\tfrac{3}{7}\times{}$ \eqref{eq:Z1}, $7T\le a$ & (9) \\
\midrule
$19$ &  &  &  &  &  &  &  &  &  & $-333$ & $-\tfrac{66}{7}$ & $19P\le 333+\tfrac{66}{7}a$ &  \\
\bottomrule
\end{tabular}}%
}
% ---- certificate r5-out-2-lo ----
\expandafter\def\csname certtables@r5-out-2-lo\endcsname{%
\certfloat{\certcaption{Terms of the certificate for Row~$5$, $N=3$, $49\le a\le 51$ (units $L=420$).}\label{tab:cert-r5-out-2-lo-terms}}{%
\begin{tabular}{@{}lll@{}}
\toprule
$P$ & $F(177)$ &  \\
$T_{1}$ & $F(177-a)$ & $q+r$ \\
$T_{2}$ & $F(177-2a)$ & $r$ \\
$T_{3}$ & $F(354-2a)$ & $F(2Y)$ \\
$T_{7}$ & $F(243-3a)$ & $H_3$ \\
$T_{8}$ & $F(4a)$ &  \\
$T_{9}$ & $F(420-5a)$ & $J$ \\
$T_{11}$ & $F(66)$ & $T$ \\
\midrule
\multicolumn{3}{@{}l@{}}{$F(243-4a)=F(177-3a)=F(66-a)=F(a)=0$ (arguments $\le a$ on every range).} \\
\bottomrule
\end{tabular}}%
\certfloat{\certcaption{Proof by tabulation of $10P\le \tfrac{306}{35}a-21$ on $49\le a\le 50$ (with row~(7)) and of $10P\le \tfrac{121}{14}a-21$ on $50\le a\le 51$ (with row~(7$'$) instead), with terms from \cref{tab:cert-r5-out-2-lo-terms}.}\label{tab:cert-r5-out-2-lo}\label{tab:cert-r5-out-2-hi}}{%
\begin{tabular}{@{}rrrrrrrrrr@{\qquad}l@{\quad}r@{}}
\toprule
$P$ & $T_{1}$ & $T_{2}$ & $T_{3}$ & $T_{7}$ & $T_{8}$ & $T_{9}$ & $T_{11}$ & $1$ & $a$ &  &  \\
\midrule
 & $2$ & $-2$ &  & $2$ & $-2$ & $2$ &  & $-420$ & $8$ & $2\times{}$ merge $(177-a, 243-3a)$, refl.\ $420-4a$ & (1) \\
$2$ &  &  &  &  &  & $-2$ &  & $486$ & $-10$ & $2\times{}$ Lipschitz, $[420-5a, 177]$ & (2) \\
$4$ &  &  &  & $-2$ & $2$ &  &  & $66$ & $-6$ & $2\times{}$ \eqref{eq:Z9} with $P$ & (3) \\
$1$ &  &  & $-1$ &  &  &  &  & $33$ &  & monotone, $[243, 354-2a]$, refl.\ $243$ & (4) \\
$3$ & $-2$ & $-1$ & $1$ &  &  &  & $-1$ & $-144$ &  & \eqref{eq:Z8} & (5) \\
 &  &  &  &  &  &  & $1$ &  & $-\tfrac{1}{7}$ & $\tfrac{1}{7}\times{}$ \eqref{eq:Z1}, $7T\le a$ & (6) \\
 &  & $3$ &  &  &  &  &  &  & $-\tfrac{3}{5}$ & $\tfrac{3}{5}\times{}$ \eqref{eq:Z1}, $5r\le a$, $49\le a\le 50$ & (7) \\
 &  & $3$ &  &  &  &  &  &  & $-\tfrac{1}{2}$ & $\tfrac{1}{2}\times{}$ \eqref{eq:Z1}, $6r\le a$, $50\le a\le 51$ & (7$'$) \\
\midrule
$10$ &  &  &  &  &  &  &  & $21$ & $-\tfrac{306}{35}$ & $10P\le \tfrac{306}{35}a-21$, sum with (7), $49\le a\le 50$ &  \\
$10$ &  &  &  &  &  &  &  & $21$ & $-\tfrac{121}{14}$ & $10P\le \tfrac{121}{14}a-21$, sum with (7$'$), $50\le a\le 51$ &  \\
\bottomrule
\end{tabular}}%
}
% ---- certificate r5-out-2-hi ----
\expandafter\def\csname certtables@r5-out-2-hi\endcsname{\PackageError{certtables}{Certificate r5-out-2-hi is typeset in the table of r5-out-2-lo}{}}
% ---- certificate r5-out-3-lo ----
\expandafter\def\csname certtables@r5-out-3-lo\endcsname{%
\certfloat{\certcaption{Terms of the certificate for Row~$5$, $N=3$, $\tfrac{107}{2}\le a\le 59$ (units $L=420$).}\label{tab:cert-r5-out-3-lo-terms}}{%
\begin{tabular}{@{}lll@{}}
\toprule
$P$ & $F(177)$ &  \\
$T_{1}$ & $F(177-a)$ & $q+r$ \\
$T_{2}$ & $F(177-2a)$ & $r$ \\
$T_{3}$ & $F(354-2a)$ & $F(2Y)$ \\
$T_{7}$ & $F(243-3a)$ & $H_3$ \\
$T_{8}$ & $F(4a)$ &  \\
$T_{9}$ & $F(420-5a)$ & $J$ \\
$T_{10}$ & $F(2a)$ &  \\
$T_{11}$ & $F(66)$ & $T$ \\
\midrule
\multicolumn{3}{@{}l@{}}{$F(177-3a)=F(66-a)=F(a)=0$ (arguments $\le a$ on every range).} \\
\bottomrule
\end{tabular}}%
\certfloat{\certcaption{Proof by tabulation of $47P\le 3852-\tfrac{246}{7}a$ on $\tfrac{107}{2}\le a\le \tfrac{111}{2}$ (with row~(5)) and of $47P\le 3186-\tfrac{162}{7}a$ on $\tfrac{111}{2}\le a\le 59$ (with row~(5$'$) instead), with terms from \cref{tab:cert-r5-out-3-lo-terms}.}\label{tab:cert-r5-out-3-lo}\label{tab:cert-r5-out-3-hi}}{%
\begin{tabular}{@{}rrrrrrrrrrr@{\qquad}l@{\quad}r@{}}
\toprule
$P$ & $T_{1}$ & $T_{2}$ & $T_{3}$ & $T_{7}$ & $T_{8}$ & $T_{9}$ & $T_{10}$ & $T_{11}$ & $1$ & $a$ &  &  \\
\midrule
 &  & $9$ &  & $9$ &  & $-9$ & $9$ &  &  &  & $9\times{}$ anchor $(1,1)$ on $(Z, 243-3a)$ & (1) \\
$9$ &  & $9$ &  &  & $-9$ & $9$ & $-9$ &  & $-3483$ & $63$ & $9\times{}$ anchor $(1,4)$ on $(Z, 243)$, refl. & (2) \\
$10$ &  &  &  & $-5$ & $5$ &  &  &  & $165$ & $-15$ & $5\times{}$ \eqref{eq:Z9} with $P$ & (3) \\
$4$ & $12$ & $-12$ &  & $-4$ & $4$ &  &  &  & $132$ & $-12$ & $4\times{}$ \eqref{eq:Z9} with $3q$ & (4) \\
$6$ &  &  & $-6$ &  &  &  &  &  & $198$ &  & $6\times{}$ monotone, $[243, 2Y]$, refl.\ $243$, $\tfrac{107}{2}\le a\le \tfrac{111}{2}$ & (5) \\
$6$ &  &  & $-6$ &  &  &  &  &  & $864$ & $-12$ & $6\times{}$ Lipschitz, $[2Y, 243]$, refl.\ $243$, $\tfrac{111}{2}\le a\le 59$ & (5$'$) \\
$18$ & $-12$ & $-6$ & $6$ &  &  &  &  & $-6$ & $-864$ &  & $6\times{}$ \eqref{eq:Z8} & (6) \\
 &  &  &  &  &  &  &  & $6$ &  & $-\tfrac{6}{7}$ & $\tfrac{6}{7}\times{}$ \eqref{eq:Z1}, $7T\le a$ & (7) \\
\midrule
$47$ &  &  &  &  &  &  &  &  & $-3852$ & $\tfrac{246}{7}$ & $47P\le 3852-\tfrac{246}{7}a$, sum with (5), $\tfrac{107}{2}\le a\le \tfrac{111}{2}$ &  \\
$47$ &  &  &  &  &  &  &  &  & $-3186$ & $\tfrac{162}{7}$ & $47P\le 3186-\tfrac{162}{7}a$, sum with (5$'$), $\tfrac{111}{2}\le a\le 59$ &  \\
\bottomrule
\end{tabular}}%
}
% ---- certificate r5-out-3-hi ----
\expandafter\def\csname certtables@r5-out-3-hi\endcsname{\PackageError{certtables}{Certificate r5-out-3-hi is typeset in the table of r5-out-3-lo}{}}
% ---- certificate r5-mid-up-a ----
\expandafter\def\csname certtables@r5-mid-up-a\endcsname{%
\certfloat{\certcaption{Terms of the certificate for inequality~(a), Row~$5$, $N=3$, $35\le a\le\tfrac{107}{3}$ (units $L=280$).}\label{tab:cert-r5-mid-up-a-terms}}{%
\begin{tabular}{@{}lll@{}}
\toprule
$P$ & $F(118)$ &  \\
$T_{1}$ & $F(118-a)$ & $q+r$ \\
$T_{2}$ & $F(118-2a)$ & $r$ \\
$T_{3}$ & $F(2a)$ & $u$ \\
$T_{4}$ & $F(3a)$ & $v$ \\
$T_{5}$ & $F(4a-44)$ & $X_1$ \\
$T_{6}$ & $F(44+2a)$ & $M$ \\
$T_{7}$ & $F(280-4a)$ & $K$ \\
$T_{8}$ & $F(280-5a)$ & $J$ \\
$T_{13}$ & $F(162-a)$ & $H_1$ \\
$T_{14}$ & $F(162-2a)$ & $H_2$ \\
$T_{15}$ & $F(162-3a)$ & $H_3$ \\
$T_{16}$ & $F(3a-44)$ &  \\
$T_{17}$ & $F(5a-44)$ &  \\
$T_{18}$ & $F(324-6a)$ & $V$ \\
\midrule
\multicolumn{3}{@{}l@{}}{$F(162-4a)=F(118-3a)=F(a)=F(2a-44)=0$ (arguments $\le a$ on the range).} \\
\bottomrule
\end{tabular}}%
\certfloat{\certcaption{Proof by tabulation of inequality~(a) on $35\le a\le \tfrac{107}{3}$, with terms from \cref{tab:cert-r5-mid-up-a-terms}.}\label{tab:cert-r5-mid-up-a}}{%
\begin{tabular}{@{}rrrrrrrrrrrrrrrrr@{\qquad}l@{\quad}r@{}}
\toprule
$P$ & $T_{1}$ & $T_{2}$ & $T_{3}$ & $T_{4}$ & $T_{5}$ & $T_{6}$ & $T_{7}$ & $T_{8}$ & $T_{13}$ & $T_{14}$ & $T_{15}$ & $T_{16}$ & $T_{17}$ & $T_{18}$ & $1$ & $a$ &  &  \\
\midrule
 &  &  &  &  &  &  &  &  & $10$ & $-10$ &  & $5$ &  &  &  & $-5$ & $5\times{}$ $(1,1)$, $j=2$ & (1) \\
$4$ &  &  &  &  & $4$ &  &  &  & $-4$ &  & $4$ & $-4$ &  &  & $88$ & $-4$ & $4\times{}$ $(0,3)$, $j=3$ & (2) \\
 &  &  &  &  & $1$ &  &  &  & $1$ &  & $-1$ & $-1$ &  &  &  & $-1$ & $(1,2)$, $j=3$ & (3) \\
 &  &  &  &  & $-3$ &  &  &  &  & $6$ & $-6$ &  & $3$ &  &  & $-3$ & $3\times{}$ $(2,2)$, $j=4$ & (4) \\
 &  &  &  &  &  &  &  &  &  & $5$ &  &  & $-5$ & $5$ & $-920$ & $25$ & $5\times{}$ $(2,3)$, $j=5$ & (5) \\
 &  &  &  &  &  & $5$ &  &  &  &  &  &  &  & $-5$ & $1400$ & $-40$ & $5\times{}$ $M-V\le 8a-280$ & (6) \\
 &  &  &  &  &  &  & $-2$ &  &  &  &  &  & $2$ &  &  &  & $2\times{}$ $F(5a-44)\le K$ & (7) \\
$7$ & $7$ & $-7$ & $7$ &  &  &  &  &  & $-7$ &  &  &  &  &  & $154$ & $-7$ & $7\times{}$ merge $(Y, 2a)$, refl. & (8) \\
$3$ &  & $3$ & $-3$ & $3$ &  &  &  &  & $-3$ &  &  &  &  &  & $66$ & $-3$ & $3\times{}$ merge $(Z, 3a)$, refl. & (9) \\
 & $3$ & $-3$ & $-3$ & $3$ &  &  &  &  & $3$ & $-3$ &  &  &  &  &  & $-3$ & $3\times{}$ merge $(Y, 3a)$, refl. & (10) \\
 &  & $2$ & $-2$ & $2$ &  &  & $-2$ &  &  & $2$ &  &  &  &  &  &  & $2\times{}$ anchor $(1,2)$ & (11) \\
 &  & $3$ & $3$ &  &  &  &  & $-3$ &  &  & $3$ &  &  &  &  &  & $3\times{}$ anchor $(1,1)$ & (12) \\
\midrule
$14$ & $10$ & $-2$ & $2$ & $8$ & $2$ & $5$ & $-4$ & $-3$ &  &  &  &  &  &  & $788$ & $-41$ & (a) &  \\
\bottomrule
\end{tabular}}%
}
% ---- certificate r5-mid-up-b ----
\expandafter\def\csname certtables@r5-mid-up-b\endcsname{%
\certfloat{\certcaption{Terms of the certificate for inequality~(b), Row~$5$, $N=3$, $35\le a\le\tfrac{107}{3}$ (units $L=280$).}\label{tab:cert-r5-mid-up-b-terms}}{%
\begin{tabular}{@{}lll@{}}
\toprule
$P$ & $F(118)$ &  \\
$T_{1}$ & $F(118-a)$ & $q+r$ \\
$T_{2}$ & $F(118-2a)$ & $r$ \\
$T_{6}$ & $F(44+2a)$ & $M$ \\
$T_{9}$ & $F(122)$ & $R$ \\
$T_{10}$ & $F(44)$ & $T$ \\
$T_{19}$ & $F(192-2a)$ &  \\
\bottomrule
\end{tabular}}%
\certfloat{\certcaption{Proof by tabulation of inequality~(b) on $35\le a\le \tfrac{107}{3}$, with terms from \cref{tab:cert-r5-mid-up-b-terms}.}\label{tab:cert-r5-mid-up-b}}{%
\begin{tabular}{@{}rrrrrrrrr@{\qquad}l@{\quad}r@{}}
\toprule
$P$ & $T_{1}$ & $T_{2}$ & $T_{6}$ & $T_{9}$ & $T_{10}$ & $T_{19}$ & $1$ & $a$ &  &  \\
\midrule
$4$ & $-2$ &  & $-1$ &  & $-2$ & $1$ & $-148$ & $2$ & \eqref{eq:Z10} & (1) \\
 &  &  &  & $1$ &  & $-1$ & $70$ & $-2$ & Lipschitz, $[192-2a, 122]$ & (2) \\
\midrule
$4$ & $-2$ &  & $-1$ & $1$ & $-2$ &  & $-78$ &  & (b) &  \\
\bottomrule
\end{tabular}}%
}
% ---- certificate r5-mid-up-c ----
\expandafter\def\csname certtables@r5-mid-up-c\endcsname{%
\certfloat{\certcaption{Terms of the certificate for inequality~(c), Row~$5$, $N=3$, $35\le a\le\tfrac{107}{3}$ (units $L=280$).}\label{tab:cert-r5-mid-up-c-terms}}{%
\begin{tabular}{@{}lll@{}}
\toprule
$P$ & $F(118)$ &  \\
$T_{1}$ & $F(118-a)$ & $q+r$ \\
$T_{2}$ & $F(118-2a)$ & $r$ \\
$T_{3}$ & $F(2a)$ & $u$ \\
$T_{4}$ & $F(3a)$ & $v$ \\
$T_{6}$ & $F(44+2a)$ & $M$ \\
$T_{7}$ & $F(280-4a)$ & $K$ \\
$T_{10}$ & $F(44)$ & $T$ \\
$T_{11}$ & $F(40)$ & $t$ \\
$T_{12}$ & $F(120)$ &  \\
$T_{20}$ & $F(44+a)$ &  \\
$T_{21}$ & $F(80)$ &  \\
$T_{22}$ & $F(236-4a)$ & $F(2Z)$ \\
\midrule
\multicolumn{3}{@{}l@{}}{$F(a)=0$ (arguments $\le a$ on the range).} \\
\bottomrule
\end{tabular}}%
\certfloat{\certcaption{Proof by tabulation of inequality~(c) on $35\le a\le \tfrac{107}{3}$, with terms from \cref{tab:cert-r5-mid-up-c-terms}.}\label{tab:cert-r5-mid-up-c}}{%
\begin{tabular}{@{}rrrrrrrrrrrrrrr@{\qquad}l@{\quad}r@{}}
\toprule
$P$ & $T_{1}$ & $T_{2}$ & $T_{3}$ & $T_{4}$ & $T_{6}$ & $T_{7}$ & $T_{10}$ & $T_{11}$ & $T_{12}$ & $T_{20}$ & $T_{21}$ & $T_{22}$ & $1$ & $a$ &  &  \\
\midrule
$2$ & $-2$ &  &  &  &  &  & $-1$ &  &  & $1$ &  &  &  & $-1$ & \eqref{eq:Z1} for $(118, 118, 44+a)$ & (1) \\
 &  &  &  &  &  &  &  &  &  & $-1$ & $1$ &  & $-36$ & $1$ & Lipschitz, $[44+a, 80]$ & (2) \\
 & $2$ &  &  &  & $-1$ &  &  &  & $1$ &  & $-2$ &  & $-76$ & $2$ & \eqref{eq:win-scale}, $n=2$, $[80, Y]$, refl.\ $2Y, 160$ & (3) \\
 &  & $2$ &  &  &  &  &  & $-2$ &  &  & $1$ & $-1$ &  &  & \eqref{eq:win-scale}, $n=2$, $[40, Z]$ & (4) \\
 &  &  & $-1$ & $1$ &  & $-1$ & $1$ &  &  &  &  & $1$ &  &  & anchor $(1,2)$ on $(44, 2Z)$ & (5) \\
\midrule
$2$ &  & $2$ & $-1$ & $1$ & $-1$ & $-1$ &  & $-2$ & $1$ &  &  &  & $-112$ & $2$ & (c) &  \\
\bottomrule
\end{tabular}}%
}
% ---- certificate r5-mid-up-d ----
\expandafter\def\csname certtables@r5-mid-up-d\endcsname{%
\certfloat{\certcaption{Terms of the certificate for inequality~(d), Row~$5$, $N=3$, $35\le a\le\tfrac{107}{3}$ (units $L=280$).}\label{tab:cert-r5-mid-up-d-terms}}{%
\begin{tabular}{@{}lll@{}}
\toprule
$P$ & $F(118)$ &  \\
$T_{5}$ & $F(4a-44)$ & $X_1$ \\
$T_{7}$ & $F(280-4a)$ & $K$ \\
$T_{8}$ & $F(280-5a)$ & $J$ \\
$T_{9}$ & $F(122)$ & $R$ \\
$T_{10}$ & $F(44)$ & $T$ \\
$T_{11}$ & $F(40)$ & $t$ \\
$T_{12}$ & $F(120)$ &  \\
$T_{23}$ & $F(132)$ &  \\
$T_{24}$ & $F(36)$ &  \\
$T_{25}$ & $F(96)$ &  \\
\midrule
\multicolumn{3}{@{}l@{}}{$F(a)=0$ (arguments $\le a$ on the range).} \\
\bottomrule
\end{tabular}}%
\certfloat{\certcaption{Proof by tabulation of inequality~(d) on $35\le a\le \tfrac{107}{3}$, with terms from \cref{tab:cert-r5-mid-up-d-terms}.}\label{tab:cert-r5-mid-up-d}}{%
\begin{tabular}{@{}rrrrrrrrrrrrr@{\qquad}l@{\quad}r@{}}
\toprule
$P$ & $T_{5}$ & $T_{7}$ & $T_{8}$ & $T_{9}$ & $T_{10}$ & $T_{11}$ & $T_{12}$ & $T_{23}$ & $T_{24}$ & $T_{25}$ & $1$ & $a$ &  &  \\
\midrule
 &  &  &  &  & $9$ & $-9$ & $3$ & $-3$ &  &  &  &  & $3\times{}$ \eqref{eq:win-scale}, $n=3$, $[40, 44]$ & (1) \\
 &  &  &  & $4$ &  & $2$ & $-4$ &  & $-2$ &  & $-8$ &  & $2\times{}$ \eqref{eq:win-scale}, $n=2$, $[120, 122]$, refl. & (2) \\
 &  & $-2$ & $2$ &  &  &  &  & $2$ & $2$ & $-2$ & $-72$ & $2$ & $2\times{}$ anchor $(1,4)$ on $(36, 148)$, refl. & (3) \\
 & $-2$ &  &  &  &  &  &  &  &  & $2$ &  &  & $2\times{}$ monotone, $[96, 4a-44]$ & (4) \\
 &  & $-1$ &  &  &  &  &  & $1$ &  &  &  &  & monotone, $[132, 280-4a]$ & (5) \\
\midrule
 & $-2$ & $-3$ & $2$ & $4$ & $9$ & $-7$ & $-1$ &  &  &  & $-80$ & $2$ & (d) &  \\
\bottomrule
\end{tabular}}%
}
% ---- certificate r5-mid-up ----
\expandafter\def\csname certtables@r5-mid-up\endcsname{%
\certfloat{\certcaption{Terms of the certificate for Row~$5$, $N=3$, $35\le a\le\tfrac{107}{3}$ (units $L=280$).}\label{tab:cert-r5-mid-up-terms}}{%
\begin{tabular}{@{}lll@{}}
\toprule
$P$ & $F(118)$ &  \\
$T_{1}$ & $F(118-a)$ & $q+r$ \\
$T_{2}$ & $F(118-2a)$ & $r$ \\
$T_{3}$ & $F(2a)$ & $u$ \\
$T_{4}$ & $F(3a)$ & $v$ \\
$T_{5}$ & $F(4a-44)$ & $X_1$ \\
$T_{6}$ & $F(44+2a)$ & $M$ \\
$T_{7}$ & $F(280-4a)$ & $K$ \\
$T_{8}$ & $F(280-5a)$ & $J$ \\
$T_{9}$ & $F(122)$ & $R$ \\
$T_{10}$ & $F(44)$ & $T$ \\
$T_{11}$ & $F(40)$ & $t$ \\
$T_{12}$ & $F(120)$ &  \\
\midrule
\multicolumn{3}{@{}l@{}}{$F(a)=0$ (arguments $\le a$ on the range).} \\
\bottomrule
\end{tabular}}%
\certfloat{\certcaption{Proof by tabulation of $45P\le 1260$ on $35\le a\le \tfrac{107}{3}$, with terms from \cref{tab:cert-r5-mid-up-terms}.}\label{tab:cert-r5-mid-up}}{%
\begin{tabular}{@{}rrrrrrrrrrrrrrr@{\qquad}l@{\quad}r@{}}
\toprule
$P$ & $T_{1}$ & $T_{2}$ & $T_{3}$ & $T_{4}$ & $T_{5}$ & $T_{6}$ & $T_{7}$ & $T_{8}$ & $T_{9}$ & $T_{10}$ & $T_{11}$ & $T_{12}$ & $1$ & $a$ &  &  \\
\midrule
$14$ & $10$ & $-2$ & $2$ & $8$ & $2$ & $5$ & $-4$ & $-3$ &  &  &  &  & $788$ & $-41$ & (a), \cref{tab:cert-r5-mid-up-a} & (1) \\
$20$ & $-10$ &  &  &  &  & $-5$ &  &  & $5$ & $-10$ &  &  & $-390$ &  & $5\times{}$ (b), \cref{tab:cert-r5-mid-up-b} & (2) \\
$2$ &  & $2$ & $-1$ & $1$ &  & $-1$ & $-1$ &  &  &  & $-2$ & $1$ & $-112$ & $2$ & (c), \cref{tab:cert-r5-mid-up-c} & (3) \\
 &  &  &  &  & $-2$ &  & $-3$ & $2$ & $4$ & $9$ & $-7$ & $-1$ & $-80$ & $2$ & (d), \cref{tab:cert-r5-mid-up-d} & (4) \\
$9$ &  &  &  & $-9$ &  &  & $9$ &  & $-9$ &  & $9$ &  & $-1422$ & $36$ & $9\times{}$ (e), anchor $(1,3)$, refl. & (5) \\
 &  &  & $-1$ &  &  & $1$ & $-1$ & $1$ &  & $1$ &  &  & $-44$ & $1$ & (f), anchor $(1,4)$, refl. & (6) \\
\midrule
$45$ &  &  &  &  &  &  &  &  &  &  &  &  & $-1260$ &  & $45P\le 1260$ &  \\
\bottomrule
\end{tabular}}%
}
% ---- certificate lp-r5-n2-1 ----
\expandafter\def\csname certtables@lp-r5-n2-1\endcsname{\PackageError{certtables}{Certificate lp-r5-n2-1 is typeset in the table of pw-r5-n2}{}}
% ---- certificate lp-r5-n2-2 ----
\expandafter\def\csname certtables@lp-r5-n2-2\endcsname{%
\certfloat{\certcaption{Terms of the certificate for Row~$5$, $N=2$, $22\le a\le 24$ (units $L=140$).}\label{tab:cert-lp-r5-n2-2-terms}}{%
\begin{tabular}{@{}lll@{}}
\toprule
$P$ & $F(59)$ &  \\
$T_{1}$ & $F(118-2a)$ & $F(2Y)$ \\
$T_{2}$ & $F(59-a)$ & $y$ \\
$T_{3}$ & $F(27+\tfrac{1}{3}a)$ & $g$ \\
$T_{4}$ & $F(22+a)$ & $p$ \\
$T_{5}$ & $F(27+\tfrac{4}{3}a)$ & $g'$ \\
$T_{6}$ & $F(22+2a)$ & $q$ \\
\midrule
\multicolumn{3}{@{}l@{}}{$F(59-2a)=F(27-\tfrac{2}{3}a)=F(22)=F(a)=0$ (arguments $\le a$ on the range).} \\
\bottomrule
\end{tabular}}%
\certfloat{\certcaption{Proof by tabulation of $9P\le 192-3a$ on $22\le a\le 24$, with terms from \cref{tab:cert-lp-r5-n2-2-terms}.}\label{tab:cert-lp-r5-n2-2}}{%
\begin{tabular}{@{}rrrrrrrrr@{\qquad}l@{\quad}r@{}}
\toprule
$P$ & $T_{1}$ & $T_{2}$ & $T_{3}$ & $T_{4}$ & $T_{5}$ & $T_{6}$ & $1$ & $a$ &  &  \\
\midrule
$2$ &  &  &  & $-2$ &  & $2$ &  & $-2$ & $2\times{}$ \eqref{eq:Z1} for $(59, 59-a, 22+2a)$ & (1) \\
 & $2$ &  &  &  &  & $-2$ & $-96$ & $4$ & $2\times{}$ reflection at $118-2a$ $(=)$ & (2) \\
$1$ &  & $-1$ & $3$ &  &  &  &  & $-1$ & \eqref{eq:Z1} for $(59, c, c, c)$ & (3) \\
 & $-2$ & $4$ & $-2$ &  & $2$ &  &  &  & $2\times{}$ \eqref{eq:Z3}, $(u,v,\zeta)=(c,59-a,59-a)$ & (4) \\
$4$ &  & $-4$ &  & $2$ &  &  &  & $-2$ & $2\times{}$ \eqref{eq:Z1} for $(59, 59, 22+a)$ & (5) \\
$2$ &  &  &  &  & $-2$ &  & $-64$ & $\tfrac{8}{3}$ & $2\times{}$ Lipschitz, $[27+\tfrac{4}{3}a, 59]$ & (6) \\
 &  & $1$ & $-1$ &  &  &  & $-32$ & $\tfrac{4}{3}$ & Lipschitz, $[27+\tfrac{1}{3}a, 59-a]$ & (7) \\
\midrule
$9$ &  &  &  &  &  &  & $-192$ & $3$ & $9P\le 192-3a$ &  \\
\bottomrule
\end{tabular}}%
}
% ---- certificate two-r5-mid-eq ----
\expandafter\def\csname certtables@two-r5-mid-eq\endcsname{%
\certfloat{\certcaption{Terms of the certificate for Row~$5$, $N=2$, $22\le a\le 24$, case $F(59-a)\le F(c)$, $c=27+\tfrac13a$ (units $L=140$).}\label{tab:cert-two-r5-mid-eq-terms}}{%
\begin{tabular}{@{}lll@{}}
\toprule
$P$ & $F(59)$ &  \\
$T_{1}$ & $F(59-a)$ & $y$ \\
$T_{2}$ & $F(27+\tfrac{1}{3}a)$ & $g$ \\
\midrule
\multicolumn{3}{@{}l@{}}{$F(59-2a)=F(27-\tfrac{2}{3}a)=F(a)=0$ (arguments $\le a$ on the range).} \\
\bottomrule
\end{tabular}}%
\certfloat{\certcaption{Proof by tabulation of $12P\le 168$ on $22\le a\le 24$, with terms from \cref{tab:cert-two-r5-mid-eq-terms}.}\label{tab:cert-two-r5-mid-eq}}{%
\begin{tabular}{@{}rrrrr@{\qquad}l@{\quad}r@{}}
\toprule
$P$ & $T_{1}$ & $T_{2}$ & $1$ & $a$ &  &  \\
\midrule
$2$ & $-2$ & $6$ &  & $-2$ & $2\times{}$ \eqref{eq:Z1} for $(59, c, c, c)$ & (1) \\
 & $6$ & $-6$ &  &  & $6\times{}$ case $F(59-a)\le F(c)$ & (2) \\
$4$ & $-2$ &  &  & $-2$ & $2\times{}$ bracket $[21]$ & (3) \\
$6$ & $-2$ &  & $-168$ & $4$ & $2\times{}$ \eqref{eq:Z4}, $(k,j)=(2,0)$ & (4) \\
\midrule
$12$ &  &  & $-168$ &  & $12P\le 168$ &  \\
\bottomrule
\end{tabular}}%
}
% ---- certificate lp-r5-n2-3 ----
\expandafter\def\csname certtables@lp-r5-n2-3\endcsname{\PackageError{certtables}{Certificate lp-r5-n2-3 is typeset in the table of pw-r5-n2}{}}
% ---- certificate lp-r5-n2-4 ----
\expandafter\def\csname certtables@lp-r5-n2-4\endcsname{\PackageError{certtables}{Certificate lp-r5-n2-4 is typeset in the table of pw-r5-n2}{}}
% ---- certificate lp-r5-n2-5 ----
\expandafter\def\csname certtables@lp-r5-n2-5\endcsname{\PackageError{certtables}{Certificate lp-r5-n2-5 is typeset in the table of pw-r5-n2}{}}
% ---- certificate lp-r6-n2-1 ----
\expandafter\def\csname certtables@lp-r6-n2-1\endcsname{%
\certfloat{\certcaption{Terms of the certificate for Row~$6$, $N=2$, $\tfrac{37}{3}\le a\le \tfrac{27}{2}$ (units $L=84$).}\label{tab:cert-lp-r6-n2-1-terms}}{%
\begin{tabular}{@{}lll@{}}
\toprule
$P$ & $F(37)$ &  \\
$T_{1}$ & $F(37-a)$ & $y$ \\
$T_{2}$ & $F(10+a)$ & $p$ \\
$T_{3}$ & $F(10+2a)$ & $q$ \\
\midrule
\multicolumn{3}{@{}l@{}}{$F(37-2a)=F(10)=0$ (arguments $\le a$ on the range).} \\
\bottomrule
\end{tabular}}%
\certfloat{\certcaption{Proof by tabulation of $12P\le 81+2a$ on $\tfrac{37}{3}\le a\le \tfrac{27}{2}$, with terms from \cref{tab:cert-lp-r6-n2-1-terms}.}\label{tab:cert-lp-r6-n2-1}}{%
\begin{tabular}{@{}rrrrrr@{\qquad}l@{\quad}r@{}}
\toprule
$P$ & $T_{1}$ & $T_{2}$ & $T_{3}$ & $1$ & $a$ &  &  \\
\midrule
$3$ &  & $-3$ & $3$ &  & $-3$ & $3\times{}$ \eqref{eq:Z1} for $(37, 37-a, 10+2a)$ & (1) \\
$6$ & $-6$ & $3$ &  &  & $-3$ & $3\times{}$ \eqref{eq:Z1} for $(37, 37, 10+a)$ & (2) \\
 & $6$ &  &  &  & $-2$ & $2\times{}$ bracket $[03]$ & (3) \\
$3$ &  &  & $-3$ & $-81$ & $6$ & $3\times{}$ Lipschitz, $[10+2a, 37]$ & (4) \\
\midrule
$12$ &  &  &  & $-81$ & $-2$ & $12P\le 81+2a$ &  \\
\bottomrule
\end{tabular}}%
}
% ---- certificate lp-r6-n2-2 ----
\expandafter\def\csname certtables@lp-r6-n2-2\endcsname{\PackageError{certtables}{Certificate lp-r6-n2-2 is typeset in the table of pw-r6-n2}{}}
% ---- certificate lp-r6-n2-3 ----
\expandafter\def\csname certtables@lp-r6-n2-3\endcsname{\PackageError{certtables}{Certificate lp-r6-n2-3 is typeset in the table of pw-r6-n2}{}}
% ---- certificate two-r4-a ----
\expandafter\def\csname certtables@two-r4-a\endcsname{\PackageError{certtables}{Certificate two-r4-a is typeset in the table of pw-r4-n2}{}}
% ---- certificate two-r4-b ----
\expandafter\def\csname certtables@two-r4-b\endcsname{\PackageError{certtables}{Certificate two-r4-b is typeset in the table of pw-r4-n2}{}}
% ---- certificate two-r4-c ----
\expandafter\def\csname certtables@two-r4-c\endcsname{\PackageError{certtables}{Certificate two-r4-c is typeset in the table of pw-r4-n2}{}}
% ---- certificate two-r4-d ----
\expandafter\def\csname certtables@two-r4-d\endcsname{%
\certfloat{\certcaption{Terms of the certificate for Row~$4$, $N=2$, $\tfrac{75}{8}\le a\le\tfrac{54}{5}$ (units $L=60$).}\label{tab:cert-two-r4-d-terms}}{%
\begin{tabular}{@{}ll@{}}
\toprule
$P$ & $F(23)$ \\
$T_{1}$ & $F(12)$ \\
$T_{2}$ & $F(17)$ \\
\midrule
\multicolumn{2}{@{}l@{}}{$F(a)=0$ (arguments $\le a$ on the range).} \\
\bottomrule
\end{tabular}}%
\certfloat{\certcaption{Proof by tabulation of $P\le 5$ on $\tfrac{75}{8}\le a\le \tfrac{54}{5}$, with terms from \cref{tab:cert-two-r4-d-terms}.}\label{tab:cert-two-r4-d}}{%
\begin{tabular}{@{}rrrrr@{\qquad}l@{\quad}r@{}}
\toprule
$P$ & $T_{1}$ & $T_{2}$ & $1$ & $a$ &  &  \\
\midrule
 & $1$ &  & $-2$ &  & \cref{lem:win-center}, point $(0,0)$, centre $10$, $[a,12]$ & (1) \\
 & $-1$ & $1$ &  &  & no time of $X$ in $[12,17]$ & (2) \\
$1$ &  & $-1$ & $-3$ &  & \cref{lem:win-center}, point $(0,0)$, centre $20$, $[17,23]$ & (3) \\
\midrule
$1$ &  &  & $-5$ &  & $P\le 5$ &  \\
\bottomrule
\end{tabular}}%
}
% ---- piecewise table pw-low ----
\expandafter\def\csname certtables@pw-low\endcsname{%
\certfloat{\certcaption{Piecewise proof for the low corners $n=7,8,9$ in Case~4 of \cref{lem:win-low}. On each range of $a$, the weighted sum of the inequalities is the bound (every other value of $F$ cancels); below the bound are its right-hand side at the ends of the range and, in parentheses, the target. Vanishing values ($F(t)=0$ for $t\le a$): $F(7-2a)=0$ ($a \ge \tfrac{7}{3}$); $F(8-2a)=0$ ($a \ge \tfrac{8}{3}$); $F(9-2a)=0$ ($a \ge 3$).}\label{tab:cert-pw-low}\label{tab:cert-low-n9}\label{tab:cert-low-n8-a}\label{tab:cert-low-n8-b}\label{tab:cert-low-n7-a}\label{tab:cert-low-n7-b}\label{tab:cert-low-n9-terms}\label{tab:cert-low-n8-a-terms}\label{tab:cert-low-n7-a-terms}}{%
\begin{tabular}{@{}lllll@{}}
\toprule
range of $a$ & weight & inequality & source & bound; values \\
\midrule
$n=9$ ($L=56$, $P=F(9)$), $3\le a\le \tfrac{16}{5}$ & $1$ & $4P-F(9-a) \le a$ & bracket $[43]$ & $7P\le 2a$ \\
 & $1$ & $3P+F(9-a) \le a$ & bracket $[34]$ & $6,\ \tfrac{32}{5}$ ($\le 7$) \\
\midrule
$n=8$ ($L=42$, $P=F(8)$), $\tfrac{8}{3}\le a\le \tfrac{16}{5}$ & $4$ & $4P-2F(8-a) \le a$ & bracket $[42]$ & $16P\le 5a$ \\
 & $1$ & $8F(8-a) \le a$ & bracket $[08]$ & $\tfrac{40}{3},\ 16$ ($\le 16$) \\
\midrule
$n=8$, $\tfrac{16}{5}\le a\le \tfrac{10}{3}$ & $1$ & $2P+4F(8-a) \le a$ & bracket $[26]$ & $7P\le 2a$ \\
 & $1$ & $5P-4F(8-a) \le a$ & bracket $[51]$ & $\tfrac{32}{5},\ \tfrac{20}{3}$ ($\le 7$) \\
\midrule
$n=7$ ($L=30$, $P=F(7)$), $\tfrac{7}{3}\le a\le \tfrac{5}{2}$ & $6$ & $3P-F(7-a) \le a$ & bracket $[32]$ & $18P\le 7a$ \\
 & $1$ & $6F(7-a) \le a$ & bracket $[06]$ & $\tfrac{49}{3},\ \tfrac{35}{2}$ ($\le 18$) \\
\midrule
$n=7$, $\tfrac{5}{2}\le a\le \tfrac{8}{3}$ & $2$ & $4P-3F(7-a) \le a$ & bracket $[41]$ & $8P\le 3a$ \\
 & $1$ & $6F(7-a) \le a$ & bracket $[06]$ & $\tfrac{15}{2},\ 8$ ($\le 8$) \\
\bottomrule
\end{tabular}}%
}
% ---- piecewise table pw-r1-n2 ----
\expandafter\def\csname certtables@pw-r1-n2\endcsname{%
\certfloat{\certcaption{Piecewise proof for Row~$1$, $N=2$, $28\le a\le\tfrac{98}{3}$ (units $L=280$, $P=F(79)$). On each range of $a$, the weighted sum of the inequalities is the bound (every other value of $F$ cancels); below the bound are its right-hand side at the ends of the range and, in parentheses, the target. Vanishing values ($F(t)=0$ for $t\le a$): $F(79-2a)=0$ ($a \ge \tfrac{79}{3}$).}\label{tab:cert-pw-r1-n2}\label{tab:cert-lp-r1-n2-1}\label{tab:cert-lp-r1-n2-2}\label{tab:cert-lp-r1-n2-1-terms}\label{tab:cert-lp-r1-n2-2-terms}}{%
\begin{tabular}{@{}lllll@{}}
\toprule
range of $a$ & weight & inequality & source & bound; values \\
\midrule
$28\le a\le \tfrac{154}{5}$ & $3$ & $3P-2F(79-a) \le a$ & bracket $[31]$ & $9P\le 4a$ \\
 & $1$ & $6F(79-a) \le a$ & bracket $[06]$ & $112,\ \tfrac{616}{5}$ ($\le 126$) \\
\midrule
$\tfrac{154}{5}\le a\le \tfrac{98}{3}$ & $4$ & $2P+F(79-a) \le a$ & bracket $[23]$ & $12P\le 36+4a$ \\
 & $1$ & $4P-4F(79-a) \le 36$ & bracket $[40]$ & $\tfrac{796}{5},\ \tfrac{500}{3}$ ($\le 168$) \\
\bottomrule
\end{tabular}}%
}
% ---- piecewise table pw-r2-n2 ----
\expandafter\def\csname certtables@pw-r2-n2\endcsname{%
\certfloat{\certcaption{Piecewise proof for Row~$2$, $N=2$, $330\le a\le\tfrac{1485}{4}$ (units $L=3080$, $P=F(921)$). On each range of $a$, the weighted sum of the inequalities is the bound (every other value of $F$ cancels); below the bound are its right-hand side at the ends of the range and, in parentheses, the target. Vanishing values ($F(t)=0$ for $t\le a$): $F(921-2a)=0$ ($a \ge 307$).}\label{tab:cert-pw-r2-n2}\label{tab:cert-lp-r2-n2-1}\label{tab:cert-lp-r2-n2-2}\label{tab:cert-lp-r2-n2-1-terms}\label{tab:cert-lp-r2-n2-2-terms}}{%
\begin{tabular}{@{}lllll@{}}
\toprule
range of $a$ & weight & inequality & source & bound; values \\
\midrule
$330\le a\le 363$ & $3$ & $3P-2F(921-a) \le a$ & bracket $[31]$ & $11P\le 5a$ \\
 & $2$ & $P+3F(921-a) \le a$ & bracket $[14]$ & $1650,\ 1815$ ($\le 1815$) \\
\midrule
$363\le a\le \tfrac{1485}{4}$ & $3$ & $3P-2F(921-a) \le a$ & bracket $[31]$ & $9P\le 4a$ \\
 & $1$ & $6F(921-a) \le a$ & bracket $[06]$ & $1452,\ 1485$ ($\le 1485$) \\
\bottomrule
\end{tabular}}%
}
% ---- piecewise table pw-r2-n3 ----
\expandafter\def\csname certtables@pw-r2-n3\endcsname{%
\certfloat{\certcaption{Piecewise proof for Row~$2$, $N=3$, $\tfrac{921}{4}\le a\le 275$ (units $L=3080$, $P=F(921)$). On each range of $a$, the weighted sum of the inequalities is the bound (every other value of $F$ cancels); below the bound are its right-hand side at the ends of the range and, in parentheses, the target. Vanishing values ($F(t)=0$ for $t\le a$): $F(921-3a)=0$ ($a \ge \tfrac{921}{4}$).}\label{tab:cert-pw-r2-n3}\label{tab:cert-lp-r2-n3-1}\label{tab:cert-lp-r2-n3-2}\label{tab:cert-lp-r2-n3-1-terms}\label{tab:cert-lp-r2-n3-2-terms}}{%
\begin{tabular}{@{}lllll@{}}
\toprule
range of $a$ & weight & inequality & source & bound; values \\
\midrule
$\tfrac{921}{4}\le a\le \tfrac{770}{3}$ & $7$ & $2P-2F(921-2a) \le a$ & bracket $[220]$ & $14P\le 9a$ \\
 & $2$ & $7F(921-2a) \le a$ & bracket $[007]$ & $\tfrac{8289}{4},\ 2310$ ($\le 2310$) \\
\midrule
$\tfrac{770}{3}\le a\le 275$ & $5$ & $2P-F(921-a)+F(921-2a) \le a$ & bracket $[212]$ & $10P\le 6a$ \\
 & $1$ & $5F(921-a)-5F(921-2a) \le a$ & bracket $[050]$ & $1540,\ 1650$ ($\le 1650$) \\
\bottomrule
\end{tabular}}%
}
% ---- piecewise table pw-r3-n2 ----
\expandafter\def\csname certtables@pw-r3-n2\endcsname{%
\certfloat{\certcaption{Piecewise proof for Row~$3$, $N=2$, $24\le a\le 27$ (units $L=220$, $P=F(67)$). On each range of $a$, the weighted sum of the inequalities is the bound (every other value of $F$ cancels); below the bound are its right-hand side at the ends of the range and, in parentheses, the target. Vanishing values ($F(t)=0$ for $t\le a$): $F(67-2a)=0$ ($a \ge \tfrac{67}{3}$).}\label{tab:cert-pw-r3-n2}\label{tab:cert-r123-r3-n2-init-b}\label{tab:cert-r123-r3-n2-init-c}\label{tab:cert-r123-r3-n2-init-b-terms}}{%
\begin{tabular}{@{}lllll@{}}
\toprule
range of $a$ & weight & inequality & source & bound; values \\
\midrule
$24\le a\le \tfrac{132}{5}$ & $3$ & $3P-2F(67-a) \le a$ & bracket $[31]$ & $11P\le 5a$ \\
 & $2$ & $P+3F(67-a) \le a$ & bracket $[14]$ & $120,\ 132$ ($\le 132$) \\
\midrule
$\tfrac{132}{5}\le a\le 27$ & $3$ & $3P-2F(67-a) \le a$ & bracket $[31]$ & $9P\le 4a$ \\
 & $1$ & $6F(67-a) \le a$ & bracket $[06]$ & $\tfrac{528}{5},\ 108$ ($\le 108$) \\
\bottomrule
\end{tabular}}%
}
% ---- piecewise table pw-r3-n3 ----
\expandafter\def\csname certtables@pw-r3-n3\endcsname{%
\certfloat{\certcaption{Piecewise proof for Row~$3$, $N=3$, $\tfrac{67}{4}\le a\le 20$ (units $L=220$, $P=F(67)$). On each range of $a$, the weighted sum of the inequalities is the bound (every other value of $F$ cancels); below the bound are its right-hand side at the ends of the range and, in parentheses, the target. Vanishing values ($F(t)=0$ for $t\le a$): $F(67-3a)=0$ ($a \ge \tfrac{67}{4}$).}\label{tab:cert-pw-r3-n3}\label{tab:cert-r123-r3-n3-init-a}\label{tab:cert-r123-r3-n3-init-b}\label{tab:cert-r123-r3-n3-init-c}\label{tab:cert-r123-r3-n3-init-a-terms}}{%
\begin{tabular}{@{}lllll@{}}
\toprule
range of $a$ & weight & inequality & source & bound; values \\
\midrule
$\tfrac{67}{4}\le a\le \tfrac{56}{3}$ & $7$ & $2P-2F(67-2a) \le a$ & bracket $[220]$ & $14P\le 9a$ \\
 & $2$ & $7F(67-2a) \le a$ & bracket $[007]$ & $\tfrac{603}{4},\ 168$ ($\le 168$) \\
\midrule
$\tfrac{56}{3}\le a\le \tfrac{96}{5}$ & $4$ & $2P-2F(67-2a) \le a$ & bracket $[220]$ & $8P\le 5a$ \\
 & $1$ & $8F(67-2a) \le a$ & bracket $[008]$ & $\tfrac{280}{3},\ 96$ ($\le 96$) \\
\midrule
$\tfrac{96}{5}\le a\le 20$ & $5$ & $2P-F(67-a)+F(67-2a) \le a$ & bracket $[212]$ & $10P\le 6a$ \\
 & $1$ & $5F(67-a)-5F(67-2a) \le a$ & bracket $[050]$ & $\tfrac{576}{5},\ 120$ ($\le 120$) \\
\bottomrule
\end{tabular}}%
}
% ---- piecewise table pw-r4-n2 ----
\expandafter\def\csname certtables@pw-r4-n2\endcsname{%
\certfloat{\certcaption{Piecewise proof for Row~$4$, $N=2$, $\tfrac{23}{3}\le a\le\tfrac{25}{3}$ and $\tfrac{54}{5}\le a\le\tfrac{23}{2}$ (units $L=60$, $P=F(23)$). On each range of $a$, the weighted sum of the inequalities is the bound (every other value of $F$ cancels); below the bound are its right-hand side at the ends of the range and, in parentheses, the target. Vanishing values ($F(t)=0$ for $t\le a$): $F(23-2a)=0$ ($a \ge \tfrac{23}{3}$).}\label{tab:cert-pw-r4-n2}\label{tab:cert-two-r4-a}\label{tab:cert-two-r4-b}\label{tab:cert-two-r4-c}\label{tab:cert-two-r4-a-terms}}{%
\begin{tabular}{@{}lllll@{}}
\toprule
range of $a$ & weight & inequality & source & bound; values \\
\midrule
$\tfrac{23}{3}\le a\le 8$ & $4$ & $2P-F(23-a) \le a$ & bracket $[21]$ & $8P\le 5a$ \\
 & $1$ & $4F(23-a) \le a$ & bracket $[04]$ & $\tfrac{115}{3},\ 40$ ($\le 40$) \\
\midrule
$8\le a\le \tfrac{25}{3}$ & $2$ & $2P-F(23-a) \le a$ & bracket $[21]$ & $5P\le 3a$ \\
 & $1$ & $P+2F(23-a) \le a$ & bracket $[13]$ & $24,\ 25$ ($\le 25$) \\
\midrule
$\tfrac{54}{5}\le a\le \tfrac{23}{2}$ & $1$ & $3P-3F(23-a) \le a$ & bracket $[30]$ & $3P\le 69-5a$ \\
 & $3$ & $F(23-a) \le 23-2a$ & Lipschitz, $[a, 23-a]$ & $15,\ \tfrac{23}{2}$ ($\le 15$) \\
\bottomrule
\end{tabular}}%
}
% ---- piecewise table pw-r4-n3 ----
\expandafter\def\csname certtables@pw-r4-n3\endcsname{%
\certfloat{\certcaption{Piecewise proof for Row~$4$, $N=3$, $\tfrac{23}{4}\le a\le\tfrac{20}{3}$ (units $L=60$, $P=F(23)$). On each range of $a$, the weighted sum of the inequalities is the bound (every other value of $F$ cancels); below the bound are its right-hand side at the ends of the range and, in parentheses, the target. Vanishing values ($F(t)=0$ for $t\le a$): $F(37-5a)=0$ ($a \ge \tfrac{37}{6}$); $F(23-3a)=0$ ($a \ge \tfrac{23}{4}$); $F(3a-17)=0$ ($a \le \tfrac{17}{2}$).}\label{tab:cert-pw-r4-n3}\label{tab:cert-r4-n3-a-lo}\label{tab:cert-r4-n3-a-hi}\label{tab:cert-r4-n3-b-lo}\label{tab:cert-r4-n3-b-hi}\label{tab:cert-r4-n3-a-lo-terms}\label{tab:cert-r4-n3-b-lo-terms}}{%
\begin{tabular}{@{}lllll@{}}
\toprule
range of $a$ & weight & inequality & source & bound; values \\
\midrule
$\tfrac{23}{4}\le a\le \tfrac{37}{6}$ & $1$ & $4P-2F(23-2a) \le 23-a$ & \eqref{eq:Z4} & $4P\le 23-\tfrac{3}{5}a$ \\
 & $\tfrac{2}{5}$ & $5F(23-2a) \le a$ & \eqref{eq:Z1}, $5r\le a$ & $\tfrac{391}{20},\ \tfrac{193}{10}$ ($\le 20$) \\
\midrule
$\tfrac{37}{6}\le a\le \tfrac{19}{3}$ & $1$ & $4P-2F(23-2a) \le 5a-14$ & \eqref{eq:Z4} & $4P\le \tfrac{16}{3}a-14$ \\
 & $\tfrac{1}{3}$ & $6F(23-2a) \le a$ & \eqref{eq:Z1}, $6r\le a$ & $\tfrac{170}{9},\ \tfrac{178}{9}$ ($\le 20$) \\
\midrule
$\tfrac{19}{3}\le a\le \tfrac{32}{5}$ & $2$ & $2P-2F(23-a)+2F(23-2a) \le 32-4a$ & bracket $[202]$ & $4P\le 96-12a$ \\
 & $1$ & $4F(23-a)-4F(23-2a) \le 32-4a$ & bracket $[040]$ & $20,\ \tfrac{96}{5}$ ($\le 20$) \\
\midrule
$\tfrac{32}{5}\le a\le \tfrac{20}{3}$ & $2$ & $2P-2F(23-a)+2F(23-2a) \le a$ & bracket $[202]$ & $4P\le 3a$ \\
 & $1$ & $4F(23-a)-4F(23-2a) \le a$ & bracket $[040]$ & $\tfrac{96}{5},\ 20$ ($\le 20$) \\
\bottomrule
\end{tabular}}%
}
% ---- piecewise table pw-r5-n2 ----
\expandafter\def\csname certtables@pw-r5-n2\endcsname{%
\certfloat{\certcaption{Piecewise proof for Row~$5$, $N=2$, $\tfrac{59}{3}\le a\le 22$ and $24\le a\le\tfrac{59}{2}$ (units $L=140$, $P=F(59)$). On each range of $a$, the weighted sum of the inequalities is the bound (every other value of $F$ cancels); below the bound are its right-hand side at the ends of the range and, in parentheses, the target. Vanishing values ($F(t)=0$ for $t\le a$): $F(59-2a)=0$ ($a \ge \tfrac{59}{3}$); $F(81-2a)=0$ ($a \ge 27$).}\label{tab:cert-pw-r5-n2}\label{tab:cert-lp-r5-n2-1}\label{tab:cert-lp-r5-n2-3}\label{tab:cert-lp-r5-n2-4}\label{tab:cert-lp-r5-n2-5}\label{tab:cert-lp-r5-n2-1-terms}\label{tab:cert-lp-r5-n2-3-terms}\label{tab:cert-lp-r5-n2-4-terms}\label{tab:cert-lp-r5-n2-5-terms}}{%
\begin{tabular}{@{}lllll@{}}
\toprule
range of $a$ & weight & inequality & source & bound; values \\
\midrule
$\tfrac{59}{3}\le a\le 22$ & $1$ & $4F(59-a) \le a$ & bracket $[04]$ & $8P\le 5a$ \\
 & $4$ & $2P-F(59-a) \le a$ & bracket $[21]$ & $\tfrac{295}{3},\ 110$ ($\le 112$) \\
\midrule
$24\le a\le 25$ & $4$ & $3P-F(59-a) \le 84-2a$ & \eqref{eq:Z4}, $(k,j)=(2,0)$ & $12P\le 336-7a$ \\
 & $1$ & $4F(59-a) \le a$ & bracket $[04]$ & $168,\ 161$ ($\le 168$) \\
\midrule
$25\le a\le 27$ & $1$ & $4F(59-a) \le a$ & bracket $[04]$ & $12P\le 236-3a$ \\
 & $4$ & $3P-F(59-a) \le 59-a$ & \eqref{eq:Z4}, $(k,j)=(2,0)$ & $161,\ 155$ ($\le 168$) \\
\midrule
$27\le a\le \tfrac{59}{2}$ & $1$ & $3P-F(59-a) \le 2a-22$ & \eqref{eq:Z4}, $(k,j)=(2,0)$ & $3P\le 37$ \\
 & $1$ & $F(59-a) \le 59-2a$ & Lipschitz, $[a, 59-a]$ & $37,\ 37$ ($\le 42$) \\
\bottomrule
\end{tabular}}%
}
% ---- piecewise table pw-r6-n2 ----
\expandafter\def\csname certtables@pw-r6-n2\endcsname{%
\certfloat{\certcaption{Piecewise proof for Row~$6$, $N=2$, $\tfrac{27}{2}\le a\le\tfrac{37}{2}$ (units $L=84$, $P=F(37)$). On each range of $a$, the weighted sum of the inequalities is the bound (every other value of $F$ cancels); below the bound are its right-hand side at the ends of the range and, in parentheses, the target. Vanishing values ($F(t)=0$ for $t\le a$): $F(37-2a)=0$ ($a \ge \tfrac{37}{3}$); $F(47-2a)=0$ ($a \ge \tfrac{47}{3}$).}\label{tab:cert-pw-r6-n2}\label{tab:cert-lp-r6-n2-2}\label{tab:cert-lp-r6-n2-3}\label{tab:cert-lp-r6-n2-2-terms}\label{tab:cert-lp-r6-n2-3-terms}}{%
\begin{tabular}{@{}lllll@{}}
\toprule
range of $a$ & weight & inequality & source & bound; values \\
\midrule
$\tfrac{27}{2}\le a\le \tfrac{47}{3}$ & $4$ & $3P-F(37-a) \le 37-a$ & \eqref{eq:Z4}, $(k,j)=(2,0)$ & $12P\le 148-3a$ \\
 & $1$ & $4F(37-a) \le a$ & bracket $[04]$ & $\tfrac{215}{2},\ 101$ ($\le 108$) \\
\midrule
$\tfrac{47}{3}\le a\le \tfrac{37}{2}$ & $1$ & $3P-F(37-a) \le 2a-10$ & \eqref{eq:Z4}, $(k,j)=(2,0)$ & $3P\le 27$ \\
 & $1$ & $F(37-a) \le 37-2a$ & Lipschitz, $[a, 37-a]$ & $27,\ 27$ ($\le 27$) \\
\bottomrule
\end{tabular}}%
}
%% ---- coverage of the cases ----
\expandafter\def\csname certtables@coverage\endcsname{%
\begin{table}[htbp]
\centering\small
\renewcommand{\arraystretch}{1.1}
\caption{Coverage of the case analysis of \cref{prop:win-corners}, generated from the ancillary file. A row is a corner and a number $N$ of windows: the low corners $(t_m,B_m)$, $m=4,5,6$, with $N=2$ (Case~4 of the proof of \cref{lem:win-low}, where $n=m+3$; the other low corners and $N$ are treated in the text without tables), and each row of \cref{tab:S-intervals} with each $N$ not excluded in \cref{sec:app-corners-reduction}. The range $[D/(N+1),D/N]$ of $a$ (in units $L$) is the union of the listed pieces: a range with the table proving it, a range split into two cases, each case with its table(s) on the whole range, or a range proved in the text. The ancillary script checks that the pieces cover the range and that both cases of a split cover the same range.}\label{tab:app-corners-cover}
\begin{tabular}{@{}cccl>{\raggedright\arraybackslash}p{0.6\linewidth}@{}}
\toprule
Row & $N$ & $L$ & range of $a$ & pieces of the range \\
\midrule
$(t_{4},B_{4})$ & $2$ & $30$ & $[\tfrac{7}{3},\tfrac{7}{2}]$ & $[\tfrac{7}{3},\tfrac{8}{3}]$ \cref{tab:cert-pw-low}; $[\tfrac{8}{3},3]$ \cref{tab:cert-low-n7-c}; $[3,\tfrac{7}{2}]$ in the text (Case~2 of the proof of \cref{lem:win-low}) \\
$(t_{5},B_{5})$ & $2$ & $42$ & $[\tfrac{8}{3},4]$ & $[\tfrac{8}{3},\tfrac{10}{3}]$ \cref{tab:cert-pw-low}; $[\tfrac{10}{3},4]$ in the text (Case~2) \\
$(t_{6},B_{6})$ & $2$ & $56$ & $[3,\tfrac{9}{2}]$ & $[3,\tfrac{16}{5}]$ \cref{tab:cert-pw-low}; $[\tfrac{16}{5},\tfrac{11}{3}]$ in the text ($[44]$ in Case~4); $[\tfrac{11}{3},\tfrac{9}{2}]$ in the text (Case~2) \\
\midrule
$1$ & $2$ & $280$ & $[\tfrac{79}{3},\tfrac{79}{2}]$ & $[\tfrac{79}{3},28]$ in the text ($[22]$, initial ranges of \cref{sec:app-corners-r123}); $[28,\tfrac{98}{3}]$ \cref{tab:cert-pw-r1-n2}; $[\tfrac{98}{3},\tfrac{273}{8}]$ \cref{tab:cert-lp-r1-n2-3}; $[\tfrac{273}{8},36]$ \cref{tab:cert-lp-r1-n2-4}; $[36,\tfrac{79}{2}]$ \cref{tab:cert-lp-r1-n2-5} \\
$2$ & $2$ & $3080$ & $[307,\tfrac{921}{2}]$ & $[307,330]$ in the text ($[22]$, initial ranges); $[330,\tfrac{1485}{4}]$ \cref{tab:cert-pw-r2-n2}; $[\tfrac{1485}{4},\tfrac{1525}{4}]$ \cref{tab:cert-lp-r2-n2-3}; $[\tfrac{1525}{4},\tfrac{1238}{3}]$ \cref{tab:cert-lp-r2-n2-4}; $[\tfrac{1238}{3},\tfrac{921}{2}]$ \cref{tab:cert-lp-r2-n2-5} \\
$2$ & $3$ & $3080$ & $[\tfrac{921}{4},307]$ & $[\tfrac{921}{4},275]$ \cref{tab:cert-pw-r2-n3}; $[275,285]$ split into case $F(510)>F(336)$, \cref{tab:cert-r123-r2-n3-mid-a}, and case $F(336)=F(510)$, \cref{tab:cert-r123-r2-n3-mid-b}; $[285,307]$ \cref{tab:cert-r123-r2-n3-top} \\
$3$ & $2$ & $220$ & $[\tfrac{67}{3},\tfrac{67}{2}]$ & $[\tfrac{67}{3},24]$ in the text ($[22]$, initial ranges); $[24,27]$ \cref{tab:cert-pw-r3-n2}; $[27,\tfrac{86}{3}]$ \cref{tab:cert-r123-r3-n2}; $[\tfrac{86}{3},\tfrac{67}{2}]$ \cref{tab:cert-r123-r3-n2-top} \\
$3$ & $3$ & $220$ & $[\tfrac{67}{4},\tfrac{67}{3}]$ & $[\tfrac{67}{4},20]$ \cref{tab:cert-pw-r3-n3}; $[20,\tfrac{62}{3}]$ \cref{tab:cert-r123-r3-n3-mid}; $[\tfrac{62}{3},\tfrac{67}{3}]$ \cref{tab:cert-r123-r3-n3-top} \\
$3$ & $4$ & $220$ & $[\tfrac{67}{5},\tfrac{67}{4}]$ & $[\tfrac{67}{5},\tfrac{67}{4}]$ \cref{tab:cert-r123-r3-n4} \\
$4$ & $2$ & $60$ & $[\tfrac{23}{3},\tfrac{23}{2}]$ & $[\tfrac{23}{3},\tfrac{25}{3}]$ \cref{tab:cert-pw-r4-n2}; $[\tfrac{25}{3},\tfrac{75}{8}]$ in the text (\eqref{eq:Z4} with $(k,j)=(3,1)$, \cref{sec:app-corners-two}); $[\tfrac{75}{8},\tfrac{54}{5}]$ \cref{tab:cert-two-r4-d}; $[\tfrac{54}{5},\tfrac{23}{2}]$ \cref{tab:cert-pw-r4-n2} \\
$4$ & $3$ & $60$ & $[\tfrac{23}{4},\tfrac{23}{3}]$ & $[\tfrac{23}{4},\tfrac{20}{3}]$ \cref{tab:cert-pw-r4-n3}; $[\tfrac{20}{3},\tfrac{23}{3}]$ \cref{tab:cert-r4-n3-c-lo} \\
$4$ & $4$ & $60$ & $[\tfrac{23}{5},\tfrac{23}{4}]$ & $[\tfrac{23}{5},\tfrac{23}{4}]$ \cref{tab:cert-red-r4-n4-lo} \\
$5$ & $2$ & $140$ & $[\tfrac{59}{3},\tfrac{59}{2}]$ & $[\tfrac{59}{3},22]$ \cref{tab:cert-pw-r5-n2}; $[22,24]$ split into case $y>g$, \cref{tab:cert-lp-r5-n2-2}, and case $y\le g$, \cref{tab:cert-two-r5-mid-eq}; $[24,\tfrac{59}{2}]$ \cref{tab:cert-pw-r5-n2} \\
$5$ & $3$ & $420$ & $[\tfrac{177}{4},59]$ & $[\tfrac{177}{4},49]$ \cref{tab:cert-r5-out-1}; $[49,51]$ \cref{tab:cert-r5-out-2-lo}; $[51,\tfrac{105}{2}]$ \cref{tab:cert-r5-mid-lo}; $[\tfrac{105}{2},\tfrac{107}{2}]$ \cref{tab:cert-r5-mid-up} (table in units $L=280$); $[\tfrac{107}{2},59]$ \cref{tab:cert-r5-out-3-lo} \\
$6$ & $2$ & $84$ & $[\tfrac{37}{3},\tfrac{37}{2}]$ & $[\tfrac{37}{3},\tfrac{27}{2}]$ \cref{tab:cert-lp-r6-n2-1}; $[\tfrac{27}{2},\tfrac{37}{2}]$ \cref{tab:cert-pw-r6-n2} \\
$6$ & $3$ & $84$ & $[\tfrac{37}{4},\tfrac{37}{3}]$ & $[\tfrac{37}{4},10]$ \cref{tab:cert-lp-r6-n3-1}; $[10,11]$ split into case $F(14)<F(16)$, \cref{tab:cert-lp-r6-n3-2}, and case $F(14)=F(16)$, \cref{tab:cert-r6-three-d2,tab:cert-r6-three-d1}; $[11,\tfrac{37}{3}]$ \cref{tab:cert-lp-r6-n3-3} \\
$6$ & $4$ & $84$ & $[\tfrac{37}{5},\tfrac{37}{4}]$ & $[\tfrac{37}{5},\tfrac{47}{6}]$ \cref{tab:cert-r6-four-a}; $[\tfrac{47}{6},\tfrac{42}{5}]$ \cref{tab:cert-r6-four-b-lo}; $[\tfrac{42}{5},\tfrac{17}{2}]$ \cref{tab:cert-r6-four-c}; $[\tfrac{17}{2},9]$ \cref{tab:cert-r6-four-d-lo}; $[9,\tfrac{37}{4}]$ \cref{tab:cert-r6-four-d-hi} \\
\bottomrule
\end{tabular}
\end{table}}

We prove \cref{prop:win-corners} under the hypotheses of \cref{thm:window}. For a factor $L$ chosen in each part, $\widetilde F$, $A$, $\widetilde W = \widetilde W_A$, $\widetilde W_S$ are as in \cref{sec:window}, $N$, $w_i$, $H$ as in \cref{lem:win-avg}(c) with $x = LD$, brackets as in \eqref{eq:Z1}; by \cref{sec:window} we may assume $a < D/2$, so $N \ge 2$. To \emph{merge} $(u,v)$ is to use $\widetilde W(u) + \widetilde W(v) \le \widetilde W(u+v)$ (always $u, v \ge 0$, $u + v \le L + A$). Apart from $F, L, D, B, e, N, \widetilde W, w_i, a$ (and $A$ in \cref{lem:win-low}), letters are local to their paragraph. \Cref{lem:win-low} treats the low corners $(t_m,B_m)$, $m\ge4$; for the six rows of \cref{tab:S-intervals} we argue by contradiction (\cref{tab:app-corners-map}). Besides reflection and \eqref{eq:Z2} we use brackets, merges and \emph{anchors} (\cref{sec:app-corners-r123}); all combinations, found by linear programming, are nonnegative combinations of \cref{lem:win-slices,lem:win-center,lem:win-avg} and \cref{thm:window}\textup{(d)}, of the bound $F(t_m) \le B_m$ of \cref{lem:win-low} (also used in the six rows), of the seam bound $F(e) \le B$ (\cref{sec:app-corners-reduction}), which with $F(D) > B$ gives the hypothesis $F(D) > F(e)$ of the slices $[e, D]$, and of the inequalities that define, or are proved in, the cases of the case distinctions (\cref{tab:app-corners-cover}).

\emph{Convention.} In every table, and in the text from \eqref{eq:Z3} on, we rescale by an integer $L$ and write $a, D, e, B, F$ for $La, LD, Le, LB, \widetilde F$; brackets read $\sum_i b_i w_i \le \max\{a, \sum_i b_i(D - ia) - L\}$ and reflection $F(t) = t - L/2 + F(L - t)$.

A combination of finitely many inequalities is presented as a \emph{proof by tabulation}: a table of terms names the values $T_1, T_2, \dots$ of $F$ that occur besides $P = F(D)$, and in the tabulation table each row is one inequality, already multiplied by its weight and written as $\sum(\text{entry} \times \text{column}) \le 0$ over the columns $P$, $T_i$, $1$ and $a$ (blank entries are $0$; a row marked $(=)$ is an identity), with its natural form and weight in the next column (in a natural form, ``refl.\ $x$'' is the reflection at $x$, $F(x) = x - L/2 + F(L - x)$), so that the last row, the sum of the rows above it, is the bound proved, every $T_i$ cancelling. Two certificates on adjacent ranges that differ in a single row (typically a Lipschitz bound against monotonicity at a kink) share one table: the alternative rows are marked $(k)$ and $(k')$ with their ranges of $a$, and there are two sum rows. Certificates with at most two rows (other than intermediate ones) are collected, for each case, in one \emph{piecewise} table, a line for each range of $a$ with the two inequalities, their weights, the resulting bound and its values at the ends of the range. \Cref{rem:certificate-example} works through one certificate in full.

The longer finite evaluations below (bracket combinations, the comparisons in the reduction, the linear identities behind weighted sums) are collected in \cref{lem:win-checks}; these and all other finite evaluations of this appendix, including the endpoint values of every stated bound, are confirmed in exact arithmetic by the ancillary scripts (\cref{sec:app-checks}); the tabulated certificates are stored in the ancillary file \texttt{anc/corner\_certificates.json}, and the ancillary script checking them re-expands every row from its source, adds the rows and evaluates the bounds, and generates the tables printed here (the natural form of a row is a description; where it is written by hand, the script lists it next to the source that was checked).

\begin{table}[htbp]
\centering\small
\renewcommand{\arraystretch}{1.1}
\caption{The rows of \cref{tab:S-intervals}, their corners, and the subsection treating each $N$.}\label{tab:app-corners-map}
\begin{tabular}{@{}cccccc@{}}
\toprule
Row & $[e,f]$ & $(D,B)$ & $N=2$ & $N=3$ & $N=4$ \\
\midrule
$1$ & $[1/4,2/7]$ & $(79/280,1/20)$ & \cref{sec:app-corners-r123} & -- & -- \\
$2$ & $[2/7,3/10]$ & $(921/3080,3/56)$ & \cref{sec:app-corners-r123} & \cref{sec:app-corners-r123} & -- \\
$3$ & $[3/10,1/3]$ & $(67/220,3/55)$ & \cref{sec:app-corners-r123} & \cref{sec:app-corners-r123} & \cref{sec:app-corners-r123} \\
$4$ & $[1/3,2/5]$ & $(23/60,1/12)$ & \cref{sec:app-corners-two} & \cref{sec:app-corners-three} & \cref{sec:app-corners-reduction} \\
$5$ & $[2/5,3/7]$ & $(59/140,1/10)$ & \cref{sec:app-corners-two} & \cref{sec:app-corners-three} & -- \\
$6$ & $[3/7,1/2]$ & $(37/84,3/28)$ & \cref{sec:app-corners-two} & \cref{sec:app-corners-three} & \cref{sec:app-corners-four} \\
\bottomrule
\end{tabular}
\end{table}

\emph{Coverage.} \Cref{tab:app-corners-cover} shows, for each corner and each $N$ to be treated, how the range of $a$ is divided: into ranges proved by a table, ranges split into two cases, each case proved by tables on the whole range, and the few ranges proved in the text without a table (the initial ranges $[22]$ of \cref{sec:app-corners-r123}, Row~$4$ with $N = 2$ on $[25/3, 75/8]$, and parts of Cases~2 and~4 of the proof of \cref{lem:win-low}). The ancillary script checks that the pieces cover each range without a gap, that both cases of each split cover the same range, that $D$, $B$, $e$ of every certificate are those of its corner, and that every target is $cB$, where $c$ is the coefficient of $P$.

\certtables{coverage}

\begin{remark}[A worked certificate]\label{rem:certificate-example}
Each step below has the same shape: finitely many window inequalities, each linear in a few unknown values of $F$, are added with nonnegative weights (identities with any weights) so that every unknown except $P = F(D)$ cancels; it then remains to evaluate an affine function of $a$ at finitely many points. We illustrate this on the last case of Row~$4$ with $N = 3$ (\cref{sec:app-corners-three}), $20/3 \le a \le 23/3$, in the units $L = 60$ of the convention of \cref{sec:app-corners}, so that $D = 23$, $B = 5$, and $F$, $a$ stand for $\widetilde F$, $A$. The unknowns are listed in \cref{tab:cert-r4-n3-c-lo-terms}; as $23 - 3a \le a$, $F(23 - 3a) = 0$, and also $F(a) = 0$. The proof uses one step that is not linear, $F(14) - F(2a) \le (14 - 2a)_+$, so we split the range at the kink $a = 7$. \Cref{tab:cert-r4-n3-c-lo} holds two certificates that differ only in one row: with row~(7), the Lipschitz bound $F(14) - F(2a) \le 14 - 2a$, it proves $4P \le 30 - \frac32 a$ for $20/3 \le a \le 7$, and with row~(7$'$) in its place, the monotonicity $F(14) \le F(2a)$, it proves $4P \le 16 + \frac12 a$ for $7 \le a \le 23/3$.

\certtables{r4-n3-c-lo}

\emph{Reading a row.} Each row is the expansion of its source. Row~(2) of \cref{tab:cert-r4-n3-c-lo} reads
\begin{equation*}
  P - T_2 - T_4 + T_5 \le 0 ,
\end{equation*}
and its source is the merge $(23, 23 - a)$, i.e.\ $\widetilde W(23) + \widetilde W(23 - a) \le \widetilde W(46 - a)$ (here $u + v = 46 - a \le L + a$). Expanding $\widetilde W(t) = F(t) - F(t - a)$,
\begin{align*}
  &\widetilde W(23) + \widetilde W(23 - a) - \widetilde W(46 - a)\\
  &\qquad= \bigl(F(23) - F(23 - a)\bigr) + \bigl(F(23 - a) - F(23 - 2a)\bigr) - \bigl(F(46 - a) - F(46 - 2a)\bigr)\\
  &\qquad= P - T_2 - T_4 + T_5 .
\end{align*}
Likewise row~(5) is \eqref{eq:win-scale} with $n = 2$, $m = 0$ on $[a, 23 - 2a]$ (which needs $a \le 23 - 2a$, i.e.\ $a \le 23/3$), row~(6) is the reflection $F(46) = 46 - L/2 + F(L - 46)$, and row~(8) is half the bracket $[040]$, $4\widetilde W(23 - a) \le \max(a, 4(23 - a) - L) = a$ (as $a \ge 20/3 > 32/5$), i.e.\ $4(T_1 - T_2) - a \le 0$ times $\frac12$. Each merge has $u + v \le 46 \le L + a$.

\emph{The column sum.} Adding the rows (1)--(8), every column $T_1, \dots, T_9$ sums to $0$, and the sum is the first of the last two rows, $4P - 30 + \frac32 a \le 0$; with (7$'$) in place of (7) it is the second, $4P - 16 - \frac12 a \le 0$. Together they say $4P \le \varphi(a) := 16 + (14 - 2a)_+ + \frac12 a$, and as each piece is affine it suffices to evaluate at the endpoints and the kink:
\[
  \varphi\bigl(\tfrac{20}{3}\bigr) = 20, \qquad
  \varphi(7) = \tfrac{39}{2}, \qquad
  \varphi\bigl(\tfrac{23}{3}\bigr) = \tfrac{119}{6}.
\]
Hence $4P \le 20 = 4B$ on the whole range, i.e.\ $P \le B$.

\emph{The same proof as a chain.} Invoking the rows (1)--(8) of \cref{tab:cert-r4-n3-c-lo} one at a time,
\begin{align*}
  4P &\overset{(1),(2),(3)}{\le} 3T_1 + T_3 - T_6
      \overset{(4)}{\le} 2T_1 + T_3 - T_7
      \overset{(5)}{\le} 2T_1 - 2T_2 + T_3 - T_8 \\
     &\overset{(6)}{=} 2(T_1 - T_2) + 16 + T_9 - T_8
      \overset{(7)}{\le} 2(T_1 - T_2) + 30 - 2a
      \overset{(8)}{\le} 30 - \tfrac32 a ,
\end{align*}
where each step adds one row (with its weight) to both sides; as $T_1 - T_2 = \widetilde W(23 - a)$, the last step is the bracket. Any other order of the rows gives an equally valid chain, since only the sum of the rows matters. The longer certificates below have the same structure, with more unknowns; anchors (\cref{sec:app-corners-r123}) and \cref{lem:win-center} enter as further rows of this kind.
\end{remark}

\subsection{The low corners}\label{sec:app-corners-low}

\begin{lemma}\label{lem:win-low}
$F(t_m) \le B_m$ for every integer $m \ge 4$.
\end{lemma}

\begin{proof}
Let $n = m + 3$, $L = (n-1)(n-2)$, so $x = Lt_m = n \ge 7$, $LB_m = 1$; we show $H = \widetilde F(n) \le 1$. Write $\tau_p = p(p+1)/2$.

\emph{Case 1: $N \ge 3$.} Take $p = n - 3 \ge 4$, $u = A$ in \eqref{eq:Z2}. As $L - pn = 2$ and $L/2 - 2 = \tau_p + p - 1$, reflecting $\widetilde F(pn) = \widetilde F(L-2)$ gives $(\tau_p + p(p-1)(1/2 - 1/N)) H \le \tau_p + p - 1 + \widetilde F(2) - \widetilde F(pA)$. If $pA < 2$, $n/(N+1) < A < 2/p$ gives $N + 1 > np/2 \ge 14$, so $p(p-1)(1/2 - 1/N) \ge (3/7)p(p-1) \ge p + 1$, and $H \le 1$ as $\widetilde F(2) - \widetilde F(pA) \le 2$. If $pA \ge 2$, $\widetilde F(2) \le \widetilde F(pA)$, and the coefficient of $H$ is at least $\tau_p + p - 1$ as $p(1/2 - 1/N) \ge 1$, unless $(N,p) = (3,4), (3,5)$, where it falls short by $1$, $2/3$. There, if $A \ge 2$, $\widetilde F(2) = 0$ and $pA \ge 2p > n$, so $\widetilde F(2) - \widetilde F(pA) \le -H$ and $H \le 1$; if $A < 2$, $A > n/4$ forces $n = 7$, $L = 30$, $7/4 < A < 2$, and $[222]$ gives $2H \le \max(A, 12 - 6A) = A < 2$.

\emph{Case 2: $N = 2$, $3A \ge n + 2$, $5A \ge 2n$.} Take $p = n - 4$, $u = A$ in \eqref{eq:Z2}. As $L - pn = n + 2$ and $L/2 - (n+2) = \tau_p + n - 7$, reflection gives $\tau_p H \le \tau_p + n - 7 + \widetilde F(n+2) - \widetilde F(pA)$, and $\widetilde F(n+2) \le \widetilde F(3A)$; so $H \le 1$ if $n = 7$. For $n \ge 8$, merging $(n, n-A)$ gives $\widetilde W(kA) \ge \widetilde W(2n - A) \ge w_0 + w_1 = H$ for $4 \le k \le p$ (as $4A \ge 2n - A$), so $\widetilde F(pA) - \widetilde F(3A) \ge (n-7)H$ and $H \le 1$.

\emph{Case 3: $N = 2$, $n \ge 10$.} By Case~2, $n/3 < A \le 2n/5$ (as $(n+2)/3 \le 2n/5$), and $q = \lceil 2n/5 \rceil \le (3L + n)/(5n)$ ($n = 10, 11$: $4 \le 226/50$, $5 \le 281/55$; $n \ge 12$: $5q \le 2n + 4$, $3L + n - n(2n+4) = n(n-12) + 6 > 0$), so $2qn - L \le (q+1)n/3 \le (q+1)A$ and $[qq]$ gives $qH \le A \le 2n/5 \le q$.

\emph{Case 4: $N = 2$, $n \in \{7,8,9\}$.} Case~2 leaves $n/3 < A \le \max((n+2)/3, 2n/5)$, i.e.\ $A \le 11/3, 10/3, 3$ for $n = 9, 8, 7$. For $n = 9$, $[44]$ gives $4H \le A \le 11/3$ on $[16/5, 11/3]$. The other ranges are covered by bracket combinations, tabulated as in the convention of \cref{sec:app-corners}: $F$, $a$ stand for $\widetilde F$, $A$ (units $L = (n-1)(n-2)$), $D = n$, $B = LB_m = 1$ and $P = F(n) = H$. The piecewise \cref{tab:cert-pw-low} proves, for $n = 9$, $7P \le 2a$ on $[3, 16/5]$ ($[43] + [34]$); for $n = 8$, $16P \le 5a$ on $[8/3, 16/5]$ ($4[42] + [08]$) and $7P \le 2a$ on $[16/5, 10/3]$ ($[26] + [51]$); for $n = 7$, $18P \le 7a$ on $[7/3, 5/2]$ ($6[32] + [06]$) and $8P \le 3a$ on $[5/2, 8/3]$ ($2[41] + [06]$). In each line, $w_0$ and $w_1$ have equal coefficients (the value $F(n - a)$ cancels), every bracket has right side $a$ from the left endpoint on, and the bounds at the right endpoints, $32/5$, $16$, $20/3$, $35/2$, $8$, are at most the coefficients $7$, $16$, $7$, $18$, $8$ of $P$; so $H \le 1$.

\certtables{pw-low}

It remains $n = 7$ ($L = 30$), $8/3 \le A \le 3$, where again $N = 2$; in the notation of the tables, $D = 7$, $P = H = F(7)$, $w_0 = \widetilde W(7)$ and $w_1 = F(7 - a)$. \Cref{tab:cert-low-n7-c} proves $12P \le 12$, i.e.\ $H \le 1$, with the terms of \cref{tab:cert-low-n7-c-terms}. Rows~(1)--(3) add up to $6P \le 6 + 2F(4) - \widetilde W(8)$: \eqref{eq:Z2} with $p = 3$, $u = 4 \in [a, 7-a]$, with the reflection $F(21) = 6 + F(9)$, and $F(12) - F(9) \ge \widetilde W(12) \ge \widetilde W(8) + \widetilde W(4)$ (as $12 - a \ge 9$; $\widetilde W(4) = F(4)$). Rows~(4)--(9) add up to $6P \le 6 + \widetilde W(8) - 2F(4)$: rows~(4)--(6) bound $F(22 - 2a) - F(16)$ below by $2(F(4) + w_1 - \widetilde W(8))$, through \eqref{eq:win-slice} on $[a, 4]$, $[a, 7-a]$, $F(2a) \ge F(8 - a)$ (as $3a \ge 8$) and \eqref{eq:win-scale} on $[8, 11-a]$; rows~(7), (8) are the merges giving $\widetilde W(22) \ge 2w_0 + \widetilde W(8)$ and $\widetilde W(22 - a) \ge w_0 + w_1 + \widetilde W(8)$; by telescoping and reflection, $6 + F(8) - F(14) = F(22) - F(16) \ge 3P + 2F(4)$, and row~(9), \eqref{eq:Z2} with $p = 2$, $u = a$, gives $F(14) \ge 3P + F(2a)$. Row~(5) carries the weight $3$ because $F(2a) \ge F(8 - a)$ is used twice in rows~(4)--(6) and once with row~(9).

\certtables{low-n7-c}
\end{proof}

\subsection{The six rows: reduction}\label{sec:app-corners-reduction}

Take the first row $[e,f]$ of \cref{tab:S-intervals} whose corner $(D,B)$ has $F(D) > B$; by \cref{lem:win-low} and the matching at the seams (\cref{sec:window}), $F(e) \le B < F(D)$.

\emph{Bounding $N$.} Let $p = \lfloor 1/D \rfloor$, $s = 1 - pD$. By \eqref{eq:Z2} with $L = 1$, $u = a$, and reflection $F(pD) = pD - 1/2 + F(s)$, $p(p - (p-1)/N) F(D) \le pD - 1/2 + F(s) - F(pa)$. In the six rows $s \le t_m$ with $m = 5, 9, 10, 4, 6, 7$. As $F$ is monotone and $1$-Lipschitz, $F(t_m) \le B_m$ and $a > D/(N+1)$, $F(s) - F(pa) \le \min((s - pD/(N+1))_+, B_m)$. As $p(p - (p-1)/N)$ increases with $N$, comparing with the slack $p(p - (p-1)/N)B - pD + 1/2$ excludes $N \ge 3, 4, 5, 5, 4, 5$ in the six rows; the entry $B_m$ suffices for $N \ge 5, 5, 5, 5, 6, 7$ and the first entry for smaller $N$. Row~4 with $N = 4$ is excluded as follows. We rescale by $L = 60$: $D = 23$, $B = 5$, $p = 2$, $Ls = 14$, $23/5 < A \le 23/4$; in the tables $F$, $a$ stand for $\widetilde F$, $A$ (as in the convention of \cref{sec:app-corners}) and $P = F(23)$. As $4 \cdot 14 < 60$, \eqref{eq:Z1} gives $\widetilde W(14) \le a/4$, and $F(14 - a) - F(2a) \le (14 - 3a)_+$; with the kink of the latter at $a = 14/3$, \cref{tab:cert-red-r4-n4-lo} proves $7P \le 32 + \frac12 a + 2(14 - 3a)_+$ (its two sum rows, with the Lipschitz and the monotonicity bound for $F(14 - a) - F(2a)$); so $7P \le 35 = 7B$ amounts to $a/4 + (14 - 3a)_+ \le 3/2$, the slack $2(2 - 1/4) \cdot 5 - 46 + 30$. The right side is $\frac{347}{10}$, $\frac{103}{3}$, $\frac{279}{8}$ at $a = 23/5, 14/3, 23/4$, so $7P < 35$, contradicting $\widetilde F(23) > 5$.

\certtables{red-r4-n4-lo}

The other pairs of \cref{tab:app-corners-map} are refuted below, which with \cref{lem:win-low} proves \cref{prop:win-corners}.

Henceforth we work in rescaled units (the convention of \cref{sec:app-corners}), and $P = F(D) > B \ge F(e)$. If $F(v) > F(u)$ and $\zeta \ge a$, \eqref{eq:win-slice} for $[u,v]$, $[a,\zeta]$ gives
\begin{equation}\label{eq:Z3}
  F(v) - F(u) + F(\zeta) \le F(v + \zeta) - F(u + a).
\end{equation}
Let $h = L - D$. For integers $0 \le j < k$ with $ka \le h$,
\begin{equation}\label{eq:Z4}
  2P + (k-j-1)w_0 + jw_1 \le D - a + \bigl((k+1)a - h\bigr)_+ + \bigl(h - e - (j+1)a\bigr)_+ .
\end{equation}
Indeed, \eqref{eq:Z3} with $u = e$, $v = D$, $\zeta = \max(a, h - ka)$ gives $P + \widetilde W(h - ja) \le F(L - ka) - F(h - ka) + \varepsilon$, with $\varepsilon$ the sum of the positive parts in \eqref{eq:Z4}, as $F(D + \zeta) - F(\zeta) \le F(L - ka) - F(h - ka) + ((k+1)a - h)_+$ (equality if $h - ka \ge a$; else $F(h-ka) = 0$ and $F$ is $1$-Lipschitz) and $\widetilde W(e + a) \ge \widetilde W(h - ja) - (h - e - (j+1)a)_+$. For $j < l < k$, $(h - la) + D \le L + a$, so $\widetilde W(h - la) + w_0 \le \widetilde W(L - la)$. Adding, telescoping and reflecting $F(L - (j+1)a) - F(h - ja)$ gives $P + (k-j-1)w_0 \le D - a + F((j+1)a) - F(D + ja) + \varepsilon$. Finally, $\widetilde W(D + la) \ge w_1 + \widetilde W((l+1)a)$, $1 \le l \le j$, sum to $F(D + ja) - F((j+1)a) \ge P + jw_1$, giving \eqref{eq:Z4}.

\subsection{Rows 1--3}\label{sec:app-corners-r123}

In Rows~1--3, $(L, D, B, e) = (280, 79, 14, 70)$, $(3080, 921, 165, 880)$, $(220, 67, 12, 66)$; put $(x, y, z) = (w_0, w_1, w_2)$ ($z = 0$ if $N = 2$), $G_j = F(ja)$, $H_j = F(D + ja)$, $P_j = F(2D - ja)$, $A = G_2$; so $P = x + y + z$ for $N \le 3$. The \emph{anchor} $(r, r')$ on $(u,v)$ is \eqref{eq:win-slice} for $[ra, u]$, $[r'a, v]$: $F(u) - G_r + F(v) - G_{r'} \le F(u + v) - G_{r + r'}$. If $D + ja \le L + a$, merging gives \emph{column $i$} of
\begin{equation}\label{eq:Z5}
  E_j := H_j - H_{j-1} = \widetilde W(D + ja) \ge w_i + \widetilde W\bigl((j+i)a\bigr) \qquad (0 \le i < N),
\end{equation}
namely the merge $(D - ia, (j+i)a)$. A row of a table below that adds several columns of \eqref{eq:Z5} (or several merges) is the sum of these merges with the weights stated in the text; the checking script expands each of them.

\emph{Initial ranges.} For $N = 2$, $F(D - 2a) = 0$, so $x = P - F(D - a)$, $y = F(D - a)$, and $[22]$ gives $2P \le a$ for $D/3 < a \le 2B$. Beyond $2B$ we add two brackets on each range of $a$; the piecewise tables list them, with the range, the weights, the bound and its values at the ends of the range.
\begin{itemize}[leftmargin=1.5em]
\item Row~1 (first line of \cref{tab:cert-pw-r1-n2}): on $[2B, 11B/5] = [28, 154/5]$, $3[31] + [06]$ gives $9P \le 4a$.
\item Rows~2, 3 (\cref{tab:cert-pw-r2-n2,tab:cert-pw-r3-n2}): on $[2B, 11B/5]$ and $[11B/5, 9B/4]$, $3[31] + 2[14]$ and $3[31] + [06]$ give $11P \le 5a$ and $9P \le 4a$.
\item $N = 3$, Row~2 (\cref{tab:cert-pw-r2-n3}): on $[D/4, 14B/9]$ and $[14B/9, 5B/3]$, $7[220] + 2[007]$ and $5[212] + [050]$ give $14P \le 9a$ and $10P \le 6a$.
\item $N = 3$, Row~3 (\cref{tab:cert-pw-r3-n3}): $7[220] + 2[007]$, $4[220] + [008]$, $5[212] + [050]$ on consecutive intervals from $D/4$ with right ends $14B/9$, $8B/5$, $5B/3$ give $14P \le 9a$, $8P \le 5a$, $10P \le 6a$.
\end{itemize}
Each bound is increasing in $a$ and at its right end is at most the corresponding multiple of $B$ (with equality except in Row~1, where the value is $616/5 < 9B$). Hence $P \le B$ for $a \le 154/5$ in Row~1 and for $a \le 9B/4$ in Rows~2, 3 if $N = 2$, and for $a \le 5B/3$ if $N = 3$.

\certtables{pw-r1-n2}
\certtables{pw-r2-n2}
\certtables{pw-r3-n2}
\certtables{pw-r2-n3}
\certtables{pw-r3-n3}

\emph{A relation for $N = 2$.} Let $\Lambda = F(L - 2D)$. By \eqref{eq:win-scale} on $[a, D - a]$, $P_2 \ge 2y + A$; merging gives $P_0 - P_1 = \widetilde W(2D) \ge 2x$ and $P_1 - P_2 = \widetilde W(2D - a) \ge \max(P, G_3 - A)$ (as $2D - a \ge 3a$). So
\begin{equation}\label{eq:Z6}
  2D - \tfrac L2 + \Lambda = P_0 \ge 3P + P_2 - 2y, \qquad P_0 \ge 2x + G_3 - A + P_2 \ge 2P + G_3 .
\end{equation}
In Rows~2, 3, $2B \ge 2D - L/2$ ($= 302$, $24$), so $3a \le L - 2D$: else $G_3 \ge \Lambda$, and the second part of \eqref{eq:Z6} gives $2P \le 2D - L/2 \le 2B$. \Cref{tab:cert-lp-r2-n2-5,tab:cert-r123-r3-n2-top} write this out for $(L - 2D)/3 \le a \le D/2$; there $2D - 4a \le a$, so row~(2), the merge $(3a, 2D - 4a)$, reads $G_3 - A \le P_1 - P_2$.

\certtables{lp-r2-n2-5}
\certtables{r123-r3-n2-top}

\emph{The upper range for $N = 3$.} By \eqref{eq:Z2} with $p = 3$, $u = a$, reflection, and $G_3 \ge P - D + 3a$ (Lipschitz), $8P \le 4D - L/2 - 3a + F(L - 3D)$. In Row~2 with $a \ge 285$: $L - 3D = 317 < 2a$ and $10 \cdot 317 \le L + a$, so \eqref{eq:Z1} gives $F(317) = \widetilde W(317) \le a/10$, and \cref{tab:cert-r123-r2-n3-top} proves $8P \le 2144 - 29a/10$, which is $2635/2 < 8 \cdot 165$ at $a = 285$ and decreases. In Row~3 with $a \ge 62/3$, $F(19) = 0$, and \cref{tab:cert-r123-r3-n3-top} proves $8P \le 158 - 3a \le 96 = 8B$.

\certtables{r123-r2-n3-top}
\certtables{r123-r3-n3-top}

\emph{Row 2, $N = 3$, $275 \le a \le 285$.}
Let $b = F(307)$, $c = F(614)$. By \eqref{eq:win-scale} on $[a, 307]$, $c \ge A + 2b$. As $2159 - 7a \le a$, $H_7 = 7a - 619$ by reflection. As $921 - 3a \le a$, $z = F(921 - 2a)$, and $351 \le 921 - 2a \le 371$. By \eqref{eq:win-scale} with $n = 3$ on $[307, 921 - 2a]$, $3(z - b) \le F(2763 - 6a) - P$; as $2763 - 6a \le 3080 - 7a$ and $G_7 = 7a - 1540 + F(3080 - 7a)$,
\begin{equation}\label{eq:Z7}
  P + 3z - 3b \le G_7 + 1540 - 7a .
\end{equation}
If $F(510) > F(336)$, \eqref{eq:Z3} with $(u,v,\zeta) = (336, 510, 307)$, i.e.\ \eqref{eq:win-slice} for $[336, 510]$ and $[a, 307]$, gives $b \le F(817) - F(336 + a) \le G_3 - c + 3$, as $817 \le 3a$ and $336 + a \ge 611 = 614 - 3$; with $c \ge A + 2b$, $G_3 - A \ge 3b - 3$ (rows~(4)--(8) of \cref{tab:cert-r123-r2-n3-mid-a}, each with weight $3$). Columns $(0,1,2)$ of \eqref{eq:Z5} for $3E_j$ with weights $(0,2,1)$ for $j = 1$, $(1,2,0)$ for $j = 2$, $(3,0,0)$ for $3 \le j \le 7$ give $3(H_7 - P) \ge 16x + 4y + z + 3G_7 + 3(G_3 - A)$ (row~(1)). With $H_7 = 7a - 619$, three times \eqref{eq:Z7}, and three times $[042]$, $4y + 2z \le \max(a, 2446 - 8a) = a$, \cref{tab:cert-r123-r2-n3-mid-a} proves $22P \le 2772 + 3a \le 3627 < 3630 = 22B$.

\certtables{r123-r2-n3-mid-a}

Otherwise $F(336) = F(510)$. As $F$ is nondecreasing, $F$ is constant on $[336, 510]$, which contains $921 - 2a$, $340$ and $2159 - 6a$; so $F$ equals $z$ at these points, $F(614 - a) \le z$ as $614 - a \le 510$, and $z = F(336) \le 28$ by \cref{lem:win-low} ($336 = Lt_9$, $28 = LB_9$). In \cref{tab:cert-r123-r2-n3-mid-b} the case hypothesis enters as $F(510) \le F(336)$ in rows~(3), (5), (8), (10), each of which is this hypothesis added to monotonicity steps $F(t) \le F(510)$, $F(336) \le F(t')$ (and \cref{lem:win-low} in row~(10)). Then:
\begin{itemize}[leftmargin=1.5em]
\item \eqref{eq:Z1} gives $3x + \widetilde W(614) \le \max(a, 297) = 297$ (row~(1)), and $\widetilde W(614) = c - F(614 - a) \ge c - z \ge A + 2b - z$ (rows~(2), (3)); so $3x + A + 2b - z \le 297$.
\item Merging gives $\widetilde W(3684 - 4a) \ge 4y$ (the merges $(921 - a, 921 - a)$, $(1842 - 2a, 921 - a)$, $(2763 - 3a, 921 - a)$) and $\widetilde W(3684 - 5a) \ge 3y + z$ (the first two and $(2763 - 3a, 921 - 2a)$); reflection gives $F(3684 - 4a) - F(3684 - 6a) = 2a + F(4a - 604) - F(6a - 604)$ with $4a - 604 \le 2a$, $6a - 604 \ge 1020$. So $7y + z \le 2a + A - F(1020)$ (row~(4)), and by \eqref{eq:win-scale} with $n = 3$ on $[307, 340]$, $F(1020) \ge P + 3(F(340) - b) = P + 3(z - b)$ (row~(5)).
\item Column $2$ of \eqref{eq:Z5} on $E_1, \dots, E_6$ with weights $(2,2,1,0,0,0)$, resp.\ $(3,3,2,1,0,0)$, plus column $1$ with $(0,0,0,1,1,1)$, resp.\ $(0,0,0,1,2,2)$, give
\[
  \text{(C)}\ \ 2P + 3y + 5z - 2A \le H_2 - G_5 + H_6 - G_7, \qquad \text{(C$'$)}\ \ 3P + 5y + 9z - 3A \le H_2 - G_6 + 2(H_6 - G_7).
\]
By Lipschitz continuity $H_2 - G_5 \le 921 - 3a$ (row~(6)); by reflection $H_2 = 2a - 619 + F(2159 - 2a)$ with $2159 - 2a \le 6a$, so $H_2 - G_6 \le 2a - 619$ (row~(7)). By reflection $H_6 = 6a - 619 + F(2159 - 6a) \le 6a - 619 + z$ (row~(8)), and $G_7$ is bounded below by \eqref{eq:Z7} (row~(9)).
\end{itemize}
These are the inequalities $3x + A + 2b - z \le 297$, $7y + z \le 2a + A - P - 3(z - b)$, $2P + 3y + 5z - 2A \le (921 - 3a) + (921 - a - P - 2z + 3b)$ and $3P + 5y + 9z - 3A \le (2a - 619) + 2(921 - a - P - 2z + 3b)$, which \cref{tab:cert-r123-r2-n3-mid-b} adds with weights $57, 16, 8, 7$, together with $13(z - 28) \le 0$ and $4(z - A) \le 0$ ($921 - 2a \le 2a$; rows~(10), (11)); it proves $246P \le 40590 = 246B$.

\certtables{r123-r2-n3-mid-b}

\emph{Row 3, $N = 4$} ($67/5 < a \le 67/4$).
$[3000]$ and $[0400]$ give $3x \le a$ and $4y \le a$. With $w_3 = F(67 - 3a)$, the merge $(67 - 3a, a)$ gives $w_3 \le z$, so $2z \ge P - x - y$. By \eqref{eq:Z2} with $p = 3$, $u = a$, and reflection, $15P/2 \le 91 + F(19) - G_3 \le 91 - \widetilde W(3a) \le 91 - z$, as $19 \le 2a$ and the merge $(67 - 2a, 5a - 67)$ gives $z \le \widetilde W(3a)$ (here $\widetilde W(5a - 67) = 0$). \Cref{tab:cert-r123-r3-n4} combines these and proves $8P \le 91 + 7a/24 \le 9205/96 < 96 = 8B$.

\certtables{r123-r3-n4}

\emph{Row 3, $N = 3$, $20 \le a \le 62/3$.}
As $P > F(66)$, \eqref{eq:win-slice} on $[66, 67]$ and $[3a, 66]$ gives $P - G_3 \le F(133) - F(66 + 3a)$, where by reflection $F(133) = 23 + F(87)$ and $F(66 + 3a) = 3a - 44 + F(154 - 3a)$ (row~(1) of \cref{tab:cert-r123-r3-n3-mid}). Here $F(87) \le H_1$ (as $87 \le 67 + a$) and $F(154 - 3a) \ge P_2 + 20 - a$ (Lipschitz; rows~(2), (3)). Column $1$ of \eqref{eq:Z5} for $E_2$ and column $0$ for $E_3, \dots, E_7$ give $H_7 - H_1 \ge y + 5x + G_3 + G_7 - 2A$, and reflection gives $H_7 - G_7 = 67 - F(220 - 7a)$, as $153 - 7a \le a$ (row~(4)); and $F(220 - 7a) \ge P_3$, as $220 - 7a \ge 134 - 3a$ (row~(5)). By \eqref{eq:win-scale} on $[a, 67 - 2a]$ and merging, $P_4 \ge 2z + A$, $P_3 - P_4 = \widetilde W(134 - 3a) \ge y + z$, $P_2 - P_3 = \widetilde W(134 - 2a) \ge 2y$ (rows~(6)--(8)). Finally $[220]$ gives $x + y \le a/2$ (row~(9)). \Cref{tab:cert-r123-r3-n3-mid} proves $7P \le 114 - 3a/2 \le 84 = 7B$.

\certtables{r123-r3-n3-mid}

\emph{Two windows.} Let $N = 2$, $Y = D - a$, so $y = F(Y)$, $P = x + y$. If $5a \le L - D \le 6a$, column $1$ of \eqref{eq:Z5} for $E_1, \dots, E_5$ gives $H_5 - P \ge 5y + G_6$, and reflection gives $H_5 - G_6 = D - a + F(L - D - 5a) - F(L - 6a) = D - a - F(L - 6a)$ with $L - 6a \ge Y$. Hence
\begin{equation}\label{eq:win-five}
  P + 5y \le H_5 - G_6 \le D - a - y .
\end{equation}
In the tables, a row \eqref{eq:win-five} is the sum of these five merges, the two reflections and the monotonicity $F(Y) \le F(L - 6a)$.

\emph{Row 1.} Here $Y = 79 - a$, $y = F(Y)$, $P = x + y$, and the initial ranges cover $a \le 154/5$; on $[154/5, 98/3]$, $4[23] + [40]$, where $[40]$ reads $4x \le \max(a, 36) = 36$, gives $12P \le 36 + 4a \le 500/3 < 168 = 12B$ (second line of \cref{tab:cert-pw-r1-n2}). On $[98/3, 79/2]$ we combine five inequalities:
\begin{itemize}[leftmargin=1.5em]
\item $[40]$: $4x \le \max(a, 36)$, with the kink at $a = 36$;
\item $[15]$: $x + 5y \le \max(a, 194 - 5a) = a$ (as $a \ge 97/3$);
\item $[07]$: $7y \le \max(a, 273 - 7a)$, with the kink at $a = 273/8$;
\item \eqref{eq:win-five}: $P + 6y \le 79 - a$, valid for $a \ge 67/2$, as then $5a \le 201 \le 6a$;
\item Lipschitz continuity: $y \le 79 - 2a$.
\end{itemize}
On $[98/3, 273/8]$, $35[40] + 28[15] + 4[07]$ with $7y \le 273 - 7a$ gives $168P \le 2352 = 168B$ (\cref{tab:cert-lp-r1-n2-3}); the bound does not depend on $a$. On $[273/8, 36]$, $13[40] + 4[07]$ with $4x \le 36$ and $7y \le a$, plus four times \eqref{eq:win-five}, gives $56P \le 784 = 56B$ (\cref{tab:cert-lp-r1-n2-4}). On $[36, 79/2]$, $8[40]$ with $4x \le a$, five times \eqref{eq:win-five} and twice the Lipschitz bound give $37P \le 553 - a$ (\cref{tab:cert-lp-r1-n2-5}), which is $517$ and $1027/2$ at $a = 36$ and $79/2$, below $37B = 518$.

\certtables{lp-r1-n2-3}
\certtables{lp-r1-n2-4}
\certtables{lp-r1-n2-5}

\emph{Rows 2 and 3.} By the initial ranges and \eqref{eq:Z6}, $9B/4 \le a \le (L - 2D)/3$, i.e.\ $1485/4 \le a \le 1238/3$ in Row~2 and $27 \le a \le 86/3$ in Row~3. Put $s = L - 2D - 2a$, $b = F(s)$, $C = 2D - L/2$; thus $(s, C) = (1238 - 2a, 302)$, resp.\ $(86 - 2a, 24)$, and $a \le s \le Y$. \Cref{lem:win-center} with $(0,0)$ and centre $L/7$, and in Row~2 the low corner $F(495) \le 55$ ($495 = Lt_6$, $55 = LB_6$), give $b \le \min\{55 + (s - 495)_+, 440 - a, s - a\}$ in Row~2 and $b \le 220/7 - a$ in Row~3, using $s - 440 \le 440 - a$ and $s - 220/7 \le 220/7 - a$. So $2b \le 3B - a$: in Row~2, $2b \le 1596 - 4a$ for $a \le 743/2$, $2b \le 110$ for $743/2 \le a \le 385$ and $2b \le 880 - 2a$ for $a \ge 385$; in Row~3, $2b \le 440/7 - 2a \le 36 - a$ as $a \ge 27$. $[31]$ gives $3x + y \le a$ (as $4D - L \le 2a$), so $3B < 3P \le a + 2y$. So $b < y$, and $[s, Y]$ contains a time of $X$; \eqref{eq:win-slice} for $[s, Y]$, $[2a, D]$ gives $y - b + P - A \le P_1 - \Lambda$, and with $P_0 - P_1 \ge 2x$, $P_0 = C + \Lambda$,
\begin{equation}\label{eq:win-star}
  3P - y - A - b \le P_1 - \Lambda + 2x \le C .
\end{equation}
In the tables, a row \eqref{eq:win-star} is the sum of this slice inequality (whose hypothesis $F(Y) > F(s)$ was just shown), the merge $(D, D)$ and the reflection at $2D$.

\emph{Row 2.} Let $t = 3a - 604$, so $Y + t = 317 + 2a$; as $a \ge 1485/4$, $s \le t$, and $t \le Y$ exactly when $a \le 1525/4$. Merging gives $\widetilde W(2763) \ge 3x$, $\widetilde W(2763 - a) \ge 2x + y$ (the merge $(921, 921)$ twice, and $(1842, 921)$, $(1842, 921 - a)$; rows~(1)--(3)); reflection gives $F(2763) - F(2763 - 2a) = 2a - F(317 + 2a)$ (as $F(317) = 0$; rows~(4), (5)); and \eqref{eq:win-slice} on $[a, Y]$, $[a, t]$ gives $F(317 + 2a) \ge y + A + F(t)$ (row~(6)). Thus $5P - 4y \le 2a - y - A - F(t)$, and adding \eqref{eq:win-star} (row~(7)), $8P - 4y \le 302 + 2a + b - F(t)$. As $5a \le 2159 \le 6a$, \eqref{eq:win-five} gives $P + 6y \le 921 - a$.
\begin{itemize}[leftmargin=1.5em]
\item If $a \le 1525/4$, then $F(t) \ge F(s) = b$ (row~(8)), and three times $8P - 4y \le 302 + 2a$ plus twice $P + 6y \le 921 - a$ give $26P \le 2748 + 4a$: \cref{tab:cert-lp-r2-n2-3} proves this on $[1485/4, 1525/4]$, and $2748 + 4a \le 4273 < 4290 = 26B$.
\item If $a \ge 1525/4$, then $t \ge Y$, so $F(t) \ge y$ (row~(11)) and $8P - 3y \le 302 + 2a + b$; four times this plus twice $P + 6y \le 921 - a$ give $34P \le 3050 + 6a + 4b$. Three times $b \le 440 - a$ (\cref{lem:win-center} with centre $440$ on $[a, s]$; row~(9)) and once $b \le s - a = 1238 - 3a$ (Lipschitz; row~(10)) give $4b \le 2558 - 6a$, and \cref{tab:cert-lp-r2-n2-4} proves $34P \le 5608 < 5610 = 34B$ on $[1525/4, 1238/3]$.
\end{itemize}

\certtables{lp-r2-n2-3}
\certtables{lp-r2-n2-4}

\emph{Row 3.} Let $u = F(33)$, $h = F(66)$, $R = P_2 - 2y$. By \eqref{eq:win-scale} on $[a, Y]$ and on $[33, Y]$, $R \ge \max(A, h - 2u)$ (rows~(4), (5) of \cref{tab:cert-r123-r3-n2}). Merging bounds $\widetilde W(201 - ja)$, $j = 0, 1, 2, 3$, below by $3x$, $2x + y$, $x + 2y$, $3y$ (the merges $(67, 67)$, $(134, 67)$; $(67, 67)$, $(134, 67 - a)$; $(67, 67 - a)$, $(134 - a, 67 - a)$; $(67 - a, 67 - a)$, $(134 - 2a, 67 - a)$). Reflection gives $F(201) = 91$ (as $19 < a$) and $F(201 - 3a) = 91 - 3a + F(19 + 3a)$. As $19 + 3a \ge 100$ and $201 - 4a \ge 2s + a$, and \eqref{eq:win-scale} on $[a, s]$ with $m = 1$ gives $F(2s + a) \ge G_3 + 2b$, we get
\begin{align*}
  6P - 3y + F(100) &\le 3a, \tag{a}\\
  6P + G_3 + 2b \le 6P + F(2s + a) &\le 91. \tag{b}
\end{align*}
These are rows~(1), (2), and \eqref{eq:win-star} is row~(3). Further, $G_3 \ge P_2$ (as $3a \ge 134 - 2a$; row~(13)). \eqref{eq:win-slice} on $[a, 33]$ with $[2a, 67]$, and with $[66, 67]$ (which contains a time as $P > h$), and $F(66 + a) \ge H_1 - 1$ give $F(100) \ge P + u + \max(G_3 - A,\ H_1 - 1 - h)$ (rows~(6), (7)); column $1$ of \eqref{eq:Z5} for $E_1$, $E_2$ gives $H_1 \ge P + y + A$ and $H_2 - H_1 \ge y + G_3 - A$ (rows~(8), (9)). Adding $[a, s]$ and $[2a, 67]$ gives $b + P - A \le F(153 - 2a) - G_3 = 43 - 2a + H_2 - G_3$ (row~(10)). Columns $1, 0, 0$ of \eqref{eq:Z5} for $E_3, E_4, E_5$ give $H_5 - H_2 \ge 2x + y + G_4 + G_5 - 2G_3$, where $H_5 = 5a - 43$ (as $153 - 5a \le a$), and reflection gives $G_4 \ge 4a - 110 + P_1$, $G_5 \ge 5a - 110 + P_2$ (as $220 - 4a \ge 134 - a$); together this is row~(11). Finally $P_1 \ge P + P_2$ (row~(12)). \Cref{tab:cert-r123-r3-n2} adds these inequalities and proves $88P \le 1056 = 88B$.

\certtables{r123-r3-n2}

\subsection{Rows 4--6: two windows}\label{sec:app-corners-two}

Let $N = 2$; in Rows~4--6, $(L, D, B, e) = (60, 23, 5, 20)$, $(140, 59, 14, 56)$, $(84, 37, 9, 36)$, $Y = D - a$, $s = L - 2D$, $h = L - D$, $x = \widetilde W(D)$, $y = F(Y) = P - x$. In the tables, a row \eqref{eq:Z4} is the expansion of its proof (\cref{sec:app-corners-reduction}): the slices $[e, D]$ (as $P > B \ge F(e)$) and $[a, \zeta]$ with $\zeta = \max(a, h - 2a)$; if $3a \ge h$, Lipschitz continuity on $[L - 2a, D + a]$; if $a \le h - e$, Lipschitz continuity on $[e + a, h]$ and monotonicity on $[e, h - a]$, and otherwise the merge $(h, e + a - h)$; the merge $(h - a, D)$; and the reflections at $h$ and $L - a$.

\emph{Rows 5 and 6, upper range.} Let $a_0 = 24$ in Row~5 and $a_0 = 27/2$ in Row~6; here $h = 81$, $h - e = 25$ in Row~5 and $h = 47$, $h - e = 11$ in Row~6. For $a \ge a_0$, \eqref{eq:Z4} with $(k,j) = (2,0)$ (where $w_0 = x = P - y$) gives
\begin{equation*}
  3P - y \le D - a + (3a - h)_+ + (h - e - a)_+ .
\end{equation*}
If $a_0 \le a \le h/3$, the bracket $[04]$ gives $4y \le a$ (as $4Y \le L + a$), and $4$ times the display plus this gives $12P \le 4D - 3a + 4(h - e - a)_+$. In Row~5 we split at the kink $a = h - e = 25$: the second and third lines of \cref{tab:cert-pw-r5-n2} prove $12P \le 336 - 7a$ on $[24, 25]$ and $12P \le 236 - 3a$ on $[25, 27]$, with values $168$, $161$, $155$ at $a = 24, 25, 27$. In Row~6, where $h - e < a$, the first line of \cref{tab:cert-pw-r6-n2} proves $12P \le 148 - 3a$ on $[27/2, 47/3]$, with values $215/2$, $101$ at the ends. So $12P \le 12B$. If $3a \ge h$, then $(h - e - a)_+ = 0$ (as $h - e \le h/3 \le a$) and Lipschitz continuity on $[a, Y]$ gives $y \le D - 2a$, so $3P \le 3D - L$, which is $37 < 42 = 3B$ in Row~5 and $27 = 3B$ in Row~6 (the last lines of \cref{tab:cert-pw-r5-n2,tab:cert-pw-r6-n2}).

\certtables{pw-r5-n2}
\certtables{pw-r6-n2}

\emph{Rows 5 and 6, $a < a_0$.} As $D - 2a \le a$, $\widetilde W(Y) = y$. Let $p = F(s + a)$ and $q = F(s + 2a)$, where $s = 22$ in Row~5 and $s = 10$ in Row~6. If $s \le a$, then $\widetilde W(s + a) = p$ and $\widetilde W(s + 2a) = q - p$, and as $2D + (s + a) = D + Y + (s + 2a) = L + a$, \eqref{eq:Z1} for $(D, D, s + a)$ and $(D, Y, s + 2a)$ gives
\begin{equation*}
  2P - 2y + p \le a, \qquad P - p + q \le a .
\end{equation*}
In Row~6 ($37/3 < a < 27/2$) we have $s < a$; with the bracket $[03]$, $3y \le a$ (as $3Y \le L + a$), and Lipschitz continuity on $[s + 2a, D]$, $P - q \le 27 - 2a$, \cref{tab:cert-lp-r6-n2-1} adds $3$, $3$, $2$, $3$ times these four inequalities and proves $12P \le 81 + 2a$, which is $317/3$, $108$ at $a = 37/3, 27/2$; so $12P \le 108 = 12B$.

\certtables{lp-r6-n2-1}

In Row~5 ($59/3 < a < 24$), if $a \le 22$, the brackets $[21]$ and $[04]$ give $2P - y \le a$ and $4y \le a$, and the first line of \cref{tab:cert-pw-r5-n2} adds $4$ and $1$ times these: $8P \le 5a \le 110 < 112 = 8B$.

It remains $22 \le a \le 24$ in Row~5, so $s \le a$ and the display above applies. Let $c = (h + a)/3 = 27 + a/3$, $g = F(c)$ and $g' = F(c + a)$. Here $c - a \le a$, $c \le Y$, $c + a \le D$ and $D + 3c = L + a$, so \eqref{eq:Z1} for $(D, c, c, c)$ gives $P - y + 3g \le a$. We split on the sign of $y - g$.

\emph{Case $y \le g$.} \Cref{tab:cert-two-r5-mid-eq} adds twice $P - y + 3g \le a$, six times the case inequality $y \le g$, twice the bracket $[21]$, $2P - y \le a$, and twice \eqref{eq:Z4} with $(k,j) = (2,0)$, which reads $3P - y \le 84 - 2a$ as $3a < h$ and $a \le h - e$; it proves $12P \le 168 = 12B$.

\certtables{two-r5-mid-eq}

\emph{Case $y > g$.} Then $F(Y) > F(c)$, and \eqref{eq:Z3} with $(u, v, \zeta) = (c, Y, Y)$ gives $2y - g + g' \le F(2Y)$, where $F(2Y) = 48 - 2a + q$ by reflection ($L - 2Y = s + 2a$). \Cref{tab:cert-lp-r5-n2-2} adds these two relations, the display above, $P - y + 3g \le a$, and the Lipschitz bounds $P - g' \le D - c - a$ and $y - g \le Y - c$ (both $32 - 4a/3$), and proves $9P \le 192 - 3a$, which is $126$, $120$ at $a = 22, 24$; so $9P \le 126 = 9B$.

\certtables{lp-r5-n2-2}

\emph{Row 4} ($23/3 < a < 23/2$). On $[23/3, 8]$ and $[8, 25/3]$, $4[21] + [04]$ and $2[21] + [13]$ give $8P \le 5a$ and $5P \le 3a$, so $P \le 5$ (the first two lines of \cref{tab:cert-pw-r4-n2}). On $[25/3, 75/8]$, \eqref{eq:Z4} with $(k,j) = (3,1)$ gives $3P \le 23 - a + (4a - 37)_+ + (17 - 2a)_+ \le 15$ (convex in $a$, checked at $a = 25/3, 17/2, 37/4, 75/8$). So $a \ge 75/8$, and $[30]$ gives $3x \le a$; with $y \le 23 - 2a$, $3P \le 69 - 5a \le 15$ for $a \ge 54/5$ (the last line of \cref{tab:cert-pw-r4-n2}). So $a < 54/5$, and $y = P - x > 5 - a/3$.

\certtables{pw-r4-n2}

Suppose $X$ has a clock $t \in [12, 15]$. As $3 \cdot 23 < 60 + t$, \eqref{eq:Z1} for this clock gives $3\widetilde W_t(23) \le t$, so $F(23 - t) = P - \widetilde W_t(23) > 5 - t/3 \ge 0$. Lipschitz continuity gives $F(23 - t) \le 23 - t - a$, and \cref{lem:win-center} with $(0,0)$ and centre $10$ gives $F(23 - t) \le \max(10 - a, 13 - t)$. As $5 - t/3 \ge 13 - t$ for $t \ge 12$, $5 - t/3 < 10 - a$ and $5 - t/3 < 23 - t - a$, i.e.\ $3a - 15 < t < 27 - 3a/2$, forcing $a < 28/3$, contrary to $a \ge 75/8$. So no point of $X$ has time in $[12, 15]$, and $y \le F(15) = F(12) \le \max(10 - a, 2) = 2$ (centre $10$ on $[a, 12]$). If $X$ had a point $(t, g)$ with $15 \le t \le 17$, \cref{lem:win-center} with this point and centre $(60 - t)/4 \in [43/4, 45/4]$ would give $y \le F(12) \le \max(45/4 - a, 5/4) \le 5 - a/3 < y$, since $75/8 \le a < 54/5$. Hence $F(17) = F(12) \le 2$, and \cref{lem:win-center} with $(0,0)$ and centre $20$ on $[17, 23]$ gives $P \le F(17) + 3 \le 5$ (\cref{tab:cert-two-r4-d}, whose row~(2) is $F(17) \le F(12)$).

\certtables{two-r4-d}

\subsection{Rows 4--6: three windows}\label{sec:app-corners-three}

Let $N = 3$, $Y = D - a$, $Z = D - 2a$, $p = \widetilde W(D)$, $q = \widetilde W(Y)$, $r = F(Z) = P - p - q$. \emph{Row 4: $(L, D, B, e) = (60, 23, 5, 20)$, $23/4 < a \le 23/3$.}
On $[23/4, 19/3]$, \eqref{eq:Z4} with $(k,j) = (5,2)$ gives $4P \le 23 - a + (6a - 37)_+ + 2r$ (here $(17 - 3a)_+ = 0$), and \eqref{eq:Z1} gives $5r \le a$ on $[23/4, 37/6]$ and $6r \le a$ on $[37/6, 19/3]$. Splitting at $a = 37/6$, the first two lines of the piecewise \cref{tab:cert-pw-r4-n3} prove $4P \le 23 - \frac35 a$ for $23/4 \le a \le 37/6$ and $4P \le \frac{16}{3}a - 14$ for $37/6 \le a \le 19/3$. The right sides are $391/20$, $193/10$ at $a = 23/4, 37/6$, resp.\ $170/9$, $178/9$ at $a = 37/6, 19/3$, so $4P \le 20 = 4B$.

On $[19/3, 20/3]$, $[202]$ and $[040]$ bound $2p + 2r$ and $4q$ by $\max(a, 32 - 4a)$, so $4P \le 3\max(a, 32 - 4a)$. Splitting at $a = 32/5$, the last two lines of \cref{tab:cert-pw-r4-n3} prove $4P \le 96 - 12a$ for $19/3 \le a \le 32/5$ and $4P \le 3a$ for $32/5 \le a \le 20/3$; the values at $a = 19/3, 32/5, 20/3$ are $20, 96/5, 20$, so $P \le 5$.

\certtables{pw-r4-n3}

On $[20/3, 23/3]$, \cref{tab:cert-r4-n3-c-lo} of \cref{rem:certificate-example} proves $4P \le 16 + (14 - 2a)_+ + \frac12 a \le 20$.

In Rows~5, 6 let $s = L - 2D$, $T = F(s)$. Adding $\widetilde W(s + a) + 2p \le a$ and $\widetilde W(s + 2a) + p + q \le a$ (by \eqref{eq:Z1}) gives $F(s + 2a) \le 2a + T - P - 2p + r$; reflecting $F(2Y) = 2D - L/2 - 2a + F(s + 2a)$ gives
\begin{equation}\label{eq:Z8}
  F(2Y) \le 2D - \tfrac L2 - P - 2p + r + T .
\end{equation}
In the tables, a row citing \eqref{eq:Z4} or one of \eqref{eq:Z8}--\eqref{eq:Z10} is stored in the ancillary file as the sum of the inequalities of its derivation (for \eqref{eq:Z4} this uses $P > B \ge F(e)$), and is expanded and checked like the other rows.

\emph{Row 5, outer ranges: $(L, D, B) = (420, 177, 42)$, $177/4 < a \le 59$.}
Here $s = 66$, and $7 \cdot 66 \le 420 + a$ gives $T \le a/7$. Put $H_i = F(243 - ia)$, $J = F(420 - 5a)$. Merging $(Z, 3a)$ and $(2a, D)$, or $(Y, 3a)$ and $(2a, Y)$, gives $F(D + 2a) - P \ge \max(p + r, 2q) + F(3a)$. Reflecting $F(D + 2a) = 2a - 33 + H_2$ and adding $q + H_2 - H_3 + \widetilde W(4a) \le a$ (from \eqref{eq:Z1}) yields
\begin{equation}\label{eq:Z9}
  H_3 \ge P + \max(P, 3q) + F(4a) - 3a + 33 .
\end{equation}
In the tables, ``\eqref{eq:Z9} with $P$'' (resp.\ ``with $3q$'') is \eqref{eq:Z9} with $\max(P, 3q)$ replaced by $P$ (resp.\ $3q$), obtained from the first (resp.\ second) pair of merges; $T_i$ has the same meaning in all tables of the outer ranges, and the letters of the text are noted in the terms tables.
If $a \le 49$, then $2Y - 3a = 354 - 5a \ge 243 - 3a$. In \cref{tab:cert-r5-out-1}, rows~(1)--(4) are the merges $(Z,Z)$, $(Z,Y)$ and the $1:2$ average of $(D,Z)$ and $(Y,Y)$, which give $F(2Y) - F(354 - 5a) \ge 2r + (q + r) + (p + r + 4q)/3$, row~(5) is $F(354 - 5a) \ge H_3$, and rows~(6)--(9) are \eqref{eq:Z8}, \eqref{eq:Z9} with $P$, $F(4a) \ge P$ ($4a \ge 177$) and $7T \le a$. It proves $19P \le 333 + \frac{66}{7}a$, i.e.\ $19P/3 \le 111 + 3a + a/7$; the right side is $10503/14$, $795$ at $a = 177/4, 49$, so $19P \le 795 < 798 = 19B$.

\certtables{r5-out-1}

If $49 \le a \le 51$, then $243 - 4a \le a$ gives $H_3 = \widetilde W(243 - 3a)$, so merging $(Y, 243 - 3a)$ gives $q + H_3 \le \widetilde W(420 - 4a) = 210 - 4a + F(4a) - J$. Lipschitz continuity gives $J \ge P + 243 - 5a$, and with \eqref{eq:Z9}, $3P + q \le 4a - 66$. As $2Y \ge 243$, $F(2Y) \ge F(243) = P + 33$, and \eqref{eq:Z8} gives $2P + 2p - r \le 111 + T$. These, $7T \le a$ and $5r \le a$ on $[49, 50]$, resp.\ $6r \le a$ on $[50, 51]$ (by \eqref{eq:Z1}), are the rows of \cref{tab:cert-r5-out-2-lo} (with row~(7), resp.\ (7$'$)), which proves $10P \le \frac{306}{35}a - 21$ for $49 \le a \le 50$ and $10P \le \frac{121}{14}a - 21$ for $50 \le a \le 51$ (from $10P \le 8a - 21 + T + 3r$). The right sides are $2037/5$, $2913/7$ at $a = 49, 50$, resp.\ $2878/7$, $5877/14$ at $a = 50, 51$, so $10P \le 420 = 10B$.

\certtables{r5-out-2-lo}

If $a \ge 107/2$, the anchors $(1,1)$ on $(Z, 243 - 3a)$ and $(1,4)$ on $(Z, 243)$ with reflection give $r + H_3 + F(2a) \le J \le 387 - 7a + F(2a) + F(4a) - r - P$. With \eqref{eq:Z9} this gives the first two lines below, and as $F(2Y) \ge P + 33 - (2a - 111)_+$, \eqref{eq:Z8} gives the third:
\begin{align*}
  3P + 2r &\le 354 - 4a,\\
  5P - 3p - r &\le 354 - 4a,\\
  2P + 2p - r &\le \max(111, 2a) + T.
\end{align*}
Weights $5, 4, 6$ and $T \le a/7$ give $47P \le 9(354 - 4a) + 6\max(111, 2a) + 6a/7$. Splitting at the kink $a = 111/2$, \cref{tab:cert-r5-out-3-lo} proves $47P \le 3852 - \frac{246}{7}a$ for $107/2 \le a \le 111/2$ (with row~(5), $F(2Y) \ge F(243)$) and $47P \le 3186 - \frac{162}{7}a$ for $111/2 \le a \le 59$ (with row~(5$'$), $F(243) - F(2Y) \le 2a - 111$). The right sides at $a = 107/2, 111/2, 59$ are $13803/7, 13311/7, 12744/7$, so $47P < 1974 = 47B$.

\certtables{r5-out-3-lo}

\emph{Row 5, middle range: $(L, D, B, e) = (280, 118, 28, 112)$, $34 \le a \le 107/3$}, i.e.\ $51 \le a \le 107/2$ in the units of $L = 420$. Put $H_i = F(162 - ia)$, $b_i = \widetilde W(162 - ia)$, $T = F(44)$, $t = F(40)$, $u = F(2a)$, $v = F(3a)$, $V = F(324 - 6a)$, $J = F(280 - 5a)$, $M = F(44 + 2a)$, $R = F(122)$, $K = F(280 - 4a)$, $X_1 = F(4a - 44)$. From $2p + \widetilde W(44 + a) \le a$, \eqref{eq:win-scale} on $[44 + a, Y]$ and reflection,
\begin{equation}\label{eq:Z10}
  4P - 2(q + r) \le 148 - 2a + 2T + M - F(192 - 2a).
\end{equation}
We bound $\widetilde W(324 - ja)$, $2 \le j \le 5$, below by $b_i + b_{j-i}$, writing $(i, j-i)^k$ for $k$ copies of this bound. Here $H_4 = 0$ and $\sum_{j=2}^5 \widetilde W(324 - ja) = F(324 - 2a) - V = 184 - 2a - V$.

If $a \le 35$, return to the units $L = 420$ ($P = F(177)$, $B = 42$), where $51 \le a \le 105/2$ and $F(243 - 4a) = F(2a - 66) = 0$. Here \cref{tab:cert-r5-mid-lo} proves $7P \le 387 - 2a$ for $51 \le a \le 103/2$ and $7P \le 10a - 231$ for $103/2 \le a \le 105/2$, with the terms of \cref{tab:cert-r5-mid-lo-terms}. Rows~(1)--(5) are the five merged inequalities: the merges $(243 - 3a, 243 - 2a)$, $(243 - 3a, 4a - 66)$, $(243 - 3a, 243 - a)$, $(3a - 66, 243 - 2a)$, $(243 - 2a, 4a - 66)$, with the window of the sum reflected; with weights $2, 1, 2, 2, 1$ they cancel $F(ia - 66)$ ($i = 3, 4, 5$), $F(243 - a)$ and $F(243 - 3a)$. Row~(6) is the superadditivity of $\widetilde W_{2a}$ for $(2a - 66, 243)$, where $\widetilde W_{2a}(2a - 66) = 0$, with $F(243) = 33 + P$ and $F(177 + 2a) = 2a - 33 + F(243 - 2a)$ by reflection; it reads $2P \le 2F(243 - 2a) + 2a - 66$. Row~(7) is twice $P \le F(486 - 6a)$ (monotonicity, as $486 - 6a \ge 177$ for $a \le 103/2$), and row~(7$'$) twice $P - F(486 - 6a) \le 6a - 309$ (Lipschitz continuity, for $a \ge 103/2$). So the two sum rows give $7P \le 387 - 2a + 2(6a - 309)_+$, with the kink at $a = 103/2$, and the values of the right side at $a = 51, 103/2, 105/2$ are $285, 284, 294$; so $7P \le 294 = 7B$.

\certtables{r5-mid-lo}

If $35 \le a \le 107/3$ (units $L = 280$), we prove the six inequalities
\begin{align*}
  14P + 10q + 8r + 8v + 2u + 2X_1 + 5M - 4K - 3J &\le 41a - 788, \tag{a}\\
  4P - 2(q + r) + R &\le 78 + 2T + M, \tag{b}\\
  2P + 2r + v - u + F(120) - 2t &\le 112 - 2a + M + K, \tag{c}\\
  9T - 7t + 4R - F(120) + 2J - 3K &\le 80 - 2a + 2X_1, \tag{d}\\
  P + t + K - v - R &\le 158 - 4a, \tag{e}\\
  T + J + M - K - u &\le 44 - a. \tag{f}
\end{align*}
Weights $(1, 5, 1, 1, 9, 1)$ give $45P \le 1260 = 45B$: this is \cref{tab:cert-r5-mid-up}, whose rows~(5), (6) are (e), (f), the anchors $(1,3)$ on $(40, D)$ and $(1,4)$ on $(44, 2Y)$ with reflection. Inequalities (a)--(d) are proved by \cref{tab:cert-r5-mid-up-a,tab:cert-r5-mid-up-b,tab:cert-r5-mid-up-c,tab:cert-r5-mid-up-d}; there the terms do not cancel, and the last row, the sum, is the inequality written with values of $F$ ($q = T_1 - T_2$, $r = T_2$). The index of $T_i$ is the same in all six tables, and the letters above are noted in the terms tables. In \cref{tab:cert-r5-mid-up-a}, rows~(1)--(5) are the bounds $(1,1)^5$, $(0,3)^4$, $(1,2)$, $(2,2)^3$, $(2,3)^5$ (five for $j = 2, 3, 5$, three for $j = 4$), reflected at $162$ and at $324 - ja$, $2 \le j \le 5$ (so $F(324 - 2a) = 184 - 2a$ and $\widetilde W(324 - 4a) = a + X_1 - F(5a - 44)$); rows~(6), (7) are $M - V \le 8a - 280$ and $F(5a - 44) \le K$ (as $5a - 44 \le 280 - 4a$); rows~(8)--(10) are the $7:3$ average of $q + u$ and $r + v - u$ for $\widetilde W(D + a)$ and $\widetilde W(D + 2a) \ge q + v - u$ (merging $(Y, 3a)$), reflected at $D + a$, $D + 2a$; rows~(11), (12) are the anchors $(1, 4 - i)$ on $(Z, 162 - ia)$ for $i = 2, 3$, i.e.\ $H_2 \le K - r - v + u$ and $H_3 \le J - r - u$. Next, (b) is \eqref{eq:Z10} with $R - F(192 - 2a) \le 2a - 70$; (c) adds $2p + \widetilde W(44 + a) \le a$, $F(80) - F(44 + a) \le 36 - a$, \eqref{eq:win-scale} with $n = 2$ on $[80, Y]$ and on $[40, Z]$, and the anchor $(1,2)$ on $(44, 2Z)$; (d) combines three times $3(T - t) \le F(132) - F(120)$, twice $2(R - F(120)) \le 4 + F(36) - t$, and twice the anchor $(1,4)$ on $(36, 148)$, using $F(96) \le X_1$ and $F(132) \le K$.

\certtables{r5-mid-up-a}
\certtables{r5-mid-up-b}
\certtables{r5-mid-up-c}
\certtables{r5-mid-up-d}
\certtables{r5-mid-up}

\emph{Row 6: $(L, D, B, e) = (84, 37, 9, 36)$, $37/4 < a \le 37/3$.}
For $J = F(2Z)$, $K = F(2Y)$, superadditivity of $\widetilde W_{2a}$ on $(Y, Y)$ gives $K - J \ge 2(q + r)$ as $Y - 2a \le a$; with \eqref{eq:Z8},
\begin{equation}\label{eq:Z11}
  2(q + r) + J \le K \le 32 - 3p - q + T, \qquad 3P + J \le 32 + r + T .
\end{equation}
Here $T = F(10)$. In the tables below, a row whose natural form is a displayed inequality (such as \eqref{eq:Z8}) or a bound stated in the text is the sum of the inequalities of its derivation in the text, and it is expanded as such by the ancillary script.

If $a \le 10$, let $U = 74 - 5a$; \cref{tab:cert-lp-r6-n3-1} proves $14P \le 126 = 14B$, with the terms of \cref{tab:cert-lp-r6-n3-1-terms}. Row~(1) and three of the four copies of \eqref{eq:Z8} in row~(2) give three times the second inequality of \eqref{eq:Z11}; row~(3) is $J - F(U) = \widetilde W(2Z) \ge 2r$; row~(4) is \eqref{eq:win-scale} on $[U, Y]$ ($U \le Y$), and row~(5) is $F(2U) \ge F(47) = P + 5$ ($2U \ge 47$); rows~(6), (7) are $T \le 10 - a$ and $J \ge P + 37 - 4a$.

\certtables{lp-r6-n3-1}

If $a \ge 10$, then $T = 0$. Write $(u, C, T', A, M) = F(12, 24, 36, 2a, 74 - 3a)$; as $Z - a \le a$, $r = \widetilde W(Z)$. The two certificates below share the following inequalities: \eqref{eq:Z8}; the merges $(Z, Y)$, $(Y, Y)$, $(D, Y)$ and $(D, Z)$, which read
\[
  q + r \le M - J, \qquad 2q \le K - M, \qquad p + q \le F(74 - a) - K, \qquad p + r \le K - M;
\]
\eqref{eq:win-scale} with $n = 2$ on $[a, Z]$, $[12, Z]$, $[24, Y]$ and $[36, 37]$, which read (with the reflections $F(48) = 6 + T'$, $F(74) = 32$ and $F(72) = 30 + u$)
\[
  2r \le J - A, \qquad 2(r - u) \le J - C, \qquad 2(q + r - C) \le K - 6 - T', \qquad 2(P - T') \le 2 - u;
\]
and $F(74 - a) = 32 - a + F(10 + a) \le 32 - a + A$ (reflection, and $10 + a \le 2a$).

If $a \ge 11$, let $\Upsilon = F(11 + a)$; as $11 + a \le 2a$ and $11 + a \le 24$, monotonicity and Lipschitz continuity give $C \le \Upsilon + 13 - a \le A + 13 - a$. \Cref{tab:cert-lp-r6-n3-3} proves $140P \le 1557 - 27a$ for $11 \le a \le 37/3$, with the terms of \cref{tab:cert-lp-r6-n3-3-terms}. Row~(1) is \eqref{eq:Z8}, rows~(2), (3), (8), (9) are the merges $(Z, Y)$, $(Y, Y)$, $(D, Y)$, $(D, Z)$, rows~(4)--(7) are \eqref{eq:win-scale} on $[a, Z]$, $[12, Z]$, $[24, Y]$, $[36, 37]$, row~(10) is $F(74 - a) \le 32 - a + A$, and rows~(11), (12) give $C \le A + 13 - a$. The right side is $1260 = 140B$ at $a = 11$ and $1224$ at $a = 37/3$; so $140P \le 140B$.

\certtables{lp-r6-n3-3}

\emph{Case $10 \le a \le 11$ and $F(14) < F(16)$.} Let $v = F(14)$. By \eqref{eq:Z3} on $[14, 16]$ with $\zeta = 12, 14$ (and $14 + a \ge 24$), $F(28) \ge C + u$ and $F(30) \ge C + v$. \Cref{tab:cert-lp-r6-n3-2} proves $82P \le 738 = 82B$, with the terms of \cref{tab:cert-lp-r6-n3-2-terms}. Rows~(1)--(5), (7), (9)--(12) are the shared inequalities above: \eqref{eq:Z8}, the merges $(Z, Y)$, $(Y, Y)$, \eqref{eq:win-scale} on $[a, Z]$, $[12, Z]$, $[24, Y]$, $[36, 37]$, the merges $(D, Y)$, $(D, Z)$ and $F(74 - a) \le 32 - a + A$. Row~(6) is \eqref{eq:win-scale} on $[14, Z]$, $2(r - v) \le J - F(28)$, with $F(28) \ge C + u$, and row~(8) is the reflection $K = 32 - 2a + F(10 + 2a)$ with $F(10 + 2a) \ge F(30) \ge C + v$.

\certtables{lp-r6-n3-2}

\emph{Case $10 \le a \le 11$ and $F(14) = F(16) =: C$.} Here $C$ stands for $F(14) = F(16)$ (not $F(24)$); with $T' = F(36)$ as above, write $(U, S, E, \Upsilon) = F(74 - 5a, 36 - a, 36 - 2a, 11 + a)$. Merging gives $J \ge U + 2r$ and $K \ge J + q + r + \max(2q, p + r)$. By \eqref{eq:Z3} on $[36, 37]$ with $\zeta = 36 - 2a$, reflection (with $48 - a \ge 37$), and $q + T' - S + \widetilde W(11 + 2a) \le a$,
\begin{equation}\label{eq:Z12}
  2P - S + E + q \le 37 - 2a + \Upsilon .
\end{equation}
If $a \ge 21/2$, \cref{tab:cert-r6-three-d1} proves $16P \le 144$, i.e.\ $16P/3 \le 48 = 16B/3$. Row~(2) is the sum of the merges $(36 - a, 74 - ja)$, $j = 2, 3, 4$, the reflections $F(110 - 3a) = 68 - 3a$, $F(110 - 6a) = 68 - 6a + F(6a - 26)$, and $F(6a - 26) \ge P$ (as $6a - 26 \ge 37$), and rows~(3)--(5) are the merges giving $K - U \ge 3(q + r)$. Row~(8) is $K = 32 - 2a + F(10 + 2a)$ with $F(10 + 2a) \ge F(31) \ge 2C + F(2a)$ (by \eqref{eq:win-scale} on $[a, 31/2]$, as $F(31/2) = C$); row~(6) is $\Upsilon \le F(2a) + 11 - a$, and row~(9) is $r \le F(16) = C$ (as $Z \le 16$).

\certtables{r6-three-d1}

If $a \le 21/2$, then $E = C$ and $\Upsilon \le U$ (as $74 - 5a \ge 11 + a$). Also
\begin{align*}
  2P + r - T' &\le 16 - a + J, \tag{a}\\
  P + 2T' - S - C + 2J + q + r &\le 63 - 3a + 2U, \tag{b}\\
  2S + T' - C + P &\le 7a - 54 + 3U. \tag{c}
\end{align*}
For (a), use \eqref{eq:Z3} on $[36, 37]$ with $\zeta = 15$ ($F(15) = C$) and average $2(r - C) \le J - F(32)$ (from $[16, Z]$) and $F(32) \le J$. For (b), merge $(36 - a, 74 - 4a)$, $(36, 74 - 4a)$, $(36, 74 - 3a)$ and use $3a - F(6a - 26) \le 63 - 3a - P$. For (c), \eqref{eq:win-scale} with $n = 2$ on $[74 - 5a, 36 - a]$ gives $2(S - U) \le 6a - 55 + F(12 + 2a) - P$ (as $10a - 64 \ge 16 + 2a$ and $16 + 2a \le 37$ give $F(10a - 64) \ge P + 2a - 21$), with $T' - C + \widetilde W(12 + 2a) \le a$ (\eqref{eq:Z1} for $36, 36 - a, 12 + 2a$, as $T' - C = \widetilde W(36) + \widetilde W(36 - a)$) and $F(12 + a) \le 1 + \Upsilon \le 1 + U$. \Cref{tab:cert-r6-three-d2} proves $66P \le 594 = 66B$: rows~(1)--(3) are three times \eqref{eq:Z12} with $E \ge C$ and $\Upsilon \le U$, rows~(4)--(6) are (a)--(c), row~(7) is $T' \le P$, and rows~(8)--(12) are $J \ge U + 2r$ and the lower bound for $K$ against \eqref{eq:Z8}, with $\max(2q, p + r) \ge (8q + 3p + 3r)/7$.

\certtables{r6-three-d2}

\subsection{Row 6: four windows}\label{sec:app-corners-four}

Let $N = 4$ in Row~6, with $(L, D, B, e) = (84, 37, 9, 36)$, so $37/5 < a \le 37/4$. On $[37/5, 47/6]$, \cref{tab:cert-r6-four-a} proves $4P \le 37 - a/6 < 36$: there \eqref{eq:Z4} with $(k,j) = (5,2)$ reads $4P \le 37 - a + 2(w_2 + w_3)$ (both positive parts vanish), and $4w_2, 6w_3 \le a$ are the brackets $[0040]$, $[0006]$. The values of $37 - a/6$ at $a = 37/5, 47/6$ are $1073/30$, $1285/36$.

\certtables{r6-four-a}

On $[47/6, 42/5]$, $F(47) = \sum_{i=0}^4 \widetilde W(47 - ia)$ as $47 - 5a \le a$; merging the windows in the index pairs $(4,2)$, $(3,2)$, $(4,0)$, $(3,0)$, $(1,1)$ gives $2F(47) \le F(94 - 2a) - F(94 - 7a)$, with the reflections $F(47) = P + 5$, $F(94 - 2a) = 52 - 2a$. With $F(94 - 7a) \ge P$ (monotonicity, $94 - 7a \ge 37$), resp.\ $F(94 - 7a) \ge P - (7a - 57)$ (Lipschitz continuity), \cref{tab:cert-r6-four-b-lo} proves $3P \le 42 - 2a$ for $a \le 57/7$ (with row~(6)) and $3P \le 5a - 15$ for $a \ge 57/7$ (with row~(6$'$)), with the terms of \cref{tab:cert-r6-four-b-lo-terms}. So $3P \le 42 - 2a + (7a - 57)_+$, whose values at $a = 47/6, 57/7, 42/5$ are $79/3, 180/7, 27$; so $3P \le 27 = 3B$.

\certtables{r6-four-b-lo}

For $42/5 \le a \le 37/4$ write $M = F(10)$, $X_1 = 37 - 2a$, $Y_1 = 47 - 3a$, $H = F(2a)$. As $2w_0 + \widetilde W(10 + a) \le a$ gives $F(10 + a) \le M + a - 2w_0$, \eqref{eq:win-scale} on $[10 + a, X_1]$ if $a \le 9$ (and, if $a > 9$, $F(X_1) \le F(10 + a)$ with $F(20 + 2a) - F(2X_1) \le 2(3a - 27)$) gives
\begin{equation}\label{eq:Z13}
  F(2X_1) \ge F(20 + 2a) + 2F(X_1) - 2M - 2a + 4w_0 - 2(3a - 27)_+ .
\end{equation}

\emph{Case $42/5 \le a \le 17/2$.} Let $u = 37 - 3a$, $v = Y_1 - a$, $q = 4a - 10 \ge 2u$. Applying \eqref{eq:Z1} to the triples $(v, q + a, 47)$ and $(v, 47 - a, q + 2a)$ (with $F(v) = \widetilde W(v)$ as $47 - 5a \le a$), merging $(Y_1, X_1)$, $(Y_1, 37 - a)$, $(Y_1 + a, 37 - a)$ and using $\widetilde W(t) = a - \widetilde W(L + a - t)$ gives
\begin{align*}
  2F(v) + F(q + 2a) - F(q) + F(47) - F(Y_1 + a) &\le 2a, \tag{a}\\
  w_2 + 2w_1 + 2\widetilde W(Y_1) + \widetilde W(Y_1 + a) &\le 3a - F(6a) + F(3a). \tag{b}
\end{align*}
The anchor $(1,2)$ on $(10, 2u)$ gives $M + F(2u) + \widetilde W(3a) \le 42 - 6a + F(6a)$. As $2\widetilde W(Y_1) + \widetilde W(Y_1 + a) = F(Y_1 + a) + F(Y_1) - 2F(v)$, adding (a), (b) and this anchor bound (with $F(47) = P + 5$) cancels $2F(v)$, $F(Y_1 + a)$, $F(3a)$, $F(6a)$; this is row~(1) of \cref{tab:cert-r6-four-c}, which proves $6P \le 54 = 6B$. Row~(2) is the superadditivity of $\widetilde W_{2a}$ on $(2X_1, q + 2a - 2X_1)$: since $2X_1 \le q + 2a$ and $\widetilde W_{2a}(q + 2a - 2X_1) = 0$ (as $10a - 84 \le a$), $F(q + 2a) - F(q) = \widetilde W_{2a}(q + 2a) \ge \widetilde W_{2a}(2X_1) = F(2X_1) - F(2u)$. Rows~(3), (4) give \eqref{eq:Z13} (where $(3a - 27)_+ = 0$), row~(5) is the anchor $(1,1)$ on $(10, u)$, $M + w_3 + H \le F(Y_1)$, row~(6) is $F(20 + 2a) \ge P - 17 + 2a$, and row~(7) is the bracket $[0211]$, $2w_1 + w_2 + w_3 \le a$.

\certtables{r6-four-c}

\emph{Case $17/2 \le a \le 37/4$.} Adding the anchors $(1,2)$ on $(10, X_1)$, $(2,2)$ on $(X_1, Y_1)$, $(1,4)$ on $(10, 2X_1)$ and $w_1 + \widetilde W(Y_1 + a) \le a - \widetilde W(4a)$, and reflecting $F(84 - 5a)$ and $F(84 - 4a)$, gives
\begin{equation*}
  2M + 2F(X_1) + w_1 + F(2X_1) - 3H \le 84 - 8a. \tag{c}
\end{equation*}
Bound $\widetilde W(74 - ja)$ ($0 \le j \le 5$) below by $w_i + w_{j-i}$ (merging) and add $F(74 - 6a) \ge 2w_3 + H$ (\eqref{eq:win-scale} on $[a, 37 - 3a]$); the total is $F(74) = 32 + M$. Each choice of the index pairs $(i, j - i)$, one for each $j$, gives such a bound (d); we use the pairing $(00, 01, 11, 12, 22, 23)$ and the same pairing with $22$ replaced by $13$. \Cref{tab:cert-r6-four-d-lo} proves $47P \le 624 - 71a/3$ for $17/2 \le a \le 9$, and \cref{tab:cert-r6-four-d-hi} proves $47P \le 408 + a/3$ for $9 \le a \le 37/4$, with the terms of \cref{tab:cert-r6-four-d-lo-terms}. Rows~(2)--(4) are the shift of $[X_1, 20]$ by $2a$ (\eqref{eq:win-scale} with $n = 1$, $m = 2$, as $20 + 2a \ge 37 = X_1 + 2a$), $F(20 + 2a) \ge P$, and $F(20) \ge 2M + H$ (\eqref{eq:win-scale} on $[a, 10]$); they give $F(20 + 2a) - P \ge 3(2M + H - F(X_1))/4$. The following rows, up to the pairings, give \eqref{eq:Z13}, and the last row is $9M \le a$ (as $9 \cdot 10 \le 84 + a$). So $47P \le 624 - 24a + 8(3a - 27)_+ + a/3$, whose values at $a = 17/2, 9, 37/4$ are $2537/6$, $411$, $4933/12$; so $47P < 423 = 47B$.

\certtables{r6-four-d-lo}
\certtables{r6-four-d-hi}

\subsection{Finite checks}\label{sec:app-corners-checks}

\begin{lemma}[Finite checks]\label{lem:win-checks}
The following finite claims hold.
\begin{enumerate}[label=\textup{(\roman*)},leftmargin=2.4em]
\item For the six rows and the low corners with $7 \le n \le 11$: the values of $U_k$, $U_\ell$ at $e$, $D$, $f$ (\cref{tab:S-intervals}); $\max(1/(r(r+1)), D - 1/r) \le B$ with $r = \lceil 1/D \rceil$; and $\lceil 2n/5 \rceil \le (3L + n)/(5n)$ for $n = 10, 11$.
\item For every bracket combination of Case~4 of \cref{lem:win-low}, of the initial ranges of \cref{sec:app-corners-r123}, and $4[21] + [04]$, $2[21] + [13]$ on $[23/3, 8]$, $[8, 25/3]$ in Row~4: each bracket $[b_0 \cdots b_{N-1}]$ has $\sum_i b_i(x - iA) - L \le A$ at the left endpoint, all window coefficients of the combination are equal, and the resulting bound at the right endpoint is at most $B$.
\item In the reduction of the six rows: $Ls \le Lt_m$ for the stated $m$, and, for each excluded $N$ up to the threshold, the comparison of $(s - pD/(N+1))_+$ or of $B_m$ with the slack; for Row~$4$ with $N = 4$, $A/4 + (14 - 3A)_+ \le 3/2$ at $A = 23/5, 14/3, 23/4$.
\item The linear identities behind the weighted column sums and final combinations in Rows~2 and~3 (\cref{sec:app-corners-r123}), the combinations with weights $(1,5,1,1,9,1)$ and $5, 4, 6$ and the five merged inequalities with weights $2, 1, 2, 2, 1$ (with the merges and the clock $2a$ behind them) together with the values $285, 284, 294$ of $387 - 2a + 2(6a - 309)_+$ at $a = 51, 103/2, 105/2$ in Row~5 and the two final combinations in Row~6 (\cref{sec:app-corners-three}), and the comparisons of linear functions of $a$ used in Rows~2 and~3, at the endpoints of the relevant ranges.
\end{enumerate}
\end{lemma}

\begin{proof}
Each claim is an evaluation at finitely many rational points, confirmed in exact arithmetic by the ancillary scripts. The weighted combinations among them are, moreover, the tabulated certificates of this appendix, which an ancillary script checks row by row (\cref{sec:app-checks}).
\end{proof}

\section{The uniform lower bound with constant two}\label{sec:app-sharp}

\begin{proof}[Proof of \cref{prop:sharp-lower}]
We restore integer endpoints omitted in \cref{prop:basic-lower}, using that the summands in $\Sigma(A)$ are distinct, \cref{prop:S-formula} (its upper bound, \cref{cor:trivial-group}, is proved independently) and the reflection construction of \cref{prop:dedup-refl}. For $c\ge1$ see the end of the proof of \cref{prop:basic-lower}. \Cref{prop:sharp-lower} is used only for the second assertion of \cref{thm:main}. Let $0<c<1$, $d=\min(c,1-c)$, $p=p(n)$. If $M_n(d)=d/g(n)$ we use the ray; otherwise, if $S(d)\ge P_p(d)$, the interval staircase $U_k$ with $k$ as in \cref{prop:basic-lower}; otherwise $P_p(d)>\max\{S(d),d/g(n)\}$ and we use the prime staircase (Case~1). For the ray, and for $U_k$ when only one band meets $(0,d)$, the construction of \cref{prop:basic-lower} in $1\le x<dn$ loses at most $1$ relative to $nM_n(d)$; this gives $F_c(n)\ge n\Gamma_n(c)-1$ if $c\le1/2$, and if $c>1/2$ the construction lies in $[1,n-\lfloor cn\rfloor-1]$ (for integers $x$, $x<dn$ iff $x\le n-\lfloor cn\rfloor-1$, as in the proof of \cref{prop:basic-lower}) and the reflection adjoins $\lfloor cn\rfloor-\lfloor n/2\rfloor>n(c-1/2)-1$ elements, so the loss is $<2$. By \cref{tab:S-intervals}, at least two bands of $U_k$ meet $(0,d)$ only if $d>1/4$ and $k\in\{5,7,10\}$, and $k=10$ only if $d\le1/3$ (rows $2$, $3$); this is Case~2.

\emph{Case 1: prime staircase.} Let $m=p-1$ and $a=\lceil mc\rceil\le m$. We claim
\begin{equation}\label{eq:prime-gamma-sym}
  \Gamma_n(c)=\frac1p\sum_{j=0}^m\Bigl(c-\frac jm\Bigr)_+=P_p(c).
\end{equation}
For $c\le1/2$ this is $\Gamma_n(c)=P_p(d)$; for $c>1/2$, $\Gamma_n(c)=c-1/2+P_p(1-c)=P_p(c)$ by \cref{lem:Pm-reflect}.

For $0\le j<a$ let layer $j$ consist of the integers $x$ with $jn/m<x\le cn$ and $x\equiv-jn\pmod p$; as $p\nmid n$ and $a<p$, the layers are disjoint. Choose $\mathcal E\subseteq\{1,\dots,a-1\}$ with $m\mid jn$ for $j\in\mathcal E$ and no subset of $\mathcal E$ summing to $m$, and adjoin the $|\mathcal E|$ endpoints $x_j=jn/m$, $j\in\mathcal E$. As $j<mc$, $0<x_j<cn$; as $mx_j=jn$ and $m\equiv-1\pmod p$, $x_j\equiv-jn\pmod p$, so $x_j$ is in the class of layer $j$ but not interior. If distinct elements $y_r$ (in the class of layer $j_r$) sum to $n$, then $n\equiv-(\sum_rj_r)n\pmod p$, so $\sum_rj_r\equiv-1\pmod p$ and $\sum_rj_r\ge m$; and $y_r\ge j_rn/m$, with equality only if $y_r=x_{j_r}$, so $\sum_rj_r\le m$. Then all $y_r=x_{j_r}$, and the distinct $j_r\in\mathcal E$ sum to $m$, which is excluded.

\emph{Counting.} Writing $x=pu-jn$, $jn/m<x\le cn$ iff $jn/m<u\le(c+j)n/p$ (as $1+1/m=p/m$), so layer $j$ has $\lfloor(c+j)n/p\rfloor-\lfloor jn/m\rfloor$ interior points. As $(c+j)n/p-jn/m=n(c-j/m)/p$ and $n\Gamma_n(c)=\sum_{j<a}n(c-j/m)/p$ by \eqref{eq:prime-gamma-sym}, the loss is
\[
  \sum_{j=0}^{a-1}\Bigl(\Bigl\{\frac{(c+j)n}p\Bigr\}-\Bigl\{\frac{jn}m\Bigr\}\Bigr)-|\mathcal E|.
\]
The $a$ numbers $\{(c+j)n/p\}$ lie in one coset of $(1/p)\Z$ modulo $1$ and are distinct (as $p\nmid n$), so the $i$-th largest is $<1-i/p$ ($0\le i<a$) and their sum is $<\phi(a):=a-a(a-1)/(2p)$. So the loss is $<\Delta:=\phi(a)-\sum_{j<a}\{jn/m\}-|\mathcal E|$; we show $\Delta<2$. As $\phi(a+1)-\phi(a)=1-a/p>0$ for $a<m$, $\phi$ increases on $\{1,\dots,m\}$; $\phi(m)=m/2+m/p<m/2+1$. If $p\le3$ or $a\le2$, take $\mathcal E=\varnothing$: $\Delta\le\phi(2)=2-1/p<2$.

Let $a\ge3$; then $p\ge5$, all primes below $p$ divide $n$, and $h=\gcd(m,n)$ is even. For $p\le13$ we take $\mathcal E$ from \cref{tab:prime-endpoints}. The endpoints are integers: for $p=5$ as $\mathcal E=\{2\}$ and $2n/4=n/2\in\Z$; for $p\in\{7,11\}$ as $m=6,10$ is squarefree, so $m\mid n$; for $p=13$ as $12\mid n$ (below). Every index in $\mathcal E$ is less than $a$, and no subset of $\mathcal E$ sums to $m$: $\{2\}$ and the prefixes $\{1,\dots,a'\}$ have total $<m$; in the last rows for $p=11,13$, two of the large indices $m/2,\dots,m-4$ sum to at least $m+1$, and one of them plus a subset of $\{1,2\}$ is at most $m-1$. The last column bounds $\Delta$ by $\phi(a)-|\mathcal E|$ at the largest $a$ of the row (by $\phi(a)-(a-1)$ if $\mathcal E=\{1,\dots,a-1\}$), as $\phi$ is increasing; so $\Delta<2$. All $35$ pairs $(p,a)$, $p\le13$ ($a\le2$ included), are checked by computer (\cref{sec:app-checks}).

\begin{table}[htbp]
\centering\small
\caption{Restored endpoints $jn/m$, $j\in\mathcal E$, for $p\le13$, $a\ge3$ (Case~1 of the proof of \cref{prop:sharp-lower}); for $a\le2$, $\mathcal E=\varnothing$. The last column bounds $\phi(a)-|\mathcal E|\ge\Delta$ (for $p=13$, $3\le a\le4$, it is $\phi(a)-(a-1)$); every entry is $<2$, the largest being $25/13$.}\label{tab:prime-endpoints}
\begin{tabular}{@{}cccc@{}}
\toprule
$p$ & range of $a$ & $\mathcal E$ & bound for $\Delta$ \\
\midrule
$5$ & $3\le a\le4$ & $\{2\}$ & $\phi(4)-1=9/5$ \\
$7$ & $3\le a\le6$ & $\{1,2\}$ & $\phi(6)-2=13/7$ \\
$11$ & $a=3$ & $\{1,2\}$ & $\phi(3)-2=8/11$ \\
$11$ & $4\le a\le6$ & $\{1,2,3\}$ & $\phi(6)-3=18/11$ \\
$11$ & $7\le a\le10$ & $\{1,2\}\cup\{5,6\}$ & $\phi(10)-4=21/11$ \\
$13$ & $3\le a\le4$ & $\{1,\dots,a-1\}$ & $1-a(a-1)/26<1$ \\
$13$ & $5\le a\le8$ & $\{1,2,3,4\}$ & $\phi(8)-4=24/13$ \\
$13$ & $9\le a\le12$ & $\{1,2\}\cup\{6,7,8\}$ & $\phi(12)-5=25/13$ \\
\bottomrule
\end{tabular}
\end{table}

For $p=13$, $6\mid n$ and also $4\mid n$, so $12\mid n$: otherwise $g(n)=4$; but $P_{13}(37/84)=3/28<37/336=(37/84)/4$, and as $P_{13}$ is convex, $1$-Lipschitz and $P_{13}(0)=0$, $P_{13}(d)\le d/4$ on $[0,37/84]$ and $P_{13}(d)\le3/28+d-37/84=d-1/3\le S(d)$ on $[37/84,1/2]$, contradicting $P_{13}(d)>\max\{S(d),d/4\}$.

Finally let $p\ge17$. As $P_p(d)>S(d)$, \cref{lem:finite-selection} gives $p\le2\lfloor1/d\rfloor$, so $md<pd\le2$. As $mc>a-1\ge2>md$, $c>1/2$, $d=1-c$ and $mc=m-md>m-2$, so $a\ge m-1$. Let $\mathcal E=\{j:m/2\le j<a,\ m\mid jn\}$; two distinct elements sum to more than $m$ and each is $<m$, so no subset sums to $m$. Write $m=hm_1$, $n=hn_1$ with $\gcd(m_1,n_1)=1$. For $0\le j<m$, $\{jn/m\}=\{jn_1/m_1\}$ takes each value $i/m_1$ ($0\le i<m_1$) exactly $h$ times, with sum $(m-h)/2$, and $m\mid jn$ iff $m_1\mid j$, which holds for exactly $h/2$ indices $j\in[m/2,m-1]$ ($h$ even). So $\sum_{j=0}^{m-1}\{jn/m\}+\#\{m/2\le j\le m-1:m\mid jn\}=m/2$, and each $j\ge a$ contributes $\{jn/m\}+\ind_{m\mid jn}\le1$. Hence $\Delta\le\phi(m)-(m/2-(m-a))<1+(m-a)\le2$.

\emph{Case 2: interval staircase with at least two bands.} Here $S_k(t):=\Leb(U_k\cap[0,t])$, $S(d)=S_k(d)\ge P_p(d)$, $M_n(d)=S(d)$, $k\in\{5,7,10\}$, $d>1/4$, and $2/7\le d\le1/3$ if $k=10$.

First, $P_k(t)>S_k(t)$ for $0<t<1$. In $(0,1)$ the bands of $U_k$ are $(j/(k+1),j/k)$, $1\le j\le k$, separated by the gaps $(0,1/(k+1)]$ and $[j/k,(j+1)/(k+1)]$, $1\le j<k$. At $t=j/k$, $1\le j<k$, the bands $i\le j$ lie in $[0,t]$ and band $j+1$ starts after $t$, so
\[
 S_k\Bigl(\frac jk\Bigr)=\sum_{i=1}^j\Bigl(\frac ik-\frac i{k+1}\Bigr)=\frac{j(j+1)}{2k(k+1)}=\frac1{k+1}\sum_{i=0}^{j}\frac{j-i}k=P_{k+1}\Bigl(\frac jk\Bigr).
\]
So $S_k(j/k)\le P_k(j/k)$ by \cref{lem:Pm-monotone}, and the computation below shows that the inequality is strict. As $(j-1)/(k-1)<j/k<j/(k-1)$, the grid points $i/(k-1)$ below $j/k$ are those with $i\le j-1$; so, using $(j-1)/(k-1)+(j+1)/(k+1)=2(jk-1)/(k^2-1)$,
\[
 P_k\Bigl(\frac jk\Bigr)=\frac1k\sum_{i=0}^{j-1}\Bigl(\frac jk-\frac i{k-1}\Bigr)=\frac{j^2}{k^2}-\frac{j(j-1)}{2k(k-1)},\qquad
 P_k\Bigl(\frac jk\Bigr)-S_k\Bigl(\frac jk\Bigr)=\frac{j(k-j)}{k^2(k^2-1)}>0.
\]
On a gap $[j/k,(j+1)/(k+1)]$, $S_k$ is constant and $P_k$ nondecreasing, so it persists; on the first gap $S_k=0<t/k\le P_k(t)$. On a band, $S_k$ has slope $1$ and $P_k$ slope at most $1-1/k$ (for $t<1$ at most $k-1$ of the $k$ grid points $i/(k-1)$ lie below $t$), so $P_k-S_k$ strictly decreases; it is positive at the right ends of the bands $j<k$, and on the last band $(k/(k+1),1)$ it decreases to $P_k(1)-S_k(1)=1/2-1/2=0$.

If $p=p(n)\le k$, then \cref{lem:Pm-monotone} gives $P_p(d)\ge P_k(d)>S_k(d)=S(d)\ge P_p(d)$, a contradiction. So all primes $q\le k$ divide $n$; as $5,7,10$ are squarefree, $k\mid n$.

\emph{The set.} It consists of the integers $x\in[1,cn]$ with $x/n\in U_k$, together with some right endpoints $jn/k\in\Z$ and left endpoints $jn/(k+1)\in\Z$ in $[1,cn]$, such that no subset of the indices of the adjoined right (left) endpoints sums to $k$ ($k+1$). (As $\gcd(k,k+1)=1$ and $c<1$, no integer is both.) Each element, with the index $j$ of its band or endpoint, has $kx/n\le j\le(k+1)x/n$, the left inequality strict unless $x$ is a right endpoint and the right one strict unless $x$ is a left endpoint. If distinct elements sum to $n$, their indices sum to an integer in $[k,k+1]$; the value $k$ forces all of them to be adjoined right endpoints and $k+1$ all adjoined left endpoints, both excluded.

\emph{Counting.} For $0<t<1$ with $kt\notin\Z$, $t\in U_k$ iff $\{kt\}+t>1$, $\{k(1-t)\}+(1-t)=2-(\{kt\}+t)$, and $\{kt\}+t=1$ iff $t=j/(k+1)$. So outside finitely many points exactly one of $t,1-t$ lies in $U_k$; integrating over $(d,c]$ when $c>1/2$ gives $S_k(c)=(c-1/2)_++S_k(d)=\Gamma_n(c)$. Let $N=\lceil(k+1)c\rceil-1$, the number of bands meeting $(0,c)$. The integers of $n(U_k\cap(0,c])$ in a band, full or cut off at $cn$, are those of an interval of length $L$ open at least at its left end, at least $L-1$ of them; so there are at least $n\Gamma_n(c)-N$ band points, and each restored endpoint reduces the loss by $1$. As $c<1$, $N-1<(k+1)c-1<kc$, so the right endpoints $jn/k$, $1\le j\le N-1$, are integers ($k\mid n$) strictly below $cn$, not band points. Restore the first $\min(N-1,h_k)$ of them, $h_k=2,3,3$ for $k=5,7,10$ (index sums $\le3,6,6<k$). The loss is then at most $N-\min(N-1,h_k)\le2$ if $N\le h_k+2$. This covers $k=5,7$: $d>1/4$ gives $c<3/4$, so $\lceil6c\rceil\le5$ and $N\le\lceil6c\rceil-1\le4$ ($k=5$), resp.\ $N\le\lceil8c\rceil-1\le5$ ($k=7$); and $k=10$ with $c\le1/2$, as then $N\le\lceil11/2\rceil-1=5$.

Let $k=10$, $c>1/2$. Then $d\in[2/7,1/3]$, $c\in[2/3,5/7]$, $11c\in[22/3,55/7]$ and $N=7$ (also at both ends); restoring the right endpoints of index $1,2,3$ leaves a loss $\le4$. \emph{If $11\mid n$}, also restore the left endpoints $n/11$, $2n/11$ (index sum $3<11$; they lie in $[1,cn]$ and are distinct from the other elements), leaving a loss $\le7-5=2$. \emph{If $11\nmid n$}, the $\{jn/11\}$, $1\le j\le7$, are distinct nonzero multiples of $1/11$, with sum $\ge28/11$. The bands $j\le6$ are full, as $6/10<2/3\le c$, and contain exactly $jn/10-\lceil jn/11\rceil=n(j/10-j/11)-(1-\{jn/11\})$ integers, since their right endpoints are integers; so band $j$ loses $1-\{jn/11\}$. For $j=7$: if $cn\ge7n/10$ the same count applies; otherwise the band contributes the $\lfloor cn\rfloor-\lfloor7n/11\rfloor\ge n(c-7/11)-(1-\{7n/11\})$ integers in $(7n/11,cn]$, so again the loss is at most $1-\{7n/11\}$ (also if $cn\in\Z$). With the three restored right endpoints (below $cn$), the total loss is at most $7-28/11-3=16/11<2$.

In all cases the set lies in $[1,\lfloor cn\rfloor]$, has $\ge n\Gamma_n(c)-2$ elements and no subset summing to $n$.
\end{proof}

\section{Summary of the finite checks}\label{sec:app-checks}

Several proofs reduce a statement on an interval to finitely many rational inequalities; that reduction is always proved in the text. All of these (\cref{tab:finite-checks}), including the items of \cref{lem:fs-checks,lem:lg-checks} also verified by hand, are confirmed in exact rational arithmetic by the ancillary scripts (Python standard library, with recorded output). Those on which the formalized results depend are also proved in Lean (\cref{sec:formalization}), some in a different form (\cref{sec:formal-scope}).

Several comparisons have no slack; for example, the margin $0$ is attained in \cref{lem:up-checks}\textup{(a)} (row~$4$ of \cref{tab:up-endpoints}), \textup{(b)} ($W_{13}=W_0$ at $r=84/37$ and $r=60/23$), \textup{(c)} (at the knots $r=84/37$ for $p=7$ and $r=60/23$ for $p=5$; see \cref{tab:up-checks-cd}) and \textup{(d)} (at $d=1/3$ in the third, fourth and seventh inequalities and at $d=37/84$ in the ninth), and in \cref{lem:fs-checks}\textup{(i)}; also in \cref{lem:finite-selection} ($B-P_{16}(t_4)=0$), in \cref{lem:S-lower-bounds}\textup{(b)}, \textup{(c)} (at $d=23/60,37/84$, resp.\ $79/280,67/220$), in \cref{lem:rel-checks}\textup{(b)} (at $v=1/4,5/16$) and in the corner condition $\max(1/(q(q+1)),D-1/q)\le B$ of \cref{sec:window} (at $D=79/280,67/220,23/60,37/84$ and at every low corner $t_m$, where both terms equal $B_m$). The estimates entering these comparisons are used at full strength.

\begin{table}[!htbp]
\centering\footnotesize
\caption{Finite checks in exact rational arithmetic.}\label{tab:finite-checks}
\begin{tabular}{@{} >{\raggedright\arraybackslash}p{3.3cm} >{\raggedright\arraybackslash}p{11cm} @{}}
\toprule
Location & Claims checked \\
\midrule
\cref{prop:S-formula,rem:S-shape,lem:finite-selection,rem:periods} & Staircase bands on the six rows; the nine differences $B - P_{16}(D)$; periods $12$, $420$ and \cref{tab:period-420}; the corners compared in \cref{rem:S-shape}. \\
\cref{prop:sharp-lower} & The $35$ endpoint choices for primes $p \le 13$ (\cref{tab:prime-endpoints}); the strict comparison $P_k>S_k$ at the right endpoints $j/k$ for $k\in\{5,7,10\}$; the restored index sums and the number $N=7$ of bands for $k=10$; the saving $\sum_{j\le7}\{jn/11\}\ge28/11$ for every residue $n\not\equiv0\pmod{11}$; a regression test of the interval-staircase restoration. \\
\cref{prop:basic-lower,prop:sharp-lower} & End-to-end test of the constructions of \cref{sec:app-sharp} (rays, interval staircases with one or more bands, prime staircases with $p\le17$, and the reflection): for all $n\le240$ on a grid of values of $c$, and for several highly divisible $n$, the set is built, and $A\subseteq[1,\lfloor cn\rfloor]$, $n\notin\Sigma(A)$ and $|A|\ge n\Gamma_n(c)-2$ are verified. \\
\cref{lem:win-checks} & Endpoint inequalities and weighted window combinations for the corners, including the cancellation with weights $2,1,2,2,1$ and the values $285,284,294$ of the Lipschitz certificate for Row~$5$, $51\le a\le105/2$; the worked certificate of \cref{rem:certificate-example}; every other endpoint evaluation of \cref{sec:app-corners}, including the four-window margins $0$ at $a=42/5$ and $1/6$ at $a=17/2$ in Row~$6$. \\
\cref{sec:app-corners} (tables) & Every tabulated certificate of \cref{sec:app-corners}: each row is re-expanded from its source (merge, bracket, reflection, \eqref{eq:win-scale}, slice, anchor, centre, \eqref{eq:Z1}, \eqref{eq:Z2}, Lipschitz or monotonicity step), with its side conditions checked on the whole range of $a$; the weighted sum of the rows is the stated bound identically in $a$; the bound is evaluated at the endpoints and kinks; the printed tables, including the shared tables of certificates that differ in one row and the piecewise tables of two-row certificates, are generated from the stored certificates. Each target is $cB$ ($c$ the coefficient of $P$), with $D$, $B$, $e$ of its corner; the pieces of \cref{tab:app-corners-cover} cover each case, each certificate is in one case, both cases of a split cover the same range, and the cases are the $N$ left by the reduction. Case hypotheses, \cref{lem:win-low} and the ranges proved in the text are taken from the text. \\
\cref{rem:example-Z2,lem:rel-checks,lem:up-checks} & The numbers of \cref{rem:example-Z2}; endpoint values for \cref{thm:scalar-relative}, including $S(v)\le v/5$ at $v=1/4,2/7,3/10,5/16$ and the gap $5/756$ at $d=37/84$; \eqref{eq:pre-D} at \cref{tab:up-endpoints}; sparse, short-reflection and three-layer bounds. \\
\cref{lem:sm-checks,lem:lg-checks} & Order-two and order-three endpoints, including $1-r/9\le2W$ for $4\le r\le6$ (\cref{prop:sm-order-two}); dense and sparse middle and long targets, including the polynomial identity for the second entry in \cref{prop:lg-dense-long} and the affine bounds of \cref{lem:lg-checks}\textup{(iv)}. \\
\cref{sec:questions} & The values in \cref{tab:small} and the statements after it, by exact search (branch and bound with its pruning bound, each optimal set re-verified to avoid $n$, and exhaustive search for $n\le24$): $F_c(n)$ for all $n\le100$ ($c=1/3,1/2$), $n\le66$ ($c=2/3$), $n\le56$ ($c=3/4$). \\
\cref{lem:fs-checks} & Case bounds for kernels of order $5$ and $7$, and the constants of items \textup{(ii)} and \textup{(iv)}; the sparse inequalities and their tails. \\
\cref{tab:S-intervals,rem:deficit-example,rem:divisor-sharp,rem:pre-sharp,tab:up-short-cases,tab:up-checks-cd,tab:lg-Wtilde,rem:lg-prime-vertex} & The numbers in the examples, remarks and tables that accompany the proofs: the band sums and the columns $q=\lceil1/D\rceil$ of \cref{tab:S-intervals}; the deficit example and $h_*(1/m)=S(1/m)$ (for $m<60$, as a check of the proof); the prime staircase at $x=1$ in \cref{rem:pre-sharp}; the $\zeta$-coefficients in \cref{tab:up-short-cases}, and every minimum margin and its location in \cref{tab:up-checks-cd} (against the scripts for \cref{lem:up-checks}); the values of $\widetilde W$ in \cref{tab:lg-Wtilde}; the vertex value in \cref{rem:lg-prime-vertex}; the exact gap $P_k(j/k)-S_k(j/k)$ in \cref{sec:app-sharp}; the margins quoted for the window of Case~2 in \cref{sec:relative}. \\
\bottomrule
\end{tabular}
\end{table}

\bookmarksetup{startatroot}
\section*{Acknowledgments}
We thank Jianbo Li, Yong Su, and Qi Zhang for helpful discussions, suggestions, and assistance.
This work was done with extensive use of AI systems directed by the authors; the authors are responsible for all of its content.


\begin{thebibliography}{99}

\bibitem{EG80}
P.~Erd\H{o}s and R.~L.~Graham,
\emph{Old and New Problems and Results in Combinatorial Number Theory},
Monographies de L'Enseignement Math\'ematique~28, Universit\'e de Gen\`eve, 1980.

\bibitem{EP361}
T.~F.~Bloom,
Erd\H{o}s Problem \#361,
\url{https://www.erdosproblems.com/361}, accessed December 2026.

\bibitem{Alon87}
N.~Alon,
Subset sums,
\emph{J. Number Theory} \textbf{27} (1987), 196--205, \href{https://doi.org/10.1016/0022-314X(87)90061-8}{doi:10.1016/0022-314X(87)90061-8}.

\bibitem{Basile}
B.~Beyer de Ryke,
Arithmetic oscillations in a prescribed subset-sum problem of Erd\H{o}s and Graham,
manuscript, revised version, 25 July 2026, linked from the discussion of~\cite{EP361},
\url{https://drive.google.com/file/d/1ltZiJN3Z4CFcrjWuLHKrxjBtLqAvq4pA/view}.

\bibitem{PM1}
Principia Math,
The Erd\H{o}s--Graham irregularity problem for subset sums,
manuscript, July 2026,
\url{https://github.com/antoshashakov/Principia-Math-Solutions/tree/main/erdos361}.

\bibitem{PM2}
Principia Math,
An inverse zero-sum theorem for dense subsets of an interval,
manuscript, August 2026,
\url{https://github.com/antoshashakov/Principia-Math-Solutions/tree/main/erdos361}.

\bibitem{Mat26}
M.~Matijasevick,
Forbidden subset sums in a linear range: an inverse theorem and the Erd\H{o}s--Graham irregularity problem,
arXiv:2611.17205, version~1, 12 November 2026, \url{https://arxiv.org/abs/2611.17205}.

\bibitem{Chan26}
ChanTinPing (GitHub user),
The lower envelope for forbidden subset sums in a linear interval,
manuscript, December 2026, \url{https://github.com/ChanTinPing/Erdos-361}, directory \texttt{paper/}, commit \texttt{a38a1ee}.

\bibitem{Hen26}
A.~Henriksson,
Forbidden subset sums and periodic approximation,
manuscript, version~1.1, 8 December 2026, \url{https://github.com/adkn-ox/erdos-number-theory-preprints}, directory \texttt{erdos-361}, commit \texttt{219df9c}.

\bibitem{Dav26}
C.~Davis,
Forbidden subset sums at the integer cutoffs,
project manuscript, 11--12 December 2026, \url{https://github.com/1337isnot1337/solved-conjectures}, file \texttt{results/erdos-361-critical/PROOF.md}, commit \texttt{d169ea9}.

\bibitem{Cauchy}
A.-L.~Cauchy,
Recherches sur les nombres,
\emph{J. \'Ecole Polytech.} \textbf{9} (1813), 99--116.

\bibitem{Davenport}
H.~Davenport,
On the addition of residue classes,
\emph{J. London Math. Soc.} \textbf{10} (1935), 30--32, \href{https://doi.org/10.1112/jlms/s1-10.37.30}{doi:10.1112/jlms/s1-10.37.30}.

\bibitem{Green05}
B.~Green,
A Szemer\'edi-type regularity lemma in abelian groups, with applications,
\emph{Geom. Funct. Anal.} \textbf{15} (2005), 340--376, \href{https://doi.org/10.1007/s00039-005-0509-8}{doi:10.1007/s00039-005-0509-8}.

\bibitem{KSV09}
D.~Kr\'al', O.~Serra, and L.~Vena,
A combinatorial proof of the removal lemma for groups,
\emph{J. Combin. Theory Ser. A} \textbf{116} (2009), 971--978, \href{https://doi.org/10.1016/j.jcta.2008.12.003}{doi:10.1016/j.jcta.2008.12.003}.

\bibitem{Szemeredi78}
E.~Szemer\'edi,
Regular partitions of graphs,
in: \emph{Probl\`emes combinatoires et th\'eorie des graphes}, Colloq. Internat. CNRS~260, CNRS, Paris, 1978, 399--401.

\bibitem{Roth53}
K.~F.~Roth,
On certain sets of integers,
\emph{J. London Math. Soc.} \textbf{28} (1953), 104--109, \href{https://doi.org/10.1112/jlms/s1-28.1.104}{doi:10.1112/jlms/s1-28.1.104}.

\bibitem{Kneser53}
M.~Kneser,
Absch\"atzung der asymptotischen Dichte von Summenmengen,
\emph{Math. Z.} \textbf{58} (1953), 459--484, \href{https://doi.org/10.1007/BF01174162}{doi:10.1007/BF01174162}.

\bibitem{Kneser56}
M.~Kneser,
Summenmengen in lokalkompakten abelschen Gruppen,
\emph{Math. Z.} \textbf{66} (1956), 88--110, \href{https://doi.org/10.1007/BF01186598}{doi:10.1007/BF01186598}.

\bibitem{FC}
Google DeepMind et al.,
\emph{formal-conjectures}, Erd\H{o}s Problem 361,
\url{https://github.com/google-deepmind/formal-conjectures}, accessed December 2026.

\bibitem{BD23}
M.~Bak\v{s}ys and Y.~Dillies,
Kneser's addition theorem, Lean formalization in \emph{LeanCamCombi},
\url{https://github.com/YaelDillies/LeanCamCombi}, 2023.

\bibitem{Lean4}
L.~de Moura and S.~Ullrich,
The Lean 4 theorem prover and programming language,
in: \emph{CADE 28}, LNCS 12699, Springer, 2021, 625--635, \href{https://doi.org/10.1007/978-3-030-79876-5_37}{doi:10.1007/978-3-030-79876-5\_37}.

\bibitem{Mathlib}
The mathlib Community,
The Lean mathematical library,
in: \emph{CPP 2020}, ACM, 2020, 367--381, \href{https://doi.org/10.1145/3372885.3373824}{doi:10.1145/3372885.3373824}.

\end{thebibliography}
\end{document}